\documentclass[11pt,a4paper]{article}
\usepackage[margin=27mm]{geometry}
\usepackage[T1]{fontenc}
\usepackage{lmodern,microtype}
\usepackage{amsmath,amssymb,amsthm,mathtools,enumitem,comment,xcolor,makecell,physics,subcaption,float}
\usepackage{graphicx}
\let\ewincludegraphics\includegraphics
\renewcommand{\includegraphics}[2][]{\IfFileExists{#2}{\ewincludegraphics[#1]{#2}}{%
  \fbox{\parbox[c][30mm][c]{0.9\linewidth}{\centering\footnotesize\itshape figure file missing:\\ \detokenize{#2}}}}}
\usepackage[numbers,sort&compress]{natbib}
\usepackage[hidelinks]{hyperref}
\newtheorem{theorem}{Theorem}[section]
\newtheorem{corollary}[theorem]{Corollary}
\newtheorem{lemma}[theorem]{Lemma}
\newtheorem{proposition}[theorem]{Proposition}
\theoremstyle{definition}
\newtheorem{definition}[theorem]{Definition}
\newtheorem{remark}[theorem]{Remark}
\newtheorem{ass}[theorem]{Assumption}

\newcommand{\R}{\mathbb R}\newcommand{\N}{\mathbb N}\newcommand{\Z}{\mathbb Z}
\newcommand{\E}{\mathbb E}\renewcommand{\P}{\mathbb P}
\DeclareMathOperator{\cov}{cov}\DeclareMathOperator{\corr}{corr}
\providecommand{\Var}{\operatorname{Var}}
\newcommand{\1}{\mathbf 1}
\newcommand{\edgeworthpoly}[2]{\mathcal P_{#1}^{#2}}
\newcommand{\hatedgeworthpoly}[2]{\hat{\mathcal P}_{#1}^{#2}}
\newcommand{\errorSn}{\mathcal E^{S}}\newcommand{\errorTn}{\mathcal E^{T}}

\newcommand{\cw}{c_W}\newcommand{\CW}{C_W}
\newcommand{\B}{\mathcal B}

\usepackage{hyperref}
\hypersetup{
    colorlinks,
    linkcolor={blue!80!black},
    citecolor={green!50!black},
    urlcolor={blue!80!black}
  }

\title{Edgeworth expansions for high-dimensional maxima:\\ higher-order inference from pooled moments}
\author{
  Jirak, Moritz\\
  \texttt{University of Vienna}
  \and
  Peer, Daniel\\
  \texttt{University of Vienna}
}

\date{ \today}

\begin{document}

\maketitle
\begin{abstract}
    Let $\textbf{X}_1,\ldots, \textbf{X}_n \in  \R^d$ be i.i.d.\ random vectors, where the dimension $d\asymp n^\beta$ may be much larger than the sample size $n$. This paper develops Edgeworth-type expansions of arbitrary order $s$ for the maximum of the $d$ normalized sums and of the $d$ self-normalized sums, that is, of $d$ Student $t$ statistics. The components may be dependent. The approximation is the exponential of a sum of marginal Edgeworth terms, as suggested by a Poisson limit for the number of exceedances. Up to logarithmic factors, its error consists of a truncation term $n^{-(s+1)/2}$, a dependence term $d^{-(1-\rho)/(1+\rho)}$, where $\rho$ bounds the correlations, and a moment term. Examples show that none of the three can be removed. For self-normalized sums more than $s+3$ moments suffice, with no link to the dimension, and the dependence term is one-sided: to this order, dependence can make the resulting tests conservative but not liberal. The corrections can be estimated from pooled moments. The resulting critical values have a coverage error of the same order as the expansion, without resampling and without sample splitting. For the first two orders this remains true when the means are unknown, which yields simultaneous confidence intervals. For components with arbitrary moments the same holds with an additional term of order $n^{-1}d^{-1/2}$, and we show that no estimator of the distribution of the maximum can avoid this term. Since the procedure uses the data only through sums, tests of high order can be computed from short summaries when the observations or the components are held by several sites, and when the observations arrive sequentially.
\end{abstract}

\section{Introduction}

\subsection{Maxima of many sums}

Let $\textbf{X}_1,\ldots,\textbf{X}_n$ be i.i.d.\ copies of a centred random vector $\textbf{W}=(W_1,\ldots,W_d)^\top$ in $\R^d$, where $d\asymp n^\beta$ for some $\beta>0$. We study the distribution of the two statistics
\begin{align*}
    \max_{1\leq k \leq d} S_{n,k}, \qquad S_{n,k}=\frac{1}{\sqrt{n}}\sum_{i=1}^n X_{i,k},
    \qquad\text{and}\qquad
    \max_{1\leq k \leq d} T_{n,k}, \qquad T_{n,k}=\frac{\sum_{i=1}^n X_{i,k}}{\big(\sum_{i=1}^n X_{i,k}^2\big)^{1/2}}.
\end{align*}
These maxima are the basic tools for simultaneous inference on many means: tests of a high-dimensional mean vector against sparse alternatives, simultaneous confidence intervals, and screening. In practice the variances are unknown, so the self-normalized statistic, which is a monotone function of Student's $t$ statistic, is the one that is used. To calibrate a test one needs the distribution of the maximum at levels $x$ of order $\sqrt{2\ln d}$. At these levels each component is far out in its tail, and the quality of a normal approximation of a single component is governed by its relative error, which is of order $x^3/\sqrt{n}$.

The first central limit theorem for $\max_k S_{n,k}$ in high dimensions is due to Chernozhukov, Chetverikov and Kato \cite{Cher_Chet_Kato_2013}. They compare the maximum with the maximum of a Gaussian vector with the same covariance, with an error of order $\ln^{7/8}(dn)/n^{1/8}$, and they show that a multiplier bootstrap yields critical values with the same accuracy. The rate was improved to $n^{-1/6}$ and extended to hyperrectangles in \cite{Cher_Chet_Kato_2017}, to $n^{-1/4}$ in \cite{Chern_Chet_Kato_Koike_2022}, and to $n^{-1/3}$ in \cite{Fang_Koike_2021} for covariance matrices with eigenvalues bounded away from zero, in each case up to logarithmic factors. The rate $n^{-1/2}$ up to logarithmic factors was obtained in \cite{Miles_2022} and optimized in \cite{Chern_Chet_Koike_2023}. This is the natural limit for an approximation by a Gaussian maximum.

For self-normalized sums the Gaussian approximation in high dimensions is more recent. Das \cite{das_2024} treats hyperrectangles for vectors with independent components and shows that polynomial moments suffice for a dimension that grows exponentially with a power of $n$. Chang, Takatsu, Urban and Kuchibhotla \cite{chang_et_al_2025} prove a Berry--Esseen bound of order $\ln^{5/4}(d)/n^{1/8}$ for the maximum under a third moment. Su and Zhao \cite{su_zhao_2026} determine the admissible dimensions exactly: under a third moment and an upper bound on the correlations that stays away from one, the Gaussian approximation over hyperrectangles holds if and only if $\ln d=o(n^{1/3})$. A Cram\'{e}r-type moderate deviation theorem for the self-normalized Gaussian approximation is due to Qiu, Chen and Shao \cite{qiu_chen_shao_2025}.

To go beyond $n^{-1/2}$ one has to correct for skewness and higher cumulants. Koike \cite{koike_2024} established an Edgeworth expansion for normalized sums in high dimensions for random vectors that possess a Stein kernel, and proved that a double wild bootstrap is second-order accurate. Very recently, Das \cite{das_2026} derived Edgeworth expansions for componentwise self-normalized sums over hyperrectangles and determined the coverage error of several empirical and wild bootstrap rules for the one-sided and the absolute maximum. We compare our results with these two works in Section \ref{sec:intro_related}.

A second line of work looks at the same problem one component at a time. Fan, Hall and Yao \cite{fan_hall_yao_2007} showed how a large number of simultaneous $t$ tests can be calibrated by the normal or the $t$ distribution and by the bootstrap. Delaigle, Hall and Jin \cite{delaigle_hall_jin_2011} and Liu and Shao \cite{liu_shao_2014} showed that bootstrap calibration corrects the skewness of the $t$ statistic far out in the tails, and that calibration by the normal distribution undergoes a phase transition when $\ln d$ is of order $n^{1/3}$. The underlying tools are expansions of tail probabilities of the $t$ statistic with a relative error, see \cite{jing_shao_wang_2003} and \cite{wang_hall_2009}. It is also observed there, and in \cite{clarke_hall_2009}, that short-range dependence between the components is often harmless at small significance levels.

\subsection{The approximation and its error}

This paper combines the two points of view. Our starting point is the classical extreme value theory for dependent sequences \cite{leadbetter_ext} and its high-dimensional version in \cite{jirak_2015}: the number of components that exceed a high level $x$ is approximately Poisson, so that
\begin{align*}
    \P\Big(\max_{1\leq k \leq d} T_{n,k}\leq x\Big)\approx \exp\Big(-\sum_{k=1}^d \P\big(T_{n,k}>x\big)\Big).
\end{align*}
Each of the tail probabilities on the right-hand side has an Edgeworth expansion with a relative error. If we insert the expansions of order $s$, we arrive at the approximation
\begin{align}\label{eq:intro_approximation}
    \exp\Big(-d\big(1-\Phi(x)\big)+\sum_{r=1}^s\frac{1}{n^{r/2}}\sum_{k=1}^d \edgeworthpoly{r}{T_{n,k}}(D)\Phi(x)\Big),
\end{align}
where $\edgeworthpoly{r}{T_{n,k}}(D)\Phi$ is the term of order $r$ of the Edgeworth expansion of $T_{n,k}$. It depends on the law of $\textbf{W}$ only through the standardized moments of $W_k$ of order at most $r+2$. The same construction applies to the normalized sums.

Our main results, Theorems \ref{thm:edgeworth_exp} and \ref{thm:edgeworth_exp_self_norm}, bound the error of this approximation uniformly in $x$. The components may be dependent. We assume that $\textbf{W}$ is a function of independent innovations whose physical dependence measure in the sense of \cite{wu_weak_dependence} decays polynomially, that the correlations between different components are bounded by some $\rho<1$, and that pairs of components satisfy a Cram\'{e}r condition. Let $r=(1-\rho)/(1+\rho)$ and $L=\ln(en)$. For the maximum of the self-normalized sums the error of \eqref{eq:intro_approximation} is at most a constant times
\begin{align}\label{eq:intro_rate}
    \frac{L^{3(s+1)/2}}{n^{(s+1)/2}}+\frac{d^{-r}}{L^{(1-r)/2}}+n^{-(p-2)/2+\varepsilon},
\end{align}
where $p$ is the number of finite moments of the components. Let us discuss the three terms.

The first term is the \emph{truncation term}. It is the size of the first marginal correction that has been omitted, and it can be made smaller than any given power of $n$ by increasing $s$.

The second term is the \emph{dependence term}. The approximation \eqref{eq:intro_approximation} involves only the marginal laws of the components, and the dependence term is the price for ignoring their joint law. It decreases polynomially in the dimension. A larger dimension therefore permits a higher order: the truncation term dominates as soon as $\beta r\geq (s+1)/2$. Two features of the dependence term are worth noting. First, the rate at which the dependence decays does not enter. Second, the term is one-sided (Corollary \ref{cor:one_sided}): the distribution function of the maximum may exceed its approximation by this amount, but it cannot fall below it by more than the other two terms and a term that is smaller than the dependence term by a power of $n$. For a test that is calibrated by \eqref{eq:intro_approximation} this means that dependence can cost power but, to this order, not the level.

The third term is the \emph{moment term}. It disappears if $p>s+3$, which is the threshold that is known for a single self-normalized sum. In particular, the number of moments is not linked to the dimension. The reason is that a single large observation cannot produce an exceedance of a self-normalized sum. For normalized sums the situation is different: there the moment term is $d\,n^{1-P/2}L^{-P/2}$ if $P$ moments are finite, and $P>2(\beta+1)$ is necessary.

None of the three terms can be removed. In Section \ref{sec:sharpness} we give examples in which the truncation term and the dependence term are attained, including their logarithmic factors. The examples also show that no approximation based on the marginal laws alone can improve on the dependence term. The moment term is attained for normalized sums, and for self-normalized sums it is sharp up to the factor $n^{\varepsilon}$.

Two-sided tests are based on the maximum of the absolute values. In its approximation the corrections of odd order cancel (Corollary \ref{cor:absolute_maximum}). Without any correction the truncation error is then of order $L^3/n$, and with the correction of order $n^{-1}$ alone it is of order $L^6/n^2$.

\subsection{Estimated corrections}\label{sec:intro_pooled}

The approximation \eqref{eq:intro_approximation} contains unknown moments, but only in a special form: as sums over the components of polynomials in the standardized moments of order $3,\ldots,s+2$. Such sums can be estimated far more accurately than the moments of a single component, because all $nd$ entries of the sample contribute. We give three results of this kind.

Suppose first that the moments are the same for all components and that the means are known, as under the null hypothesis of a test. Then the moments can be estimated by pooled power sums of all entries, with an error of order $(nd)^{-1/2}$ in place of $n^{-1/2}$. For a sufficiently large dimension this error is negligible, even for corrections of high order. Theorem \ref{thm:empirical_bootstrap_paper} shows that the critical values $\hat{x}_u$ that are computed from \eqref{eq:intro_approximation} with estimated moments satisfy
\begin{align*}
    \P\Big(\max_{1\leq k \leq d} T_{n,k}\leq \hat{x}_u\Big)=u+O\bigg(\frac{L^{3(s+1)/2}}{n^{(s+1)/2}}+\frac{d^{-r}}{L^{(1-r)/2}}\bigg),
\end{align*}
uniformly for $u$ in a compact subset of $(0,1)$. For $s=2$, the case in which the errors of order $n^{-1/2}$ and $n^{-1}$ are removed, this holds if $d\gtrsim n$ and seven moments are finite, and if $d\gtrsim n^{15/8}$ under the minimal condition $p>5$.

Second, for $s\leq 2$ the same is true if the means are unknown and the entries are centred at the sample means (Theorem \ref{thm:unknown_means}). This yields simultaneous confidence intervals for the means of the form $\Bar{X}_k\pm\hat{y}\,s_{n,k}/\sqrt{n}$, that is, Student's $t$ intervals with a common critical value, whose coverage error is of the order \eqref{eq:intro_rate}.

Third, suppose that every component has its own moments. Then products of moments have to be estimated within each component. If sufficiently many moments are finite, Theorem \ref{thm:heterogeneous} gives the same coverage bound with the additional term $L^{3/2}/(n\sqrt{d})$, and without a lower bound on the dimension. This term is the price of not knowing the moments. Indeed, Theorem \ref{thm:lower_bound} shows that no estimator of the distribution function of the maximum has a smaller error, even if it uses all observations. For $s\leq 3$ the term is always of smaller order than the other two.

In all three results the maximum and its critical value are computed from the same sample, and neither resampling nor sample splitting is involved. It is the high dimension that makes the corrections estimable.

\subsection{Inference from summaries}\label{sec:intro_summaries}

The procedure has a structural feature that resampling methods do not share: it uses the sample only through sums. If the moments are equal and the means are known, the statistic $\max_k T_{n,k}$ and its critical value are functions of
\begin{align*}
    \sum_{i=1}^n X_{i,k},\qquad \sum_{i=1}^n X_{i,k}^2 \qquad (1\leq k\leq d),
\end{align*}
and of $O(s\ln n)$ pooled sums of clipped powers of the entries. This has three consequences, which we develop in Section \ref{sec:summaries}.
\begin{itemize}
    \item \emph{Observations held by several sources.} Each source transmits its own sums once. The centre adds them and obtains exactly the test that it would have computed from the pooled sample. There is no loss of accuracy and no condition on the number of sources, and the observations themselves are not transmitted.
    \item \emph{Components held by several sites.} If each site records some of the components, for instance the channels of a sensor array, it transmits the maximum of its own statistics and $O(s\ln n)$ pooled sums. The centre again obtains exactly the pooled test. This is possible because the approximation uses only marginal laws. The dependence between sites is ignored, which by the one-sided bound can cost power but, to that order, not validity. With the estimator for heterogeneous components a message consists of $3s+2$ numbers.
    \item \emph{Sequential data.} If the observations arrive one at a time, the sums are updated with each new observation. The memory requirement is $2d+O(s\ln n)$ numbers and does not grow with $n$.
\end{itemize}
Statistical inference from summary statistics of distributed data has been studied intensively, mostly for estimation and for tests in parametric and sparse models, see \cite{jordan_lee_yang_2019} and \cite{battey_et_al_2018}. For simultaneous inference, Yu, Chao and Cheng \cite{yu_chao_cheng_2020, yu_chao_cheng_2022} propose a distributed multiplier bootstrap that is carried out at a central machine on gradients received from the workers. For streaming data, summary-based updating of estimators and of their standard errors is developed in \cite{luo_song_2020}, and an online bootstrap in \cite{fang_xu_yang_2018}. Gaussian approximations for federated learning with local stochastic gradient descent are established in \cite{federated_leraning_wu}. All these results are of first order. The present paper shows that, for the maximum of many self-normalized sums, inference of arbitrarily high order is possible from a single round of very short messages.

Data that are split by components rather than by observations are called vertically partitioned in the literature on federated learning, see the survey \cite{liu_et_al_2024}. Lower bounds for distributed estimation usually quantify the loss that is caused by a limited communication budget, see \cite{zhang_duchi_jordan_wainwright_2013}. Our lower bound is of a different kind: it holds without any constraint on communication, and it shows that the summaries lose nothing in the rate.

Two limitations should be mentioned. Our guarantees hold for a fixed total sample size. They are not valid at data-dependent stopping times, which is the subject of the theory of confidence sequences, see \cite{waudby_smith_et_al_2024}. Moreover, we assume that all observations have the same distribution, so that sources with different distributions are not covered.

\subsection{Related work}\label{sec:intro_related}

\emph{Expansions in high dimensions.} The expansion of Koike \cite{koike_2024} concerns normalized sums. It is of second order and requires a Stein kernel. The feasible procedure is a double wild bootstrap, which is shown to be second-order accurate regardless of the covariance structure. That paper also contains a blessing of dimensionality of a different kind: a wild bootstrap that matches third moments is second-order accurate in high dimensions without studentization, if the covariance matrix has identical diagonal entries and bounded eigenvalues. Song and Feng \cite{song_feng_2026} transfer this second-order theory from the maximum to the $k$-th largest coordinate.

The work of Das \cite{das_2026} is closest to ours, since it treats self-normalized sums. It gives expansions with $s$ terms for the probabilities of hyperrectangles, under moment conditions, spectral bounds on the covariance matrix and Cram\'{e}r conditions, and it allows the dimension to grow exponentially in a fractional power of $n$. The terms of the expansion involve the joint law of the components. On this basis the coverage of bootstrap rules is analysed. Among other results, the row-wise empirical bootstrap can fail when $d$ is of order $n(\ln n)^3$, while the wild bootstrap attains the nominal level for the one-sided maximum with a coverage error of order $D^{3/2}/\sqrt{n}$, where $D=\ln(end)$, and, under stronger assumptions, of order $D^3/n$ for a double wild bootstrap of the one-sided maximum and for the wild bootstrap of the absolute maximum.

Our results are complementary. We consider only maxima, and only dimensions that grow polynomially. In exchange we obtain an approximation of arbitrary order that uses only the marginal laws, and a calibration that needs neither the joint law nor resampling. The routes differ as well: in \cite{das_2026} the reference is the Gaussian law with the correlation matrix of the components, and the dependence is treated by inclusion--exclusion over intersections of exceedances; here the reference is the product of the marginal laws, and the tool is the Poisson approximation of extreme value theory. Dependence is controlled through the bound on the pairwise correlations and the physical dependence measure, not through spectral bounds, and neither set of conditions contains the other. An upper bound on the correlations also appears in \cite{su_zhao_2026}. There it separates the range $\ln d=o(n^{1/3})$ of the Gaussian approximation from the range $d=o(\sqrt{n})$, which is all that can be had under arbitrary dependence between the components. The price is the dependence term in \eqref{eq:intro_rate}, which is absent when the joint law enters the approximation. The moment conditions are comparable: both approaches reach the full rate at about $s+3$ moments, and the lower bound of \cite{das_2026} for independent components shows that our moment term is sharp up to the factor $n^{\varepsilon}$.

\emph{Extremes and Poisson approximation.} The Poisson step of our argument is classical. It goes back to the theory of extremes of dependent sequences \cite{leadbetter_ext}, and the Chen--Stein method \cite{chen_1975,arratia_goldstein_gordon_1989} makes it quantitative; see also \cite{aldous_1989}. Combined with a normal approximation or a moderate deviation result for the single statistics, it yields the Gumbel limit for the maximum of a large number of statistics. Examples are the largest entries of sample correlation matrices \cite{jiang_2004,liu_lin_shao_2008,cai_jiang_2011,shao_zhou_2014}, the maximum deviation of sample covariances \cite{xiao_wu_2013}, the maximum of the periodogram \cite{davis_mikosch_1999}, maxima of independent random walks \cite{mikosch_yslas_2020} and two-sample tests for high-dimensional means \cite{cai_liu_xia_2014}. Closest to our setting is the work of Jirak \cite{jirak_2015} on the maximum of $d$ CUSUM statistics of a weakly dependent high-dimensional time series. There, as here, the dimension grows polynomially in $n$ at a rate that is tied to the number of moments, and the correlations between the components are bounded away from one from above; in addition they are required to decay logarithmically.

The Gumbel limit is approached at a logarithmic rate only; see \cite{liu_lin_shao_2008}, where a modified statistic with a rate of order $(\ln n)^{5/2}/\sqrt{n}$ is constructed. We keep the Poisson step and change its input: an Edgeworth expansion with a relative error takes the place of the normal approximation. The approximation \eqref{eq:intro_approximation} avoids the Gumbel limit and keeps the exact Gaussian tail and its corrections. It depends on the law of the observations only through marginal moments, and this is what makes inference from summaries possible. The error of the Poisson step is the dependence term. For Gaussian sequences it is classical \cite{rootzen_1983}; see Section \ref{sec:edgeworth_expansion}.

\emph{Self-normalized sums.} For a single self-normalized sum, the Edgeworth expansion under minimal moment conditions is due to \cite{hall_1987}, and moderate deviations with a relative error to \cite{jing_shao_wang_2003}; see also \cite{self-normalized_sums_book}. Non-uniform bounds for Edgeworth expansions of a single self-normalized sum were recently obtained in \cite{beckedorf_rohde_2025}. Critical values for maxima of self-normalized sums based on moderate deviations are used in \cite{chernozhukov_chetverikov_kato_2019}. A by-product of our proof is an Edgeworth expansion of order $s$ for the tail of a self-normalized sum with a relative error at levels of order $\sqrt{\ln n}$, under $p>s+3$ moments.

\emph{Dependence.} Gaussian approximations for maxima under physical dependence between the observations are given in \cite{zhang_wu_2017}. In the present paper the observations are independent and the dependence is between the components. The concentration of the pooled moments under this dependence rests on a Nagaev-type inequality in the spirit of \cite{liu_xiao_wu_2013} and \cite{wu_wu_2016}.

\subsection{About the proofs}

The proof of the expansions follows the Poisson heuristic and has to make it precise with relative errors. Section \ref{sec:proof_overview} contains an overview. Here we only mention the three ideas that we consider new.

The first idea concerns the dependence between distant components. The classical route replaces the sequence by an $m$-dependent one and pays for the dependence beyond the distance $m$ by a union bound. This loses a power of $n$ that depends on the decay of the dependence. Instead we compare coupled versions of the components along a finite sequence of increasing ranges. When one component is switched from a shorter to a longer range, its law does not change, and the effect on the probability of no exceedance cancels exactly unless a neighbouring component exceeds the level as well. What remains is the probability that one component crosses the level by a small amount while a neighbour exceeds it, and the small width of the crossing supplies the missing factor. This is why the decay of the dependence does not appear in the bound.

The second idea concerns the moments. The observations are clipped, in the proof only, and the tail probability of a single clipped sum is expanded with a relative error. For self-normalized sums the errors that are caused by large observations are charged to an exceedance of the remaining observations. This removes the factor $d$ that would otherwise tie the number of moments to the dimension. Furthermore, the square of an observation enters $T_{n,k}$ only through the average of the squares. In the expansion every factor of an observation is therefore accompanied by one factor $n^{-1/2}$, also inside a square. Exploiting this reduces the moment condition from moments of $W_k^2$ to moments of $W_k$.

The third idea concerns the lower bound, which is a two-point argument. Two laws whose third moments differ by a multiple of $(nd)^{-1/2}$ cannot be distinguished, while the distribution functions of their maxima differ by a multiple of $L^{3/2}/(n\sqrt{d})$. This difference can be smaller than the error of the approximation itself, so that the two distribution functions have to be compared directly, by an expansion of the tail probability of a self-normalized sum in the perturbation. For the matching upper bound the estimated corrections must be unbiased to a high order. This is achieved by forming products of moments, and the Taylor polynomials of the standardization, from distinct observations.

\subsection{Roadmap}

Section \ref{sec:main_results} contains the assumptions, the expansions, the results on estimated corrections and the lower bound. Section \ref{sec:summaries} describes the computation from summaries for distributed and sequential data. Section \ref{sec:resampling} discusses a pooled empirical bootstrap and components with different moments. Section \ref{sec:simulations} reports simulations, and Section \ref{sec:discussion} lists open problems. The expansions are proved in Section \ref{sec:proof_of_Theorem_edgworth}, the results on estimated corrections in Section \ref{sec:proofs_estimated}, and the results on heterogeneous components and the lower bound in Section \ref{sec:proofs_estimation}. Section \ref{sec:sharpness} contains the examples for the sharpness of the bounds. Appendix \ref{sec:appendix_polynomials} collects the Edgeworth polynomials, and Appendix \ref{sec:appendix_simulations} contains additional simulations.

\section{Main results}\label{sec:main_results}

This section presents the results of the paper. Sections \ref{sec:notation} and \ref{sec:spatial_dependence} fix the notation and describe the dependence between the components. Section \ref{sec:assumptions} states the assumptions, and Section \ref{sec:edgeworth_expansion} contains the expansions for the two maxima. The remaining sections concern corrections that are estimated from the sample: for components with equal moments (Section \ref{sec:moment_matching}), for unknown means (Section \ref{sec:unknown_means}), and for components with arbitrary moments (Section \ref{sec:cost_of_estimation}), where we also show that the error of the estimation cannot be avoided. The proofs are postponed to Sections \ref{sec:proof_of_Theorem_edgworth}--\ref{sec:proofs_estimation}.


\subsection{Notation and conventions}\label{sec:notation}

For a random variable $X$ and $p\geq 1$ we write $\Vert X\Vert_p=(\E\vert X\vert^p)^{1/p}$, and $X\stackrel{d}{=}Y$ means that $X$ and $Y$ have the same law. We assume throughout that the underlying probability space is rich enough to carry all random variables that we introduce. For real numbers $a$ and $b$ we write $a\vee b=\max\lbrace a,b\rbrace$ and $a\wedge b=\min\lbrace a,b\rbrace$, and $\vert\mathcal{I}\vert$ denotes the cardinality of a set $\mathcal{I}$. Inequalities between vectors are understood componentwise.

The symbols $\lesssim$, $\gtrsim$ and $\asymp$ denote one-sided and two-sided inequalities up to a multiplicative constant, and we write $\lesssim_a$ if we wish to indicate that the constant depends on a parameter $a$. Unless we say otherwise, the constants in these relations and in the $O(\cdot)$ and $o(\cdot)$ notation depend only on the parameters $\alpha,\kappa,\beta,\rho,p,\cw,\CW$ and $s$ of the assumptions below.

For a covariance matrix $\Sigma$ we write $\Phi_\Sigma$ and $\phi_\Sigma$ for the distribution function and the density of the normal law $\mathcal{N}(0,\Sigma)$. In dimension one we index by the standard deviation: $\Phi_\sigma$ and $\phi_\sigma$ belong to $\mathcal{N}(0,\sigma^2)$, and $\Phi=\Phi_1$ and $\phi=\phi_1$ are the standard normal distribution function and density. Finally,
\begin{align*}
    L=\ln(en).
\end{align*}

\subsection{Dependence between the components}\label{sec:spatial_dependence}

We measure the dependence between the components by the functional dependence measure of \cite{wu_weak_dependence, wu_weak_dependence_survey}. In contrast to the usual causal setting we work with a two-sided version, in which a component may depend on innovations on both sides.

Let $(\epsilon_j)_{j\in\Z}$ be a sequence of i.i.d.\ random variables, the \emph{innovations}, and let $(g_k)_{k\in\N}$ be a sequence of measurable functions. The components are
\begin{align*}
    W_k=g_k(\xi_k),\qquad \xi_k=(\epsilon_{k+j})_{j\in\Z},\qquad k\geq 1.
\end{align*}
Thus $W_k$ is a function of the whole sequence of innovations, viewed from the position $k$. To quantify how much a component depends on a single innovation, we replace this innovation by an independent copy. Let $(\epsilon'_j)_{j\in\Z}$ be an independent copy of $(\epsilon_j)_{j\in\Z}$. For a set $I\subseteq\Z$ let $\xi_{k,I}$ be the sequence $\xi_k$ in which the innovations at the positions in $I$ are replaced by the corresponding $\epsilon'_j$, that is,
\begin{align*}
    \xi_{k,I}=(\epsilon_{k+j,I})_{j\in\Z},\qquad\epsilon_{j,I}=
    \begin{cases}
        \epsilon_j&\text{if } j\notin I,\\
        \epsilon'_j&\text{if } j\in I.
    \end{cases}
\end{align*}

\begin{definition}[Physical dependence measure]
    Let $p\geq 1$ and $I\subseteq\Z$. The \emph{functional} or \emph{physical dependence measure} is
    \begin{align*}
        \delta_p(I)=\sup_{k\in\N}\big\Vert g_k(\xi_k)-g_k(\xi_{k,k+I})\big\Vert_p,\qquad k+I=\lbrace k+i:\ i\in I\rbrace .
    \end{align*}
    We write $\delta_p(j)=\delta_p(\lbrace j\rbrace)$, and we call the sequence $(W_k)_{k\in\N}$ \emph{weakly dependent} if $\sum_{j\in\Z}\delta_p(j)<\infty$.
\end{definition}

In words, $\delta_p(j)$ bounds the effect that the innovation at the distance $j$ has on a component. Below we assume the stronger condition $\sum_{j\in\Z}(1+\vert j\vert)^{\alpha}\delta_p(j)<\infty$ for some $\alpha>0$, so that $\alpha$ measures the decay of the dependence. For a triangular array $\textbf{W}_n$ with $W_{n,k}=g_{n,k}(\xi_k)$ we write $\delta_p^{\textbf{W}_n}$ for the corresponding quantity.

\subsection{Assumptions}\label{sec:assumptions}

We state the assumptions for the normalized sums first. The integer $s\geq 1$ is the order of the expansion.

\begin{ass}[Normalized sums]\label{ass:main}
Let $\textbf{X}_1,\ldots,\textbf{X}_n$ be i.i.d.\ copies of a random vector $\textbf{W}_n=(W_1,\ldots,W_d)^\top$ in $\R^d$ with $\E\textbf{W}_n=0$ that has the following properties.
\begin{enumerate}[label=(S\arabic*),ref=(S\arabic*),leftmargin=*,align=left]
\item \label{S1} \emph{Dimension.} $d\asymp n^\beta$ for some $\beta>0$.
\item \label{S2} \emph{Variances.} There is a $\kappa>0$ such that $\kappa\leq\sigma_k^2=\Var W_k\leq 1$ for all $1\leq k\leq d$.
\item \label{S3} \emph{Moments.} There are an integer $p>2(\beta+1)$, a real number $P\geq p$ and a constant $\CW>1$ such that $\E\vert W_k\vert^{P}\leq\CW$ for all $1\leq k\leq d$.
\item \label{S4} \emph{Cram\'{e}r condition.} The pairs $W_{kl}=(W_k,W_l)^\top$, $1\leq k\neq l\leq d$, satisfy
\begin{align*}
\limsup_{\Vert t\Vert\longrightarrow\infty}\ \sup_{n\in\N}\ \max_{1\leq k\neq l\leq d}\Big\vert\E e^{\mathrm{i}\langle t,W_{kl}\rangle}\Big\vert\leq\cw<1,\qquad t\in\R^2 .
\end{align*}
\item \label{S5} \emph{Correlations.} There is a $\rho\in(0,1)$ such that $\vert\corr(W_k,W_l)\vert\leq\rho$ for all $1\leq k\neq l\leq d$.
\item \label{S6} \emph{Decay of the dependence.} There is an $\alpha>0$ such that $\sum_{j\in\Z}(1+\vert j\vert)^{\alpha}\sup_{n\in\N}\delta_p^{\textbf{W}_n}(j)<\infty$ and
\begin{align*}
    \beta\kappa\min\lbrace 1,\alpha\rbrace>\min\Big\lbrace\frac{s+1}{2},\ \beta\kappa r\Big\rbrace,\qquad\text{where}\quad r=\frac{1-\rho}{1+\rho}.
\end{align*}
\end{enumerate}
\end{ass}

For the self-normalized sums the variances need not be known. The assumptions differ from the previous ones in three places: in the moment condition, in the Cram\'{e}r condition, and in the role of $\kappa$ in the last condition.

\begin{ass}[Self-normalized sums]\label{ass:self-norm}
Let $\textbf{X}_1,\ldots,\textbf{X}_n$ be i.i.d.\ copies of a random vector $\textbf{W}_n=(W_1,\ldots,W_d)^\top$ in $\R^d$ with $\E\textbf{W}_n=0$ that has the following properties.
\begin{enumerate}[label=(T\arabic*),ref=(T\arabic*),leftmargin=*,align=left]
\item \label{T1} \emph{Dimension.} $d\asymp n^\beta$ for some $\beta>0$.
\item \label{T2} \emph{Variances.} There is a $\kappa>0$ such that $\kappa\leq\sigma_k^2=\Var W_k\leq 1$ for all $1\leq k\leq d$.
\item \label{T3} \emph{Moments.} There are a real number $p>4$ with $p\geq s+2$ and a constant $\CW>1$ such that $\E\vert W_k\vert^{p}\leq\CW$ for all $1\leq k\leq d$.
\item \label{T4} \emph{Cram\'{e}r condition.} The vectors $W_{kl}^{\diamond}=(W_k,W_k^2,W_l,W_l^2)^\top$, $1\leq k\neq l\leq d$, satisfy
\begin{align*}
\limsup_{\Vert t\Vert\longrightarrow\infty}\ \sup_{n\in\N}\ \max_{1\leq k\neq l\leq d}\Big\vert\E e^{\mathrm{i}\langle t,W_{kl}^{\diamond}\rangle}\Big\vert\leq\cw<1,\qquad t\in\R^4 .
\end{align*}
\item \label{T5} \emph{Correlations.} There is a $\rho\in(0,1)$ such that $\vert\corr(W_k,W_l)\vert\leq\rho$ for all $1\leq k\neq l\leq d$.
\item \label{T6} \emph{Decay of the dependence.} There is an $\alpha>0$ such that $\sum_{j\in\Z}(1+\vert j\vert)^{\alpha}\sup_{n\in\N}\delta_p^{\textbf{W}_n}(j)<\infty$ and
\begin{align*}
    \beta\min\lbrace 1,\alpha\rbrace>\min\Big\lbrace\frac{s+1}{2},\ \beta r\Big\rbrace,\qquad\text{where}\quad r=\frac{1-\rho}{1+\rho}.
\end{align*}
\end{enumerate}
\end{ass}

The number $r=(1-\rho)/(1+\rho)$ appears throughout the paper. It is the exponent of the dependence term. Let us comment on the assumptions.

\emph{Moments.} The number $p$ of moments in \ref{T3} is not linked to the dimension, in contrast to \ref{S3}. A single large observation can produce an exceedance of a normalized sum by itself, and the condition $p>2(\beta+1)$ in \ref{S3} cannot be avoided: the moment term of Theorem \ref{thm:edgeworth_exp} below is attained, and it tends to zero only if $P>2(\beta+1)$. For a self-normalized sum this cannot happen, because deleting one observation lowers the squared statistic by at most one. Observe also that \ref{T3} asks for $p$ moments of $W_k$ and not of $W_k^2$. The squares enter $T_{n,k}$ only through their average, which needs no more than a law of large numbers. The case $P=p$ is included in \ref{S3}.

\emph{Dependence.} Since $r<1$, the conditions on $\alpha$ in \ref{S6} and \ref{T6} hold for every $\alpha\geq 1$, and more generally for every $\alpha>r$. Both conditions can be replaced by
\begin{align*}
    \sup_{n\in\N}\sum_{\vert j\vert\geq m}\delta_p^{\textbf{W}_n}(j)=O\big(m^{-\alpha}\big)\qquad\text{as } m\longrightarrow\infty,
\end{align*}
with $\alpha$ as before. Indeed, the proof uses the dependence measure only through these tail sums, when a component is compared with a version of finite range $m$, and through $\sum_{j\in\Z}\delta_2^{\textbf{W}_n}(j)<\infty$ for the summability of the correlations.

\emph{Cram\'{e}r condition.} The condition for pairs implies the condition for single components, as one sees by setting the coordinates of $t$ that belong to the other component to zero.

\emph{Correlations.} For the maximum itself only positive correlations matter: two components with a negative correlation are less likely to exceed a high level together than independent ones. Accordingly, Theorems \ref{thm:edgeworth_exp} and \ref{thm:edgeworth_exp_self_norm} and Corollary \ref{cor:one_sided} remain true if \ref{S5} and \ref{T5} are replaced by the one-sided bound $\corr(W_k,W_l)\leq\rho$ for all $k\neq l$; see Remark \ref{rem:pf_negative_correlations}. Correlations close to $-1$ are excluded by the Cram\'{e}r condition in any case. For Gaussian sequences it is classical that only the positive correlations enter the rate \cite{rootzen_1983}, and one-sided conditions are also used in \cite{jirak_2015} and \cite{su_zhao_2026}. For the maximum of the absolute values in Corollary \ref{cor:absolute_maximum} both signs matter, and the bound on $\vert\corr(W_k,W_l)\vert$ is needed.

\emph{Normalization.} The bound $\Var W_k\leq 1$ is no restriction, since all components can be rescaled if the variances are bounded. By \ref{S2} and \ref{T2} the moments satisfy $\sqrt{\kappa}\leq\Vert W_k\Vert_2\leq\Vert W_k\Vert_l\leq\CW^{1/p}$ for $2\leq l\leq p$.

\emph{Triangular arrays.} The assumptions are stated for a triangular array $\textbf{W}_n$. To simplify the notation we write $\textbf{W}_n=\textbf{W}$ from now on. All results hold for triangular arrays.

\subsection{Student's t statistic}\label{sec:student}

The statistic $T_{n,k}$ is normalized by $\sum_iX_{i,k}^2$, without centring at the sample mean. This is not a different studentization. Let
\begin{align*}
    t_{n,k}=\frac{S_{n,k}}{s_{n,k}},\qquad s_{n,k}^2=\frac{1}{n-1}\sum_{i=1}^n\big(X_{i,k}-\Bar{X}_k\big)^2,\qquad \Bar{X}_k=\frac{1}{n}\sum_{i=1}^nX_{i,k},
\end{align*}
be Student's $t$ statistic of the $k$-th component. Since $\sum_i(X_{i,k}-\Bar{X}_k)^2=\sum_iX_{i,k}^2-n^{-1}(\sum_iX_{i,k})^2$, we have the well-known identity
\begin{align}\label{eq:stud_t_stat_to_self_norm}
    t_{n,k}=T_{n,k}\sqrt{\frac{n-1}{n-T_{n,k}^2}},\qquad\text{equivalently}\qquad T_{n,k}=g_n(t_{n,k}),\quad g_n(y)=y\sqrt{\frac{n}{n+y^2-1}};
\end{align}
see, for example, \cite{self-normalized_sums_book}. (If $s_{n,k}=0$, we set $t_{n,k}=\pm\infty$ with the sign of $S_{n,k}$, and $t_{n,k}=0$ if $S_{n,k}=0$.) The map $g_n$ is strictly increasing, and it is the same for all components. As a consequence,
\begin{align}\label{eq:max_t_to_max_T}
    \Big\lbrace\max_{1\leq k \leq d} t_{n,k}\leq y\Big\rbrace=\Big\lbrace\max_{1\leq k \leq d} T_{n,k}\leq g_n(y)\Big\rbrace\qquad\text{for all } y\in\R,
\end{align}
and likewise for the maximum of the absolute values. A test that rejects for large values of $\max_kT_{n,k}$ is therefore a test based on $\max_kt_{n,k}$, with the critical value transformed by $g_n^{-1}$. We state all results for $T_{n,k}$, which is the convenient form for the proofs. By \eqref{eq:max_t_to_max_T} they are results for Student's $t$ statistics; see Corollary \ref{cor:student}.

Recall that the observations have mean zero. For a test of the hypothesis $\E\textbf{X}_i=\mu_0$ this means that $\mu_0$ is subtracted first. Observe that $s_{n,k}$ does not depend on $\mu_0$.

\subsection{The expansions}\label{sec:edgeworth_expansion}

We now state the expansions for the two maxima. The approximation is the exponential of a sum of marginal terms, as suggested by the Poisson heuristic of the introduction.

\subsubsection*{Correction terms}
The correction terms of order $s$ are sums of the classical corrections for the single components. If $\E\vert W_k\vert^{s+2}<\infty$ for all $k$, we set
\begin{align}\label{eq:def_tilde_As}
    \Tilde{A}_s(x)&=\sum_{r=1}^s\frac{1}{n^{r/2}}\sum_{k=1}^d \edgeworthpoly{r}{S_{n,k}}(D)\Phi_{\sigma_k}(x),\\
    \label{eq:def_tilde_Bs}
    \Tilde{B}_s(x)&=\sum_{r=1}^s\frac{1}{n^{r/2}}\sum_{k=1}^d \edgeworthpoly{r}{T_{n,k}}(D)\Phi(x).
\end{align}
Here $\sum_{r=1}^s n^{-r/2} \edgeworthpoly{r}{S_{n,k}}(D)\Phi_{\sigma_k}(x)$ and $\sum_{r=1}^s n^{-r/2} \edgeworthpoly{r}{T_{n,k}}(D)\Phi(x)$ are the correction terms of the formal Edgeworth expansions of order $s$ of $\P(S_{n,k}\leq x)$ and of $\P(T_{n,k}\leq x)$. The polynomials are given in Sections \ref{edgeworht_expansion_normalized_sums} and \ref{edgeworth_self-norm_sum}. In both cases the term of order $r$ is $\phi$ times a polynomial of degree $3r-1$, whose coefficients are polynomials in the standardized moments of $W_k$ of order at most $r+2$. Both definitions therefore need only $s+2$ moments.

We use the polynomials as definitions. No remainder bound for the univariate expansions enters our argument. Instead, the proofs rely on an expansion for sums of clipped observations with a relative error; see Proposition \ref{prop:marginal}.

\subsubsection*{The two theorems}
We have the following results. The first one concerns the normalized sums.

\begin{theorem}[Maximum of normalized sums]\label{thm:edgeworth_exp}
    Fix an order $s\in\N$, and suppose that Assumption \ref{ass:main} holds with $p\geq s+2$. Then
        \begin{align*}
            &\sup_{x\in \R}\Big| \P\big(\max\limits_{1\leq k \leq d} S_{n,k} \leq x\big)-\exp\Big(-\sum_{k=1}^d \big(1-\Phi_{\sigma_k}(x)\big)+\Tilde{A}_s(x)\Big)\Big|\lesssim \errorSn_n,
             \end{align*}
        where
        \begin{align*}
            \errorSn_n=\frac{L^{3(s+1)/2}}{n^{(s+1)/2}}+\frac{d^{-\kappa r}}{L^{(1-\kappa r)/2}} +\frac{d\, n^{1-P/2}}{L^{P/2}} .
        \end{align*}
        The constant depends only on $\alpha, \kappa, \beta, \rho, p, P, \cw, \CW, s$ and the sum in \ref{S6}.
\end{theorem}

For the self-normalized sums the moment term takes a different form.

\begin{theorem}[Maximum of self-normalized sums]\label{thm:edgeworth_exp_self_norm}
    Fix an order $s\in\N$, and suppose that Assumption \ref{ass:self-norm} holds. Then, for every fixed $\varepsilon>0$,
        \begin{align*}
            &\sup_{x\in \R}\Big| \P\big(\max\limits_{1\leq k \leq d} T_{n,k} \leq x\big)-\exp\Big(-d\big(1-\Phi(x)\big)+\Tilde{B}_s(x)\Big)\Big|\lesssim \errorTn_n,
        \end{align*}
        where
        \begin{align*}
            \errorTn_n=\frac{L^{3(s+1)/2}}{n^{(s+1)/2}}+\frac{d^{-r}}{L^{(1-r)/2}} +n^{-(p-2)/2+\varepsilon} .
        \end{align*}
        If $p>s+3$, the last term can be omitted. The constant depends only on $\alpha, \kappa, \beta, \rho, p, \cw, \CW, s, \varepsilon$ and the sum in \ref{T6}.
\end{theorem}

The proofs appear in Section \ref{sec:proof_of_Theorem_edgworth}, which begins with an overview of the argument. In the remainder of this section we discuss the two bounds and derive some consequences.

\subsubsection*{The three terms}
Both bounds consist of a truncation term, a dependence term and a moment term.

The \emph{truncation term} $L^{3(s+1)/2}n^{-(s+1)/2}$ is the size of the first correction that has been omitted. It determines the rate if the other two terms are smaller, that is, if
\begin{align*}
    \beta\kappa r\geq \frac{s+1}{2}\quad\text{and}\quad \frac{P}{2}-1-\beta\geq \frac{s+1}{2}
    \qquad\text{for } \max_{1\leq k\leq d}S_{n,k},
\end{align*}
and if
\begin{align*}
    \beta r\geq \frac{s+1}{2}\quad\text{and}\quad p>s+3
    \qquad\text{for } \max_{1\leq k\leq d}T_{n,k}.
\end{align*}

The \emph{dependence term} is the price for an approximation that ignores the joint law of the components. It does not depend on $\alpha$: the decay of the dependence enters only through the conditions \ref{S6} and \ref{T6}. If the components of $\textbf{W}$ are independent, the dependence terms can be replaced by $d^{-\kappa}L^{-(1-\kappa)/2}$ and $d^{-1}$, respectively, and only the Cram\'{e}r condition for single components is needed. For dependent components the bounds approach these rates as $\rho\longrightarrow 0$.

For Gaussian sequences the dependence term is classical. Rootz\'{e}n \cite{rootzen_1983} bounded the distance between the law of the maximum of $n$ stationary standard normal variables and the law of the maximum of $n$ independent ones by a term of the order $n^{-r}$, up to a logarithmic factor, where $\rho$ is the supremum of the positive correlations, and showed that this order is attained for $m$-dependent sequences. The factor $(\ln n)^{-(1-r)/2}$ appears in the bound of \cite{huesler_kratz_1995} for nonstationary Gaussian sequences. Theorems \ref{thm:edgeworth_exp} and \ref{thm:edgeworth_exp_self_norm} show that the same term governs the maxima of sums of non-Gaussian vectors, with the dimension $d$ in the role of $n$ (and with $\kappa=1$ in the case of the normalized sums).

The \emph{moment term} accounts for large observations. For the normalized sums it bounds the probability that a single observation carries some component above the level. For the self-normalized sums it disappears as soon as $p>s+3$.

None of the three terms can be removed; see Section \ref{sec:sharpness}. The dependence term is attained, including its logarithmic factor, for independent pairs of Gaussian components with correlation $\rho$, and no approximation that uses only the marginal laws of the components can improve on it. The truncation term is attained for independent components with a non-zero third moment. The moment term of $\errorSn_n$ is attained for independent components with rare large positive values. For self-normalized sums the moment term is sharp up to the factor $n^{\varepsilon}$ when $s+2<p\leq s+3$, by the lower bound for independent components in \cite[Proposition 2.10]{das_2026}. Finally, a term of order $d^{-1}$ is necessary even for independent standard normal components.

\subsubsection*{The dependence term is one-sided}
The dependence term has a sign. The reason is elementary. The probability that no component exceeds the level is bounded from below by a product over nearly independent blocks, and this bound makes no reference to joint exceedances. Joint exceedances of neighbouring components, on the other hand, can only reduce the probability that at least one component exceeds. The next result makes this precise.

\begin{corollary}[One-sided bounds]\label{cor:one_sided}
    Under the assumptions of Theorem \ref{thm:edgeworth_exp} there are constants $c>0$ and $C$, which depend only on the parameters in the assumptions, such that for all $x\in\R$
    \begin{align*}
        \P\big(\max\limits_{1\leq k \leq d} S_{n,k} \leq x\big)\geq{}& \exp\Big(-\sum_{k=1}^d \big(1-\Phi_{\sigma_k}(x)\big)+\Tilde{A}_s(x)\Big)\\
        &-C\bigg(\frac{L^{3(s+1)/2}}{n^{(s+1)/2}}+\frac{d\, n^{1-P/2}}{L^{P/2}}+n^{-c}d^{-\kappa r}\bigg).
    \end{align*}
    Under the assumptions of Theorem \ref{thm:edgeworth_exp_self_norm}, for all $x\in\R$ and every fixed $\varepsilon>0$,
    \begin{align*}
        \P\big(\max\limits_{1\leq k \leq d} T_{n,k} \leq x\big)\geq \exp\Big(-d\big(1-\Phi(x)\big)+\Tilde{B}_s(x)\Big)-C\bigg(\frac{L^{3(s+1)/2}}{n^{(s+1)/2}}+n^{-(p-2)/2+\varepsilon}+n^{-c}d^{-r}\bigg).
    \end{align*}
\end{corollary}

In words, dependence between the components can only raise the distribution function of the maximum above its approximation, up to terms of smaller order. To see what this means for a test, consider the test that rejects if the maximum exceeds a solution $x_u$ of the equation $\exp\big(-d(1-\Phi(x))+\Tilde{B}_s(x)\big)=u$, so that $1-u$ is its nominal level. If $p>s+3$, its actual level satisfies
\begin{align*}
    \P\big(\max\limits_{1\leq k \leq d} T_{n,k} > x_{u}\big)\leq 1-u+C\bigg(\frac{L^{3(s+1)/2}}{n^{(s+1)/2}}+n^{-c}d^{-r}\bigg),
\end{align*}
whatever the size of the dependence term $d^{-r}L^{-(1-r)/2}$. The test may be conservative by the amount of the dependence term, but it is not liberal to this order. Ignoring the dependence therefore costs power and not validity. The constant $c$ depends on $\rho$ and tends to zero as $\rho\longrightarrow 0$. This cannot be improved, because a term of order $1/d$ with the unfavourable sign is present even for independent components; see Section \ref{sec:sharpness}.

\subsubsection*{The maximum of the absolute values}
Two-sided tests use the maximum of the absolute values. For these the corrections of odd order cancel.

\begin{corollary}[Absolute maximum]\label{cor:absolute_maximum}
    Under the assumptions of Theorem \ref{thm:edgeworth_exp_self_norm}, for every fixed $\varepsilon>0$,
    \begin{align*}
        \sup_{x\geq 0}\bigg\vert\P\big(\max_{1\leq k\leq d}\vert T_{n,k}\vert\leq x\big)-\exp\bigg(-2d\big(1-\Phi(x)\big)+2\sum_{\substack{1\leq r\leq s\\ r~\text{even}}}\frac{1}{n^{r/2}}\sum_{k=1}^d \edgeworthpoly{r}{T_{n,k}}(D)\Phi(x)\bigg)\bigg\vert\lesssim \errorTn_n .
    \end{align*}
    Under the assumptions of Theorem \ref{thm:edgeworth_exp} the same holds for $\max_{1\leq k\leq d}\vert S_{n,k}\vert$, with $\Phi_{\sigma_k}$ and $\edgeworthpoly{r}{S_{n,k}}$ in place of $\Phi$ and $\edgeworthpoly{r}{T_{n,k}}$, with the sum over $k$ of $1-\Phi_{\sigma_k}(x)$ in place of $d\big(1-\Phi(x)\big)$, and with the bound $\errorSn_n$.
\end{corollary}

\begin{remark}[Parity]\label{rem:absolute_maximum}
    For even $s$ the approximations of order $s$ and of order $s+1$ coincide. Hence, if the assumptions hold with $s+1$ in place of $s$, the truncation term of an approximation of even order $s$ is $L^{3(s+2)/2}n^{-(s+2)/2}$. In particular, the correction of order $n^{-1}$ alone gives a truncation error of order $L^6n^{-2}$. With no correction at all, the approximation $\exp\big(-2d(1-\Phi(x))\big)$ has a truncation error of order $L^{3}n^{-1}$, by the corollary with $s=1$. The skewness of the components enters the two-sided approximation only through its square.
\end{remark}

\subsubsection*{Student's $t$ statistics}
The results for the self-normalized sums carry over to Student's $t$ statistics by the identity \eqref{eq:max_t_to_max_T}.

\begin{corollary}[Student's $t$ statistics]\label{cor:student}
    Let $t_{n,k}$ and $g_n$ be as in \eqref{eq:stud_t_stat_to_self_norm}. Under the assumptions of Theorem \ref{thm:edgeworth_exp_self_norm}, for every fixed $\varepsilon>0$,
    \begin{align*}
        \sup_{y\in \R}\Big| \P\big(\max\limits_{1\leq k \leq d} t_{n,k} \leq y\big)-\exp\Big(-d\big(1-\Phi(g_n(y))\big)+\Tilde{B}_s\big(g_n(y)\big)\Big)\Big|\lesssim \errorTn_n .
    \end{align*}
    Corollaries \ref{cor:one_sided} and \ref{cor:absolute_maximum} hold for $t_{n,k}$ in the same way, with $x=g_n(y)$ in the approximations. If $\hat{x}$ is any critical value for $\max_kT_{n,k}$ with $\hat{x}^2<n$, then
    \begin{align*}
        \Big\lbrace\max_{1\leq k \leq d} t_{n,k}>\hat{y}\Big\rbrace=\Big\lbrace\max_{1\leq k \leq d} T_{n,k}>\hat{x}\Big\rbrace\qquad\text{for}\qquad \hat{y}=\hat{x}\sqrt{\frac{n-1}{n-\hat{x}^2}} .
    \end{align*}
    In particular, the coverage statements of Theorems \ref{thm:empirical_bootstrap_paper} and \ref{thm:heterogeneous} below hold verbatim for $\max_kt_{n,k}$ and the critical values $\hat{y}_u=\hat{x}_u\sqrt{(n-1)/(n-\hat{x}_u^2)}$.
\end{corollary}
\begin{proof}
    By \eqref{eq:max_t_to_max_T} the two events coincide, and $g_n$ maps $\R$ onto $(-\sqrt{n},\sqrt{n})$. The first claim is therefore Theorem \ref{thm:edgeworth_exp_self_norm} at $x=g_n(y)$. The remaining claims follow in the same way, since $g_n^{-1}(x)=x\sqrt{(n-1)/(n-x^2)}$.
\end{proof}

\begin{remark}[Expansion at the level $y$]
    The approximation of Corollary \ref{cor:student} can be expanded in powers of $n^{-1/2}$ at $y$ instead of $g_n(y)$. This leads to the polynomials of the Edgeworth expansion of Student's $t$ statistic. Section \ref{sec:appendix_studentized} lists them up to the second order, for the variance estimator with the factor $1/n$. We do not need this form, because the substitution $x=g_n(y)$ is exact.
\end{remark}

\subsubsection*{The lower tail and the classical form}
The quantity
\begin{align*}
    z=\sum_{k=1}^d \big(1-\Phi_{\sigma_k}(x)\big)
\end{align*}
is the expected number of exceedances of the level $x$ in the Gaussian case. For self-normalized sums $z=d\big(1-\Phi(x)\big)$. The proofs work on the window $n^{-(s+1)/2}\leq z\leq \frac{s+1}{2}\ln(n)$ and treat the two tails by monotonicity. Outside the window the distribution function of the maximum and its approximation are within $O\big(n^{-(s+1)/2}\big)$ of zero or of one, and the correction terms can be set to zero there.

\begin{remark}[Cut-off]\label{rem:cut_off}
    Theorems \ref{thm:edgeworth_exp} and \ref{thm:edgeworth_exp_self_norm} also hold with $\Tilde{A}_s$ and $\Tilde{B}_s$ replaced by
    \begin{align}\label{eq:def_A_s}
        A_s(x)=
        \begin{cases}
            \sum_{r=1}^s\frac{1}{n^{r/2}}\sum_{k=1}^d \edgeworthpoly{r}{S_{n,k}}(D)\Phi_{\sigma_k}(x) \qquad &\text{if}~n^{-(s+1)/2}\leq z\leq \frac{s+1}{2}\ln(n),\\
            0 & \text{else}
        \end{cases}
        \end{align}
    and
    \begin{align}\label{eq:def_B_s}
        B_s(x)=
        \begin{cases}
            \sum_{r=1}^s\frac{1}{n^{r/2}}\sum_{k=1}^d \edgeworthpoly{r}{T_{n,k}}(D)\Phi(x)  \qquad &\text{if}~n^{-(s+1)/2}\leq z\leq \frac{s+1}{2}\ln(n),\\
            0 & \text{else}.
        \end{cases}
    \end{align}
    These are the versions that are used in the proofs and for the estimated corrections below.
\end{remark}

The approximation can also be written in the classical form of an Edgeworth expansion, as a sum of powers of $n^{-1/2}$. On the window, Lemma \ref{lem:window} gives $\vert\Tilde{A}_s(x)\vert\lesssim L^{3/2}n^{-1/2}z$. The Taylor expansion of the exponential function then yields
\begin{align*}
    \exp\big(\Tilde{A}_s(x)\big)=1+\sum_{r=1}^s\frac{1}{n^{r/2}} \sum_{m=1}^r\frac{1}{m!}\sum_{\substack{(j_1,\ldots,j_m)\in\N^m\\j_1+\ldots+j_m=r} } \prod_{l=1}^m\bigg(\sum_{k=1}^d\edgeworthpoly{j_l}{S_{n,k}}(D)\Phi_{\sigma_k}(x)\bigg)+O\bigg(\frac{L^{5(s+1)/2}}{n^{(s+1)/2}}\bigg),
\end{align*}
and the same holds for $\Tilde{B}_s$ with $\edgeworthpoly{j_l}{T_{n,k}}$ in place of $\edgeworthpoly{j_l}{S_{n,k}}$. We prefer the exponential form, because its remainder carries a smaller power of $L$.

\subsubsection*{Example: the first order}
The corrections of order one are explicit. By \eqref{eq:edgworht_exp_sums_order_1} the Edgeworth expansion of order one of $S_{n,k}$ is
\begin{align*}
    \Phi_{\sigma_k}(x) -\frac{\E W_k^3}{6\sigma_k^2\sqrt{n}}\bigg(\frac{x^2}{\sigma_k^2}-1\bigg)\phi_{\sigma_k}(x) .
\end{align*}
Theorem \ref{thm:edgeworth_exp} therefore gives
\begin{align*}
    \P\big(\max_{1\leq k\leq d} S_{n,k}\leq x\big)=\exp\Big(-\sum_{k=1}^d \big(1-\Phi_{\sigma_k}(x)\big)+\Tilde{A}_1(x)\Big)+O(\errorSn_n)
\end{align*}
with
\begin{align*}
    \Tilde{A}_1(x)=-\sum_{k=1}^d \frac{\E W_k^3}{6\sigma_k^2\sqrt{n}}\bigg(\frac{x^2}{\sigma_k^2}-1\bigg)\phi_{\sigma_k}(x).
\end{align*}
If $\sigma_k^2=1$ for all $1\leq k \leq d$, this reduces to
\begin{align*}
    \Tilde{A}_1(x)=-\frac{\Bar{\mu}_3}{6\sqrt{n}}(x^2-1)\phi(x),\qquad \Bar{\mu}_3=\sum_{k=1}^d\E W_k^3 .
\end{align*}
For the self-normalized sums we obtain in the same way
\begin{align*}
    \Tilde{B}_1(x)=\frac{1}{6\sqrt{n}}\sum_{k=1}^d\frac{\E W_k^3}{\sigma_k^3}\big(2 x^2 +  1 \big)\phi(x) .
\end{align*}
Observe the different sign and the different polynomial: a positive skewness makes the upper tail of a normalized sum heavier and that of a self-normalized sum lighter.

\subsection{Estimated corrections}\label{sec:moment_matching}

The correction term $\Tilde{B}_s$ contains unknown moments. In this section we estimate them under the assumption that the moments of order up to $s+2$ are the same for all components. Components with different moments are the subject of Section \ref{sec:cost_of_estimation}.

Under this assumption $\Tilde{B}_s$ depends on the law of $\textbf{W}$ only through the common standardized moments of order $3,\ldots,s+2$. We estimate them from all $nd$ entries of the sample. For a sufficiently large dimension the error of the estimation is negligible. Moreover, the estimates are functions of sums over all entries. They can therefore be updated when new observations arrive, and they can be combined across sources of data without an exchange of the observations themselves; see Section \ref{sec:summaries}.

\subsubsection*{Clipped pooled moments}
Let $\mathrm{clip}(x,\vartheta)=\max\lbrace-\vartheta,\min\lbrace x,\vartheta\rbrace\rbrace$, and fix a level $b$ with $s/(2(p-3))\leq b<1/2$, where $p$ is the number of moments in \ref{T3}. Set
\begin{align*}
    \hat{\sigma}_0^2=\frac{1}{nd}\sum_{k=1}^d\sum_{i=1}^n X_{i,k}^2,\qquad \hat{\vartheta}=\min\big\lbrace 2^j : j\in\Z,\ 2^j\geq \hat{\sigma}_0 n^{b}\big\rbrace ,
\end{align*}
and
\begin{align}\label{eq:clipped_pooled_moments}
    \hat{M}_l=\frac{1}{nd}\sum_{k=1}^d\sum_{i=1}^n \mathrm{clip}\big(X_{i,k},\hat{\vartheta}\big)^l,\qquad \hat{\sigma}^2=\hat{M}_2,\qquad \hat{\mu}_l=\frac{\hat{M}_l}{\hat{\sigma}^{l}},\qquad 3\leq l\leq s+2.
\end{align}
We call these the \emph{clipped pooled moments}. The clipping makes the estimates insensitive to rare large entries, which is what allows us to work with few moments. The thresholds are powers of two, so that the sums $\sum_{i,k}\mathrm{clip}(X_{i,k},2^j)^l$ can be formed for a logarithmic number of values of $j$ before $\hat{\sigma}_0$ and the final sample size are known.

\subsubsection*{Critical values}
Let $\hatedgeworthpoly{r}{T_{n,k}}$ be the polynomial of the Edgeworth expansion of $T_{n,k}$ in which the standardized moments of order $3,\ldots,s+2$ are replaced by $\hat{\mu}_3,\ldots,\hat{\mu}_{s+2}$. With $z=d\big(1-\Phi(x)\big)$, set
    \begin{align*}
        \hat{B}_{s}(x)=\begin{cases}
            \sum_{r=1}^{s} \frac{1}{n^{r/2}} \sum_{k=1}^d\hatedgeworthpoly{r}{T_{n,k}}(D)\Phi(x)  \qquad &\text{if}~n^{-(s+1)/2}\leq z\leq \frac{s+1}{2}\ln(n),\\
            0 & \text{else}.
        \end{cases}
    \end{align*}
This is the correction term $B_s$ of \eqref{eq:def_B_s} with estimated moments. We define critical values as follows. Fix $0<\eta<1/2$ and constants $0<c<C$ with $e^{-C}<\eta/2$ and $e^{-c}>1-\eta/2$. For $u\in[\eta,1-\eta]$ let $\hat{x}_u$ be the smallest $x$ with $c\leq d\big(1-\Phi(x)\big)\leq C$ and
\begin{align*}
    \exp\big(-d\big(1-\Phi(x)\big)+\hat{B}_{s}(x)\big)=u,
\end{align*}
and $\hat{x}_u=0$ if there is no such $x$.

\begin{theorem}[Estimated corrections]\label{thm:empirical_bootstrap_paper}
    Fix an order $s\in\N$. Suppose that Assumption \ref{ass:self-norm} holds with $p>s+3$ and with $\alpha>1/2-1/p$ in \ref{T6}, that
    \begin{align*}
    \E W_k^l=\E W_{k'}^l\qquad \text{for}~1\leq k,k' \leq d~\text{and}~2\leq l \leq s+2,
    \end{align*}
    and that
    \begin{align}\label{eq:condition_beta_moment_matching}
        \beta\geq \max\bigg\lbrace s-1+b\,(6-p)_+\,,\ \frac{(s+3)/2+p(s-2)/2+2pb}{p-1}\bigg\rbrace .
    \end{align}
    Then, with probability at least $1-O\big(n^{-(s+1)/2}\big)$,
    \begin{align*}
        \sup_{x\in\R} \Big| \P\big(\max_{1\leq k \leq d} T_{n,k} \leq x\big)-\exp\Big(-d\big(1-\Phi(x)\big)+\hat{B}_{s}(x)\Big)\Big|\lesssim \frac{L^{3(s+1)/2}}{n^{(s+1)/2}}+\frac{d^{-r}}{L^{(1-r)/2}} .
    \end{align*}
    Moreover,
    \begin{align*}
        \sup_{u\in[\eta,1-\eta]}\Big| \P\big(\max_{1\leq k \leq d} T_{n,k} \leq \hat{x}_u\big)-u\Big|\lesssim \frac{L^{3(s+1)/2}}{n^{(s+1)/2}}+\frac{d^{-r}}{L^{(1-r)/2}} .
    \end{align*}
    The constants depend only on $\kappa, \alpha, \beta, \rho, p, \cw, s, \CW, b, \eta$ and the sum in \ref{T6}.
\end{theorem}

The proof appears in Section \ref{sec:proofs_estimated}. The second statement says that the critical values $\hat{x}_u$ have a coverage error of the same order as the expansion itself. Observe that the maximum and the critical value are computed from the same sample. The proof needs no sample splitting, no density for the maximum and no monotonicity of the polynomial approximation.

As in Corollary \ref{cor:one_sided}, there is a one-sided version without the dependence term: for some constant $c'>0$,
\begin{align}\label{eq:one_sided_coverage}
    \P\big(\max_{1\leq k \leq d} T_{n,k} > \hat{x}_u\big)\leq 1-u+C\bigg(\frac{L^{3(s+1)/2}}{n^{(s+1)/2}}+n^{-c'}d^{-r}\bigg),\qquad u\in[\eta,1-\eta].
\end{align}

\subsubsection*{Student's $t$ statistics and centring}
By Corollary \ref{cor:student} the test that rejects if $\max_kT_{n,k}>\hat{x}_u$ is the test that rejects if $\max_kt_{n,k}>\hat{x}_u\sqrt{(n-1)/(n-\hat{x}_u^2)}$. Its statistic is studentized with the centred sample variance.

The pooled moments \eqref{eq:clipped_pooled_moments}, in contrast, are computed from the entries themselves and not from $X_{i,k}-\Bar{X}_k$. This is appropriate when the means are known, as under the null hypothesis of a test, where the hypothesized means are subtracted first. The level of the test is not affected by this choice. Centring matters when the moments about unknown means are needed, that is, for simultaneous confidence intervals and for the behaviour of the critical value under alternatives. We treat this case in Section \ref{sec:unknown_means}.

\subsubsection*{The condition on the dimension}
Condition \eqref{eq:condition_beta_moment_matching} ensures that the error of the estimated moments is below the truncation term. Its first entry comes from the fluctuation of the pooled third moment, and its second entry from large entries. With the smallest admissible level $b=s/(2(p-3))$ and $s=2$ the condition reads
\begin{align*}
    \beta\geq\max\bigg\lbrace 1+\frac{(6-p)_+}{p-3}\,,\ \frac{5/2+2p/(p-3)}{p-1}\bigg\rbrace .
\end{align*}
Thus $\beta\geq 1$ suffices if $p\geq 7$, and $\beta\geq 15/8$ suffices for every $p>5$. For $s=1$ and $b=1/(2(p-3))$, the bound $\beta\geq 4/3$ suffices for every $p>4$, and there is no restriction on $\beta$ if $p\geq 8$.

The level $b$ balances the bias of the clipping against the concentration of the pooled sums, and any $b$ in the stated range is admissible. A low level is severe for small samples: for $n=50$, $s=2$, $p=7$ and $b=1/4$ the entries are clipped at a level between about $2.7$ and $5.3$ standard deviations. A higher level costs dimension and not moments. As $b\longrightarrow 1/2$, condition \eqref{eq:condition_beta_moment_matching} tends to $\beta\geq\max\lbrace s-1+(6-p)_+/2,\ (s+3+ps)/(2(p-1))\rbrace$. For $s=2$ this is $\beta\geq 1.58$ for $p=7$ and $\beta\geq 1.39$ for $p=10$.

\begin{remark}[Variants]\label{rem:variants}
    \begin{enumerate}[label=(\roman*)]
        \item \emph{Raw pooled moments.} If $\hat{M}_l=\frac{1}{nd}\sum_{k=1}^d\sum_{i=1}^n X_{i,k}^l$ is used in \eqref{eq:clipped_pooled_moments}, both statements of the theorem hold if $p>2(s+2)$ and
        \begin{align*}
        \beta\geq \max\bigg\lbrace s-1\,,\ \max_{2\leq l\leq s+2}\frac{l(s+3)+p(a_l-2)}{2(p-l)}\bigg\rbrace ,
        \end{align*}
        where $a_2=a_3=s$ and $a_l=s+3-l$ for $l\geq 4$.
        For $s=2$, $\beta\geq 1$ suffices if $p\geq 21/2$.
        \item \emph{Decay of the dependence.} The assumption $\alpha>1/2-1/p$ holds for every $\alpha\geq 1/2$. It is used for a Nagaev-type inequality for the pooled sums. Without it, the theorem remains true if the second entry in \eqref{eq:condition_beta_moment_matching} is replaced by $s-2+(s+3)/p+4b$.
        \item \emph{Independent components.} Here $\beta\geq\max\lbrace s-1+b(6-p)_+,\ s/2-1+3b\rbrace$ suffices.
    \end{enumerate}
\end{remark}

\begin{remark}[Choice of the order]
    For a given dimension the order $s$ should be chosen such that the truncation term does not exceed the dependence term, that is, $s+1\geq 2\beta r$, as long as \eqref{eq:condition_beta_moment_matching} permits. The bound is then of order $d^{-r}L^{-(1-r)/2}$. This is the price of an approximation that uses only the marginal laws of the components; see Section \ref{sec:edgeworth_expansion}.
\end{remark}

\subsubsection*{The second order}
For $s=2$ the result takes the following explicit form.

\begin{corollary}[Second order]\label{cor:second_order_high_dim_edgeworth}
    Suppose that the assumptions of Theorem \ref{thm:empirical_bootstrap_paper} hold with $s=2$. Then, with probability at least $1-O\big(n^{-3/2}\big)$,
    \begin{align*}
        &\sup_{x\in\R} \Big| \P\big(\max\limits_{1\leq k \leq d} T_{n,k} \leq x\big)- \exp\Big(-d\big(1-\Phi(x)\big)+\hat{B}_{2}(x)\Big)\Big|
        \lesssim\frac{L^{9/2}}{n^{3/2}}+\frac{d^{-r}}{L^{(1-r)/2}},
   \end{align*}
   where, for $n^{-3/2}\leq d\big(1-\Phi(x)\big)\leq \frac{3}{2}\ln(n)$,
   \begin{align*}
       \hat{B}_2(x)=\frac{d\,\hat{\mu}_3}{6 \sqrt{n}}\big(2x^2+1\big)\phi(x)+\frac{d}{n}\, x\bigg[\frac{\hat{\mu}_{4}}{12} (x^2-3)-\frac{\hat{\mu}_{3}^2}{18} (x^4+2x^2-3)\bigg]\phi(x),
   \end{align*}
   with $\hat{\mu}_3$ and $\hat{\mu}_4$ from \eqref{eq:clipped_pooled_moments}.
\end{corollary}
\begin{proof}
    This is Theorem \ref{thm:empirical_bootstrap_paper} with $s=2$ and the polynomials of the second-order expansion of $T_{n,k}$ from Section \ref{edgeworth_self-norm_sum}.
\end{proof}

\begin{remark}[Unequal third and fourth moments]\label{rem:unequal_third_fourth_moments}
    For $s=2$ the third and fourth moments need not coincide. Assume only that the variances coincide. Then $\hat{\mu}_3$ and $\hat{\mu}_4$ estimate the averages over the components of the standardized third and fourth moments, which is what the terms of $\Tilde{B}_2$ that are linear in the moments require. The only non-linear term is the average of the squared third moments. It can be estimated without bias from pairs of distinct observations: with $\tilde{X}_{i,k}=\mathrm{clip}(X_{i,k},\hat{\vartheta})$, replace $\hat{\mu}_3^2$ in $\hat{B}_2$ by
    \begin{align*}
        \frac{1}{d\,n(n-1)\,\hat{\sigma}^6}\sum_{k=1}^d\bigg[\Big(\sum_{i=1}^n\tilde{X}_{i,k}^3\Big)^2-\sum_{i=1}^n\tilde{X}_{i,k}^6\bigg].
    \end{align*}
    Then Corollary \ref{cor:second_order_high_dim_edgeworth} and the coverage statement of Theorem \ref{thm:empirical_bootstrap_paper} hold under the same conditions. The price is that the sums $\sum_{i}\tilde{X}_{i,k}^3$ are needed for each component.
\end{remark}

\subsubsection*{Moment matching}
The estimated moments can also be used to simulate. Choose $s\in \N$ and compute $\hat{\sigma}$ and $\hat{\mu}_l$ for $3\leq l \leq s+2$ as in \eqref{eq:clipped_pooled_moments}. Consider independent random variables $\hat{X}_{i,k}$, $1\leq i\leq n$, $1\leq k\leq d$, where $\hat{X}_{i,k}$ has a known distribution with
    \begin{align*}
        \E \hat{X}_{i,k}=0, \qquad \E \hat{X}_{i,k}^2=1,\qquad\E \hat{X}_{i,k}^l=\hat{\mu}_l \quad\text{for } 3\leq l \leq s+2.
    \end{align*}
    The distribution is taken from a family that satisfies Assumption \ref{ass:self-norm} with more than $s+3$ moments, uniformly for all moments $(\hat{\mu}_3,\ldots,\hat{\mu}_{s+2})$ in a neighbourhood of the true ones. Set
    \begin{align*}
        \hat{T}_{n,k}=\frac{\sum_{i=1}^n \hat{X}_{i,k}}{\big(\sum_{i=1}^n \hat{X}_{i,k}^2\big)^{1/2}}.
    \end{align*}
    We apply Theorem \ref{thm:empirical_bootstrap_paper} to the sample, and Theorem \ref{thm:edgeworth_exp_self_norm} to the independent variables $\hat{X}_{i,k}$, conditionally on the sample. The triangle inequality gives
    \begin{align*}
        &\big|\P\big(\max_{1\leq k\leq d} T_{n,k}\leq x\big)-\P\big(\max_{1\leq k\leq d} \hat{T}_{n,k} \leq x \mid \textbf{X}_1,\ldots, \textbf{X}_n\big) \big|\\
        &\leq \big|\P\big(\max_{1\leq k\leq d} T_{n,k}\leq x\big)-\exp\big(-d\big(1-\Phi(x)\big)+\hat{B}_{s}(x)\big)\big|\\
        &\qquad+\big|\exp\big(-d\big(1-\Phi(x)\big)+\hat{B}_{s}(x)\big)-\P\big(\max_{1\leq k\leq d} \hat{T}_{n,k}\leq x\mid \textbf{X}_1,\ldots, \textbf{X}_n\big) \big|\\
        &\lesssim \frac{L^{3(s+1)/2}}{n^{(s+1)/2}}+\frac{d^{-r}}{L^{(1-r)/2}}
    \end{align*}
    uniformly in $x$, with probability at least $1-O\big(n^{-(s+1)/2}\big)$. Consequently, the law of $\max_k\hat{T}_{n,k}$, which can be simulated, approximates the law of $\max_kT_{n,k}$ to the same order. We call this procedure \emph{moment matching}. For $s=2$ only the first four moments have to be matched. In the simulations we use
\begin{align*}
        \hat{X}_{i,k}\sim \mathrm{Pearson}(\nu_{1}, \nu_{2}, \nu_{3}, \nu_{4}),
    \end{align*}
    where the Pearson distribution is parametrized by its first four moments. An analogous construction is possible for $\max_{1\leq k\leq d}S_{n,k}$.

\begin{remark}[Components with different moments]
    The assumption that the moments agree can be relaxed in several ways. For $s=2$ and coinciding variances this is Remark \ref{rem:unequal_third_fourth_moments}. With more moments, Section \ref{sec:cost_of_estimation} treats components with arbitrary moments at every order. If the moments are constant on blocks $\B_l \subset \lbrace 1, \ldots, d \rbrace$ that are large enough compared to $n$, the arguments above can also be applied block by block, after the blocks have been identified by a clustering method; see Section \ref{sec:extension_to_non-uniform_moments}.
\end{remark}

\subsection{Unknown means and simultaneous confidence intervals}\label{sec:unknown_means}

So far the observations had mean zero. This covers tests of a given mean vector, because the hypothesized means can be subtracted from the observations. Confidence intervals are a different matter. Suppose that
\begin{align*}
    X_{i,k}=\mu_k+W_{i,k},\qquad 1\leq i\leq n,\quad 1\leq k\leq d,
\end{align*}
where the mean vector $\mu\in\R^d$ is unknown and the vectors $\textbf{W}_i=(W_{i,1},\ldots,W_{i,d})^\top$ are i.i.d.\ copies of a random vector $\textbf{W}$ that satisfies Assumption \ref{ass:self-norm}. The natural pivot is the vector of the $t$ statistics
\begin{align*}
    t_{n,k}(\mu)=\frac{\sqrt{n}\,(\Bar{X}_k-\mu_k)}{s_{n,k}},\qquad 1\leq k\leq d .
\end{align*}
Its distribution does not depend on $\mu$. Indeed, $t_{n,k}(\mu)$ is the $t$ statistic of the centred observations $W_{1,k},\ldots,W_{n,k}$, and Corollary \ref{cor:student} describes the distribution of the maximum.

\subsubsection*{Centred pooled moments}
What changes is the estimation of the corrections. They involve the moments of $W_k=X_{1,k}-\mu_k$, and the means $\mu_k$ are not known. The obvious remedy is to centre the observations at the sample means. We set $\tilde{X}_{i,k}=X_{i,k}-\Bar{X}_k$ and define the \emph{centred pooled moments}
\begin{align}\label{eq:centred_pooled_moments}
    \hat{M}^{\mathrm{c}}_l=\frac{1}{nd}\sum_{k=1}^d\sum_{i=1}^n\tilde{X}_{i,k}^{\,l},\qquad\hat{\sigma}_{\mathrm{c}}^2=\hat{M}^{\mathrm{c}}_2,\qquad\hat{\mu}^{\mathrm{c}}_l=\frac{\hat{M}^{\mathrm{c}}_l}{\hat{\sigma}_{\mathrm{c}}^{\,l}},\qquad 3\leq l\leq s+2 .
\end{align}
In this section the entries are not clipped. Let $\hat{B}^{\mathrm{c}}_s$ be the correction term $\hat{B}_s$ of Section \ref{sec:moment_matching} with $\hat{\mu}^{\mathrm{c}}_l$ in place of $\hat{\mu}_l$, and let $\hat{x}^{\mathrm{c}}_u$ be the corresponding critical value. For two-sided intervals only the terms of even order are needed, by Corollary \ref{cor:absolute_maximum}. Let $\hat{B}^{\mathrm{c,ev}}_s$ be the sum of the terms of even order of $\hat{B}^{\mathrm{c}}_s$, so that $\hat{B}^{\mathrm{c,ev}}_1=0$ and, for $n^{-3/2}\leq d(1-\Phi(x))\leq\frac{3}{2}\ln(n)$,
\begin{align*}
    \hat{B}^{\mathrm{c,ev}}_2(x)=\frac{d}{n}\,x\bigg[\frac{\hat{\mu}^{\mathrm{c}}_{4}}{12}(x^2-3)-\frac{(\hat{\mu}^{\mathrm{c}}_{3})^2}{18}(x^4+2x^2-3)\bigg]\phi(x).
\end{align*}
We define $\hat{x}^{\mathrm{c},\pm}_u$ as the smallest $x$ with $c\leq 2d(1-\Phi(x))\leq C$ and
\begin{align*}
    \exp\Big(-2d\big(1-\Phi(x)\big)+2\hat{B}^{\mathrm{c,ev}}_s(x)\Big)=u ,
\end{align*}
with the constants $c$ and $C$ of Section \ref{sec:moment_matching}. Finally we pass to the scale of the $t$ statistics by Corollary \ref{cor:student},
\begin{align*}
    \hat{y}^{\mathrm{c}}_u=\hat{x}^{\mathrm{c}}_u\sqrt{\frac{n-1}{n-(\hat{x}^{\mathrm{c}}_u)^2}},\qquad\hat{y}^{\mathrm{c},\pm}_u=\hat{x}^{\mathrm{c},\pm}_u\sqrt{\frac{n-1}{n-(\hat{x}^{\mathrm{c},\pm}_u)^2}} .
\end{align*}

\begin{theorem}[Unknown means]\label{thm:unknown_means}
    Fix an order $s\in\lbrace 1,2\rbrace$. Suppose that $\textbf{W}$ satisfies Assumption \ref{ass:self-norm} with $p>2(s+2)$ and with $\alpha>1/2-1/p$ in \ref{T6}, that the moments of order $2,\ldots,s+2$ of its components agree, and that $\beta$ satisfies the condition of Remark \ref{rem:variants} \textup{(i)}. Then, uniformly in $\mu\in\R^d$,
    \begin{align*}
        \sup_{u\in[\eta,1-\eta]}\Big\vert\P\Big(\max_{1\leq k\leq d}t_{n,k}(\mu)\leq\hat{y}^{\mathrm{c}}_u\Big)-u\Big\vert\lesssim\frac{L^{3(s+1)/2}}{n^{(s+1)/2}}+\frac{d^{-r}}{L^{(1-r)/2}}
    \end{align*}
    and
    \begin{align*}
        \sup_{u\in[\eta,1-\eta]}\bigg\vert\P\bigg(\vert\Bar{X}_k-\mu_k\vert\leq\hat{y}^{\mathrm{c},\pm}_u\,\frac{s_{n,k}}{\sqrt{n}}\ \text{ for all } 1\leq k\leq d\bigg)-u\bigg\vert\lesssim\frac{L^{3(s+1)/2}}{n^{(s+1)/2}}+\frac{d^{-r}}{L^{(1-r)/2}} .
    \end{align*}
\end{theorem}

The proof appears in Section \ref{sec:proof_unknown_means}. In words, the second statement says that the intervals $\Bar{X}_k\pm\hat{y}^{\mathrm{c},\pm}_u\,s_{n,k}/\sqrt{n}$, $1\leq k\leq d$, are simultaneous confidence intervals for the means, whose coverage error is of the order of the expansion. They are the usual $t$ intervals with a common critical value. For $s=2$ this critical value is computed from the pooled fourth moment and from the square of the pooled third moment of the centred entries. For $s=1$ it involves no estimated moment at all: it is the critical value of the Gaussian approximation $\exp(-2d(1-\Phi(x)))$, transformed to the scale of the $t$ statistics, and in this case the second statement follows directly from Corollaries \ref{cor:absolute_maximum} and \ref{cor:student}, without the additional assumptions of the theorem.

Let us comment on the restrictions of the theorem.

\begin{remark}[Why $s\leq 2$]\label{rem:centring_bias}
    Centred empirical moments are biased. For instance,
    \begin{align*}
        \E\bigg[\frac{1}{n}\sum_{i=1}^n\big(X_{i,k}-\Bar{X}_k\big)^3\bigg]=\Big(1-\frac{1}{n}\Big)\Big(1-\frac{2}{n}\Big)\,\E W_k^3 .
    \end{align*}
    The bias is of order $1/n$ in every component, and it does not average out when the components are pooled. It changes the approximation by a term of order $L^{3/2}n^{-3/2}$. This is below the truncation term $L^{3(s+1)/2}n^{-(s+1)/2}$ for $s\leq 2$, but not for $s\geq 3$. For higher orders the centred moments have to be replaced by unbiased estimators. We do not pursue this.
\end{remark}

\begin{remark}[Clipping and summaries]
    Centring and clipping do not commute, and we have not treated clipped centred moments. This is why the theorem asks for the moment condition $p>2(s+2)$ of the raw pooled moments. Note also that the centred sums in \eqref{eq:centred_pooled_moments} are not sums over the observations. They are functions of the power sums $\sum_iX_{i,k}^j$, $1\leq j\leq s+2$, of each component. For observations that are held by several sources (Section \ref{sec:distributed_rows}) the summary therefore consists of $(s+2)d$ numbers instead of $2d$. For components that are held by several sites (Section \ref{sec:distributed_columns}) nothing changes, since each site can centre its own components.
\end{remark}

\begin{remark}[Two-sided intervals of higher accuracy]
    By Remark \ref{rem:absolute_maximum} the approximation for the absolute maximum with the correction of order $n^{-1}$ has a truncation error of order $L^6n^{-2}$. We expect that the intervals of Theorem \ref{thm:unknown_means} with $s=2$ inherit this accuracy when $d\gtrsim n$. The theorem only gives $L^{9/2}n^{-3/2}$.
\end{remark}

\subsection{Heterogeneous components and the cost of estimation}\label{sec:cost_of_estimation}

Theorem \ref{thm:empirical_bootstrap_paper} assumes that all components have the same moments, and it requires the dimension to be large. This section addresses both points. We first show that, with more moments, the corrections can be estimated when every component has its own moments. The error of the estimation then appears as an additional term $L^{3/2}/(n\sqrt{d})$ in the bound, in place of a condition on the dimension. We then show that this term cannot be avoided by any estimator of the distribution function of the maximum.

\subsubsection*{An estimator for heterogeneous components}
Write $v_k=\E W_k^2$. After expanding the polynomials, the correction term $\Tilde{B}_s$ is a linear combination, with known coefficients that depend on $x$ and $n$, of constants and of sums over the components of monomials
\begin{align}\label{eq:monomial}
    D_k\,v_k^{-a},\qquad D_k=\prod_{l=1}^{\mathsf{b}}\E W_k^{q_l},\qquad 3\leq q_l\leq s+2,\qquad a=\frac{1}{2}\sum_{l=1}^{\mathsf{b}}q_l .
\end{align}
Two difficulties arise. First, pooled moments estimate averages of moments, but not averages of products of moments. We resolve this by estimating each product without bias from distinct observations. Second, the standardization by $v_k^{-a}$ would introduce a bias of order $1/n$ in every component, and this bias does not average out. We remove it by a Taylor expansion whose terms are again estimated from distinct observations.

Here is the construction. Let $\bar{p}\in\N$. The first $m=\lfloor n/2\rfloor$ observations are used for the pilot estimates $c_k=m^{-1}\sum_{i=1}^{m}X_{i,k}^2$. The remaining observations are partitioned into disjoint tuples of $\mathsf{b}+\bar{p}-1$ observations, the same for all components. For a tuple $(i_1,\ldots,i_{\mathsf{b}+\bar{p}-1})$ and a component $k$ we form
\begin{align}\label{eq:tuple_estimator}
    \bigg(\prod_{l=1}^{\mathsf{b}}X_{i_l,k}^{q_l}\bigg)\,c_k^{-a}\sum_{h=0}^{\bar{p}-1}\binom{-a}{h}\prod_{l=1}^{h}\bigg(\frac{X_{i_{\mathsf{b}+l},k}^2}{c_k}-1\bigg),
\end{align}
and we set this quantity to zero if $c_k=0$. Given the pilot, the expectation of \eqref{eq:tuple_estimator} is $D_k$ times the Taylor polynomial of degree $\bar{p}-1$ of $v\mapsto v^{-a}$ around $c_k$, evaluated at $v_k$. We estimate the sum over $k$ of the monomials \eqref{eq:monomial} by the sum over $k$ of the averages of \eqref{eq:tuple_estimator} over all tuples. Let $\check{B}_s$ be the resulting correction term, with the same cut-off as $\hat{B}_s$, and let $\check{x}_u$ be defined as $\hat{x}_u$ with $\check{B}_s$ in place of $\hat{B}_s$.

\begin{theorem}[Heterogeneous components]\label{thm:heterogeneous}
    Fix an order $s\in\N$. Suppose that Assumption \ref{ass:self-norm} holds with $p=2\bar{p}$, where $\bar{p}$ is an integer with $\bar{p}\geq 2(s+2)$ and $\bar{p}>2(1+\beta)$. No relation between the moments of different components is assumed. Then
    \begin{align*}
        \sup_{u\in[\eta,1-\eta]}\Big| \P\big(\max_{1\leq k \leq d} T_{n,k} \leq \check{x}_u\big)-u\Big|\lesssim \frac{L^{3(s+1)/2}}{n^{(s+1)/2}}+\frac{d^{-r}}{L^{(1-r)/2}}+\frac{L^{3/2}}{n\sqrt{d}} .
    \end{align*}
    Moreover, with $z=d\big(1-\Phi(x)\big)$ and the exponents $-z+\check{B}_s(x)$ capped from above by $1-z/2$,
    \begin{align*}
        \P\bigg(\sup_{x\in\R}\Big\vert \exp\big(-z+\check{B}_s(x)\big)-\exp\big(-z+B_s(x)\big)\Big\vert> C\sqrt{t}\,\frac{L^{3/2}}{n\sqrt{d}}\bigg)\leq C'e^{-t}
    \end{align*}
    for $1\leq t\leq \frac{s+1}{2}\ln(n)$,
    and the expectation of the supremum is at most a constant times $L^{3/2}/(n\sqrt{d})$.
\end{theorem}

The proof appears in Sections \ref{sec:proof_het_fit} and \ref{sec:proof_het_cov}. The estimator \eqref{eq:tuple_estimator} is chosen for the proof. It discards observations, and for small samples one would average over all tuples of distinct observations instead. We have not analysed this version.

\subsubsection*{A lower bound}
The term $L^{3/2}/(n\sqrt{d})$ is the price of not knowing the moments. To state this precisely, let $F_P(x)=\P\big(\max_{1\leq k\leq d}T_{n,k}\leq x\big)$ be the distribution function of the maximum when the observations have the law $P$, let $G_{s,P}(x)=\exp\big(-d(1-\Phi(x))+B_s(x)\big)$ be its approximation, and let $x_d=\Phi^{-1}(1-1/d)$.

\begin{theorem}[Lower bound]\label{thm:lower_bound}
    Let $s\in\N$, $\beta>0$ and $A>0$. There are a class $\mathcal{P}$ of laws of $\textbf{W}$ with independent components, which satisfies Assumption \ref{ass:self-norm} with the same constants for every $p$, and a constant $c>0$, such that for all sufficiently large $n$ and all $1\leq t\leq A L$
    \begin{align*}
        \inf_{\hat{b}}\,\sup_{P\in\mathcal{P}}\ P\bigg(\big\vert\hat{b}-F_P(x_d)\big\vert\geq c\sqrt{t}\,\frac{L^{3/2}}{n\sqrt{d}}\bigg)\geq \frac{1}{4}e^{-t/4}.
    \end{align*}
    The infimum is over all estimators, that is, over all functions of $\textbf{X}_1,\ldots,\textbf{X}_n$ and of an independent randomization. The same bound holds with $G_{s,P}(x_d)$ in place of $F_P(x_d)$.
\end{theorem}

The proof appears in Section \ref{sec:proof_lower_bound}. Let us record three consequences of the theorem.

\emph{The rate is optimal.} With $t=1$ the theorem shows that no estimator of the distribution function of the maximum has an error below $L^{3/2}/(n\sqrt{d})$ with fixed confidence. With $t=\frac{s+1}{2}\ln(n)$ and $A\geq(s+1)/2$ the right-hand side is $n^{-(s+1)/8}/4$. It follows that an error bound that holds with probability $1-O\big(n^{-(s+1)/2}\big)$ cannot be of smaller order than $L^{2}/(n\sqrt{d})$. For the approximation $G_{s,P}$ these lower bounds match the upper bounds of Theorem \ref{thm:heterogeneous}. Whether the term $L^{3/2}/(n\sqrt{d})$ is also necessary in the coverage error of a critical value is open.

\emph{Heterogeneity is not the cause.} The class $\mathcal{P}$ consists of laws with two groups of components. The components of the first group have a density close to the normal density with a small third moment, and those of the second group are normal. The groups and the variances may be known to the estimator. Moreover, the same argument applies when all components belong to the first group, so that the bound also holds for laws with equal moments, as in Theorem \ref{thm:empirical_bootstrap_paper}.

\emph{Communication is not the cause.} The estimator has access to all observations. The bound thus applies to every distributed or sequential procedure, whatever the amount of communication or memory, and to every resampling method. It measures statistical uncertainty: the first correction depends on the average third moment, which cannot be estimated better than with an error of order $(nd)^{-1/2}$.

\begin{remark}[When the estimation error matters]\label{rem:when_estimation_matters}
    Write $R_s=L^{3(s+1)/2}n^{-(s+1)/2}+d^{-r}L^{-(1-r)/2}$ for the bound of Theorem \ref{thm:edgeworth_exp_self_norm} and $H_0=L^{3/2}/(n\sqrt{d})$. If $\beta\geq s-1$, then $H_0\lesssim L^{3(s+1)/2}n^{-(s+1)/2}$. If $\beta<s-1$, then
    \begin{align*}
        \frac{H_0}{d^{-r}L^{-(1-r)/2}}\asymp n^{\beta(r-1/2)-1}L^{2-r/2}.
    \end{align*}
    For $s\leq 3$ the exponent of $n$ is negative, because then $\beta<2$ and $r<1$. Hence for $s\leq 3$ the estimation error is always of smaller order than $R_s$, and the bound of Theorem \ref{thm:heterogeneous} is $R_s$, for every dimension that the assumptions admit. For $s\geq 4$ the estimation error can dominate. An example is $s=4$, $\beta=14/5$ and $\rho=1/19$, where $r=9/10$, $R_s\lesssim n^{-5/2}L^{15/2}$ and $H_0\asymp n^{-12/5}L^{3/2}$. In this case no estimator of the distribution function of the maximum attains the rate $R_s$.
\end{remark}

The lower bound also explains the first entry of condition \eqref{eq:condition_beta_moment_matching}. In the proof of Theorem \ref{thm:empirical_bootstrap_paper} the estimation error is kept below the truncation term with probability $1-O\big(n^{-(s+1)/2}\big)$. By the lower bound this is possible only if $L^2/(n\sqrt{d})\lesssim L^{3(s+1)/2}n^{-(s+1)/2}$, that is, if $\beta\geq s-1$ up to logarithmic factors. No other estimator of the moments could do better in this respect. When the dependence term exceeds the truncation term, condition \eqref{eq:condition_beta_moment_matching} asks for more than is needed. We do not pursue this.

Theorems \ref{thm:empirical_bootstrap_paper} and \ref{thm:heterogeneous} are complementary. The first one needs few moments and pooled sums only, but equal moments and a large dimension. The second one needs neither of the latter, but $4(s+2)$ moments and a number of moments that grows with $\beta$.

\section{Inference from summaries: distributed and sequential data}\label{sec:summaries}

The procedure of Section \ref{sec:moment_matching} uses the sample only through sums. This section records what has to be stored or transmitted, and what this implies in three situations: the observations are held by several sources, the components are held by several sites, or the observations arrive sequentially.

\subsection{The summary}

Fix the order $s$ and a finite set $\mathcal{J}\subset\Z$ of consecutive integers. For a set $\mathcal{I}$ of observations define the \emph{summary}
\begin{align}\label{eq:summary}
    \mathfrak{S}(\mathcal{I})=\Big(\vert\mathcal{I}\vert,\ \big(A_k\big)_{1\leq k\leq d},\ \big(Q_k\big)_{1\leq k\leq d},\ \big(M_{l,j}\big)_{2\leq l\leq s+2,\ j\in\mathcal{J}}\Big),
\end{align}
where
\begin{align*}
    A_k=\sum_{i\in\mathcal{I}}X_{i,k},\qquad Q_k=\sum_{i\in\mathcal{I}}X_{i,k}^2,\qquad M_{l,j}=\sum_{i\in\mathcal{I}}\sum_{k=1}^d\mathrm{clip}\big(X_{i,k},2^j\big)^l .
\end{align*}
The summary consists of $2d+(s+1)\vert\mathcal{J}\vert+1$ numbers. The set $\mathcal{J}$ has to contain the index of the threshold $\hat{\vartheta}$ of Section \ref{sec:moment_matching}. Since $\hat{\vartheta}$ lies between $\hat{\sigma}_0n^{b}$ and $2\hat{\sigma}_0n^{b}$ with $b<1/2$, it suffices that the thresholds $2^j$, $j\in\mathcal{J}$, cover the range from a lower bound for the standard deviations to $2\sqrt{n_{\max}}$ times an upper bound, where $n_{\max}$ bounds the final sample size. Rough prior bounds are enough, and $\vert\mathcal{J}\vert=O(\ln n_{\max})$.

\begin{lemma}[The summary is additive and sufficient]\label{prop:summary}
    \begin{enumerate}[label=(\roman*)]
        \item For disjoint sets of observations, $\mathfrak{S}(\mathcal{I}\cup\mathcal{I}')=\mathfrak{S}(\mathcal{I})+\mathfrak{S}(\mathcal{I}')$.
        \item The statistics $T_{n,k}=A_k/\sqrt{Q_k}$, $1\leq k\leq d$, and hence the $t$ statistics $t_{n,k}$ of \eqref{eq:stud_t_stat_to_self_norm}, the clipped pooled moments \eqref{eq:clipped_pooled_moments}, the correction term $\hat{B}_s$ and the critical values $\hat{x}_u$ are functions of the summary $\mathfrak{S}(\lbrace 1,\ldots,n\rbrace)$ of the whole sample.
    \end{enumerate}
\end{lemma}
\begin{proof}
    The first statement is obvious. For the second note that $\hat{\sigma}_0^2=\sum_kQ_k/(nd)$, that this determines $\hat{\vartheta}=2^{\hat{\jmath}}$ with $\hat{\jmath}\in\mathcal{J}$, and that $\hat{M}_l=M_{l,\hat{\jmath}}/(nd)$.
\end{proof}

The lemma is elementary. Nevertheless, it is the property that distinguishes a calibration by moments from a calibration by resampling. A bootstrap needs the observations themselves, or, in the case of a multiplier bootstrap with $B$ replications, the $B$ weighted sums $\sum_{i}e_i^{(b)}X_{i,k}$ for every component, that is $Bd$ numbers from each holder of data.

\subsection{Observations held by several sources}\label{sec:distributed_rows}

Suppose that the sample is held by $m$ sources, where source $j$ holds the observations with indices in $\mathcal{I}_j$, the sets $\mathcal{I}_1,\ldots,\mathcal{I}_m$ are disjoint and $n=\sum_j\vert\mathcal{I}_j\vert$. Fix $u\in[\eta,1-\eta]$. The following protocol yields a test with the nominal level $1-u$.

\begin{enumerate}[label=\arabic*.]
    \item Each source computes $\mathfrak{S}(\mathcal{I}_j)$ and transmits it.
    \item The centre forms $\mathfrak{S}=\sum_{j=1}^m\mathfrak{S}(\mathcal{I}_j)$, and from it $\max_{1\leq k\leq d}T_{n,k}$ and $\hat{x}_{u}$.
    \item The hypothesis that all means are zero is rejected if $\max_{1\leq k\leq d}T_{n,k}>\hat{x}_{u}$, or equivalently if $\max_{1\leq k\leq d}t_{n,k}>\hat{y}_{u}$ with $\hat{y}_{u}$ from Corollary \ref{cor:student}.
\end{enumerate}

\begin{corollary}[Distributed test]\label{cor:distributed}
    The test above coincides with the test computed from the pooled sample. Under the assumptions of Theorem \ref{thm:empirical_bootstrap_paper},
    \begin{align*}
        \P\big(\max_{1\leq k\leq d}T_{n,k}>\hat{x}_{u}\big)=1-u+O\bigg(\frac{L^{3(s+1)/2}}{n^{(s+1)/2}}+\frac{d^{-r}}{L^{(1-r)/2}}\bigg),
    \end{align*}
    and this probability is at most $1-u+O\big(L^{3(s+1)/2}n^{-(s+1)/2}+n^{-c}d^{-r}\big)$ for some $c>0$. This holds for any number of sources and any sizes $\vert\mathcal{I}_j\vert$. Each source transmits $2d+(s+1)\vert\mathcal{J}\vert+1$ numbers, once.
\end{corollary}
\begin{proof}
    This follows from Lemma \ref{prop:summary}, Theorem \ref{thm:empirical_bootstrap_paper} and the one-sided bound \eqref{eq:one_sided_coverage}.
\end{proof}

Let us compare this with what one usually finds for distributed data. There is no statistical price for the distribution of the data: the accuracy is that of the pooled analysis, of arbitrary order $s$, and no condition relates the number of sources to the sample size, as is typical for the aggregation of local estimators. The message of a source does not grow with its sample size. Moreover, the sources need not know each other's sample sizes or scales, because the pooled clipped sums are transmitted for all thresholds in $\mathcal{J}$, and the threshold is selected at the centre.

\begin{remark}[Unequal third and fourth moments]\label{rem:summary_unequal_moments}
    If the third and fourth moments differ between the components and $s=2$, the estimator of Remark \ref{rem:unequal_third_fourth_moments} requires in addition the sums $\sum_{i\in\mathcal{I}}\mathrm{clip}(X_{i,k},2^j)^3$ for every component and the pooled sums of the sixth clipped powers. The summary then has $(2+\vert\mathcal{J}\vert)d+O(\vert\mathcal{J}\vert)$ entries, or $3d+O(1)$ if the scale is known in advance up to a factor two. Note that the square of a sum over all observations is formed at the centre, from the transmitted sums.
\end{remark}

\begin{remark}[Unknown means]
    For the confidence intervals of Section \ref{sec:unknown_means} the pooled moments are centred at the sample means. They are functions of the power sums $\sum_{i\in\mathcal{I}}X_{i,k}^{j}$, $1\leq j\leq s+2$, of the single components, which are additive over disjoint sets of observations as well. A source then transmits $(s+2)d+1$ numbers, and the centre obtains exactly the intervals of the pooled sample.
\end{remark}

\begin{remark}[Limitations]
    The observations are assumed to have the same distribution. Sources with different distributions are not covered by our results. Since the corrections involve only averages of moments, an extension to independent, non-identically distributed observations seems possible, but we do not pursue it. Differences between the components, as opposed to the observations, are admissible under the conditions of Section \ref{sec:cost_of_estimation}. We make no claim about formal privacy guarantees. What can be said is that a source transmits only sums over all of its observations.
\end{remark}

\begin{remark}[More communication does not help]
    The protocol uses one round of communication and messages of fixed length. One may ask what could be gained by more communication. By Theorem \ref{thm:lower_bound}, the rate of the estimation error cannot be improved. The lower bound $L^{3/2}/(n\sqrt{d})$ for the error of an estimated distribution function holds for estimators that see all observations at once, and under the assumptions of Theorem \ref{thm:empirical_bootstrap_paper} the estimation error of the protocol is below the truncation term in any case.
\end{remark}

\subsection{Components held by several sites}\label{sec:distributed_columns}

In the second situation the components are distributed. Site $g$ records the components with indices in $\mathcal{K}_g$ for all $n$ observations, where $\mathcal{K}_1,\ldots,\mathcal{K}_G$ is a partition of $\lbrace 1,\ldots,d\rbrace$. One may think of channels or sensors, each of which records its own coordinate. Components at different sites may be dependent. Fix $u\in[\eta,1-\eta]$ and consider the following protocol.

\begin{enumerate}[label=\arabic*.]
    \item Site $g$ computes $T_{n,k}$ for $k\in\mathcal{K}_g$ and transmits
    \begin{align*}
        \max_{k\in\mathcal{K}_g}T_{n,k},\qquad \vert\mathcal{K}_g\vert,\qquad \sum_{k\in\mathcal{K}_g}\sum_{i=1}^nX_{i,k}^2,\qquad \sum_{k\in\mathcal{K}_g}\sum_{i=1}^n\mathrm{clip}\big(X_{i,k},2^j\big)^l
    \end{align*}
    for $2\leq l\leq s+2$ and $j\in\mathcal{J}$.
    \item The centre takes the largest of the transmitted maxima, adds the other quantities, and computes $\hat{x}_{u}$ as in Section \ref{sec:moment_matching}.
    \item The hypothesis that all means are zero is rejected if $\max_{1\leq k\leq d}T_{n,k}>\hat{x}_{u}$, or equivalently if $\max_{1\leq k\leq d}t_{n,k}>\hat{y}_{u}$ with $\hat{y}_{u}$ from Corollary \ref{cor:student}.
\end{enumerate}
Again this is exactly the test computed from the pooled sample, and the conclusions of Corollary \ref{cor:distributed} hold. Each site transmits $(s+1)\vert\mathcal{J}\vert+3$ numbers. The length of the message depends neither on $n$ nor on the number of components at the site.

\begin{remark}[Why no joint statistic is needed]
    The protocol is possible because the approximation uses only the marginal laws of the components. No statistic that involves two sites is needed, although the maximum depends on the joint law. By Corollary \ref{cor:one_sided}, what is lost by ignoring the dependence between sites is power and, to the order considered, not validity. The loss is at most the dependence term, and by Section \ref{sec:sharpness} an approximation that uses only the marginal laws cannot reduce it. A multiplier bootstrap can be carried out in this situation if all sites use the same multipliers. Each site then transmits one maximum for every bootstrap replication.
\end{remark}

\begin{remark}[Heterogeneous components]\label{rem:sites_heterogeneous}
    The estimator \eqref{eq:tuple_estimator} of Section \ref{sec:cost_of_estimation} involves one component at a time, and the monomials enter $\check{B}_s$ linearly. Hence, for fixed $n$, a site can transmit the $3s$ coefficients of the polynomial of degree at most $3s-1$ that multiplies $\phi$ in its part of $\check{B}_s$, together with its maximum and the number of its components. The centre adds the polynomials and obtains $\check{x}_{u}$. Under the assumptions of Theorem \ref{thm:heterogeneous} this gives a test with level $1-u+O\big(L^{3(s+1)/2}n^{-(s+1)/2}+d^{-r}L^{-(1-r)/2}+L^{3/2}/(n\sqrt{d})\big)$ from $3s+2$ numbers per site, whatever the moments of the individual components are. When the observations are distributed as in Section \ref{sec:distributed_rows}, this estimator needs the pilot estimates in a first round. We do not pursue this.
\end{remark}

\subsection{Sequential data}

Suppose now that the observations arrive one at a time. By Lemma \ref{prop:summary} the summary of the first $n$ observations is obtained from that of the first $n-1$ by adding the contribution of $\textbf{X}_n$, which takes $O(ds\vert\mathcal{J}\vert)$ operations. The observations need not be stored. The memory requirement is the size of the summary and does not depend on $n$. At any given $n$ the summary yields the statistic $\max_kT_{n,k}$ and the critical value $\hat{x}_{u}$, and the conclusions of Corollary \ref{cor:distributed} hold for this $n$. The two situations can be combined: several sources may each update their own summary and transmit it when an analysis is requested.

\begin{remark}[Fixed sample size]
    These guarantees hold for a sample size that is fixed in advance. They do not hold if the analysis is stopped at a time that depends on the data. For a fixed number $K$ of analyses at sample sizes $n_1<\ldots<n_K$ chosen in advance, the Bonferroni correction applies: if every analysis has the nominal level $(1-u)/K$, the overall level is at most $1-u$, up to the sum of the errors of Corollary \ref{cor:distributed} at $n_1,\ldots,n_K$. Inference that is valid uniformly over time requires different tools, see \cite{waudby_smith_et_al_2024}.
\end{remark}

\begin{remark}[Growing sample size]
    In the sequential setting the dimension is fixed while $n$ grows, whereas \eqref{eq:condition_beta_moment_matching} is a lower bound for the dimension in terms of $n$. A given order $s$ is therefore covered up to a sample size of order $d^{1/\beta_s}$, where $\beta_s$ denotes the right-hand side of \eqref{eq:condition_beta_moment_matching}. For $s=2$ and $p\geq 7$ this means $n\lesssim d$. For larger samples the order has to be lowered. For $s=1$, $p\geq 8$ and the smallest admissible level $b$, the right-hand side of \eqref{eq:condition_beta_moment_matching} is zero, so that this condition imposes no restriction. Recall that \eqref{eq:condition_beta_moment_matching} is sufficient and compares the estimation error with the truncation term only; see Remark \ref{rem:when_estimation_matters}. Note also that the dependence term $d^{-r}L^{-(1-r)/2}$ does not decrease with $n$.
\end{remark}

\section{Resampling and non-uniform moments}\label{sec:resampling}

This section discusses two related questions. First, we describe a resampling scheme that pools the entries of all components, as an alternative to estimated corrections. Second, we ask what pooling can achieve when the components have different moments. In contrast to Sections \ref{sec:main_results} and \ref{sec:summaries}, the statements on the bootstrap in this section are not proved.

\subsection{Empirical bootstrap}\label{sec:empirical_bootstrap}

Estimated corrections are not the only way to go beyond the second order. If the first moments of the components coincide, for instance if the components form a stationary sequence, one can also resample from the pool of all entries.

Here is the construction. Given the sample $\textbf{X}_1,\ldots,\textbf{X}_n$, let $X^*_{i,k}$, $1\leq i\leq n$, $1\leq k\leq d$, be random variables that are conditionally independent given the sample and uniformly distributed on the $nd$ entries of the sample, that is,
\begin{align*}
    \P\big(X^*_{i,k}=X_{j,l}\mid \textbf{X}_1,\ldots, \textbf{X}_n \big)=\frac{1}{nd} .
\end{align*}
The bootstrap version of $T_{n,k}$ is
\begin{align*}
    T^*_{n,k}=\frac{\sum_{i=1}^n (X^*_{i,k}-\hat{\mu}_1)}{\sqrt{\sum_{i=1}^n (X^*_{i,k}-\hat{\mu}_1)^2}},
\end{align*}
where $\hat{\mu}_1=(nd)^{-1}\sum_{k=1}^d\sum_{i=1}^nX_{i,k}$ is the pooled mean. The conditional law of $\max_{1\leq k \leq d} T^*_{n,k}$ given the sample then serves as an approximation of the law of $\max_{1\leq k \leq d} T_{n,k}$. Like the estimated corrections, this bootstrap uses all $nd$ entries, and it can be accurate to the third and higher orders.

A proof would require univariate and bivariate Edgeworth expansions for $T^*_{n,k}$ conditionally on the sample, which is beyond the scope of this paper. We therefore only formulate what such expansions would give. In the following statement $\hat{B}_s$ is computed from the raw pooled moments.

\begin{theorem}[Informal statement, not proved]\label{thm:emp_bootstrap_informal}
    If Assumption \ref{ass:self-norm} and additional regularity conditions for the moments hold, then
    \begin{align*}
        \P\big(\max_{1\leq k \leq d} T^*_{n,k} \leq x \mid \textbf{X}_1,\ldots, \textbf{X}_n \big) =\exp(-d\big(1-\Phi(x)\big)+\hat{B}_{s}(x))+ O\big(\errorTn_n)
    \end{align*}
    uniformly in $x$ with high probability.
\end{theorem}

In words, $\max_{1\leq k \leq d} T_{n,k}^*$ would admit the same expansion as $\max_{1\leq k \leq d} T_{n,k}$, with the moments $\E W_k^q$ replaced by their pooled empirical counterparts $\frac{1}{nd}\sum_{i=1}^n\sum_{k=1}^d X_{i,k}^q$. Together with Theorem \ref{thm:empirical_bootstrap_paper} this would give
\begin{align*}
    \sup_{x\in\R}\big| \P\big(\max_{1\leq k \leq d} T_{n,k}^*\leq x\mid \textbf{X}_1,\ldots,\textbf{X}_n\big)-\P\big(\max_{1\leq k \leq d} T_{n,k}\leq x\big)\big|\lesssim \errorTn_n
\end{align*}
with high probability, that is, accuracy of the third and higher orders under appropriate assumptions.

\subsection{Extension to non-uniform moments}\label{sec:extension_to_non-uniform_moments}

The pooled procedures above require that the first moments coincide across the components. What happens if the moments vary with the component?

For estimated corrections the answer is satisfactory, provided that products of moments are estimated within each component and averaged afterwards. For $s=2$ and equal variances this is Remark \ref{rem:unequal_third_fourth_moments}, and with more moments Theorem \ref{thm:heterogeneous} covers arbitrary components at every order. The situation is different for procedures that pool the entries of different components before forming products, such as the pooled moments of Theorem \ref{thm:empirical_bootstrap_paper} for $s\geq 3$ or the empirical bootstrap of Section \ref{sec:empirical_bootstrap}. For these the answer is negative in general, unless further information is available on where and how the moments change. Let us explain why. We write
\begin{eqnarray*}
    &\mu_{k,q}=\E W_k^q, \qquad& \mu_{\mathcal{S},q}=\frac{1}{|\mathcal{S}|}\sum_{k\in\mathcal{S}}\E W_k^q\\
    &\hat{\mu}_{k,q}=\frac{1}{n}\sum_{i=1}^n X_{i,k}^q,\qquad& \hat{\mu}_{\mathcal{S},q}=\frac{1}{n |\mathcal{S}|}\sum_{k\in\mathcal{S}}\sum_{i=1}^n  X_{i,k}^q,\\
    &\hat{\mu}_{q}=\frac{1}{n d}\sum_{k=1}^d\sum_{i=1}^n  X_{i,k}^q.
\end{eqnarray*}
For each coefficient of a correction term of order $r$ it suffices to show that
\begin{align*}
    \Big|\frac{1}{d}\sum_{k=1}^d \big[\mu_{k, q_1}\cdots\mu_{k, q_j} - \hat{\mu}_{k,q_1}\cdots\hat{\mu}_{k,q_j}\big
    ] \Big|\lesssim n^{-(s+1-r)/2}
\end{align*}
with high probability.

Consider first a single moment. Assume that $\lbrace 1,\ldots, d\rbrace=\bigcup_{j=1}^m \B_j$, where the blocks $\B_j$ are disjoint and the moments are constant on each block, that is, $\E W_{k_1}^q=\E W_{k_2}^q$ if $k_1, k_2\in \B_j$. Then
\begin{align}\label{eq:decomp_non_uniform_moments}
    \hat{\mu}_q=\frac{1}{nd}\sum_{i=1}^n \sum_{k=1}^d X_{i,k}^q&=\sum_{j=1}^m \frac{|\B_j|}{d} \frac{1}{n|\B_j|}\sum_{k\in\B_j}\sum_{i=1}^n X_{i,k}^q\notag\\
    &=\sum_{j=1}^m \frac{|\B_j|}{d} \hat{\mu}_{\B_j,q},
\end{align}
and therefore
\begin{align*}
    \sum_{k=1}^d \mu_{k,q} - \sum_{k=1}^d \hat{\mu}_q&=\sum_{j=1}^m |\B_j|\mu_{\B_j,q}-\sum_{j=1}^m |\B_j| \hat{\mu}_{\B_j,q}=\sum_{j=1}^m |\B_j|\big[ \mu_{\B_j,q}-  \hat{\mu}_{\B_j,q}\big].
\end{align*}
Thus the rate of convergence of a single pooled moment is the slowest of the rates for the individual blocks; see Theorem \ref{thm:empirical_bootstrap_paper} for these rates.

To extend moment matching and the empirical bootstrap to non-uniform moments, we would need the same for products of moments, that is, for
\begin{align*}
    \sum_{k=1}^d \big[\mu_{k, q_1}\cdots\mu_{k, q_r} - \hat{\mu}_{q_1}\cdots\hat{\mu}_{q_r}\big
    ],
\end{align*}
because the coefficients of the Edgeworth expansion are of this form. This fails in general, because products are not linear. Even the sum
\begin{align*}
    \sum_{k=1}^d \mu_{k, 3}^2
\end{align*}
cannot be written as a convex combination as in \eqref{eq:decomp_non_uniform_moments}. The rate depends on the size of the quantities
\begin{align*}
       &\frac{1}{d}\sum_{k=1}^d \mu_{k,q_1}\mu_{k,q_2}-\bar{\mu}_{q_1}\bar{\mu}_{q_2}=\frac{1}{d}\sum_{k=1}^d \big(\mu_{k,q_1}-\bar{\mu}_{q_1}\big)\big(\mu_{k,q_2}-\bar{\mu}_{q_2}\big),\\
       & \bar{\mu}_{q}=\frac{1}{d}\sum_{k=1}^d \mu_{k,q},
\end{align*}
and it is faster the smaller they are. As a consequence, with moments that are pooled over all components, and under the additional assumption that the variances $\sigma_k^2$ coincide, only the expansion of order one can be estimated, because its coefficients are linear in $\E W_k^3$. The resulting rate is $n^{-1}$ up to logarithmic factors. The estimator of Remark \ref{rem:unequal_third_fourth_moments} avoids this for $s=2$ by estimating the product within each component before averaging.

For products of pooled moments an improvement is possible only for symmetric distributions, when all odd moments vanish and the variances of the components coincide. In this case all products of moments vanish in the expansions of second and third order (see Corollary \ref{cor:second_order_high_dim_edgeworth} and Section \ref{sec:third_and_fourth_order_edgeworth_self_norm}), and the rate can be improved to $n^{-2}$ up to logarithmic factors, under appropriate assumptions on the moments, the dimension and the dependence.

\subsubsection{Change point detection}\label{sec:change_point_det_mom}
Pooling improves the rate only for symmetric distributions. We now describe a method for pooled procedures that can be used if the moments do not coincide for all components. The idea is to split $\lbrace 1,\ldots,d\rbrace$ into blocks of approximately equal moments and to apply the pooled procedure to each block. To find the blocks we consider the sequence of vectors
\begin{align*}
        \begin{pmatrix}
            \frac{1}{n} \sum_{i=1}^n X_{i,1}\\
            \frac{1}{n} \sum_{i=1}^n X_{i,1}^2\\
            \frac{1}{n} \sum_{i=1}^n X_{i,1}^3\\
            \frac{1}{n} \sum_{i=1}^n X_{i,1}^4\\
        \end{pmatrix}, \ldots,
        \begin{pmatrix}
            \frac{1}{n} \sum_{i=1}^n X_{i,d}\\
            \frac{1}{n} \sum_{i=1}^n X_{i,d}^2\\
            \frac{1}{n} \sum_{i=1}^n X_{i,d}^3\\
            \frac{1}{n} \sum_{i=1}^n X_{i,d}^4\\
        \end{pmatrix}
    \end{align*}
and determine its change points. Let $\lambda_0=1<\lambda_1<\lambda_2<\ldots<\lambda_m<\lambda_{m+1}=d+1$ be the partition that is given by the change points.
If $\lambda_j \leq k < \lambda_{j+1}$, we sample the $X^*_{i,k}$ uniformly and independently from the entries
\begin{align*}
    X_{1,\lambda_j},\ldots,X_{n,\lambda_j},\ldots, X_{1,\lambda_{j+1}-1},\ldots,X_{n,\lambda_{j+1}-1}
\end{align*}
of the block that contains $k$. This is the empirical bootstrap of Section \ref{sec:empirical_bootstrap}, applied to each block, with $\hat{\mu}_1$ replaced by the empirical mean of the block. By Theorem \ref{thm:emp_bootstrap_informal}, and up to logarithmic factors,
    \begin{align*}
        \P\big(\max_{1 \leq k \leq d} T^*_{n,k}\leq x\mid \textbf{X}_1, \ldots, \textbf{X}_n\big)=\P\big(\max_{1 \leq k \leq d} T_{n,k}\leq x\big)+O\big(n^{-3/2}+d^{-r}\big)
    \end{align*}
uniformly in $x$ with high probability, if the blocks are large enough.

For the simulations we use the change point detection algorithm ``e-divisive'' of \cite{change_point_det}; for the theory see \cite{change_point_theory_2}. We chose it because it has few tuning parameters. Change point detection is not the only option. Clustering can be used in the same way, with the additional advantage that blocks with the same moments are merged, which improves the rates. Moment matching can be used in this setting as well.

\section{Simulation study}\label{sec:simulations}
This section reports simulations. We first examine the accuracy of the expansion itself. We then compare moment matching and the empirical bootstrap with a double bootstrap, consider components with different moments, and finally quantify the price of ignoring the dependence.

Throughout we use two kinds of processes for the components: linear processes and GARCH processes. In the first case the components of $\textbf{X}_i$ are given by
\begin{align*}
    X_{i,k}=\sum_{l=1}^\infty l^{-4} \epsilon_{i,k-l} ,
\end{align*}
where the innovations $\epsilon_{i,k}$ are i.i.d.\ centred random variables whose distribution varies between the experiments.

In the second case we use a GARCH$(1,1)$ process with parameters $a=(0.1,0.25)$ and $b=0.25$, that is,
\begin{align*}
    &X_{i,k}=\sigma_{i,k}\delta_{i,k}\\
    &\sigma_{i,k}^2=0.1+0.25 X_{i,k-1}^2+0.25\sigma_{i,k-1}^2,
\end{align*}
where $\delta_{i,k} \stackrel{i.i.d.}{\sim}\mathcal{N}(0,1)$.

\subsection{Edgeworth expansions}
In the first part of the study we examine the error of the expansion for $\max_{1\leq k \leq d} T_{n,k}$, with estimated corrections of order four, for several laws of the components. We approximate the error
\begin{align*}
    \sup_{x\in \R}\big| \P\big(\max\limits_{1\leq k \leq d} T_{n,k} \leq x\big)-\exp(-d\big(1-\Phi(x)\big)+\hat{B}_4(x))\big|
\end{align*}
by
\begin{align*}
    \max_{\alpha\in \Theta} \big| \P\big(\max\limits_{1\leq k \leq d} T_{n,k} \leq q_\alpha\big)-\exp(-d\big(1-\Phi(q_\alpha)\big)+\hat{B}_4(q_\alpha))\big|,
\end{align*}
where $\Theta=\lbrace 0.01,0.02,\ldots,0.99\rbrace$ and $q_\alpha$ denotes the $\alpha$-quantile of $\max_{1\leq k \leq d} T_{n,k}$. 

The quantiles $q_\alpha$ are approximated by a Monte Carlo simulation with 10\,000 iterations. We set $d=600$, and for each $n\in \lbrace 20, \ldots, 80\rbrace$ we run 1000 simulations. 

\begin{figure}[!ht]
     \centering
     \begin{subfigure}[b]{0.45\textwidth}
         \centering
         \includegraphics[width=\linewidth]{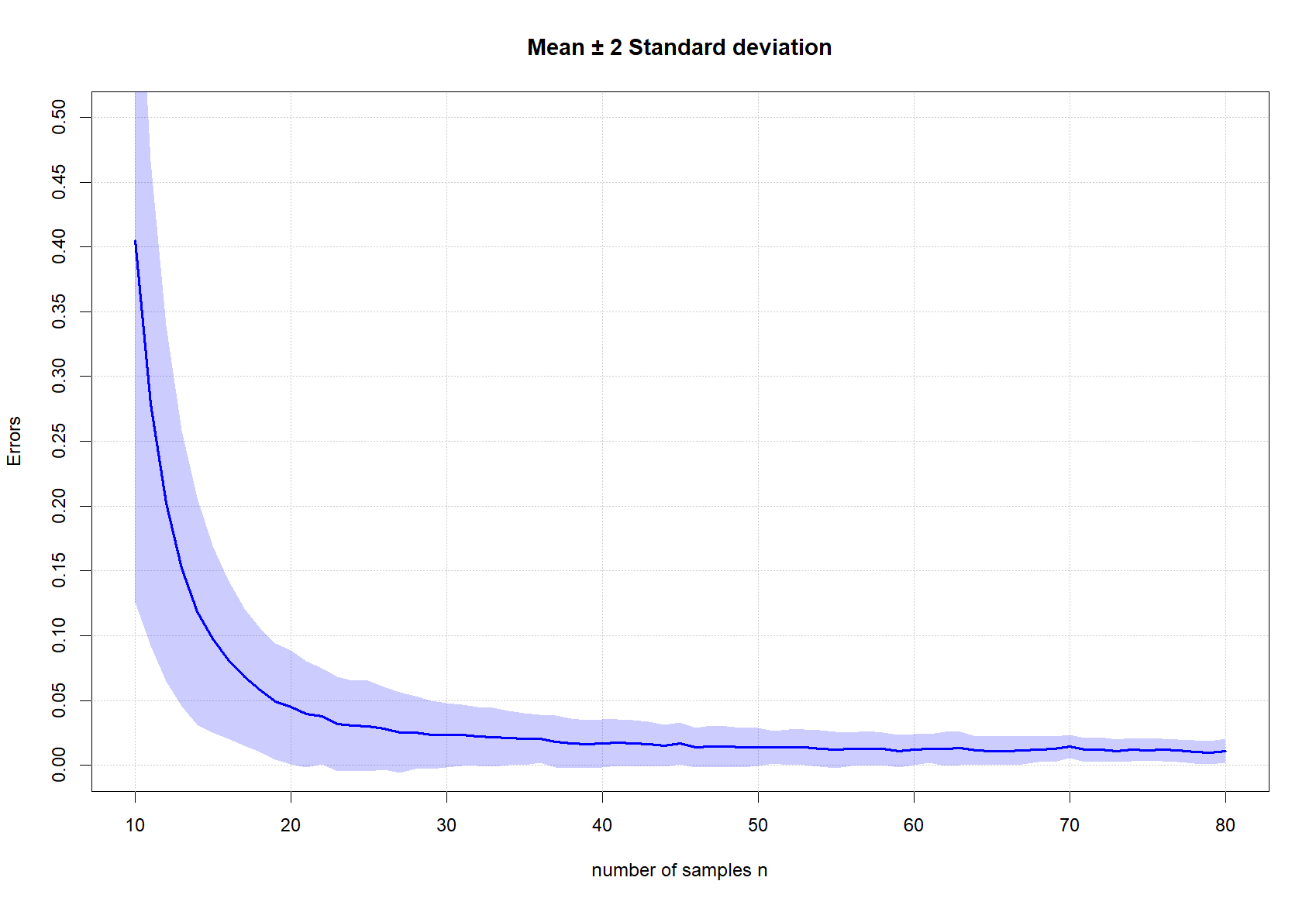}
         \caption{Linear process with $\epsilon_{i,k}\sim \mathcal{N}(0,1)$}
         \label{fig:plot_edgeworth_normal}
     \end{subfigure}
     \hfill
     \begin{subfigure}[b]{0.45\textwidth}
         \centering
         \includegraphics[width=\linewidth]{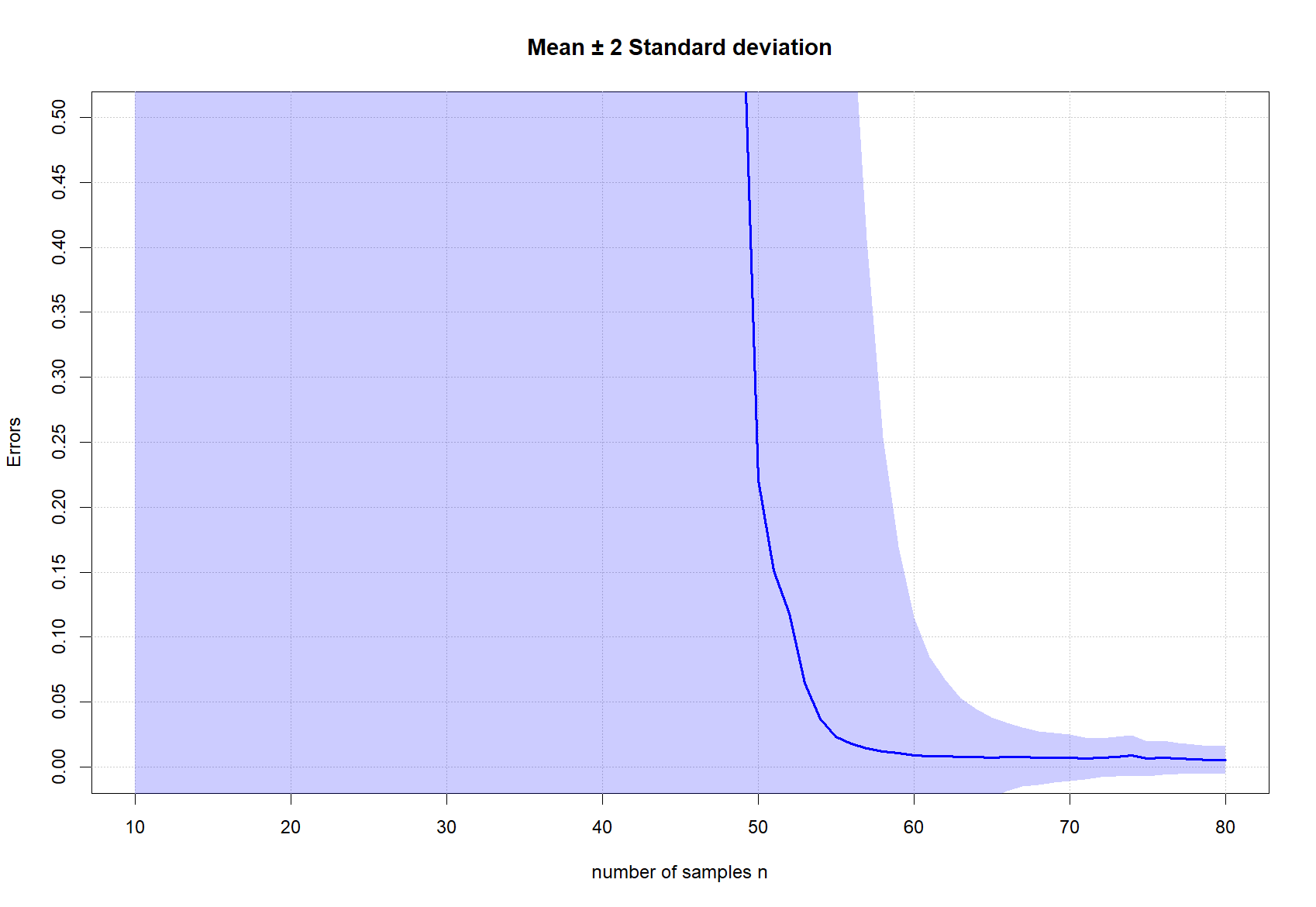}
         \caption{Linear process with $\epsilon_{i,k}\sim t(8)$}
         \label{fig:plot_edgeworth_t}
     \end{subfigure}
     \\
     \begin{subfigure}[b]{0.45\textwidth}
         \centering
         \includegraphics[width=\linewidth]{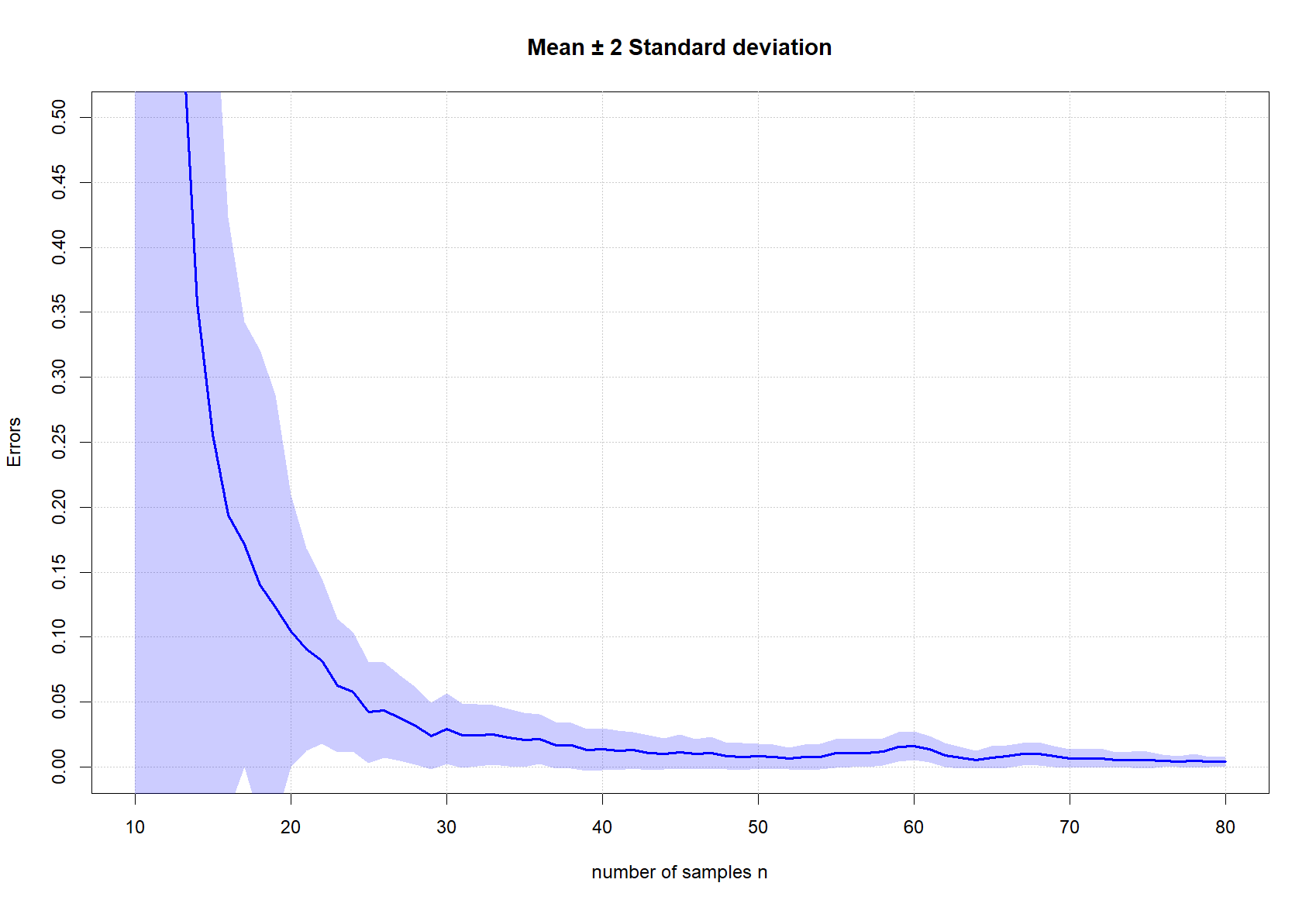}
         \caption{Linear process with $\epsilon_{i,k}\sim \Gamma(4,3)$}
         \label{fig:plot_edgeworth_gamma}
     \end{subfigure}
     \hfill
     \begin{subfigure}[b]{0.45\textwidth}
         \centering
         \includegraphics[width=\linewidth]{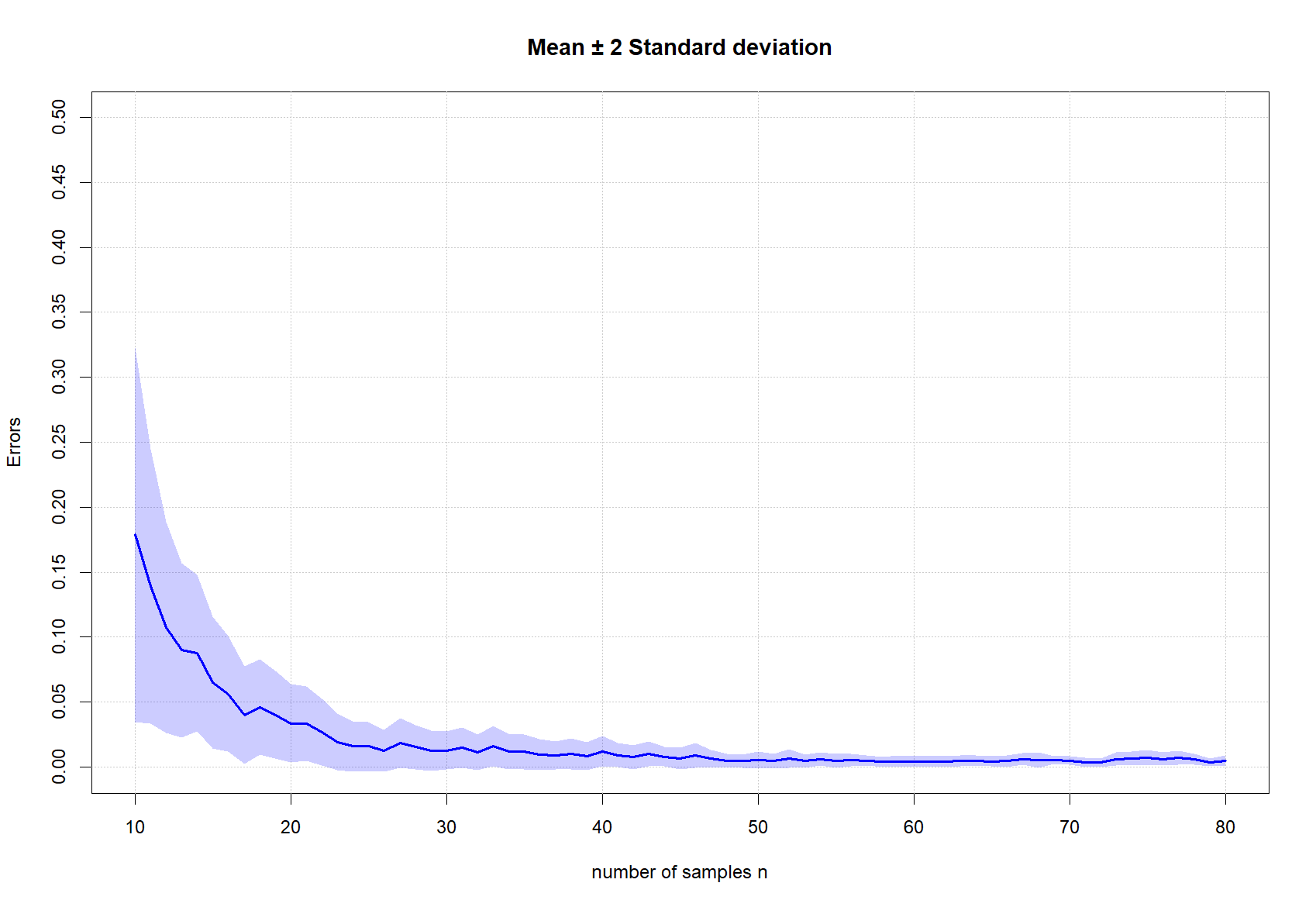}
         \caption{Linear process with $\epsilon_{i,k}\sim \mathrm{Weibull}(2,1)$}
         \label{fig:plot_edgeworth_weibull}
     \end{subfigure}
     \\
     \begin{subfigure}[b]{0.45\textwidth}
         \centering
         \includegraphics[width=\linewidth]{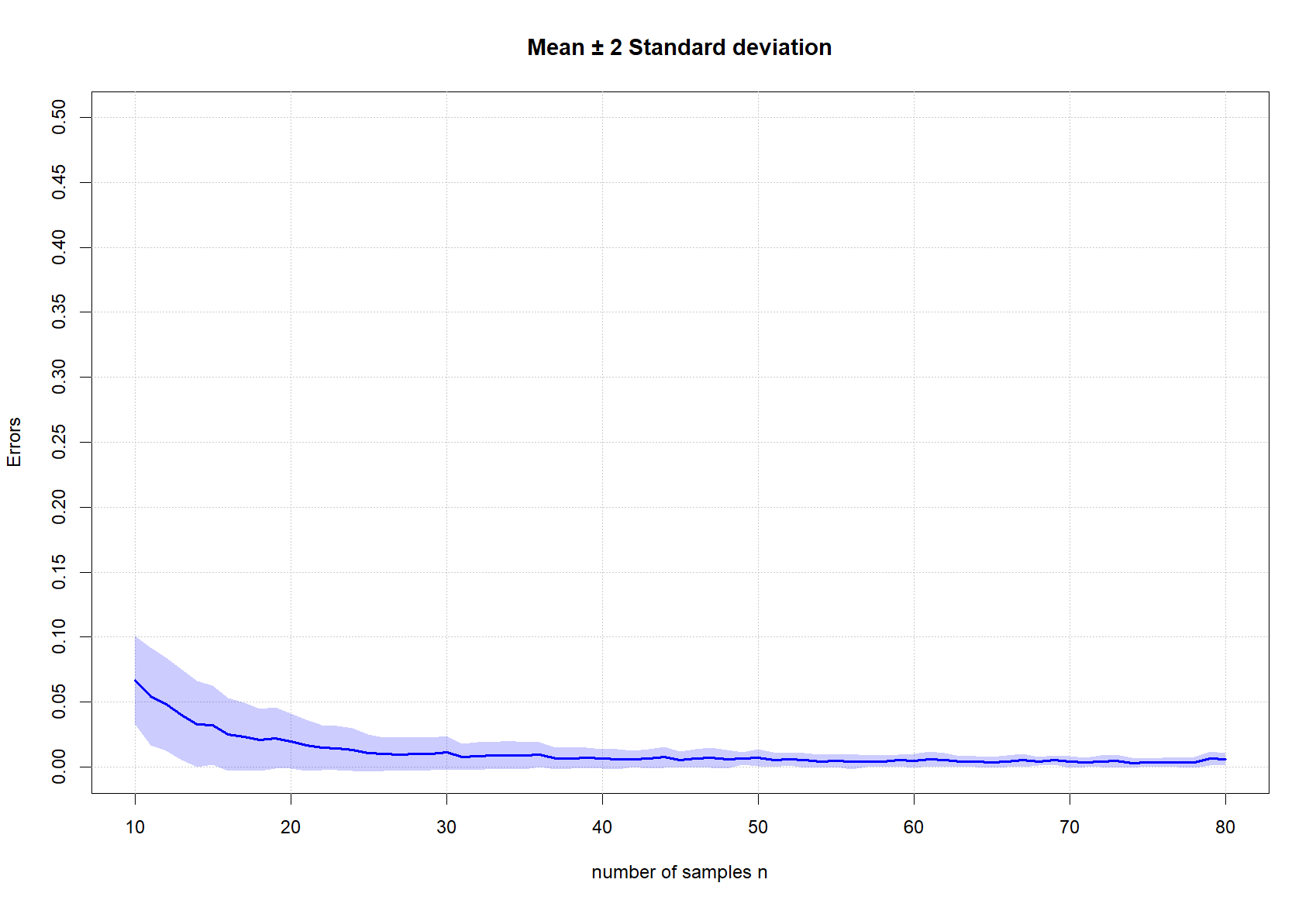}
         \caption{Linear process with $\epsilon_{i,k}\sim \mathrm{Beta}(4,2)$}
         \label{fig:plot_edgeworth_beta}
     \end{subfigure}
     \hfill
     \begin{subfigure}[b]{0.45\textwidth}
         \centering
         \includegraphics[width=\linewidth]{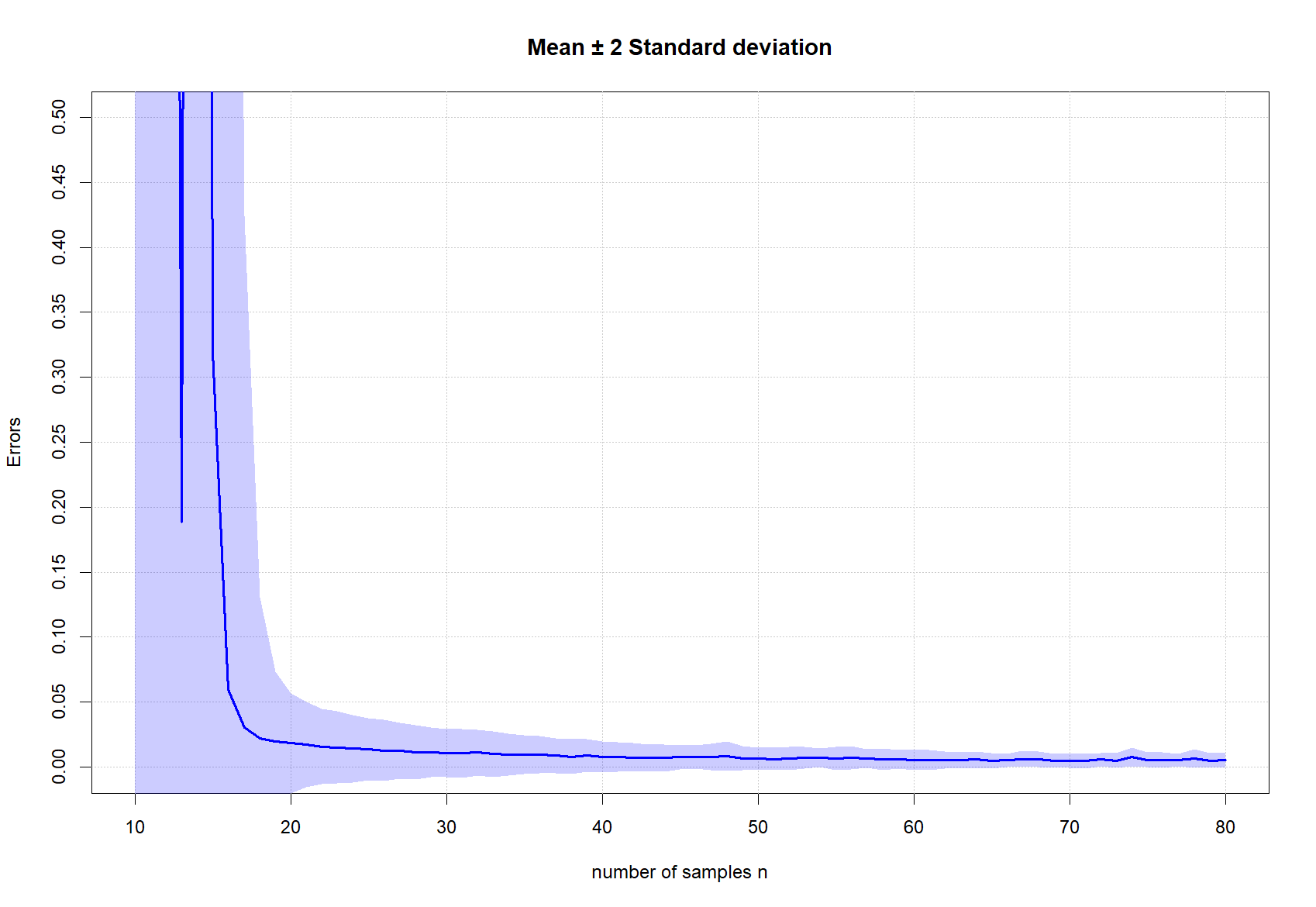}
    \caption{GARCH$(1,1)$ process}
    \label{fig:plot_edgeworth_garch}
     \end{subfigure}
     
\end{figure}

Figures \ref{fig:plot_edgeworth_normal} and \ref{fig:plot_edgeworth_t} show the results for linear processes with symmetric innovations, Figures \ref{fig:plot_edgeworth_gamma}, \ref{fig:plot_edgeworth_weibull} and \ref{fig:plot_edgeworth_beta} for linear processes with non-symmetric innovations, and Figure \ref{fig:plot_edgeworth_garch} for a GARCH process.

For $n\geq 50$ the expansion of order four is accurate up to the Monte Carlo error for all distributions, regardless of symmetry and of the type of process, as the theory suggests. The variance of the error is very small as well. This is remarkable. Even in the classical setting Edgeworth expansions are not well suited for direct approximation, which is why saddlepoint approximations \cite{edgeworth_hall_book, Saddlepoint_origin_paper, Saddlepoint_statistic_applications} or rearrangements \cite{edgeworth_rearrangement} are used to improve them.

The strong concentration for $n\geq 50$ also suggests that $\hat{B}_4$ is stable, although the moments are estimated by raw empirical moments, which are not robust. The explanation is that the moments are estimated from $nd$ entries instead of $n$. The high dimension thus provides stability even for small $n$.

\subsection{Moment matching, empirical bootstrap and double bootstrap}
For small $n$ the approximation can be improved by matching moments instead of evaluating the expansion. This helps in finite samples, because the approximation is then a probability distribution and not a signed measure. (The classical Edgeworth expansion has the same defect: its error can be large for small $n$.) The theoretical justification of moment matching is given in Section \ref{sec:moment_matching}. To highlight the advantage of a high dimension we set $n=20$ and $d=800$, and we match the first four moments across all components, that is, we set
\begin{align*}
    \E \hat{X}_{i,k}^q=\frac{1}{nd}\sum_{l=1}^d\sum_{i=1}^n X_{i,l}^q
\end{align*}
for $q\in \lbrace 1,2,3,4\rbrace$, and we use the Pearson distribution with these four moments. Its quantiles are approximated by a Monte Carlo simulation with 10\,000 iterations. 

For comparison we apply to $\max_{1\leq k \leq d} T_{n,k}$ the double bootstrap that was introduced in \cite{koike_2024} for the maximum of normalized sums $\max_{1\leq k \leq d} S_{n,k}$. We use the same setting as in \cite{koike_2024}: we implement it with the standardized beta distribution with $\nu=0.1$ and use 499 iterations for the first-level bootstrap and 99 iterations for the second-level bootstrap.

For all three methods we use 20\,000 simulations to approximate 
\begin{align*}
    \P\big(\max_{1\leq k \leq d} T_{n,k} > \hat{q}_{1-\alpha}\big) \qquad \text{for } \alpha\in\lbrace 0.2, 0.1, 0.05\rbrace,
\end{align*}
where $\hat{q}_\alpha$ denotes the respective quantile. The results are as follows.


\begin{center}
    \begin{tabular}{c|c|c|c}
    \textbf{Moment matching}&  0.2 & 0.1 & 0.05\\
    \hline
    LP with $\mathcal{N}(0,1)$ innovations &0.19665 & 0.10025 & 0.05115  
\\
    LP with $t(8)$ innovations &  0.20265& 0.10010 &0.05040

\\
    LP with $\Gamma(4,3)$ innovations & 0.19810 & 0.09725 & 0.04900
 \\
    LP with $\Gamma(0.5,2)$ innovations & 0.20290 & 0.10175 & 0.05185
\\
    LP with $\mathrm{Weibull}(2,1)$ innovations & 0.20560 & 0.10415 & 0.05290

\\
    LP with $\mathrm{Beta}(4,2)$ innovations & 0.20080 & 0.09805 & 0.04815
 \\
    GARCH$(1,1)$ &  0.2065 & 0.1040 & 0.0550
\end{tabular}
\end{center}

\begin{center}
    \begin{tabular}{c|c|c|c}
    \textbf{Empirical bootstrap}&  0.2 & 0.1 & 0.05\\
    \hline
    LP with $\mathcal{N}(0,1)$ innovations & 0.19525 & 0.09970 & 0.05115

\\
    LP with $t(8)$ innovations & 0.20185 & 0.09830 & 0.05015

\\
    LP with $\Gamma(4,3)$ innovations & 0.19585 & 0.09665 & 0.04780
 \\
    LP with $\Gamma(0.5,2)$ innovations &0.20135 & 0.10095 & 0.05200

\\
    LP with $\mathrm{Weibull}(2,1)$ innovations & 0.19920 & 0.09985 & 0.04965

\\
    LP with $\mathrm{Beta}(4,2)$ innovations & 0.19900 & 0.09735 & 0.04775

 \\
    GARCH$(1,1)$ &   0.19840 & 0.09855 & 0.05250

\end{tabular}
\end{center}


\begin{center}
    \begin{tabular}{c|c|c|c}
    \textbf{Double bootstrap}& 0.2 & 0.1 & 0.05\\
    \hline
    LP with $\mathcal{N}(0,1)$ innovations & 0.49785 & 0.31540 & 0.18665 \\
    LP with $t(8)$ innovations & 0.50895 & 0.31720  & 0.19250
 \\
    LP with $\Gamma(4,3)$ innovations & 0.29040 & 0.16950 & 0.09345
 \\
    LP with $\Gamma(0.5,2)$ innovations & 0.17120 & 0.09765 & 0.0543 \\
    LP with $\mathrm{Weibull}(2,1)$ innovations & 0.34620 & 0.20675 & 0.11970\\
    LP with $\mathrm{Beta}(4,2)$ innovations & 0.64730 & 0.43435 & 0.24850 \\
    GARCH$(1,1)$ &  0.51140 & 0.32695 & 0.19730

\end{tabular}
\end{center}

The double bootstrap does not work for such small $n$, while moment matching and the empirical bootstrap recover the correct quantiles by using the additional information that the high dimension provides. Moment matching and the empirical bootstrap work equally well in this setting. This changes for smaller $n$, where the empirical bootstrap starts to outperform moment matching.

The double bootstrap of \cite{koike_2024} is not restricted to components with equal moments, while moment matching with pooled moments is. This raises the question of how well the pooled procedures can be extended to components with different moments. 

\subsection{Non-uniform moments}
We start with a simple setting with non-uniform moments: $\textbf{X}_i$ consists of two independent blocks, each of which follows its own process. We use the notation
\begin{align*}
    \lambda_1*\text{Process 1}+\lambda_2*\text{Process 2}
\end{align*}
to indicate that the first $\lfloor \lambda_1 d\rfloor$ components are given by Process 1, while the last $\lceil \lambda_2 d\rceil$ are given by Process 2. For $n=40$ and $d=800$ we obtain the following results.

\begin{center}
    \begin{tabular}{c|c|c|c}
    \textbf{Moment matching}& 0.2 & 0.1 & 0.05 \\
    \hline
    $0.5*\mathcal{N}(0,1)+0.5*t(8)$& 0.21215 & 0.10620 & 0.05460

    \\
    $0.5*\mathcal{N}(0,1)+0.5*\Gamma(2,0.5) $& 0.21460 & 0.11970 &0.06375
    \\
    $0.5*\mathcal{N}(0,1)+0.5*\Gamma(0.5,2)$ & 0.70175 & 0.53775&  0.39420
    \\
    $0.5*\mathcal{N}(0,1)+0.5*\mathrm{Weibull}(2,1)$ & 0.17265 & 0.08805 & 0.04570

    \\
    $0.5*\mathcal{N}(0,1)+0.5*\mathrm{Beta}(4,2) $& 0.41510 & 0.26415 & 0.16245

    \\
    
    $0.5*\mathcal{N}(0,1)+0.5*\mathrm{Beta}(1,2)$ &0.17870 & 0.09010 & 0.04655

    \\
    $0.5*\mathcal{N}(0,1)+0.5*\mathrm{GARCH}(1,1)$ & 0.2249 & 0.1153 & 0.0602

    \\
\end{tabular}
\end{center}

\begin{center}
    \begin{tabular}{c|c|c|c}
    \textbf{Empirical bootstrap}&  0.2 & 0.1 & 0.05 \\
    \hline
    $0.5*\mathcal{N}(0,1)+0.5*t(8)$&0.20360 & 0.10105 & 0.05155

    \\
    $0.5*\mathcal{N}(0,1)+0.5*\Gamma(2,0.5) $& 0.2433 & 0.1402 & 0.0797
    \\
    $0.5*\mathcal{N}(0,1)+0.5*\Gamma(0.5,2)$ & 0.69175 & 0.52345 & 0.37790
    \\
    $0.5*\mathcal{N}(0,1)+0.5*\mathrm{Weibull}(2,1)$ &0.20530 & 0.11000 & 0.05905

    \\
    $0.5*\mathcal{N}(0,1)+0.5*\mathrm{Beta}(4,2) $&0.53510 & 0.37620 &0.26565\\
    
    $0.5*\mathcal{N}(0,1)+0.5*\mathrm{Beta}(1,2)$ &0.24815 & 0.14515 & 0.08370
    \\
    $0.5*\mathcal{N}(0,1)+0.5*\mathrm{GARCH}(1,1)$ & 0.25135 & 0.13500 & 0.07285
    \\
\end{tabular}
\end{center}

\begin{center}
    \begin{tabular}{c|c|c|c}
    \textbf{Double bootstrap}&  0.2 & 0.1 & 0.05 \\
    \hline
    $0.5*\mathcal{N}(0,1)+0.5*t(8)$&0.28840 & 0.16010 & 0.08575

    \\
    $0.5*\mathcal{N}(0,1)+0.5*\Gamma(2,0.5) $& 0.32685 & 0.19540 & 0.11365
    \\
    $0.5*\mathcal{N}(0,1)+0.5*\Gamma(0.5,2)$ &0.36225 & 0.22360 & 0.13620
    \\
    $0.5*\mathcal{N}(0,1)+0.5*\mathrm{Weibull}(2,1)$ &0.28220& 0.16135 & 0.08945

    \\
    $0.5*\mathcal{N}(0,1)+0.5*\mathrm{Beta}(4,2) $& 0.27760 &0.15690 & 0.08685

    \\
    
    $0.5*\mathcal{N}(0,1)+0.5*\mathrm{Beta}(1,2)$ & 0.27210 &0.15575  &0.08585

    \\
    $0.5*\mathcal{N}(0,1)+0.5*\mathrm{GARCH}(1,1)$ & 0.2782 & 0.1553 & 0.0826

    \\
\end{tabular}
\end{center}

Moment matching with pooled moments and the empirical bootstrap fail in general, except for symmetric distributions, although the sample size $n$ is twice that of the stationary setting. This is in line with Section \ref{sec:extension_to_non-uniform_moments}. The double bootstrap also has difficulties, because $n$ is not large enough. In our experience $n\geq 60$ is required for a reasonable approximation by the double bootstrap.

We now consider a more difficult scenario, the \emph{changing innovations} setting. We again use the linear processes from before, but the distribution of the innovations changes across components. More precisely, we split the set $\lbrace 1,\ldots, d \rbrace$ into five parts, namely $\mathcal{S}_1=\lbrace 1,\ldots, d_1 \rbrace, \ldots, \mathcal{S}_5=\lbrace d_{4}+1,\ldots, d \rbrace$, where $1\leq d_1 \leq \ldots \leq d_4$, and define the innovations by
\begin{align*}
    \epsilon_{i,k}\sim\begin{cases}
        \mathcal{N}(0,1) & k\leq d_1\\
        t(8) & d_1 < k \leq d_2\\
        \Gamma(4,3) & d_2 <k \leq d_3\\
        \mathrm{Weibull}(2,1)& d_3 <k \leq d_4\\
        \mathrm{Beta}(4,2) & \text{else.}
    \end{cases}
\end{align*}
 We denote the setup $d_j=\big\lfloor (\lambda_1+\ldots+\lambda_j) d\big\rfloor$ for $1\leq j\leq 4$ by $\lambda_1*\mathcal{N}(0,1)+\lambda_2*t(8)+\lambda_3*\Gamma(4,3)+\lambda_4*\mathrm{Weibull}(2,1)+\lambda_5*\mathrm{Beta}(4,2)$, where $\lambda_1+\ldots+\lambda_5=1$ and terms with $\lambda_j=0$ are omitted.

The moments of the components then differ, but components within a block have similar moments. Using the empirical bootstrap together with change point detection to identify the blocks (see Section \ref{sec:change_point_det_mom}), with $n=20, d=800$, we obtain the following results.
\begin{center}
    \begin{tabular}{c|c|c|c}
    \textbf{Empirical bootstrap}& 0.2 & 0.1 & 0.05 \\
    \hline
    $0.5*\mathcal{N}(0,1)+0.5*t(8)$& 0.19205 & 0.09705 & 0.04895

    \\
    $0.5*\mathcal{N}(0,1)+0.5*\Gamma(4,3) $  &0.21755 & 0.11655 & 0.05780
    \\
    $0.5*\mathcal{N}(0,1)+0.5*\mathrm{Weibull}(2,1)$ &0.20360 & 0.10465 & 0.05195

    \\
    $0.5*\mathcal{N}(0,1)+0.5*\mathrm{Beta}(4,2) $&0.20580 & 0.10815 & 0.05715
    
\end{tabular}
\end{center}

\begin{center}
    \begin{tabular}{c|c|c|c}
    \textbf{Empirical bootstrap}& 0.2 & 0.1 & 0.05 \\
    \hline
    $0.2*\mathcal{N}(0,1)+0.4*\Gamma(4,3)+0.4*\mathrm{Weibull}(2,1)$ & 0.18270 & 0.09655 & 0.05055

\\
    $0.4*\mathcal{N}(0,1)+0.3*\Gamma(4,3)+0.3*\mathrm{Weibull}(2,1)$ &  0.19990 & 0.10285 & 0.05300

 \\
    $0.6*\mathcal{N}(0,1)+0.2*\Gamma(4,3)+0.2*\mathrm{Weibull}(2,1)$ & 0.19530  &0.10175 &0.05335

 \\
    $0.8*\mathcal{N}(0,1)+0.1*\Gamma(4,3)+0.1*\mathrm{Weibull}(2,1)$  & 0.20210 & 0.10530 & 0.05515

    \\
    \makecell{$0.25*\mathcal{N}(0,1)+0.25*\Gamma(4,3)$\\$ +0.25*\mathrm{Weibull}(2,1)+0.25*\mathrm{Beta}(4,2)$} & 0.42950 &0.28150 & 0.17815

\end{tabular}
\end{center}
Identifying blocks of similar moments works well and almost completely recovers the accuracy of the stationary setting. An exception is the last case, where the innovations change three times, which leads to a large variety of moments. As expected, the product $nd$ is then not large enough to compensate for strongly varying moments, in particular those of the $\Gamma(4,3)$ innovations, which grow quickly with the order. Further results for both settings are reported in Appendix \ref{sec:appendix_simulations}.

\section{Discussion and open problems}\label{sec:discussion}

The approximations of this paper use only the marginal laws of the components. This is what makes them simple: the corrections are sums of univariate Edgeworth terms of arbitrary order, they can be estimated from pooled sums, and tests can be computed from short summaries of distributed or sequential data. The price is the dependence term $d^{-r}L^{-(1-r)/2}$, which cannot be removed without information on the joint law, but which by Corollary \ref{cor:one_sided} affects the power and, to that order, not the level. We close with some questions that remain open.

\begin{itemize}
    \item \emph{Moments.} For self-normalized sums the moment term $n^{-(p-2)/2+\varepsilon}$ is sharp up to the factor $n^{\varepsilon}$. We do not know whether this factor can be removed when $s+2\leq p\leq s+3$. For $s=1$ the range $3<p\leq 4$, in which the one-term expansion of a single self-normalized sum is valid \cite{hall_1987}, is not covered.
    \item \emph{The cost of estimation.} The term $L^{3/2}/(n\sqrt{d})$ is necessary for estimating the distribution function of the maximum. Whether it is necessary in the coverage error of a critical value is open. It is also open whether components with different moments can be treated under the weak moment conditions of Theorem \ref{thm:empirical_bootstrap_paper}, and how condition \eqref{eq:condition_beta_moment_matching} can be relaxed when the dependence term dominates.
    \item \emph{Beyond marginal laws.} The dependence term is caused by joint exceedances of strongly correlated components, and marginal information alone cannot remove it (Section \ref{sec:sharpness}). Including the exceedance probabilities of pairs in the approximation should reduce it. This requires statistics of pairs, and for distributed components it requires communication between sites.
    \item \emph{Heterogeneous observations and time-uniform guarantees.} We assume that the observations are identically distributed, and our guarantees hold for a fixed sample size. Sources with different distributions and inference that is valid at data-dependent stopping times are natural next steps.
    \item \emph{Small samples.} The corrections are polynomial in $x^3/\sqrt{n}$, which is not small for small $n$ and large $d$. The simulations show that corrections of higher order compensate for this. An alternative is to write the corrections of the marginal tails in the exponent, as in moderate deviation theory \cite{jing_shao_wang_2003}. We have not investigated this form.
    \item \emph{Unknown means.} Theorem \ref{thm:unknown_means} covers the orders $s\leq 2$ and pooled moments without clipping. For $s\geq 3$ the centred moments have to be replaced by unbiased estimators, see Remark \ref{rem:centring_bias}. We have treated neither this case nor clipped centred moments, which would require fewer moments. It is also open whether the two-sided intervals of order two attain the accuracy $L^6/n^2$ of the population approximation.
    \item \emph{Resampling.} The statement on the pooled empirical bootstrap in Section \ref{sec:empirical_bootstrap} is not proved. A proof requires Edgeworth expansions for self-normalized sums conditionally on the sample.
\end{itemize}

\section{Proofs of the expansions}\label{sec:proof_of_Theorem_edgworth}\label{sec:proof_of_Theorem_edgworth_self_norm}

In this section we prove Theorems \ref{thm:edgeworth_exp} and \ref{thm:edgeworth_exp_self_norm} and Corollaries \ref{cor:one_sided} and \ref{cor:absolute_maximum}. The normalized and the self-normalized sums are treated together. We write $U_k$ for either $S_{n,k}$ or $T_{n,k}$, and we refer to the two cases as \emph{case} (S) and \emph{case} (T).

\subsection{Overview of the argument}\label{sec:proof_overview}

The maximum is at most $x$ if and only if no component exceeds $x$. For the levels $x$ that matter, an exceedance $\lbrace U_k>x\rbrace$ is a rare event, and components that are far apart are almost independent. This suggests the Poisson heuristic
\begin{align}\label{eq:pf_heuristic}
    \P\Big(\max_{1\leq k\leq d}U_k\leq x\Big)\approx\prod_{k=1}^d\big(1-\P(U_k>x)\big)\approx\exp\bigg(-\sum_{k=1}^d\P(U_k>x)\bigg).
\end{align}
If we now insert an Edgeworth expansion for each of the probabilities $\P(U_k>x)$, we arrive at the approximation of the theorems. The proof turns this heuristic into a bound. It has four ingredients. The first three are responsible for the three terms of the error bound. The fourth one shows that the dependence between distant components costs nothing more.

\emph{Truncation.} We replace the observations by observations that are clipped at a level $n^{b_0}$ with $b_0<1/2$. Sums of bounded observations obey exponential inequalities, and their distribution can be expanded with a relative error. The price of the truncation is the moment term of the theorems (Section \ref{sec:pf_truncation}).

\emph{One component.} For clipped observations we expand the probability of an exceedance of a single component,
\begin{align*}
    \P(U_k>x)=\big(1-\Phi(t_k)\big)-\gamma_k(x)+O\Big(\big(1-\Phi(t_k)\big)\,\frac{L^{3(s+1)/2}}{n^{(s+1)/2}}\Big),
\end{align*}
where $t_k$ is the standardized level and $\gamma_k$ is the correction term of the Edgeworth expansion. The error is small \emph{relative to the Gaussian tail}. This is essential, because the exponent in \eqref{eq:pf_heuristic} is a sum of $d$ such probabilities, and $d$ may be a large power of $n$. The sum of the errors is the truncation term (Sections \ref{sec:pf_marginal_S} and \ref{sec:pf_marginal_T}).

\emph{Two components.} The first approximation in \eqref{eq:pf_heuristic} fails if neighbouring components tend to exceed the level together. We bound the probability of a joint exceedance of two components with correlation $\varrho$ by a constant times $L^{-1}\exp(-x^2/(1+\varrho))$. For a Gaussian pair this is the order of the probability itself, and the sum of these bounds over the pairs is the quantity that appears in the normal comparison lemma \cite{leadbetter_ext}. For sums the tool is an exponential change of measure. Summing over all pairs gives the dependence term (Section \ref{sec:pf_pairs}).

\emph{Many components.} Under physical dependence, distant components are not independent. One can replace the components by versions that depend only on the innovations within a range $m$, but a direct comparison is too costly: its error has to be paid once for each of the $d$ components, and the range $m$ would have to be so large that the Poisson approximation for $m$-dependent events fails. We therefore compare the maximum along a finite ladder of ranges $m_1<m_2<\dots<m_J$. At the shortest range the Poisson approximation applies. When we pass from one range to the next, the laws of the single components do not change. As a consequence the effect on the probability in \eqref{eq:pf_heuristic} cancels exactly, except on the event that one component changes its state \emph{and} a neighbour exceeds the level. This event involves two components, and it is controlled by a variant of the bound for pairs (Sections \ref{sec:pf_coupling} and \ref{sec:pf_assembly}).

\subsection{Setting, notation and the main proposition}\label{sec:pf_setting}

Throughout this section Assumption \ref{ass:main} holds with $p\geq s+2$ in case (S), and Assumption \ref{ass:self-norm} holds in case (T). In both cases $p$ denotes the number of moments in \ref{S3} and \ref{T3}, and $P\geq p$ is the real number of \ref{S3}. We use the following notation.
\begin{itemize}
    \item \emph{Standardized observations.} Let $Y_{i,k}=X_{i,k}/\sigma_k$ and $Y_k=W_k/\sigma_k$. The \emph{standardized level} is $t_k=x/\sigma_k$ in case (S) and $t_k=x$ in case (T). Thus $S_{n,k}>x$ if and only if $n^{-1/2}\sum_iY_{i,k}>t_k$, while $T_{n,k}$ does not change if $X_{i,k}$ is replaced by $Y_{i,k}$. We put $T_{n,k}=0$ if all observations of the component vanish.
    \item \emph{Gaussian tails.} Let $\Psi=1-\Phi$ and
    \begin{align*}
        \psi_k=\Psi(t_k),\qquad z=\sum_{k=1}^d\psi_k,\qquad\psi_*=\max_{1\leq k\leq d}\psi_k .
    \end{align*}
    In case (T) we have $\psi_k=\Psi(x)$ and $z=d\,\Psi(x)$.
    \item \emph{Orders of magnitude.} Recall that $L=\ln(en)$ and $r=(1-\rho)/(1+\rho)$. We put
    \begin{align*}
        h=n^{-1/2},\qquad w=\frac{L^{3/2}}{\sqrt{n}},\qquad K=\frac{s+1}{2},\qquad a=\begin{cases}\kappa&\text{in case (S)},\\ 1&\text{in case (T)},\end{cases}
    \end{align*}
    so that $w^{s+1}$ is the truncation term. The dependence term and the moment term are
    \begin{align*}
        \mathcal{D}_n=\frac{d^{-ar}}{L^{(1-ar)/2}},\qquad J_n=\begin{cases}d\,n^{1-P/2}L^{-P/2}&\text{in case (S)},\\ n^{-(p-2)/2+\varepsilon}&\text{in case (T)}.\end{cases}
    \end{align*}
    \item \emph{Correction terms.} Let $\gamma_k(x)$ be the correction term of order $s$ of the $k$-th component,
    \begin{align*}
        \gamma_k(x)=\sum_{j=1}^s\frac{1}{n^{j/2}}\,\edgeworthpoly{j}{S_{n,k}}(D)\Phi_{\sigma_k}(x)\qquad\text{or}\qquad\gamma_k(x)=\sum_{j=1}^s\frac{1}{n^{j/2}}\,\edgeworthpoly{j}{T_{n,k}}(D)\Phi(x),
    \end{align*}
    so that $\sum_k\gamma_k$ is $\Tilde{A}_s$ in case (S) and $\Tilde{B}_s$ in case (T). The term of order $j$ is of the form $n^{-j/2}p_{j,k}(t_k)\phi(t_k)$ with a polynomial $p_{j,k}$ of degree $3j-1$. Its coefficients are polynomials in the moments of $Y_k$ of order at most $j+2$, and they are bounded uniformly in $k$ and $n$.
    \item \emph{Constants.} The letters $C$ and $c$ denote positive constants that depend only on the parameters of the assumptions. Their values may change from line to line. The letter $A$ denotes a number that can be chosen as large as we please, and $C$, $c$ may then depend on $A$. We write $L^C$ for a fixed power of $L$. All statements are meant for sufficiently large $n$.
\end{itemize}

We prove the theorems for an approximation with a cut-off in the lower tail,
\begin{align}\label{eq:pf_G}
    G_s(x)=\exp\bigg(-z+\1_{\lbrace z\leq K\ln(n)\rbrace}\sum_{k=1}^d\gamma_k(x)\bigg).
\end{align}
The cut-off is convenient, because the correction terms are under control only if $z$ is not too large. It is removed in Section \ref{sec:pf_conclusion}.

\begin{proposition}[Approximation with a cut-off]\label{prop:population}
    In case \textup{(S)} and in case \textup{(T)},
    \begin{align}\label{eq:pf_main}
        \sup_{x\in\R}\Big\vert\P\Big(\max_{1\leq k\leq d}U_k\leq x\Big)-G_s(x)\Big\vert\leq C\big(w^{s+1}+\mathcal{D}_n+J_n\big).
    \end{align}
    Moreover, there is a constant $c>0$ such that for all $x\in\R$
    \begin{align}\label{eq:pf_one_sided}
        \P\Big(\max_{1\leq k\leq d}U_k\leq x\Big)\geq G_s(x)-C\big(w^{s+1}+J_n+n^{-c}\,\mathcal{D}_n\big).
    \end{align}
    In case \textup{(T)} with $p>s+3$ the term $J_n$ can be omitted in both bounds.
\end{proposition}

The last assertion is a matter of bookkeeping: if $p>s+3$, then $(p-2)/2>K$, and $J_n=o(w^{s+1})$ as soon as $\varepsilon$ is small enough.

Most of the work is done on the \emph{window}
\begin{align}\label{eq:pf_window}
    n^{-K}\leq z\leq K\ln(n).
\end{align}
Outside the window the distribution function of the maximum and its approximation are within $O(n^{-K})$ of zero or of one, and \eqref{eq:pf_main} follows from its validity at the two ends of the window (Section \ref{sec:pf_assembly}). The next lemma collects what we need to know about the window.

\begin{lemma}[The window]\label{lem:window}
    Let $x$ satisfy \eqref{eq:pf_window}. Then $x>0$, and uniformly in $k$
    \begin{align}\label{eq:pf_window_size}
        c\sqrt{L}\leq x\leq t_k\leq C\sqrt{L}\qquad\text{and}\qquad\psi_*\leq C\,L^{-(1-a)/2}\Big(\frac{z}{d}\Big)^{a}.
    \end{align}
    Moreover, each term of the correction satisfies $n^{-j/2}\vert p_{j,k}(t_k)\vert\phi(t_k)\leq C\,w^{j}\psi_k$. In particular $\vert\gamma_k(x)\vert\leq C\,w\,\psi_k$.
\end{lemma}
\begin{proof}
    In case (T) all $\psi_k$ are equal to $z/d$. In case (S) we have $x\leq t_k\leq x/\sqrt{\kappa}$ by \ref{S2}, and therefore $\Psi(x/\sqrt{\kappa})\leq z/d\leq\Psi(x)$. Since $z/d$ lies between $n^{-K}/d$ and $K\ln(n)/d$, and $d\asymp n^{\beta}$, the bounds on $x$ follow from the Gaussian tail estimate
    \begin{align}\label{eq:pf_mills}
        \frac{y}{1+y^2}\,\phi(y)\leq\Psi(y)\leq\frac{1}{y}\,\phi(y),\qquad y>0 .
    \end{align}
    The same estimate gives $\Psi(x)\leq C\,x^{-(1-\kappa)}\Psi(x/\sqrt{\kappa})^{\kappa}$, which is the bound on $\psi_*$ in case (S). Finally,
    \begin{align*}
        n^{-j/2}\vert p_{j,k}(t_k)\vert\phi(t_k)\leq C\,n^{-j/2}\,t_k^{3j-1}\,\phi(t_k)\leq C\,n^{-j/2}\,t_k^{3j}\,\Psi(t_k)\leq C\,w^{j}\psi_k .
    \end{align*}
    The first inequality holds because $p_{j,k}$ has degree $3j-1$ and bounded coefficients, and $t_k\geq 1$. The second one is the lower bound in \eqref{eq:pf_mills}. The third one uses $t_k\leq C\sqrt{L}$ and the definition of $w$. This completes the proof.
\end{proof}

We close this subsection with a remark on the target. Put
\begin{align}\label{eq:pf_theta0}
    \theta_0=\min\lbrace K,\ \beta ar\rbrace .
\end{align}
Then $w^{s+1}+\mathcal{D}_n\geq c\,n^{-\theta_0}L^{-1/2}$. As a consequence, every error term of the form $n^{-\theta_0-c}L^C$ with $c>0$ is negligible, and we shall use this repeatedly. In this notation the conditions on $\alpha$ in \ref{S6} and \ref{T6} read
\begin{align}\label{eq:pf_alpha}
    \beta a\min\lbrace 1,\alpha\rbrace>\theta_0 .
\end{align}

\subsection{Truncation}\label{sec:pf_truncation}

We clip the standardized observations at a level $B$ that is slightly smaller than $\sqrt{n}$. In this subsection we show that the clipping changes the distribution function of the maximum by no more than the moment term. Along the way we derive the large deviation bounds for clipped sums that are used in the rest of the proof.

\subsubsection*{The level}
Let $B=n^{b_0}$, where the exponent $b_0<1/2$ is chosen as follows.
\begin{itemize}
    \item In case (S), $b_0p>1+\beta$. This is possible because $p>2(\beta+1)$.
    \item In case (T), $1/p<b_0<1/2$, and $b_0$ is so close to $1/2$ that $1-b_0p<-(p-2)/2+\varepsilon$.
\end{itemize}
We write
\begin{align*}
    \bar{Y}_{i,k}=\max\big\lbrace -B,\min\lbrace Y_{i,k},B\rbrace\big\rbrace,\qquad\nu_n=n\,B^{-p},\qquad\delta_0=\frac{1}{2}-b_0 .
\end{align*}
Up to a constant, $\nu_n$ bounds the expected number of clipped observations of a component. It is a negative power of $n$. In case (T) the choice of $b_0$ gives $\nu_nL^C\leq J_n$ for every fixed power of $L$. In case (S) we even have $d\,\nu_n\leq C\,n^{-\xi}$ for some $\xi>0$, and consequently
\begin{align}\label{eq:pf_nu}
    L^C\big(\nu_n+d\,\nu_n^2+d\,n^{-A}\big)=o\big(d^{-1}\big).
\end{align}
In case (T) the product $d\,\nu_n$ may be large. There a clipped observation cannot simply be discarded by a union bound over the components. Lemma \ref{lem:exceptional} below shows how to avoid this.

The moments of a clipped observation are easily compared with those of the original one. By Markov's inequality and \ref{S3} or \ref{T3},
\begin{align}\label{eq:pf_clip_moments}
\begin{split}
    \P\big(\vert Y_k\vert>B\big)&\leq C\,B^{-p},\qquad\big\vert\E\bar{Y}_k\big\vert\leq C\,B^{1-p},\\
    0\leq 1-\E\bar{Y}_k^2&\leq C\,B^{2-p},\qquad\E\vert\bar{Y}_k\vert^{l}\leq C_l\,B^{(l-p)_+}
\end{split}
\end{align}
for every $l>0$.

\subsubsection*{Sums of clipped observations}
For a set $I\subseteq\lbrace 1,\ldots,n\rbrace$ of observations we write
\begin{align*}
    \bar{U}_k(I)=h\sum_{i\in I}\bar{Y}_{i,k},\qquad\bar{V}_k(I)=h\sum_{i\in I}\big(\bar{Y}_{i,k}^2-1\big),
\end{align*}
and we drop the argument if $I=\lbrace 1,\ldots,n\rbrace$. The \emph{clipped exceedance} of the $k$-th component is the event
\begin{align}\label{eq:pf_clipped_exceedance}
    E_k=\big\lbrace\bar{U}_k>t_k\big\rbrace\quad\text{in case (S)},\qquad E_k=\Big\lbrace\bar{U}_k>x\sqrt{1+h\bar{V}_k}\Big\rbrace\quad\text{in case (T)}.
\end{align}
In case (T) this is the event that the self-normalized sum of the clipped observations exceeds $x$, because $1+h\bar{V}_k=n^{-1}\sum_i\bar{Y}_{i,k}^2$.

\begin{lemma}[Clipped sums]\label{lem:box}
    Fix an integer $k_0\geq 0$. The following holds uniformly in $k$ and in all sets $I$ with $\vert I\vert\geq n-k_0$.
    \begin{enumerate}[label=\textup{(\roman*)}]
        \item $\vert\bar{U}_k(I)\vert\leq C\sqrt{L}$ outside an event of probability $n^{-A}$.
        \item For $0\leq\lambda\leq C\sqrt{L}$ we have $\ln\E\exp\big(\lambda\bar{U}_k(I)\big)\leq\lambda^2/2+o(1)$. Consequently, for every level $t$ with $c\sqrt{L}\leq t\leq C\sqrt{L}$,
        \begin{align}\label{eq:pf_chernoff}
            \P\Big(\bar{U}_k(I)>t-\frac{C}{\sqrt{L}}\Big)\leq C\sqrt{L}\,\Psi(t).
        \end{align}
        \item In case \textup{(T)}, outside an event of probability $n^{-A}$,
        \begin{align}\label{eq:pf_denominator}
            -C\sqrt{\frac{L}{n}}\leq h\bar{V}_k(I)\leq C\Big(\sqrt{\frac{L}{n}}+\frac{L\,B^2}{n}\Big).
        \end{align}
    \end{enumerate}
\end{lemma}

We call the event that the bounds in (i) and, in case (T), in (iii) hold the \emph{good event} of the component $k$ for the observations in $I$, and we denote it by $\Omega_k(I)$. The right-hand side of \eqref{eq:pf_denominator} is $o(1/L)$. On the good event the level $x\sqrt{1+h\bar{V}_k}$ in \eqref{eq:pf_clipped_exceedance} therefore satisfies
\begin{align}\label{eq:pf_level_T}
    x-\frac{C\,L}{\sqrt{n}}\leq x\sqrt{1+h\bar{V}_k}\leq x+o\Big(\frac{1}{\sqrt{L}}\Big).
\end{align}
Part (iii) only asks for a law of large numbers for the squares. This is the reason why the self-normalized sums need no more than four moments at this point. Note, however, that $\bar{V}_k$ itself is not confined to an interval of length $O(\sqrt{L})$, since a single square can be as large as $B^2\gg\sqrt{n}$.

\begin{proof}
    We write $\bar{U}$ for $\bar{U}_k(I)$, and similarly for $\bar{V}$.

    \emph{Part} (i). The summands of $\bar{U}$ are bounded by $hB=n^{-\delta_0}$, and the sum of their variances is at most one. By \eqref{eq:pf_clip_moments} the mean of $\bar{U}$ is at most $C\sqrt{n}B^{1-p}=C\nu_nn^{-\delta_0}$ in absolute value. Bernstein's inequality gives
    \begin{align*}
        \P\big(\vert\bar{U}-\E\bar{U}\vert>y\big)\leq 2\exp\Big(-\frac{y^2}{2(1+hBy/3)}\Big),\qquad y>0 .
    \end{align*}
    For $y=C\sqrt{L}$ the product $hBy$ tends to zero, and the right-hand side is at most $n^{-A}$ if $C$ is large.

    \emph{Part} (ii). We expand the logarithm of the moment generating function of a single summand to the second order. The remainder involves the third absolute moment of $\bar{Y}_k$, which is bounded, and the factor $e^{\lambda hB}$, which is bounded as well. Summing over the observations, we obtain
    \begin{align*}
        \ln\E e^{\lambda\bar{U}}\leq\lambda\,\vert\E\bar{U}\vert+\frac{\lambda^2}{2}+C\,\frac{\lambda^3}{\sqrt{n}} .
    \end{align*}
    The first and the third term tend to zero for $\lambda\leq C\sqrt{L}$. To prove \eqref{eq:pf_chernoff} we apply Markov's inequality to $e^{t\bar{U}}$. This gives the bound $\exp(-t^2/2+C+o(1))$, which is at most $C\,t\,\Psi(t)$ by \eqref{eq:pf_mills}.

    \emph{Part} (iii). Here $p>4$, so that the fourth moments are bounded. The squares $\bar{Y}_{i,k}^2$ are non-negative, and for sums of non-negative random variables the lower tail is sub-Gaussian with the sum of the second moments as variance proxy. Hence $\sum_{i\in I}(\bar{Y}_{i,k}^2-\E\bar{Y}_k^2)\geq-C\sqrt{nL}$ outside an event of probability $n^{-A}$. By \eqref{eq:pf_clip_moments} the mean of a square is at least $1-CB^{2-p}$, and $B^{2-p}=o(\sqrt{L/n})$ because $b_0>1/p\geq 1/(2(p-2))$. This proves the lower bound. For the upper bound we use Bernstein's inequality for summands that are bounded by $B^2$ and have bounded variances,
    \begin{align*}
        \P\bigg(\sum_{i\in I}\big(\bar{Y}_{i,k}^2-\E\bar{Y}_k^2\big)>y\bigg)\leq\exp\Big(-\frac{y^2}{2(Cn+B^2y/3)}\Big),
    \end{align*}
    with $y=C(\sqrt{nL}+LB^2)$.
\end{proof}

\subsubsection*{Deleting observations}
An unbounded observation can produce an exceedance of a normalized sum by itself. For a self-normalized sum this is impossible: a single observation changes the square of the statistic by at most one. The next lemma states this elementary fact. It is the reason why the moment condition \ref{T3} is not linked to the dimension.

\begin{lemma}[Deleting observations]\label{lem:delete}
    Let $y_1,\ldots,y_m$ and $v_1,\ldots,v_l$ be real numbers, not all zero. Let $T$ be the self-normalized sum of all $m+l$ numbers, and let $T_-$ be the self-normalized sum of $v_1,\ldots,v_l$, which is zero if these all vanish. Then
    \begin{align*}
        T\leq\sqrt{m+(T_-)_+^2} .
    \end{align*}
    Consequently, $T>x>\sqrt{m}$ implies $T_->\sqrt{x^2-m}$.
\end{lemma}
\begin{proof}
    Put $V_-=(\sum_jv_j^2)^{1/2}$, so that $\sum_jv_j=T_-V_-$. If $T_-\geq 0$, we apply the Cauchy--Schwarz inequality to the vectors $(y_1,\ldots,y_m,V_-)$ and $(1,\ldots,1,T_-)$ and obtain
    \begin{align*}
        \sum_{i=1}^my_i+\sum_{j=1}^lv_j\leq\sqrt{m+T_-^2}\;\bigg(\sum_{i=1}^my_i^2+V_-^2\bigg)^{1/2}.
    \end{align*}
    If $T_-<0$, we bound $\sum_jv_j$ by zero and use the vector $(1,\ldots,1,0)$ instead.
\end{proof}

For clipped observations we need a variant that covers both statistics.

\begin{lemma}[Deleting clipped observations]\label{lem:delete_clipped}
    Fix $k_0\geq 0$, and let $I$ be a set of observations with $\vert I\vert\geq n-k_0$. On the event $E_k\cap\Omega_k(I)$ we have
    \begin{align*}
        \bar{U}_k(I)>t_k-\frac{C}{\sqrt{L}} .
    \end{align*}
\end{lemma}
\begin{proof}
    Each of the at most $k_0$ deleted summands of $\bar{U}_k$ is bounded by $hB$ in absolute value, and $hB=o(1/\sqrt{L})$. In case (S) this proves the claim. In case (T) the level of the exceedance is $x(n^{-1}\sum_i\bar{Y}_{i,k}^2)^{1/2}$, and this is at least $x(n^{-1}\sum_{i\in I}\bar{Y}_{i,k}^2)^{1/2}$. On the good event the latter is at least $x-CL/\sqrt{n}$ by \eqref{eq:pf_denominator}.
\end{proof}

\subsubsection*{Clipped observations are charged to an exceedance}
Let $N_k$ be the number of observations of the $k$-th component that are clipped, that is, the number of indices $i$ with $\vert Y_{i,k}\vert>B$. If $N_k=0$, the events $\lbrace U_k>x\rbrace$ and $E_k$ coincide. The next lemma bounds the probability that $N_k\geq 1$ \emph{and} one of the two events occurs. The point is the factor $\psi_k$ on the right-hand side: after summation over the components it turns into the factor $z$ in place of $d$.

\begin{lemma}[Exceptional observations]\label{lem:exceptional}
    Let $x$ satisfy \eqref{eq:pf_window}. In case \textup{(T)},
    \begin{align}\label{eq:pf_exceptional_T}
        \P\big(N_k\geq 1,\ T_{n,k}>x\big)+\P\big(N_k\geq 1,\ E_k\big)\leq C\Big(\nu_n\sqrt{L}\,\psi_k+\frac{n^{-A}}{d}\Big).
    \end{align}
    In case \textup{(S)} there is a constant $\eta_0\in(0,1)$ with $\beta\big(1-(1-\eta_0)^2\big)<\xi$ such that
    \begin{align}\label{eq:pf_exceptional_S}
        \P\big(N_k\geq 1,\ S_{n,k}>x\big)+\P\big(N_k\geq 1,\ E_k\big)\leq C\Big(\nu_n^2+\frac{J_n}{d}+\nu_nL^C\psi_k^{(1-\eta_0)^2}+n^{-A}\Big).
    \end{align}
\end{lemma}
\begin{proof}
    The number $N_k$ has a binomial distribution with $n$ trials and success probability at most $CB^{-p}$. Hence $\P(N_k\geq m)\leq(C\nu_n)^m$ for every $m\geq 1$.

    \emph{Case} (T). We fix $k_0$ so large that $d\,\nu_n^{k_0+1}\leq n^{-A}$. Then the event $\lbrace N_k>k_0\rbrace$ is covered by the second term of \eqref{eq:pf_exceptional_T}. Now let $1\leq m\leq k_0$, let $\mathcal{K}$ be a set of $m$ observations and $I$ its complement. Consider the event that exactly the observations in $\mathcal{K}$ are clipped. On this event the observations in $I$ coincide with their clipped versions.

    Suppose that $T_{n,k}>x$. By Lemma \ref{lem:delete} the self-normalized sum of the observations in $I$ exceeds $\sqrt{x^2-m}\geq x-C/\sqrt{L}$. On the good event $\Omega_k(I)$ this implies, by \eqref{eq:pf_denominator}, that $\bar{U}_k(I)>x-C/\sqrt{L}$. Suppose instead that $E_k$ occurs. Then the same conclusion holds by Lemma \ref{lem:delete_clipped}.

    The sum $\bar{U}_k(I)$ is independent of the observations in $\mathcal{K}$. By \eqref{eq:pf_chernoff} and Lemma \ref{lem:box} the probability that the observations in $\mathcal{K}$ are clipped and that $\bar{U}_k(I)>x-C/\sqrt{L}$ or $\Omega_k(I)$ fails is at most $(CB^{-p})^m\,(C\sqrt{L}\,\psi_k+n^{-A})$. There are at most $n^m$ sets $\mathcal{K}$. Summing over $\mathcal{K}$ and over $m$, we arrive at \eqref{eq:pf_exceptional_T}, after increasing $A$.

    \emph{Case} (S). Two or more clipped observations have probability at most $C\nu_n^2$. Assume that exactly one observation is clipped, and let $I$ be the set of the others. The event $E_k$ is treated as before: by Lemma \ref{lem:delete_clipped}, independence and \eqref{eq:pf_chernoff} its probability, together with the clipping of one observation, is at most $C\nu_n(\sqrt{L}\,\psi_k+n^{-A})$.

    It remains to consider the event $S_{n,k}>x$, that is, $h\sum_iY_{i,k}>t_k$. Here the clipped observation itself may be large. We distinguish two cases. If the clipped observation exceeds $\eta_0\sqrt{n}\,t_k$, we use Markov's inequality with the moment of order $P$ and a union bound over the observations. The probability is at most
    \begin{align*}
        n\,\frac{\E\vert Y_k\vert^P}{(\eta_0\sqrt{n}\,t_k)^P}\leq C\,n^{1-P/2}L^{-P/2}=C\,\frac{J_n}{d} .
    \end{align*}
    Otherwise the clipped observation contributes at most $\eta_0t_k$ to the normalized sum, and therefore $\bar{U}_k(I)>(1-\eta_0)t_k$. By Lemma \ref{lem:box} (ii) with $\lambda=(1-\eta_0)t_k$ this has probability at most $C\exp(-(1-\eta_0)^2t_k^2/2)\leq CL^C\psi_k^{(1-\eta_0)^2}$, and by independence the probability that in addition one observation is clipped is at most $\nu_n$ times this bound.
\end{proof}

We can now compare the maximum with its clipped version.

\begin{lemma}[The cost of truncation]\label{lem:truncation}
    Let $x$ satisfy \eqref{eq:pf_window}. Then
    \begin{align*}
        \bigg\vert\P\Big(\max_{1\leq k\leq d}U_k\leq x\Big)-\P\bigg(\bigcap_{k=1}^dE_k^{\,c}\bigg)\bigg\vert\leq C\,J_n+o\big(d^{-1}\big).
    \end{align*}
\end{lemma}
\begin{proof}
    The two events can differ only if for some component $N_k\geq 1$ and one of the events $\lbrace U_k>x\rbrace$, $E_k$ occurs. We sum the bounds of Lemma \ref{lem:exceptional} over $k$. In case (T) the sum is at most $C(\nu_n\sqrt{L}\,z+n^{-A})$. Since $z\leq K\ln(n)$ and $\nu_nL^C\leq J_n$, this is at most $CJ_n$. In case (S) we use
    \begin{align*}
        \sum_{k=1}^d\psi_k^{(1-\eta_0)^2}\leq d^{\,1-(1-\eta_0)^2}z^{(1-\eta_0)^2},
    \end{align*}
    which is Jensen's inequality. By the choice of $\eta_0$ and $d\,\nu_n\leq Cn^{-\xi}$, the corresponding term is $o(d^{-1})$. The remaining terms are $CJ_n$ and $C(d\,\nu_n^2+d\,n^{-A})$, which is $o(d^{-1})$ by \eqref{eq:pf_nu}.
\end{proof}

From now on we work with the clipped exceedances $E_k$. We write
\begin{align*}
    \pi_k=\P(E_k)
\end{align*}
for their probabilities.

\subsection{One component: normalized sums}\label{sec:pf_marginal_S}

The next proposition is the Edgeworth expansion that enters the exponent of the approximation. It holds for both statistics. We prove it for normalized sums in this subsection and for self-normalized sums in Section \ref{sec:pf_marginal_T}.

\begin{proposition}[Exceedance of one component]\label{prop:marginal}
    Let $x$ satisfy \eqref{eq:pf_window}. Then, uniformly in $k$,
    \begin{align}\label{eq:pf_marginal}
        \pi_k=\psi_k-\gamma_k(x)+O\Big(\psi_k\big(w^{s+1}+\nu_nL^C\big)+n^{-A}\Big).
    \end{align}
\end{proposition}

Three features of \eqref{eq:pf_marginal} are important. First, the error is relative: it carries the factor $\psi_k$, up to the term $n^{-A}$, which is negligible even after multiplication by $d$. Second, the expansion concerns the \emph{clipped} sum, but its coefficients are those of the original observations. The effect of the clipping on the coefficients is absorbed in the term $\nu_nL^C$. Third, no moments beyond those in \ref{S3} and \ref{T3} are needed, although the expansion is used at the level $t_k\asymp\sqrt{L}$, far in the tail. The case $p=s+2$ is included.

The proof uses Fourier inversion. The Cram\'{e}r condition enters through the following standard facts, which we shall also apply to pairs of components.

\begin{lemma}[Characteristic functions]\label{lem:cf}
    Let $D$ be a random vector in $\R^m$ with finite covariance matrix $\Sigma$ and characteristic function $\chi$. Suppose that $\vert\chi(\tau)\vert\leq 1-\varepsilon_0$ for all $\Vert\tau\Vert\geq R_0$, where $\varepsilon_0>0$. Then the smallest eigenvalue of $\Sigma$ is at least $\varepsilon_0/R_0^2$, and
    \begin{align}\label{eq:pf_cf_lower}
        1-\vert\chi(\tau)\vert^2\geq\frac{\varepsilon_0}{4R_0^2}\,\Vert\tau\Vert^2\qquad\text{for all }\Vert\tau\Vert\leq R_0 .
    \end{align}
\end{lemma}
\begin{proof}
    Let $D'$ be an independent copy of $D$. Then $1-\vert\chi(\tau)\vert^2=\E\big[1-\cos\langle\tau,D-D'\rangle\big]$. The elementary inequalities $1-\cos(jy)\leq j^2(1-\cos y)$, valid for integers $j\geq 1$, and $1-\cos y\leq y^2/2$ give
    \begin{align*}
        1-\vert\chi(j\tau)\vert^2\leq j^2\big(1-\vert\chi(\tau)\vert^2\big)\qquad\text{and}\qquad 1-\vert\chi(\tau)\vert^2\leq\tau^\top\Sigma\tau .
    \end{align*}
    The second inequality at $\Vert\tau\Vert=R_0$ yields the bound on the eigenvalues. For \eqref{eq:pf_cf_lower} we apply the first inequality with $j=\lceil R_0/\Vert\tau\Vert\rceil$. Then $\Vert j\tau\Vert\geq R_0$, so that the left-hand side is at least $\varepsilon_0$, and $j\leq 2R_0/\Vert\tau\Vert$.
\end{proof}

By \ref{S4} and \ref{T4} the lemma applies, with constants that do not depend on $k$, $l$ or $n$, to the vectors $Y_k$ and $(Y_k,Y_l)$ in case (S) and to $(Y_k,Y_k^2-1)$ and $(Y_k,Y_k^2-1,Y_l,Y_l^2-1)$ in case (T). Indeed, the standardization rescales the frequencies by factors between $1$ and $\kappa^{-1/2}$, the constant shifts do not change the modulus of a characteristic function, and the condition passes to subvectors if the remaining frequencies are set to zero. Note also that clipping changes a characteristic function by at most $2\,\P(\vert Y_k\vert>B)\leq C\nu_n/n$ at every frequency.

\begin{proof}[Proof of Proposition \ref{prop:marginal} in case \textup{(S)}]
    We fix a component and drop the index $k$. Thus $\bar{U}=h\sum_i\bar{Y}_i$ is a normalized sum of i.i.d.\ random variables that are bounded by $B$, and $\pi=\P(\bar{U}>t)$ with $c\sqrt{L}\leq t\leq C\sqrt{L}$. We denote by $\chi$ and $\bar{\chi}$ the characteristic functions of $Y$ and $\bar{Y}$, and by $\kappa_l$ the cumulant of order $l$ of $Y$. The proof has four steps. We expand the characteristic function of $\bar{U}$ near the origin, we turn the expansion into a signed density $g$, we show that $g$ approximates the law of $\bar{U}$ on intervals, and we integrate $g$ over the tail.

    \emph{Step 1: The characteristic function near the origin.} We claim that for every $A$ there is an integer $N\geq p$ such that, for $\vert\tau\vert\leq L$,
    \begin{align}\label{eq:pf_log_cf}
        n\ln\bar{\chi}(h\tau)=-\frac{\tau^2}{2}+\sum_{l=3}^{p}h^{l-2}\,\frac{\kappa_l}{l!}\,(\mathrm{i}\tau)^l+R^*_n(\tau)+O\big(n^{-A-3}\big),
    \end{align}
    where $R_n^*$ is a polynomial of degree at most $N$ whose coefficients are $O(\nu_n)$.

    To see this, we expand $\ln\bar{\chi}$ into its Taylor polynomial of degree $N$ at the origin. Its coefficients are the cumulants $\bar{\kappa}_l$ of $\bar{Y}$. By \eqref{eq:pf_clip_moments} the derivative of order $l$ of $\bar{\chi}$ is bounded by $C_lB^{(l-p)_+}$, and $\bar{\chi}$ is bounded away from zero near the origin. By the product rule the same bound holds for the derivatives of $\ln\bar{\chi}$. The Taylor remainder, multiplied by $n$, is therefore at most
    \begin{align*}
        C\,n\,(hL)^{N+1}B^{N+1-p}=C\,\nu_n\,\big(n^{-\delta_0}L\big)^{N+1},
    \end{align*}
    which is $O(n^{-A-3})$ if $N$ is large. It remains to compare the coefficients $n\,h^l\,\bar{\kappa}_l$ with those in \eqref{eq:pf_log_cf}. We use the identity $n\,h^lB^{l-p}=\nu_n\,n^{-\delta_0l}$. For $l>p$ we have $\vert\bar{\kappa}_l\vert\leq CB^{l-p}$, and the coefficient is $O(\nu_n)$. For $l\leq p$ the cumulants of $\bar{Y}$ and $Y$ differ by at most $CB^{l-p}$, as one sees by writing them in terms of moments and using the tail bound in \eqref{eq:pf_clip_moments}. This covers the mean ($l=1$), the variance ($l=2$, where $\kappa_2=1$) and the terms with $3\leq l\leq p$.

    \emph{Step 2: A signed density.} Let $R_n$ denote the sum of the second and the third term on the right-hand side of \eqref{eq:pf_log_cf}. For $\vert\tau\vert\leq L$ we have $\vert R_n(\tau)\vert\leq C(n^{-1/2}+\nu_n)L^N\leq n^{-c}$. We can therefore replace $\exp(R_n)$ by its Taylor polynomial of a sufficiently high fixed degree, at the cost of another error $O(n^{-A-3})$. This polynomial in $R_n$ is a polynomial in $\tau$, which we denote by $\Theta$. Thus
    \begin{align}\label{eq:pf_cf_poly}
        \bar{\chi}(h\tau)^n=e^{-\tau^2/2}\,\Theta(\tau)+O\big(n^{-A-3}\big),\qquad\vert\tau\vert\leq L .
    \end{align}
    We order $\Theta$ by powers of $h$. Let $\theta_j(\tau)$ be the coefficient of $h^j$ in the formal power series $\exp\big(\sum_{l\geq 3}h^{l-2}\kappa_l(\mathrm{i}\tau)^l/l!\big)$. It is a polynomial of degree at most $3j$ with bounded coefficients, it involves only the cumulants of order at most $j+2$, and for $j\geq 1$ it contains only powers $\tau^m$ with $m\geq 3$. Then
    \begin{align*}
        \Theta(\tau)=\sum_{j=0}^{p-2}h^j\theta_j(\tau)+\theta_*(\tau),
    \end{align*}
    where $\theta_*$ is a polynomial of bounded degree with coefficients $O(\nu_n)$. Indeed, $\theta_*$ collects the products that contain a coefficient of $R_n^*$ and the products of formal order at least $p-1$ in $h$, and $h^{p-1}\leq\nu_n$.

    Let $g$ be the function with Fourier transform $e^{-\tau^2/2}\Theta(\tau)$. Since multiplication by $\mathrm{i}\tau$ corresponds to the derivative $-\mathrm{d}/\mathrm{d}u$, we have
    \begin{align}\label{eq:pf_signed_density}
        g=\sum_{j=0}^{p-2}h^jg_j+g_*,\qquad g_0=\phi,\qquad g_j=\theta_j\Big(\mathrm{i}\,\frac{\mathrm{d}}{\mathrm{d}u}\Big)\phi,\qquad g_*=\theta_*\Big(\mathrm{i}\,\frac{\mathrm{d}}{\mathrm{d}u}\Big)\phi .
    \end{align}
    Each $g_j$ is $\phi$ times a polynomial of degree at most $3j$ with bounded coefficients, and $g_*$ is $\phi$ times a polynomial of bounded degree with coefficients $O(\nu_n)$. The sum $\sum_jh^jg_j$ is the formal Edgeworth expansion of the density of a normalized sum of copies of $Y$.

    \emph{Step 3: From the characteristic function to probabilities.} We claim that
    \begin{align}\label{eq:pf_smoothing}
        \bigg\vert\P\big(\bar{U}>t\big)-\int_t^\infty g(u)\,\mathrm{d}u\bigg\vert\leq C\,n^{-A}.
    \end{align}
    Since $\bar{U}$ need not have a density, we smooth. Let $\zeta=n^{-A-5}$, and let $\varsigma$ be a random variable that is independent of $\bar{U}$ and has a smooth density supported in $[-\zeta,\zeta]$. The characteristic function $\hat{\varsigma}$ of $\varsigma$ satisfies $\int\vert\hat{\varsigma}(\tau)\vert\,\mathrm{d}\tau\leq C/\zeta$. By Fourier inversion the density of $\bar{U}+\varsigma$ differs from the convolution of $g$ with the density of $\varsigma$ by at most
    \begin{align*}
        \frac{1}{2\pi}\int_{\R}\big\vert\bar{\chi}(h\tau)^n-e^{-\tau^2/2}\Theta(\tau)\big\vert\,\vert\hat{\varsigma}(\tau)\vert\,\mathrm{d}\tau .
    \end{align*}
    We split the integral into three ranges. For $\vert\tau\vert\leq L$ the integrand is $O(n^{-A-3})$ by \eqref{eq:pf_cf_poly}. For $L<\vert\tau\vert\leq c\sqrt{n}$ we use \eqref{eq:pf_cf_lower} for $Y$ and the fact that clipping changes the characteristic function by at most $C\nu_n/n$. This gives $\vert\bar{\chi}(h\tau)\vert^n\leq Ce^{-c\tau^2}$, and both terms of the integrand are smaller than any power of $n$. For $\vert\tau\vert>c\sqrt{n}$ the Cram\'{e}r condition and Lemma \ref{lem:cf} give $\vert\bar{\chi}(h\tau)\vert\leq 1-c$, so that this range contributes at most $C\zeta^{-1}(1-c)^n$. Altogether the two densities differ by $O(n^{-A-2})$, uniformly.

    We integrate this bound over $(t\pm\zeta,C\sqrt{L}\,]$. Outside $[-C\sqrt{L},C\sqrt{L}\,]$ both $\bar{U}$ and $g$ carry mass at most $n^{-A}$, by Lemma \ref{lem:box} and by the Gaussian factor of $g$. Finally we remove the smoothing: the event $\lbrace\bar{U}>t\rbrace$ lies between $\lbrace\bar{U}+\varsigma>t+\zeta\rbrace$ and $\lbrace\bar{U}+\varsigma>t-\zeta\rbrace$, and since $g$ is bounded, shifting the level by $\zeta$ or convolving with the density of $\varsigma$ changes the integral of $g$ by $O(\zeta)$. This proves \eqref{eq:pf_smoothing}.

    \emph{Step 4: Integration over the tail.} We integrate the terms of \eqref{eq:pf_signed_density} over $(t,\infty)$. The leading term gives $\Psi(t)=\psi$. For $j\geq 1$ the polynomial $\theta_j$ contains only powers $\tau^m$ with $m\geq 3$, and
    \begin{align*}
        \int_t^\infty\Big(-\frac{\mathrm{d}}{\mathrm{d}u}\Big)^m\phi(u)\,\mathrm{d}u=\Big(-\frac{\mathrm{d}}{\mathrm{d}t}\Big)^{m-1}\phi(t).
    \end{align*}
    Therefore, $\int_t^\infty g_j=-p_j(t)\phi(t)$ with a polynomial $p_j$ of degree at most $3j-1$. These are the polynomials of the formal Edgeworth expansion of the distribution function, so that the terms with $1\leq j\leq s$ add up to $-\gamma(x)$. For $s<j\leq p-2$ the argument of Lemma \ref{lem:window} gives $h^j\vert p_j(t)\vert\phi(t)\leq Cw^{j}\psi\leq Cw^{s+1}\psi$. Finally,
    \begin{align*}
        \int_t^\infty\vert g_*(u)\vert\,\mathrm{d}u\leq C\,\nu_n\int_t^\infty\big(1+u^{C}\big)\phi(u)\,\mathrm{d}u\leq C\,\nu_nL^C\psi .
    \end{align*}
    It is essential that the Gaussian tail is kept in this bound. Combining the three contributions with \eqref{eq:pf_smoothing} gives \eqref{eq:pf_marginal}.
\end{proof}

\subsection{One component: self-normalized sums}\label{sec:pf_marginal_T}

In this subsection we prove Proposition \ref{prop:marginal} in case (T). We fix a component and drop the index $k$, so that $Y$ is a standardized random variable with $p>4$ moments and $\bar{Y}$ is its clipped version. The clipped exceedance is an event of the pair of sums
\begin{align*}
    (\bar{U},\bar{V})=h\sum_{i=1}^n\big(\bar{Y}_i,\ \bar{Y}_i^2-1\big),\qquad E=\Big\lbrace\bar{U}>x\sqrt{1+h\bar{V}}\Big\rbrace .
\end{align*}
The classical route to an Edgeworth expansion of a self-normalized sum is to expand the joint distribution of the two sums and to integrate the expansion over the region $\lbrace u>x\sqrt{1+hv}\rbrace$; see \cite{edgeworth_of_functions_paper} and Section \ref{edgeworth_self-norm_sum}. We follow this route, but there are two obstacles.

The first obstacle is the size of the squares. A clipped observation can be as large as $B=n^{b_0}$ with $b_0$ close to $1/2$, and then its square is much larger than $\sqrt{n}$. The second sum is therefore not a sum of small terms, and no expansion of the joint density is available. We resolve this by a second, lower level $B_1$. Observations below $B_1$ have squares of smaller order than $\sqrt{n}$, and their sums can be expanded. Only a bounded number of observations lie between the two levels. We condition on them. They shift the region of integration by a small amount, and the effect of a small shift can be computed by a Taylor expansion.

The second obstacle is the bookkeeping. We need a relative error at the level $x\asymp\sqrt{L}$ under $p$ moments of $Y$, which are only $p/2$ moments of $Y^2$. The resolution is a geometric observation (Lemma \ref{lem:curved}): over the region in question, a derivative of the Gaussian density in the second variable is worth a factor $x^2h$ and not a factor of order one. In the Fourier picture a square $Y^2$ is therefore accompanied by the factor $(xh)^2$, exactly like a product of two linear terms, and a moment $\E Y^aY^{2b}$ is needed only as long as $a+2b\leq p$.

\subsubsection*{The region and its shifts}
Let $\Sigma$ be the covariance matrix of $(Y,Y^2-1)$, with entries $1$, $\mu_3=\E Y^3$ and $\E Y^4-1$. It is finite because $p>4$, and it is non-degenerate by Lemma \ref{lem:cf}. Let $g_0$ be the density of the centred normal law on $\R^2$ with covariance $\Sigma$, so that
\begin{align*}
    g_0(u,v)=\phi(u)\,\phi_*(v-\mu_3u),
\end{align*}
where $\phi_*$ is a centred normal density on $\R$. For a pair of \emph{shifts} $\epsilon=(\epsilon_1,\epsilon_2)$ with $x\vert\epsilon_1\vert+x^2\vert\epsilon_2\vert\leq 1$ we define the region
\begin{align}\label{eq:pf_region}
    \mathcal{S}(\epsilon)=\Big\lbrace(u,v):\ 1+\epsilon_2+hv>\tfrac{1}{4},\quad u+\epsilon_1>x\sqrt{1+\epsilon_2+hv}\Big\rbrace,\qquad\mathcal{S}_x=\mathcal{S}(0,0).
\end{align}
Then $E=\lbrace(\bar{U},\bar{V})\in\mathcal{S}_x\rbrace$, up to the event $\lbrace 1+h\bar{V}\leq 1/4\rbrace$. This event requires that the average of the squares is below $1/4$, and its probability is at most $e^{-cn}$ by the lower tail bound in the proof of Lemma \ref{lem:box}. We ignore events of this size in the sequel.

The boundary of $\mathcal{S}_x$ is the curve $u=x\sqrt{1+hv}$. For bounded $v$ it is close to the vertical line $u=x$, and its slope is $xh/2$. The next lemma quantifies what this means for integrals of derivatives of $g_0$.

\begin{lemma}[Integrals over the curved region]\label{lem:curved}
    Let $a,b\geq 0$ be integers.
    \begin{enumerate}[label=\textup{(\roman*)}]
        \item Uniformly in all shifts $\epsilon$ as above,
        \begin{align}\label{eq:pf_curved_bound}
            \bigg\vert\iint_{\mathcal{S}(\epsilon)}\partial_u^{a}\partial_v^{b}g_0(u,v)\,\mathrm{d}u\,\mathrm{d}v\bigg\vert\leq C_{a,b}\,x^{a+2b}h^{b}\,\Psi(x)+e^{-cn}.
        \end{align}
        \item Let $(a,b)\neq(0,0)$ and $k_*\geq b$. There are polynomials $R_{a,b,k}$ of degree at most $a+3k-b-1$, which depend only on $\Sigma$, such that
        \begin{align}\label{eq:pf_curved_expansion}
            \iint_{\mathcal{S}_x}\partial_u^{a}\partial_v^{b}g_0=\phi(x)\sum_{k=b}^{k_*}h^kR_{a,b,k}(x)+O\Big(x^{a+2b}h^{b}\,w^{k_*+1-b}\,\Psi(x)\Big).
        \end{align}
        For $a=b=0$ the same holds after subtracting $\Psi(x)$ on the left-hand side.
    \end{enumerate}
\end{lemma}

Part (i) says that a derivative in $u$ costs a factor $x$, as it does for a half-line, while a derivative in $v$ costs $x^2h$. For a half-plane $\lbrace u>x\rbrace$ the integral of a derivative in $v$ would vanish. Over $\mathcal{S}(\epsilon)$ it does not, but an integration by parts trades the derivative in $v$ for the slope of the boundary, which is of order $xh$, times a derivative in $u$.

\begin{proof}
    \emph{Part} (i). We describe the region as the set above a graph. Let $v_*=-(3/4+\epsilon_2)/h$ and
    \begin{align*}
        \mathfrak{b}(v)=x\sqrt{1+\epsilon_2+hv}-\epsilon_1,\qquad v>v_*,
    \end{align*}
    so that $\mathcal{S}(\epsilon)=\lbrace v>v_*,\ u>\mathfrak{b}(v)\rbrace$. Put $\Gamma(y,v)=\int_y^\infty\partial_u^{a}g_0(u,v)\,\mathrm{d}u$, and write $\partial_1$, $\partial_2$ for the derivatives of $\Gamma$ with respect to its two arguments. The integral in \eqref{eq:pf_curved_bound} equals
    \begin{align*}
        \int_{v_*}^\infty\big(\partial_2^{b}\Gamma\big)\big(\mathfrak{b}(v),v\big)\,\mathrm{d}v .
    \end{align*}
    If $b=0$, the integrand is $\Gamma(\mathfrak{b}(v),v)$ itself, which is a Gaussian tail integral for $a=0$ and equals $-\partial_u^{a-1}g_0$ at $u=\mathfrak{b}(v)$ for $a\geq 1$. The estimate at the end of the proof then applies directly. Now let $b\geq 1$. For every smooth function $F$ of two variables the chain rule gives
    \begin{align*}
        \big(\partial_2F\big)\big(\mathfrak{b}(v),v\big)=\frac{\mathrm{d}}{\mathrm{d}v}\Big[F\big(\mathfrak{b}(v),v\big)\Big]-\mathfrak{b}'(v)\,\big(\partial_1F\big)\big(\mathfrak{b}(v),v\big).
    \end{align*}
    We apply this identity $b$ times, starting with $F=\partial_2^{b-1}\Gamma$. A total derivative integrates to a boundary value at $v_*$, which is $O(e^{-cn})$ because $\vert v_*\vert\geq c\sqrt{n}$ and $g_0$ is Gaussian. When a total derivative is multiplied by derivatives of $\mathfrak{b}$, we integrate by parts, which raises the order of one of these derivatives by one. The result is a finite sum of integrals
    \begin{align}\label{eq:pf_curved_terms}
        \int_{v_*}^\infty\mathfrak{b}^{(j_1)}(v)\cdots\mathfrak{b}^{(j_\ell)}(v)\,\big(\partial_1^{\ell}\Gamma\big)\big(\mathfrak{b}(v),v\big)\,\mathrm{d}v,\qquad j_1+\dots+j_\ell=b,\quad 1\leq\ell\leq b ,
    \end{align}
    up to terms of order $e^{-cn}$.

    We estimate the integrals \eqref{eq:pf_curved_terms}. On $v>v_*$ the square root in the definition of $\mathfrak{b}$ is at least $1/2$, and therefore $\vert\mathfrak{b}^{(j)}(v)\vert\leq C_jxh^{j}$. The product of the derivatives is at most $Cx^{\ell}h^{b}$. Next, $\partial_1^{\ell}\Gamma=-\partial_u^{a+\ell-1}g_0$ is $g_0$ times a polynomial of degree $a+\ell-1$ in $u$ and $v-\mu_3u$. We evaluate it at $u=\mathfrak{b}(v)$. The condition on the shifts gives
    \begin{align*}
        x\,\vert\mathfrak{b}(v)-x\vert\leq 1+x^2h\vert v\vert .
    \end{align*}
    Since $x^2h\longrightarrow 0$, the Gaussian factors of $g_0$ at $u=\mathfrak{b}(v)$ are at most those at $u=x$, multiplied by $\exp(C+C\vert v'\vert+o(v'^2))$ with $v'=v-\mu_3x$. The integral over $v$ is therefore at most $Cx^{a+\ell-1}\phi(x)\leq Cx^{a+\ell}\Psi(x)$, by \eqref{eq:pf_mills}. Together with the factor $x^{\ell}h^{b}$ and $\ell\leq b$ this proves \eqref{eq:pf_curved_bound}.

    \emph{Part} (ii). Let $\epsilon=0$. For $b\geq 1$ we start from the representation \eqref{eq:pf_curved_terms}, in which every term carries the factor $h^{b}$ explicitly, since $\mathfrak{b}^{(j)}(v)=c_j\,x\,h^{j}(1+hv)^{1/2-j}$. For $b=0$ we start from the integral itself. We expand the integrands in powers of $h$ around $h=0$, up to the order $k_*-b$. A derivative with respect to $h$ produces a factor $v$, and it produces either a factor $x$ together with one more derivative in $u$, or nothing else. After integration each such derivative costs at most a factor $Cx^3$, by the estimate of part (i). Since $x^3h\leq Cw$, the remainder is as stated. At $h=0$ the integrals that occur are of the form
    \begin{align*}
        \int_{\R}v^{j}\,\partial_u^{l}g_0(x,v)\,\mathrm{d}v=\partial_x^{l}\Big[\phi(x)\,\E\big(V^{j}\mid U=x\big)\Big],
    \end{align*}
    where $(U,V)$ is a Gaussian pair with density $g_0$. The conditional moment is a polynomial of degree $j$ in $x$. Counting the degrees gives $a+2b-1$ for $k=b$ and three more for each further power of $h$.
\end{proof}

The regions $\mathcal{S}(\epsilon)$ are translates of each other: $\mathcal{S}(\epsilon)=\mathcal{S}_x-(\epsilon_1,\epsilon_2/h)$. Hence, for every smooth and rapidly decaying function $f$,
\begin{align}\label{eq:pf_shift_derivative}
    \partial_{\epsilon_1}^{i}\,\partial_{\epsilon_2}^{j}\iint_{\mathcal{S}(\epsilon)}f=\iint_{\mathcal{S}(\epsilon)}\big(-\partial_u\big)^{i}\big(-h^{-1}\partial_v\big)^{j}f .
\end{align}
For $f=\partial_u^{a}\partial_v^{b}g_0$ Lemma \ref{lem:curved} bounds the right-hand side by $C\,x^{i+2j}\cdot x^{a+2b}h^{b}\,\Psi(x)$. Thus a derivative with respect to $\epsilon_2$ costs a factor $x^2$ and not a factor $1/h$. This is natural: a shift of the denominator by $\epsilon_2$ moves the level by about $x\epsilon_2/2$.

\subsubsection*{Weights}
We now set up the bookkeeping. We use frequencies $\tau=(\tau_1,\tau_2)$ for the variables $(u,v)$, and we write $Q$ for the quadratic form of $\Sigma$. For a polynomial $\Theta(\tau)$ let $g_\Theta$ be the function with Fourier transform $\Theta\,e^{-Q/2}$, that is, $g_\Theta=\Theta(\mathrm{i}\partial_u,\mathrm{i}\partial_v)\,g_0$.

To a monomial $c\,\tau_1^{a}\tau_2^{b}$ we assign the \emph{degree} $a+b$, the \emph{order} $\mathsf{m}=a+2b$ and the \emph{weight} $\vert c\vert\,x^{\mathsf{m}}h^{b}$. The weight of a polynomial is the sum of the weights of its monomials. The weight of a product is at most the product of the weights. By \eqref{eq:pf_curved_bound},
\begin{align}\label{eq:pf_weight_bound}
    \bigg\vert\iint_{\mathcal{S}(\epsilon)}g_\Theta\bigg\vert\leq C\,\Psi(x)\cdot\big(\text{weight of }\Theta\big)+e^{-cn},
\end{align}
where $C$ depends only on the degree of $\Theta$. Thus the weight of a polynomial measures the contribution of the corresponding term to the probability of an exceedance, relative to the Gaussian tail.

It is instructive to compute the weight of a term of the cumulant expansion. The joint cumulant of order $(a,b)$ of the two sums gives rise to the monomial $n\,h^{a+b}\kappa_{a,b}\,\tau_1^{a}\tau_2^{b}$, up to a numerical factor, where $\kappa_{a,b}$ is the corresponding cumulant of a single summand. Its weight is
\begin{align}\label{eq:pf_weight_cumulant}
    n\,(xh)^{\mathsf{m}}\,\vert\kappa_{a,b}\vert,\qquad\mathsf{m}=a+2b .
\end{align}
Every factor $Y$ is paired with one factor $xh$, also inside a square. If the cumulant is bounded and $\mathsf{m}\geq 3$, the weight is at most $x^{\mathsf{m}}h^{\mathsf{m}-2}\leq Cw^{\mathsf{m}-2}$.

\subsubsection*{Small observations}
Fix an exponent $b_1<1/2$ with $b_1p>2$, which is possible because $p>4$, and put
\begin{align*}
    B_1=n^{b_1/2},\qquad\varpi=\P\big(\vert Y\vert>B_1\big)\leq C\,B_1^{-p}.
\end{align*}
We call an observation \emph{small} if $\vert Y_i\vert\leq B_1$, and \emph{moderate} otherwise. The expected number of moderate observations is $n\varpi\leq Cn^{1-b_1p/2}$, a negative power of $n$. We fix $k_1$ so large that $(n\varpi)^{k_1+1}\leq n^{-A}$. Then there are at most $k_1$ moderate observations, outside an event of probability $n^{-A}$.

Let $\mathsf{G}$ be the conditional law of $Y$ given $\vert Y\vert\leq B_1$, and let $\mathsf{M}$ be the conditional law of $\bar{Y}$ given $\vert Y\vert>B_1$. The law of the clipped observation is the mixture
\begin{align*}
    \bar{\mathsf{P}}=(1-\varpi)\,\mathsf{G}+\varpi\,\mathsf{M}.
\end{align*}
For a law $\mathsf{L}$ of a bounded random variable we write
\begin{align*}
    \chi_{\mathsf{L}}(\tau)=\E_{\mathsf{L}}\exp\big(\mathrm{i}\tau_1Y+\mathrm{i}\tau_2(Y^2-1)\big),\qquad\Lambda^{(m)}_{\mathsf{L}}(\tau)=\chi_{\mathsf{L}}(h\tau)^m\,e^{Q(\tau)/2}.
\end{align*}
The function $\Lambda^{(m)}_{\mathsf{L}}$ is the characteristic function of the sum of $m$ pairs with law $\mathsf{L}$, scaled by $h$, divided by the Gaussian characteristic function. It is an entire function, and we denote its Taylor coefficient at $\tau_1^{a}\tau_2^{b}$ by $[\Lambda^{(m)}_{\mathsf{L}}]_{a,b}$.

Sums of small observations can be expanded as in Section \ref{sec:pf_marginal_S}. The next lemma records the result.

\begin{lemma}[Small observations]\label{lem:small_rows}
    Let $0\leq m\leq k_1$, and let $H_-=h\sum_{i\leq n-m}(Y_i,Y_i^2-1)$, where $Y_1,Y_2,\ldots$ are i.i.d.\ with law $\mathsf{G}$. For every $A$ and every integer $N_0$ there is a polynomial $\Theta_{n-m}$ with the following properties.
    \begin{enumerate}[label=\textup{(\roman*)}]
        \item $\Theta_{n-m}$ agrees with $\Lambda^{(n-m)}_{\mathsf{G}}$ in all monomials of degree at most $N_0$.
        \item Uniformly in all shifts $\epsilon$,
        \begin{align}\label{eq:pf_small_rows}
            \bigg\vert\P\big(H_-\in\mathcal{S}(\epsilon)\big)-\iint_{\mathcal{S}(\epsilon)}g_{\Theta_{n-m}}\bigg\vert\leq C\,n^{-A}.
        \end{align}
        \item There is a constant $c_w>0$ such that every monomial of $\Theta_{n-m}$ of degree $l\geq 1$ has weight at most $L^Cn^{-c_wl}$.
    \end{enumerate}
\end{lemma}
\begin{proof}
    The pairs $(Y,Y^2-1)$ under $\mathsf{G}$ are bounded by $B_*=B_1^2=n^{b_1}$, and their absolute moments of order $l$ are at most $C_lB_*^{(l-p/2)_+}$. Moreover $hB_*$ and $\nu_*=nB_*^{-p/2}$ are negative powers of $n$. These are the properties of the clipped observations that were used in Steps 1 to 3 of the proof in Section \ref{sec:pf_marginal_S}, with $p/2$ in the role of $p$. The same arguments apply in two dimensions and with $n-m$ summands, and we only indicate the changes.

    In Step 1 the expansion of $(n-m)\ln\chi_{\mathsf{G}}(h\tau)$ on $\Vert\tau\Vert\leq L$ is $-Q(\tau)/2+R_n(\tau)$, up to an error $O(n^{-A-3})$. Here $R_n$ is a polynomial without constant term, of a degree $N$ that we may choose larger than $N_0$. In Step 2 we expand $\exp(R_n)$ to a degree larger than $N_0$ and obtain $\Theta_{n-m}$. Every monomial of $R_n$ has degree at least one. As a consequence, the truncations do not affect the monomials of degree at most $N_0$, which proves (i). In Step 3 the law of $Y$ under $\mathsf{G}$ differs from the law of $Y$ by at most $2\varpi$ in total variation, so that the bounds on the characteristic function away from the origin follow from Lemma \ref{lem:cf} as before. The smoothing is removed as follows. The complement of $\mathcal{S}(\epsilon)$ in the half-plane $\lbrace 1+\epsilon_2+hv>1/4\rbrace$ is the region below the graph of a concave function, and hence convex. The set of points within distance $\zeta$ of its boundary and inside the ball of radius $C\sqrt{L}$ has area $O(\zeta\sqrt{L})$. This ball carries $H_-$ up to probability $n^{-A}$, by Bernstein's inequality, because the summands of $H_-$ are bounded by $hB_*$. This proves (ii).

    For (iii) we bound the weights of the monomials of $R_n$. Let $c_{a,b}$ be the coefficient of $\tau_1^{a}\tau_2^{b}$, and $\mathsf{m}=a+2b$. For $a+b\geq 3$ it is $n\,h^{a+b}$ times a cumulant of $(Y,Y^2-1)$ under $\mathsf{G}$, up to a factor of modulus at most one. Writing the cumulant in terms of moments, we find $\vert c_{a,b}\vert\leq C\,n\,h^{a+b}B_1^{(\mathsf{m}-p)_+}$. For $a+b\leq 2$ the coefficient comes from the defect of the mean or of the covariance of $\mathsf{G}$ and from the $m$ missing summands, and $\vert c_{a,b}\vert\leq C(n\,h^{a+b}B_1^{\mathsf{m}-p}+m/n)$. By \eqref{eq:pf_weight_cumulant} the weight of the monomial is at most
    \begin{align*}
        C\,x^{\mathsf{m}}\Big(n\,h^{\mathsf{m}}B_1^{(\mathsf{m}-p)_+}+\frac{m}{n}\Big).
    \end{align*}
    If $a+b\geq 3$ and $\mathsf{m}\leq p$, this is at most $Cw^{\mathsf{m}-2}$. In all other cases we use $n\,h^{\mathsf{m}}B_1^{\mathsf{m}-p}=n\,B_1^{-p}\,(hB_1)^{\mathsf{m}}$, a product of negative powers of $n$. Since $\mathsf{m}\geq a+b$, every monomial of $R_n$ of degree $l$ has weight at most $L^Cn^{-c_wl}$. The claim follows, because weights are submultiplicative.
\end{proof}

\subsubsection*{Moderate observations}
We condition on the number $m$ of moderate observations and on their clipped values $y_1,\ldots,y_m$. Given these, the small observations are i.i.d.\ with law $\mathsf{G}$, and the moderate observations enter the two sums through
\begin{align*}
    \epsilon_1=h\sum_{l=1}^my_l,\qquad\epsilon_2=\frac{1}{n}\sum_{l=1}^m\big(y_l^2-1\big).
\end{align*}
With $H_-$ as in Lemma \ref{lem:small_rows} the exceedance is the event $\lbrace H_-\in\mathcal{S}(\epsilon)\rbrace$. Consequently, up to an error of order $n^{-A}$ from the terms with $m>k_1$,
\begin{align}\label{eq:pf_mixture}
    \pi=\sum_{m=0}^{k_1}\mathsf{b}_m\ \E_{\mathsf{M}^{\otimes m}}\,\P\big(H_-\in\mathcal{S}(\epsilon)\big),\qquad\mathsf{b}_m=\binom{n}{m}\varpi^m(1-\varpi)^{n-m}.
\end{align}
For $m\leq k_1$ the shifts satisfy $x\vert\epsilon_1\vert\leq k_1\,xhB$ and $x^2\vert\epsilon_2\vert\leq k_1(xhB)^2$. Both are negative powers of $n$, up to logarithms. This is the point where the level $B<\sqrt{n}$ of the clipping is used.

The next lemma is the heart of the matter. It shows that $\pi$ is given by the formal series that one obtains by expanding the characteristic function of the clipped pair of sums around the Gaussian one and integrating term by term over $\mathcal{S}_x$. The auxiliary level $B_1$ does not appear in the result.

\begin{lemma}[Monomial series]\label{lem:monomial_series}
    For every $A$ there is an integer $N_0$ such that
    \begin{align}\label{eq:pf_monomial_series}
        \pi=\sum_{a+b\leq N_0}\big[\Lambda^{(n)}_{\bar{\mathsf{P}}}\big]_{a,b}\ \mathcal{I}_{a,b}+O\big(n^{-A}\big),\qquad\mathcal{I}_{a,b}=\iint_{\mathcal{S}_x}\big(\mathrm{i}\partial_u\big)^{a}\big(\mathrm{i}\partial_v\big)^{b}g_0 .
    \end{align}
\end{lemma}
\begin{proof}
    The proof has three steps. We expand each term of \eqref{eq:pf_mixture} in the shifts, we recombine the terms of low degree by the binomial theorem, and we show that the terms of high degree are negligible.

    \emph{Step 1: Expansion in the shifts.} Fix $m\leq k_1$. By Lemma \ref{lem:small_rows} (ii) the inner probability in \eqref{eq:pf_mixture} is $\iint_{\mathcal{S}(\epsilon)}g_{\Theta_{n-m}}$, up to an error $O(n^{-A})$. We expand this integral in $\epsilon$ around the origin, up to the order $N_1$. By \eqref{eq:pf_shift_derivative} the term of order $(i,j)$ is
    \begin{align*}
        \frac{1}{i!\,j!}\iint_{\mathcal{S}_x}\big(-\epsilon_1\partial_u\big)^{i}\Big(-\frac{\epsilon_2}{h}\,\partial_v\Big)^{j}g_{\Theta_{n-m}} .
    \end{align*}
    By \eqref{eq:pf_shift_derivative} and \eqref{eq:pf_weight_bound} the remainder is at most $C(x\vert\epsilon_1\vert+x^2\vert\epsilon_2\vert)^{N_1+1}\Psi(x)$ times the weight of $\Theta_{n-m}$, which is bounded by Lemma \ref{lem:small_rows} (iii). We choose $N_1$ so large that the remainder is $O(n^{-A}\Psi(x))$.

    We now pass to the Fourier side. There the operator $-\epsilon_1\partial_u-(\epsilon_2/h)\partial_v$ is the multiplication by
    \begin{align*}
        \mathrm{i}\sum_{l=1}^m\Big(h\tau_1y_l+h\tau_2\big(y_l^2-1\big)\Big).
    \end{align*}
    This is the exponent of the characteristic function of the $m$ moderate observations at the frequency $h\tau$. The Taylor polynomial in the shifts is therefore the Taylor polynomial of this characteristic function, truncated at degree $N_1$ in $\tau$. Taking the expectation with respect to $\mathsf{M}^{\otimes m}$, we obtain
    \begin{align*}
        \E_{\mathsf{M}^{\otimes m}}\iint_{\mathcal{S}(\epsilon)}g_{\Theta_{n-m}}=\iint_{\mathcal{S}_x}g_{\Theta'_m}+O\big(n^{-A}\Psi(x)\big),\qquad\Theta'_m=\mathrm{tr}_{N_1}\Big[\chi_{\mathsf{M}}(h\tau)^m\Big]\,\Theta_{n-m},
    \end{align*}
    where $\mathrm{tr}_{N_1}$ denotes the truncation of a power series at degree $N_1$.

    \emph{Step 2: Low degree.} Let $\Theta^*=\sum_{m\leq k_1}\mathsf{b}_m\Theta'_m$, and take $N_1\geq N_0$. By Lemma \ref{lem:small_rows} (i) the polynomial $\Theta^*$ agrees in all monomials of degree at most $N_0$ with
    \begin{align*}
        \sum_{m\leq k_1}\mathsf{b}_m\,\chi_{\mathsf{M}}(h\tau)^m\,\Lambda^{(n-m)}_{\mathsf{G}}(\tau).
    \end{align*}
    Now the binomial theorem gives
    \begin{align*}
        \sum_{m=0}^n\mathsf{b}_m\,\chi_{\mathsf{M}}^{\,m}\,\chi_{\mathsf{G}}^{\,n-m}=\big((1-\varpi)\chi_{\mathsf{G}}+\varpi\chi_{\mathsf{M}}\big)^n=\chi_{\bar{\mathsf{P}}}^{\,n} .
    \end{align*}
    We conclude that $\Theta^*$ differs from $\Lambda^{(n)}_{\bar{\mathsf{P}}}$ in the monomials of degree at most $N_0$ only by the terms with $m>k_1$. Their coefficients are $O(n^{C}(n\varpi)^{k_1+1})$, which is $O(n^{-A})$ after increasing $k_1$. Note that the defects of the mean and of the covariance of $\mathsf{G}$ need no separate treatment: they are part of $\Lambda^{(n-m)}_{\mathsf{G}}$ and recombine with everything else.

    \emph{Step 3: High degree.} It remains to bound the monomials of $\Theta^*$ of degree larger than $N_0$. We write $\chi_{\mathsf{M}}^{\,m}=\sum_{\ell}\binom{m}{\ell}(\chi_{\mathsf{M}}-1)^{\ell}$ and use $\sum_m\mathsf{b}_m\binom{m}{\ell}\leq(n\varpi)^{\ell}/\ell!$. In absolute value, a coefficient of $\Theta^*$ is then at most a bounded sum of products of coefficients of the polynomials $\Theta_{n-m}$ and of coefficients of $n\varpi\,(\chi_{\mathsf{M}}(h\tau)-1)$, one for each moderate observation that is involved. A monomial of the latter function with exponents $(i,j)$ and order $\mathsf{m}=i+2j\geq 1$ has weight at most
    \begin{align*}
        C\,n\,(xh)^{\mathsf{m}}\ \E\Big[\vert\bar{Y}\vert^{\mathsf{m}};\ \vert Y\vert>B_1\Big]\leq L^C\cdot\begin{cases}n\,h^{\mathsf{m}}B_1^{\mathsf{m}-p}&\text{if }\mathsf{m}<p,\\ n\,h^{\mathsf{m}}B^{\mathsf{m}-p}&\text{if }\mathsf{m}\geq p.\end{cases}
    \end{align*}
    Both bounds are at most $L^Cn^{-c_w(i+j)}$, after decreasing $c_w$ if necessary. Together with Lemma \ref{lem:small_rows} (iii) we conclude that every monomial of $\Theta^*$ of degree $l$ has weight $O(L^Cn^{-c_wl})$, and their number is bounded. By \eqref{eq:pf_weight_bound} the monomials of degree larger than $N_0$ contribute $O(L^Cn^{-c_wN_0}\Psi(x))$ to the integral over $\mathcal{S}_x$. We choose $N_0$ with $c_wN_0>A$.
\end{proof}

\subsubsection*{Completion of the proof}
We evaluate the series \eqref{eq:pf_monomial_series}. Write
\begin{align*}
    \Lambda^{(n)}_{\bar{\mathsf{P}}}(\tau)=\exp\bigg(\sum_{a,b}c_{a,b}\,\tau_1^{a}\tau_2^{b}\bigg),
\end{align*}
and let $\mathsf{m}=a+2b$ be the order of a term. For $a+b\geq 3$ the coefficient $c_{a,b}$ is $n\,h^{a+b}$ times a joint cumulant of $(\bar{Y},\bar{Y}^2-1)$, up to a numerical factor. If $\mathsf{m}\leq p$, this cumulant is bounded, and it differs from the cumulant of $(Y,Y^2-1)$ by $O(B^{\mathsf{m}-p})$. If $\mathsf{m}>p$, it is $O(B^{\mathsf{m}-p})$. For $a+b\leq 2$ the coefficient is the defect of the mean or of the covariance of the clipped law, which is again $O(n\,h^{a+b}B^{\mathsf{m}-p})$.

We call a term \emph{heavy} if $\mathsf{m}>p$ or $a+b\leq 2$, and \emph{light} otherwise. Because of the identity $n\,h^{\mathsf{m}}B^{\mathsf{m}-p}=\nu_n(hB)^{\mathsf{m}}$ and \eqref{eq:pf_weight_cumulant}, a heavy term has weight $O(L^C\nu_n)$. The same bound holds for the change of a light term when its cumulant is replaced by the cumulant of $(Y,Y^2-1)$.

We expand the exponential. Only finitely many products have degree at most $N_0$. By \eqref{eq:pf_weight_bound} a product with a heavy factor contributes $O(L^C\nu_n\Psi(x))$. In the remaining products we replace the cumulants by those of $(Y,Y^2-1)$, at the same cost. What is left are products of light terms with the cumulants of the original pair. Consider such a product, with factors of orders $3\leq\mathsf{m}_l\leq p$ and exponents $(a_l,b_l)$, and put $a=\sum_la_l$, $b=\sum_lb_l$. It is multiplied by $\mathcal{I}_{a,b}$, which we expand by \eqref{eq:pf_curved_expansion} with $k_*=s+b$. The part of order $h^{j}$, where
\begin{align*}
    j=\sum_l(a_l+b_l-2)+k,\qquad k\geq b,
\end{align*}
is $h^{j}\phi(x)$ times a polynomial in $x$ of degree at most
\begin{align*}
    a+3k-b-1=3j-1-2\sum_l(\mathsf{m}_l-3)\leq 3j-1 .
\end{align*}
By Lemma \ref{lem:window} it is $O(w^{j}\Psi(x))$ for $j\geq 1$. The remainder of \eqref{eq:pf_curved_expansion} contributes
\begin{align*}
    O\Big(\prod_lx^{\mathsf{m}_l}h^{\mathsf{m}_l-2}\cdot w^{s+1}\,\Psi(x)\Big)=O\big(w^{s+1}\,\Psi(x)\big).
\end{align*}

It remains to identify the terms of order $j\leq s$. Since $k\geq b$, we have $j\geq\sum_l(\mathsf{m}_l-2)$. The terms of order $j\leq s$ therefore contain only cumulants of order $\mathsf{m}_l\leq s+2\leq p$, and no moment of $Y$ of order larger than $j+2$ occurs at the order $j$. These terms are the formal expansion in powers of $h$ of the mass that the bivariate Edgeworth series of $(Y,Y^2-1)$ assigns to the region $\lbrace u>x\sqrt{1+hv}\rbrace$. This is the construction of the correction polynomials of the self-normalized sum in Section \ref{edgeworth_self-norm_sum}. We conclude that the terms of order $j\leq s$ add up to $\Psi(x)-\gamma(x)$, while all terms of order $j\geq s+1$ are $O(w^{s+1}\Psi(x))$. Collecting the errors, we arrive at
\begin{align*}
    \pi=\Psi(x)-\gamma(x)+O\Big(\Psi(x)\big(w^{s+1}+\nu_nL^C\big)+n^{-A}\Big),
\end{align*}
which is \eqref{eq:pf_marginal} in case (T). The proof uses the first $s+2$ moments of $Y$ in the coefficients and $p$ moments in the error terms. This completes the proof of Proposition \ref{prop:marginal}. \hfill$\square$

\subsection{Coupling at several ranges}\label{sec:pf_coupling}

We now turn to the dependence between the components. In this subsection we construct versions of the components that depend only on the innovations within a finite range, and we control the event that a component and its version of a different range disagree about an exceedance.

\subsubsection*{The construction}
Recall from Section \ref{sec:spatial_dependence} that $W_k=g_k\big((\epsilon_{k+j})_{j\in\Z}\big)$ with i.i.d.\ innovations $\epsilon_j$. For an integer $m\geq 1$ the \emph{version of range $m$} of the $k$-th component is
\begin{align*}
    W_k^{(m)}=g_k\Big(\big(\epsilon^{(m,k)}_{k+j}\big)_{j\in\Z}\Big),\qquad\epsilon^{(m,k)}_{k+j}=\begin{cases}\epsilon_{k+j}&\text{if }\vert j\vert\leq m,\\ \text{a fresh copy}&\text{if }\vert j\vert>m.\end{cases}
\end{align*}
The fresh copies are independent of the innovations and of each other, for different positions, components and ranges. We write $W_k^{(\infty)}=W_k$. The construction is carried out for each observation separately, with independent copies. The versions are standardized and clipped as before, and $\bar{Y}^{(m)}_{i,k}$, $\bar{U}^{(m)}_k$, $\bar{V}^{(m)}_k$ and $E^{(m)}_k$ denote the corresponding clipped observations, sums and clipped exceedances. The construction has three properties.
\begin{itemize}
    \item \emph{The marginal laws do not change.} For every $k$ and $m$ the version $W_k^{(m)}$ has the same law as $W_k$. In particular $\P\big(E^{(m)}_k\big)=\pi_k$ for all $m$.
    \item \emph{Finite range.} A version of range at most $M$ of the $k$-th component depends only on the innovations at the positions $k-M,\ldots,k+M$ and on its own fresh copies. As a consequence, two families of versions of ranges at most $M$ are independent if the positions of their components are separated by more than $2M$.
    \item \emph{The versions are close.} Replacing the innovations one at a time and using the triangle inequality, we obtain from \ref{S6} or \ref{T6}
    \begin{align*}
        \big\Vert W_k^{(m)}-W_k\big\Vert_p\leq\sum_{\vert j\vert>m}\delta_p(j)\leq C\,m^{-\alpha}.
    \end{align*}
    (The replacement of infinitely many innovations is justified by an approximation with finitely many.) Clipping is a contraction. For all $m<M\leq\infty$ we therefore have
    \begin{align}\label{eq:pf_coupling_error}
        \big\Vert\bar{Y}^{(m)}_k-\bar{Y}^{(M)}_k\big\Vert_p\leq C\,m^{-\alpha}.
    \end{align}
\end{itemize}
Only the linear terms are compared in \eqref{eq:pf_coupling_error}. In case (T) the squares enter through the denominator, and we shall see that there the triangle inequality suffices. This is why \ref{T6} is a condition on $W_k$ and not on $W_k^2$.

\subsubsection*{The ladder of ranges}
By \eqref{eq:pf_alpha} we can fix an integer $J\geq 2$ so large that
\begin{align}\label{eq:pf_ranges}
    \gamma=\frac{\beta a}{J}<\beta a\min\lbrace 1,\alpha\rbrace-\theta_0,\qquad\text{and we put}\qquad m_j=\big\lceil n^{j\gamma}\big\rceil,\quad 1\leq j\leq J .
\end{align}
The shortest range $m_1$ is a small power of $n$, and the longest finite range $m_J$ is of the order $n^{\beta a}$. We shall compare the maximum of the versions of range $m_1$ with a Poisson approximation, then pass from $m_j$ to $m_{j+1}$ for $j<J$, and finally from $m_J$ to the original components.

\subsubsection*{Switches}
Let $m<M\leq\infty$ be two ranges, with $m\leq m_J$. We say that the $k$-th component \emph{switches} if exactly one of the events $E^{(m)}_k$ and $E^{(M)}_k$ occurs. Put
\begin{align*}
    \Delta=C_0\sqrt{L}\,m^{-\alpha}
\end{align*}
with a large constant $C_0$. We call a switch \emph{good} if the following holds: both versions are on their good events in the sense of Lemma \ref{lem:box}, the sums $\bar{U}^{(m)}_k$ and $\bar{U}^{(M)}_k$ differ by at most $\Delta/2$, and, in case (T), the levels $x(1+h\bar{V}^{(m)}_k)^{1/2}$ and $x(1+h\bar{V}^{(M)}_k)^{1/2}$ differ by at most $\Delta/2$. All other switches are \emph{bad}.

On a good switch the version that exceeds does so by very little. It lies in the \emph{strip}
\begin{align}\label{eq:pf_strip}
    0<\bar{U}_k-t_k\leq\Delta\quad\text{in case (S)},\qquad 0<\bar{U}_k-x\sqrt{1+h\bar{V}_k}\leq\Delta\quad\text{in case (T)},
\end{align}
where the sums are those of the exceeding version. This is immediate from the definition. The probability of the strip is small, because the strip is narrow. Bad switches are rare for a different reason.

\begin{lemma}[Bad switches]\label{lem:switch}
    Let $x$ satisfy \eqref{eq:pf_window}. The probability of a bad switch of the $k$-th component is at most
    \begin{align*}
        C\big(\nu_n\sqrt{L}\,\psi_k+\nu_n^2+n^{-A}\big)\quad\text{in case \textup{(S)}},\qquad C\Big(\nu_n\sqrt{L}\,\psi_k+\frac{n^{-A}}{d}\Big)\quad\text{in case \textup{(T)}}.
    \end{align*}
    Consequently, the sum of these probabilities over all components is $o(d^{-1})$ in case \textup{(S)} and at most $CJ_n$ in case \textup{(T)}.
\end{lemma}

The second assertion follows from the first by \eqref{eq:pf_nu} and by $\nu_nL^C\leq J_n$, as in the proof of Lemma \ref{lem:truncation}. The factor $\psi_k$ is again essential. It is obtained in the same way as in Lemma \ref{lem:exceptional}: a bad switch requires an exceptional observation \emph{and} an exceedance, and the two are almost independent.

\begin{proof}
    The good events fail with probability at most $n^{-A}$. We consider the differences of the two versions, scaled by $m^{\alpha}$,
    \begin{align*}
        Z_i=m^{\alpha}\big(\bar{Y}^{(m)}_{i,k}-\bar{Y}^{(M)}_{i,k}\big),\qquad 1\leq i\leq n .
    \end{align*}
    They are i.i.d.\ and centred, because the two versions have the same law, and their moments of order $p$ are bounded by \eqref{eq:pf_coupling_error}. We call an observation \emph{flagged} if $\vert Z_i\vert>B$. An observation is flagged with probability at most $CB^{-p}$.

    \emph{No flagged observation.} We claim that, outside an event of probability $n^{-A}$, a switch without a flagged observation is good. If no observation is flagged, the sum $h\sum_iZ_i$ equals the sum of the truncated variables $Z_i\1_{\lbrace\vert Z_i\vert\leq B\rbrace}$. These are bounded by $B$, and their mean is $O(B^{1-p})$. As in the proof of Lemma \ref{lem:box} (i), Bernstein's inequality shows that the sum is at most $C\sqrt{L}$ in absolute value, outside an event of probability $n^{-A}$. Hence
    \begin{align*}
        \big\vert\bar{U}^{(m)}_k-\bar{U}^{(M)}_k\big\vert=m^{-\alpha}\,\Big\vert h\sum_{i=1}^nZ_i\Big\vert\leq\frac{\Delta}{2} .
    \end{align*}
    In case (T) we also have to compare the levels. The triangle inequality in $\R^n$ gives
    \begin{align*}
        x\,\Big\vert\sqrt{1+h\bar{V}^{(m)}_k}-\sqrt{1+h\bar{V}^{(M)}_k}\Big\vert\leq x\,m^{-\alpha}\bigg(\frac{1}{n}\sum_{i=1}^nZ_i^2\bigg)^{1/2}.
    \end{align*}
    Without flagged observations the squares $Z_i^2$ are bounded by $B^2$, and their mean is bounded. By Bernstein's inequality their average is bounded by a constant, outside an event of probability $\exp(-cn^{1-2b_0})$. Hence the levels differ by at most $\Delta/2$. Note that no moment of the difference of the squares $(\bar{Y}^{(m)}_{i,k})^2-(\bar{Y}^{(M)}_{i,k})^2$ was used.

    \emph{Flagged observations.} It remains to bound the probability of a switch on which at least one observation is flagged. On a switch one of the two versions exceeds. Let $\mathcal{K}$ be the set of the flagged observations and $I$ its complement. If $\vert\mathcal{K}\vert\leq k_0$, Lemma \ref{lem:delete_clipped} shows that the sum over $I$ of the exceeding version is larger than $t_k-C/\sqrt{L}$, on its good event. The observations in $I$ are independent of those in $\mathcal{K}$, and hence of the flags. We now argue as in the proof of Lemma \ref{lem:exceptional}, with the flagged observations in place of the clipped ones. By \eqref{eq:pf_chernoff}, applied to both versions, the probability that a given set of $l$ observations is flagged and that one of the two sums over the complement exceeds $t_k-C/\sqrt{L}$, or that a good event fails, is at most $(CB^{-p})^{l}\,(C\sqrt{L}\,\psi_k+n^{-A})$. Summation over the sets gives $(C\nu_n)^{l}(\sqrt{L}\,\psi_k+n^{-A})$. In case (S) we use this for $l=1$ and bound the probability of two or more flagged observations by $C\nu_n^2$. In case (T) we use it for $1\leq l\leq k_0$, where $k_0$ is chosen such that $d\,\nu_n^{k_0+1}\leq n^{-A}$.
\end{proof}

\subsection{Two components}\label{sec:pf_pairs}

In this subsection we bound the probability that two components exceed their levels together, and the probability that one component lies in a strip \eqref{eq:pf_strip} while another one exceeds. Both bounds rest on an exponential change of measure. We then sum the bounds over all pairs of neighbouring components.

Throughout the subsection $k\neq l$ are two components, and we consider versions of them whose ranges are at least $m$, where $m_1\leq m\leq m_J$. The two ranges may differ, and they may be infinite. To keep the notation simple we do not indicate the ranges. We write
\begin{align*}
    \varrho=\varrho_{kl}=\big\vert\corr(W_k,W_l)\big\vert,\qquad t=\min\lbrace t_k,t_l\rbrace,\qquad u_0=\begin{cases}t&\text{in case (S)},\\ x-C\,L/\sqrt{n}&\text{in case (T)},\end{cases}
\end{align*}
where the constant is that of \eqref{eq:pf_level_T}. On the good events an exceedance of either component forces its sum $\bar{U}$ above $u_0$. Note that $u_0^2=t^2+o(1)$.

\subsubsection*{The change of measure}
Let $\textbf{Z}_i=(\bar{Y}_{i,k},\bar{Y}_{i,l})$ be the pair of clipped observations, and $\textbf{H}=h\sum_i\textbf{Z}_i=(\bar{U}_k,\bar{U}_l)$. We tilt the law of the observations by the density proportional to $\exp\langle\lambda,\textbf{H}\rangle$, where
\begin{align*}
    \lambda=\frac{u_0}{1+\varrho}\,(1,1).
\end{align*}
Under the tilted law the observations are still i.i.d. Only the linear terms are tilted, also in case (T). For a Gaussian pair with correlation $\varrho$ this choice of $\lambda$ moves the mean to the corner $(u_0,u_0)$ of the quadrant, and the cost of the tilt is $\exp(-u_0^2/(1+\varrho))$. The next bound shows that the clipped pair behaves in the same way.

\begin{lemma}[The cost of the tilt]\label{lem:tilt}
    We have
    \begin{align}\label{eq:pf_tilt_mgf}
        \ln\E\exp\langle\lambda,\textbf{H}\rangle\leq\frac{u_0^2}{1+\varrho}+o(1).
    \end{align}
\end{lemma}
\begin{proof}
    We expand the logarithm of the moment generating function of one observation to the second order, as in the proof of Lemma \ref{lem:box} (ii). The quadratic term of the original pair $(Y_k,Y_l)$ is $\lambda^\top\Sigma_{kl}\lambda/2$, where $\Sigma_{kl}$ is its correlation matrix. Since the correlation is at most $\varrho$, this is at most $u_0^2/(1+\varrho)$. Three errors have to be controlled. The means of the clipped variables contribute $O(\sqrt{n}\,u_0B^{1-p})$. The second moments of the clipped versions differ from those of the original pair by $O(m^{-\alpha}+B^{2-p})$: the first term is the effect of the coupling, by \eqref{eq:pf_coupling_error} and the Cauchy--Schwarz inequality, and the second one is the effect of the clipping, by H\"{o}lder's inequality and the moment condition. This contributes $O(u_0^2(m^{-\alpha}+B^{2-p}))$. The remainder is $O(u_0^3/\sqrt{n})$, because $u_0hB=o(1)$. All three tend to zero, since $u_0\leq C\sqrt{L}$ and $m\geq m_1$ is a power of $n$.
\end{proof}

Under the tilted law the sum $\textbf{H}$ is spread out on the scale one. We need that it does not charge small boxes, down to the scale $\Delta$ of the strips. Since the observations need not have a density, this requires an argument.

\begin{lemma}[Small boxes]\label{lem:small_boxes}
    Let $\textbf{R}_i$ be i.i.d.\ random vectors that consist of the pair $\textbf{Z}_i$ and possibly of one further coordinate, which is not tilted, of one of the following two kinds:
    \begin{enumerate}[label=\textup{(\alph*)}]
        \item $\textbf{R}_i=\textbf{Z}_i$;
        \item in case \textup{(T)}, $\textbf{R}_i=(Y_{i,k},\bar{Y}_{i,l},Y_{i,k}^2-1)$ under the conditional law given $\vert Y_{i,k}\vert\leq B_1$, with $B_1$ as in Section \ref{sec:pf_marginal_T}.
    \end{enumerate}
    Let $\textbf{H}_{\textbf{R}}=h\sum_i\textbf{R}_i$, where the sum extends over at least $n-k_1$ observations. Then, under the tilted law, the probability that $\textbf{H}_{\textbf{R}}$ lies in a box with sides parallel to the axes and of lengths $s_1,s_2,\ldots\geq\Delta$ is at most $C\prod_js_j$, uniformly in the position of the box. The same holds if the coordinate of the $l$-th component is omitted and only the $k$-th component is tilted.
\end{lemma}
\begin{proof}
    We bound the characteristic function of $\textbf{H}_{\textbf{R}}$ under the tilted law in three ranges of the frequency $v$ and then apply Fourier inversion.

    \emph{Preparation.} The exponent $\langle\lambda,h\textbf{Z}_i\rangle$ is bounded by $2u_0hB=o(1)$. Hence the density of the tilted law of one observation with respect to the original law is $1+o(1)$, uniformly.

    \emph{Low frequencies.} The smallest eigenvalue of the covariance matrix of $\textbf{R}_i$ is bounded from below. This follows from Lemma \ref{lem:cf} for the original vectors and from \eqref{eq:pf_coupling_error}. Moreover $\Vert\textbf{R}_i\Vert^2$ is uniformly integrable, in case (b) because $p>4$. Let $\textbf{R}'$ be an independent copy of $\textbf{R}=\textbf{R}_1$ under the tilted law, and $\chi_{\textbf{R}}$ the characteristic function. For $\Vert v\Vert\leq c_2$ with a small constant $c_2$,
    \begin{align*}
        1-\vert\chi_{\textbf{R}}(v)\vert^2=\E\big[1-\cos\langle v,\textbf{R}-\textbf{R}'\rangle\big]\geq c\ \E\Big[\langle v,\textbf{R}-\textbf{R}'\rangle^2;\ \Vert\textbf{R}-\textbf{R}'\Vert\leq\frac{1}{\Vert v\Vert}\Big]\geq c_1\Vert v\Vert^2 .
    \end{align*}
    Consequently the characteristic function of $\textbf{H}_{\textbf{R}}$ is at most $e^{-c_1\Vert v\Vert^2}$ in modulus for $\Vert v\Vert\leq c_2\sqrt{n}$.

    \emph{Intermediate frequencies.} Let $c_2\sqrt{n}\leq\Vert v\Vert\leq 4/\Delta$. We compare the characteristic function of one tilted observation at the frequency $hv$ with that of the corresponding original, unclipped vector. We first remove the tilt, then the conditioning and the clipping, and then the coupling. The total change is at most
    \begin{align*}
        C\big(u_0hB+B_1^{-p}+B^{-p}+h\Vert v\Vert\,m^{-\alpha}\big)=o(1).
    \end{align*}
    For the coordinate $Y_{i,k}^2-1$ the error of the coupling is $h\Vert v\Vert\,\E\vert(Y^{(m)}_k)^2-Y_k^2\vert\leq Ch\Vert v\Vert\,m^{-\alpha}$, by the Cauchy--Schwarz inequality. The last term is small because $h\,m^{-\alpha}/\Delta=O((nL)^{-1/2})$. By the Cram\'{e}r condition for the original pair and Lemma \ref{lem:cf}, the characteristic function of $\textbf{H}_{\textbf{R}}$ is at most $(1-c)^n$ in this range. The volume of the range is at most a power of $n$, because $m\leq m_J$.

    \emph{Fourier inversion.} There is a constant $C$ such that the function $C\prod_j\mathrm{sinc}^2\big((y_j-y_j^0)/s_j\big)$, where $\mathrm{sinc}(y)=\sin(y)/y$ and $y^0$ is the centre of the box, is at least one on the box. Its Fourier transform is supported in $\prod_j[-2/s_j,2/s_j]$ and bounded by $C\prod_js_j$. Since $s_j\geq\Delta$, only the two ranges above are involved. Integrating the bounds on the characteristic function of $\textbf{H}_{\textbf{R}}$ against this Fourier transform proves the claim. Note that no bound on the characteristic function of the coupled observations at frequencies beyond $4/\Delta$ is needed.
\end{proof}

\subsubsection*{Joint exceedances}

\begin{lemma}[Two exceedances]\label{lem:pair}
    For $x$ in the window \eqref{eq:pf_window},
    \begin{align}\label{eq:pf_pair}
        \P\big(E_k\cap E_l\big)\leq\frac{C}{L}\,\exp\Big(-\frac{t^2}{1+\varrho}\Big)+C\,n^{-A}.
    \end{align}
\end{lemma}
\begin{proof}
    On the good events both sums exceed $u_0$. We cover the quadrant $[u_0,\infty)^2$ by squares of side $1/u_0$, indexed by integers $l_1,l_2\geq 0$. On the square with index $(l_1,l_2)$ we have $\langle\lambda,\textbf{H}\rangle\geq(2u_0^2+l_1+l_2)/(1+\varrho)$. We write the probability of the square under the original law as an expectation under the tilted law and use \eqref{eq:pf_tilt_mgf} and Lemma \ref{lem:small_boxes} (a). The probability is at most
    \begin{align*}
        \exp\Big(\frac{u_0^2}{1+\varrho}+o(1)\Big)\cdot\exp\Big(-\frac{2u_0^2+l_1+l_2}{1+\varrho}\Big)\cdot\frac{C}{u_0^2}=\frac{C}{u_0^2}\exp\Big(-\frac{u_0^2+l_1+l_2}{1+\varrho}\Big).
    \end{align*}
    The sum over $l_1$ and $l_2$ is a geometric series. Since $u_0^2=t^2+o(1)$ and $u_0\geq c\sqrt{L}$, the claim follows. The term $n^{-A}$ accounts for the failure of the good events.
\end{proof}

\begin{lemma}[A strip and an exceedance]\label{lem:strip}
    Let $x$ satisfy \eqref{eq:pf_window}, and let $\Delta=C_0\sqrt{L}\,m^{-\alpha}$. The probability that the $k$-th component lies in the strip \eqref{eq:pf_strip}, that $E_l$ occurs and that both components are on their good events is at most
    \begin{align}\label{eq:pf_strip_pair}
        C\,L^{3/2}m^{-\alpha}\cdot\frac{1}{L}\,\exp\Big(-\frac{t^2}{1+\varrho}\Big).
    \end{align}
    The probability that the $k$-th component lies in the strip and is on its good event is at most $C\,L^{3/2}m^{-\alpha}\psi_k$.
\end{lemma}

Compared with \eqref{eq:pf_pair} we gain the factor $L^{3/2}m^{-\alpha}$, which is a negative power of $n$. The gain comes from the width of the strip.

\begin{proof}
    We prove the first assertion. The proof of the second one is the same, with a tilt by $t_k$ in the single coordinate $\bar{U}_k$.

    \emph{Case} (S). The strip is the event that $\bar{U}_k$ lies in an interval of length $\Delta$ that starts at $t_k\geq u_0$. We cover the half-line $[u_0,\infty)$ for $\bar{U}_l$ by intervals of length $1/u_0$ and proceed as in the proof of Lemma \ref{lem:pair}. By Lemma \ref{lem:small_boxes} (a) the tilted probability of each rectangle is at most $C\Delta/u_0$, in place of $C/u_0^2$. The result is the bound \eqref{eq:pf_pair} multiplied by $Cu_0\Delta\leq CL\,m^{-\alpha}$.

    \emph{Case} (T). The strip is now a neighbourhood of a curve in the plane of $(\bar{U}_k,\bar{V}_k)$. The sum $\bar{V}_k$ is not confined to an interval of length $O(\sqrt{L})$, and a partition of its range into intervals of length $\Delta$ would cost a power of $n$. We therefore proceed as in Section \ref{sec:pf_marginal_T}. We delete, in both components, the observations with $\vert Y_{i,k}\vert>B_1$. Outside an event of probability $n^{-A}$ there are at most $k_1$ of them. Given their number and their values, the remaining observations are i.i.d.\ with the conditional law given $\vert Y_{i,k}\vert\leq B_1$. Let $U_-$ and $V_-$ be the sums of the remaining observations of the $k$-th component and of their centred squares, and let $\epsilon_1$, $\epsilon_2$ be the shifts caused by the deleted observations, as in \eqref{eq:pf_mixture}. The strip is the event
    \begin{align*}
        0<U_-+\epsilon_1-x\sqrt{1+\epsilon_2+hV_-}\leq\Delta .
    \end{align*}
    The summands of $V_-$ are bounded by $hB_1^2=o(1)$. By Bernstein's inequality $\vert V_-\vert\leq C\sqrt{L}$ outside an event of probability $n^{-A}$. We partition this range of $V_-$ into intervals of length $\Delta$. On each of them the level $x\sqrt{1+\epsilon_2+hv}$ varies by at most $\Delta$, so that $U_-$ lies in an interval of length $3\Delta$, whose position depends on the deleted observations. The deleted observations change the sum of the $l$-th component by at most $k_1hB=o(1/u_0)$, and \eqref{eq:pf_tilt_mgf} holds for the remaining observations with the same proof. We apply Lemma \ref{lem:small_boxes} (b) to boxes with sides $3\Delta$, $1/u_0$ and $\Delta$. There are $C\sqrt{L}/\Delta$ intervals for $V_-$. For each interval of the second coordinate the tilted probability is therefore at most $C\sqrt{L}\,\Delta/u_0$, uniformly in the deleted observations. Undoing the tilt as before, we obtain the bound \eqref{eq:pf_pair} multiplied by $C\sqrt{L}\,u_0\Delta\leq CL^{3/2}m^{-\alpha}$.

    In both cases the first coordinate of the event is at least $u_0-o(1/u_0)$. This is what is used when the tilt is undone, also for boxes of the covering that begin below this value.
\end{proof}

\subsubsection*{Summation over pairs}
The bounds of the last two lemmas depend on the correlation of the pair. To sum them we need that the correlations are summable. This is a standard consequence of the physical dependence.

\begin{lemma}[Correlations]\label{lem:correlations}
    For all $k\neq l$,
    \begin{align*}
        \big\vert\cov(W_k,W_l)\big\vert\leq\sum_{j\in\Z}\delta_2(j-k)\,\delta_2(j-l),\qquad\text{and consequently}\qquad\sup_{k}\sum_{l\neq k}\varrho_{kl}\leq\frac{1}{\kappa}\Big(\sum_{j\in\Z}\delta_2(j)\Big)^2 .
    \end{align*}
\end{lemma}
\begin{proof}
    Let $\mathcal{P}_j$ denote the increment of the conditional expectation when the innovation at the position $j$ is revealed, the innovations being revealed in increasing order of their positions. Since the innovations are independent, $W_k=\sum_j\mathcal{P}_jW_k$ in $L^2$, and the increments are orthogonal. If the innovation at the position $j$ is replaced by an independent copy, the increment vanishes. Therefore, $\Vert\mathcal{P}_jW_k\Vert_2\leq\delta_2(j-k)$, by Jensen's inequality. The first bound follows from the orthogonality and the Cauchy--Schwarz inequality, and the second one from $\sigma_k^2\geq\kappa$ and a summation over $l$.
\end{proof}

\begin{lemma}[Sum over neighbouring pairs]\label{lem:pair_sum}
    Let $x$ satisfy \eqref{eq:pf_window}. For every $M\geq 1$,
    \begin{align}\label{eq:pf_pair_sum}
        \sum_{\substack{1\leq k,l\leq d\\ 0<\vert k-l\vert\leq 2M}}\frac{1}{L}\,\exp\bigg(-\frac{\min\lbrace t_k,t_l\rbrace^2}{1+\varrho_{kl}}\bigg)\leq C\,z\,\Big(M\psi_*+\mathcal{D}_n\,z^{ar}\Big).
    \end{align}
\end{lemma}

The two terms on the right-hand side have different origins. The term $M\psi_*$ is what one would get for independent components: there are at most $4M$ neighbours, and each of them exceeds with probability at most $\psi_*$. The term $\mathcal{D}_nz^{ar}$ is the contribution of the correlations. It is here that the dependence term of the theorems arises, together with its logarithmic factor.

\begin{proof}
    We first express the summand in terms of the Gaussian tails. By \eqref{eq:pf_mills} we have $e^{-t^2/2}\leq C\sqrt{L}\,\Psi(t)$ for $t=\min\lbrace t_k,t_l\rbrace$, and $\Psi(t)=\max\lbrace\psi_k,\psi_l\rbrace\leq\psi_*$. Hence
    \begin{align*}
        \frac{1}{L}\,\exp\Big(-\frac{t^2}{1+\varrho}\Big)\leq C\,\max\lbrace\psi_k,\psi_l\rbrace\,f(\varrho),\qquad f(v)=\frac{1}{\sqrt{L}}\big(\sqrt{L}\,\psi_*\big)^{(1-v)/(1+v)},\quad 0\leq v\leq\rho .
    \end{align*}
    The function $f$ is convex. Indeed, with $A_0=-\ln(\sqrt{L}\,\psi_*)$ a differentiation gives
    \begin{align*}
        f''(v)=\frac{4A_0\,(A_0-1-v)}{(1+v)^4}\,f(v),
    \end{align*}
    which is non-negative because $A_0\geq 2$ on the window. A convex function lies below its chord. Since $f(0)=\psi_*$, we obtain
    \begin{align*}
        f(\varrho)\leq\psi_*+\frac{\varrho}{\rho}\,f(\rho),\qquad f(\rho)=\frac{1}{\sqrt{L}}\big(\sqrt{L}\,\psi_*\big)^{r}\leq C\,L^{-(1-ar)/2}\Big(\frac{z}{d}\Big)^{ar}=C\,\mathcal{D}_n\,z^{ar},
    \end{align*}
    where the bound on $f(\rho)$ uses \eqref{eq:pf_window_size}. We now sum over the pairs. We bound the maximum of $\psi_k$ and $\psi_l$ by their sum and use the symmetry. Each component $k$ has at most $4M$ neighbours, and $\sum_{l\neq k}\varrho_{kl}\leq C$ by Lemma \ref{lem:correlations}. Since $\sum_k\psi_k=z$, the claim follows.
\end{proof}

\begin{remark}[Negative correlations]\label{rem:pf_negative_correlations}
    The bound $\rho$ of \ref{S5} and \ref{T5} has entered this subsection at two places only. In the proof of Lemma \ref{lem:tilt} we used that the correlation of the pair is at most $\varrho$, and in the proof of Lemma \ref{lem:pair_sum} that $\varrho\leq\rho$. Both remain true if $\varrho_{kl}$ denotes the positive part of $\corr(W_k,W_l)$ and $\rho\in(0,1)$ is an upper bound for the correlations themselves. Lemma \ref{lem:small_boxes} needs that the covariance matrix of a pair is non-degenerate, uniformly, and this follows from the Cram\'{e}r condition by Lemma \ref{lem:cf}. Hence Proposition \ref{prop:population} holds under the one-sided bound $\corr(W_k,W_l)\leq\rho$. In the proof of Corollary \ref{cor:absolute_maximum} the lemmas are applied to the components with arbitrary signs, and there the bound on the absolute values of the correlations is used.
\end{remark}

\subsection{Many components: proof of Proposition \ref{prop:population}}\label{sec:pf_assembly}

We now assemble the pieces. The first ingredient is a Poisson approximation for events with a finite range of dependence. It is elementary, but we include the proof, because the precise form of the error is needed.

\begin{lemma}[Rare events with finite range]\label{lem:m_dependent}
    Let $E_1,\ldots,E_d$ be events such that any two families of them are independent if their indices are separated by more than $m$. Put $p_k=\P(E_k)$ and $p_*=\max_kp_k$, and suppose that $(m+1)p_*\leq 1/8$. Then
    \begin{align}\label{eq:pf_m_dependent}
        \bigg\vert\ln\P\bigg(\bigcap_{k=1}^dE_k^{\,c}\bigg)+\sum_{k=1}^dp_k\bigg\vert\leq 4\bigg(\sum_{k=1}^dp_k^2+\sum_{\substack{l<k\\ k-l\leq m}}\Big[p_kp_l+\P\big(E_k\cap E_l\big)\Big]\bigg).
    \end{align}
    Moreover, the lower bound holds without the joint probabilities:
    \begin{align}\label{eq:pf_m_dependent_lower}
        \ln\P\bigg(\bigcap_{k=1}^dE_k^{\,c}\bigg)+\sum_{k=1}^dp_k\geq-4\bigg(\sum_{k=1}^dp_k^2+\sum_{\substack{l<k\\ k-l\leq m}}p_kp_l\bigg).
    \end{align}
\end{lemma}
\begin{proof}
    Let $F_k=\bigcap_{l\leq k}E_l^{\,c}$, with $F_k=\Omega$ for $k\leq 0$, and let $v_k=\P(E_k\mid F_{k-1})$. Then $\P(F_d)=\prod_k(1-v_k)$. We compare $v_k$ with $p_k$. For $l\leq 0$ we put $E_l=\emptyset$ and $v_l=p_l=0$, so that sums and products over $k-m\leq l<k$ extend over the preceding neighbours of $k$.

    \emph{An upper bound for $v_k$.} The event $E_k$ is independent of $F_{k-m-1}$. Hence
    \begin{align*}
        \P\big(E_k\cap F_{k-1}\big)\leq\P\big(E_k\cap F_{k-m-1}\big)=p_k\,\P\big(F_{k-m-1}\big),\qquad\frac{\P(F_{k-1})}{\P(F_{k-m-1})}=\prod_{l=k-m}^{k-1}(1-v_l).
    \end{align*}
    By induction on $k$ we see that $v_k\leq 2p_k$: if this holds for all $l<k$, the product is at least $1-2mp_*\geq 3/4$. With this information the same two relations give the sharper bound
    \begin{align*}
        v_k-p_k\leq 4\,p_k\sum_{l=k-m}^{k-1}p_l .
    \end{align*}

    \emph{A lower bound for $v_k$.} The event $E_k\cap F_{k-1}$ contains $E_k\cap F_{k-m-1}$ with the exception of the events $E_k\cap E_l\cap F_{k-m-1}$, $k-m\leq l<k$. For these $l$ the pair $(E_k,E_l)$ is independent of $F_{k-2m-1}$. A union bound yields
    \begin{align*}
        \P\big(E_k\cap F_{k-1}\big)\geq p_k\,\P\big(F_{k-m-1}\big)-\sum_{l=k-m}^{k-1}\P\big(E_k\cap E_l\big)\,\P\big(F_{k-2m-1}\big).
    \end{align*}
    The ratio $\P(F_{k-1})/\P(F_{k-2m-1})$ is a product of at most $2m$ factors $1-v_l$ and is at least $1-4mp_*\geq 1/2$. Dividing by $\P(F_{k-1})$, we obtain
    \begin{align*}
        v_k-p_k\geq-2\sum_{l=k-m}^{k-1}\P\big(E_k\cap E_l\big).
    \end{align*}

    \emph{Conclusion.} Since $v_k\leq 1/4$, we have $0\leq-\ln(1-v_k)-v_k\leq v_k^2/(2(1-v_k))\leq(8/3)\,p_k^2$. Summing over $k$ and inserting the two bounds for $v_k-p_k$ gives \eqref{eq:pf_m_dependent}. In the lower bound for $\ln\P(F_d)$ only the upper bound for $v_k-p_k$ enters, and this bound does not involve the joint probabilities. This proves \eqref{eq:pf_m_dependent_lower}.
\end{proof}

We write
\begin{align*}
    F^{(m)}=\P\bigg(\bigcap_{k=1}^d\big(E^{(m)}_k\big)^{c}\bigg)
\end{align*}
for the probability that no version of range $m$ exceeds, and $F^{(\infty)}$ for the corresponding probability of the original clipped observations. The proof of Proposition \ref{prop:population} on the window has three steps: we compare $F^{(m_1)}$ with $G_s(x)$, then $F^{(m_{j+1})}$ with $F^{(m_j)}$, and finally $F^{(\infty)}$ with $F^{(m_J)}$. Throughout, $x$ satisfies \eqref{eq:pf_window}.

\subsubsection*{Step 1: The shortest range}
We claim that
\begin{align}\label{eq:pf_initial}
    \big\vert F^{(m_1)}-G_s(x)\big\vert\leq C\big(w^{s+1}+\mathcal{D}_n+\nu_nL^C\big)+o\big(d^{-1}\big).
\end{align}
The events $E^{(m_1)}_k$ satisfy the assumption of Lemma \ref{lem:m_dependent} with $m=2m_1$. Their probabilities are $\pi_k\leq C(\psi_k+n^{-A})$, by Proposition \ref{prop:marginal} and Lemma \ref{lem:window}, and $m_1(\psi_*+n^{-A})=o(1)$ by \eqref{eq:pf_window_size} and \eqref{eq:pf_ranges}. We bound the right-hand side of \eqref{eq:pf_m_dependent}. The squares and the products contribute at most $C(z\,m_1\psi_*+d^2n^{-A})$. For the joint probabilities we combine Lemma \ref{lem:pair} with Lemma \ref{lem:pair_sum}, which gives the bound $Cz(m_1\psi_*+\mathcal{D}_nz^{ar})+Cd^2n^{-A}$. Finally, Proposition \ref{prop:marginal} relates the sum of the probabilities to the exponent of $G_s$:
\begin{align*}
    \sum_{k=1}^d\pi_k=z-\sum_{k=1}^d\gamma_k(x)+O\Big(z\big(w^{s+1}+\nu_nL^C\big)+d\,n^{-A}\Big).
\end{align*}
Altogether,
\begin{align}\label{eq:pf_initial_log}
    \Big\vert\ln F^{(m_1)}-\ln G_s(x)\Big\vert\leq C\,z\,\Big(w^{s+1}+\nu_nL^C+m_1\psi_*+\mathcal{D}_n\,z^{ar}\Big)+C\,d^2n^{-A}.
\end{align}
The right-hand side tends to zero, uniformly on the window, because $z\leq CL$. Moreover $G_s(x)\leq e^{-z/2}$, since $\vert\sum_k\gamma_k(x)\vert\leq Cwz$ by Lemma \ref{lem:window}. We exponentiate. The difference $F^{(m_1)}-G_s(x)$ is at most $Ce^{-z/2}$ times the right-hand side of \eqref{eq:pf_initial_log}, and the factor $e^{-z/2}$ absorbs the powers of $z$. By \eqref{eq:pf_window_size} we have $z\,\psi_*e^{-z/2}\leq Cd^{-a}$. Hence
\begin{align*}
    \big\vert F^{(m_1)}-G_s(x)\big\vert\leq C\big(w^{s+1}+\mathcal{D}_n+\nu_nL^C+m_1d^{-a}\big)+C\,d^2n^{-A}.
\end{align*}
By \eqref{eq:pf_ranges} the term $m_1d^{-a}$ is $O(n^{\gamma-\beta a})$, which is $O(n^{-\theta_0-c})$ and therefore negligible. This proves \eqref{eq:pf_initial}.

\subsubsection*{Step 2: From one range to the next}
Let $m=m_j$ and $M=m_{j+1}$ with $1\leq j<J$. We claim that
\begin{align}\label{eq:pf_successive}
    \big\vert F^{(M)}-F^{(m)}\big\vert\leq C\,L^{3/2}m^{-\alpha}\,z\,\Big(M\psi_*+\mathcal{D}_n\,z^{ar}\Big)+C\,\nu_nL^C+o\big(d^{-1}\big).
\end{align}
We change the range of the components from $m$ to $M$ one at a time. Consider the step in which the $k$-th component is changed. Let $E^*_l$, $l\neq k$, denote the exceedances of the other components in their current versions, and put
\begin{align*}
    D=\1_{E^{(m)}_k}-\1_{E^{(M)}_k},\qquad B_{\mathrm{far}}=\prod_{\vert l-k\vert>2M}\1_{(E^*_l)^c},\qquad B_{\mathrm{near}}=\prod_{0<\vert l-k\vert\leq 2M}\1_{(E^*_l)^c} .
\end{align*}
The step changes the probability that no component exceeds by $\E[D\,B_{\mathrm{far}}B_{\mathrm{near}}]$. Now the two versions of the $k$-th component are, jointly, independent of all components at a distance larger than $2M$, since all ranges involved are at most $M$. Moreover $\E D=0$, because the two versions have the same law. Consequently
\begin{align*}
    \E\big[D\,B_{\mathrm{far}}\big]=\E[D]\ \E[B_{\mathrm{far}}]=0 .
\end{align*}
This is the cancellation that was announced in Section \ref{sec:proof_overview}. It leaves us with
\begin{align}\label{eq:pf_exchange}
    \Big\vert\E\big[D\,B_{\mathrm{far}}B_{\mathrm{near}}\big]\Big\vert=\Big\vert\E\big[D\,B_{\mathrm{far}}(B_{\mathrm{near}}-1)\big]\Big\vert\leq\P\bigg(D\neq 0,\ \bigcup_{0<\vert l-k\vert\leq 2M}E^*_l\bigg).
\end{align}
The event on the right-hand side requires a switch of the $k$-th component \emph{and} an exceedance of a neighbour. We first remove the bad switches. By Lemma \ref{lem:switch} their probabilities, summed over $k$, are at most $C\nu_nL^C+o(d^{-1})$. It is important that this is done before the union bound over the neighbours: a rare large observation is charged once for its component and not once for each neighbour. On a good switch the exceeding version of the $k$-th component lies in the strip \eqref{eq:pf_strip}. We apply Lemma \ref{lem:strip} to this version and to each neighbour, whose range is $m$ or $M$. The failure of the good events of the neighbours contributes $O(d^2n^{-A})$. Summing \eqref{eq:pf_strip_pair} over $k$ and over the neighbours by means of Lemma \ref{lem:pair_sum}, we arrive at \eqref{eq:pf_successive}. Note that the argument needs no independence among the neighbouring components.

It remains to check that the first term on the right-hand side of \eqref{eq:pf_successive} is negligible. Here no factor $e^{-z/2}$ is available, and we simply use $z\leq CL$. By \eqref{eq:pf_window_size}, the definition of the ranges and $j\leq J$,
\begin{align*}
    M\,m^{-\alpha}\,\psi_*\leq L^C\,n^{\gamma+(1-\alpha)j\gamma-\beta a}\leq L^C\,n^{\gamma-\beta a\min\lbrace 1,\alpha\rbrace},
\end{align*}
and the exponent is smaller than $-\theta_0$ by \eqref{eq:pf_ranges}. Furthermore $m^{-\alpha}\leq n^{-\alpha\gamma}$, so that the term with $\mathcal{D}_n$ is at most $L^Cn^{-\alpha\gamma}\mathcal{D}_n$. Since the number $J$ of steps is fixed, we conclude that
\begin{align}\label{eq:pf_ladder}
    \big\vert F^{(m_J)}-F^{(m_1)}\big\vert\leq C\big(n^{-\theta_0-c}+n^{-c}\,\mathcal{D}_n+\nu_nL^C\big)+o\big(d^{-1}\big).
\end{align}

\subsubsection*{Step 3: From the longest range to the original components}
For the last comparison no cancellation is needed. The events that no component exceeds, for the versions of range $m_J$ and for the original clipped observations, can differ only if some component switches. A bad switch is covered by Lemma \ref{lem:switch}. A good switch puts one of the two versions into its strip, and by the second assertion of Lemma \ref{lem:strip} this has probability at most $CL^{3/2}m_J^{-\alpha}\psi_k$. Summing over $k$, we obtain
\begin{align}\label{eq:pf_final_range}
    \big\vert F^{(\infty)}-F^{(m_J)}\big\vert\leq C\,L^{3/2}\,m_J^{-\alpha}\,z+C\,\nu_nL^C+o\big(d^{-1}\big).
\end{align}
Since $m_J^{-\alpha}\leq n^{-\alpha\beta a}$ and $\alpha\beta a>\theta_0$ by \eqref{eq:pf_alpha}, the first term is $O(n^{-\theta_0-c})$.

\subsubsection*{Conclusion on the window}
We combine Lemma \ref{lem:truncation} with \eqref{eq:pf_initial}, \eqref{eq:pf_ladder} and \eqref{eq:pf_final_range}. Recall that $\nu_nL^C$ is $o(d^{-1})$ in case (S) and at most $J_n$ in case (T), that $d^{-1}=o(\mathcal{D}_n)$, and that terms of the order $n^{-\theta_0-c}$ are negligible. This proves \eqref{eq:pf_main} for all $x$ in the window \eqref{eq:pf_window}.

\subsubsection*{The two tails}
Let $x_{-}<x_{+}$ be the two ends of the window, that is, $z=K\ln(n)$ at $x_-$ and $z=n^{-K}$ at $x_+$. Both distribution functions in \eqref{eq:pf_main} are close to zero to the left of $x_-$ and close to one to the right of $x_+$.

\emph{The lower tail.} At $x_-$ the sum of the corrections is $O(w\ln(n))=o(1)$, so that $G_s(x_-)\leq 2n^{-K}$. For $x<x_-$ the correction is switched off, and $G_s(x)=e^{-z}\leq n^{-K}$. The distribution function of the maximum is monotone, and by \eqref{eq:pf_main} at $x_-$ it is at most $2n^{-K}$ plus the error bound there. We conclude that \eqref{eq:pf_main} holds for all $x<x_-$.

\emph{The upper tail.} The term of order $j$ of $\gamma_k$ is bounded by $Cn^{-j/2}(1+t_k^{3j-1})\phi(t_k)$, and this bound is decreasing in $x$ for $x\geq x_+$. At $x_+$ its sum over $k$ and $j$ is at most $Cwz=Cwn^{-K}$, by Lemma \ref{lem:window}. Therefore, $\vert 1-G_s(x)\vert\leq Cn^{-K}$ for all $x\geq x_+$. By monotonicity and \eqref{eq:pf_main} at $x_+$ the same holds for the distribution function of the maximum, up to the error bound. This completes the proof of \eqref{eq:pf_main}.

\subsubsection*{The one-sided bound}
We prove \eqref{eq:pf_one_sided}. We have to inspect where the dependence term $\mathcal{D}_n$ entered the proof, and with which sign.

In Step 1 it entered through the joint probabilities in Lemma \ref{lem:m_dependent}. For the lower bound we use \eqref{eq:pf_m_dependent_lower} instead of \eqref{eq:pf_m_dependent}. Then the lower bound in \eqref{eq:pf_initial_log} holds without the term $\mathcal{D}_nz^{ar}$, and we obtain
\begin{align*}
    F^{(m_1)}-G_s(x)\geq-C\big(w^{s+1}+\nu_nL^C+m_1d^{-a}\big)-C\,d^2n^{-A}.
\end{align*}
In Step 2 the dependence term carries the factor $n^{-c}$, see \eqref{eq:pf_ladder}. All other terms of Steps 2 and 3 and the cost of the truncation are of the order $n^{-\theta_0-c}$, $o(d^{-1})$ or $J_n$. It remains to express the first two in terms of the right-hand side of \eqref{eq:pf_one_sided}. If $\theta_0=K$, then $n^{-\theta_0-c}\leq w^{s+1}$. If $\theta_0=\beta ar$, then $n^{-\theta_0-c}\leq Cn^{-c/2}\mathcal{D}_n$. Moreover $d^{-1}\leq d^{-(1-r)}\cdot d^{-ar}$, which is at most $n^{-c}\mathcal{D}_n$ for a suitable $c>0$. This proves \eqref{eq:pf_one_sided} on the window. The two tails are treated as before.

The proof of Proposition \ref{prop:population} is complete. \hfill$\square$

\begin{remark}[Independent components]\label{rem:pf_independent}
    If the components of $\textbf{W}$ are independent, neither the coupling nor the bounds for pairs are needed. Lemma \ref{lem:m_dependent} with $m=0$, applied to the clipped exceedances, gives
    \begin{align*}
        \bigg\vert\ln\P\bigg(\bigcap_{k=1}^dE_k^{\,c}\bigg)+\sum_{k=1}^d\pi_k\bigg\vert\leq 4\sum_{k=1}^d\pi_k^2\leq C\big(z\,\psi_*+d\,n^{-A}\big).
    \end{align*}
    Together with Lemma \ref{lem:truncation} and Proposition \ref{prop:marginal} this proves \eqref{eq:pf_main} with $d^{-a}L^{-(1-a)/2}$ in place of $\mathcal{D}_n$. Only the Cram\'{e}r condition for single components is used.
\end{remark}

\subsection{Proofs of the theorems and of the corollaries}\label{sec:pf_conclusion}

Proposition \ref{prop:population} is a statement about the approximation $G_s$, which carries a cut-off. We now pass to the approximations of Section \ref{sec:edgeworth_expansion}.

\begin{lemma}[Removing the cut-off]\label{lem:cutoff}
    For all $x\in\R$,
    \begin{align*}
        \bigg\vert\exp\bigg(-z+\sum_{k=1}^d\gamma_k(x)\bigg)-G_s(x)\bigg\vert\leq C\,n^{-K},
    \end{align*}
    and the same bound holds if the sum of the corrections is set to zero for $z<n^{-K}$.
\end{lemma}
\begin{proof}
    The two functions differ only for $z>K\ln(n)$. We first show that $\vert\sum_k\gamma_k(x)\vert\leq Cwz$ for all $x$ with $z\geq n^{-K}$. For $c\sqrt{L}\leq t_k\leq C\sqrt{L}$ this is Lemma \ref{lem:window}, and its proof applies whenever $1\leq t_k\leq C\sqrt{L}$. For $t_k\leq 1$ we have $\psi_k\geq\Psi(1)$, and the corrections are bounded by $Cn^{-1/2}$, because the functions $t\mapsto t^{3j-1}\phi(t)$ are bounded. Finally $z\geq n^{-K}$ implies $t_k\leq C\sqrt{L}$ for all $k$. Now let $z>K\ln(n)$. Then $G_s(x)=e^{-z}\leq n^{-K}$ and
    \begin{align*}
        \exp\bigg(-z+\sum_{k=1}^d\gamma_k(x)\bigg)\leq\exp\big(-z(1-Cw)\big)\leq 2\,n^{-K}.
    \end{align*}
    This proves the first assertion. The second one was shown in the paragraph on the upper tail in Section \ref{sec:pf_assembly}.
\end{proof}

\begin{proof}[Proof of Theorems \ref{thm:edgeworth_exp} and \ref{thm:edgeworth_exp_self_norm}]
    In case (S) the sum of the corrections $\gamma_k$ is $\Tilde{A}_s$, and in case (T) it is $\Tilde{B}_s$. The theorems follow from Proposition \ref{prop:population} and Lemma \ref{lem:cutoff}, since $n^{-K}\leq w^{s+1}$. By the second assertion of the lemma, they also hold with $A_s$ and $B_s$ from \eqref{eq:def_A_s} and \eqref{eq:def_B_s}.
\end{proof}

\begin{proof}[Proof of Corollary \ref{cor:one_sided}]
    This is \eqref{eq:pf_one_sided} together with Lemma \ref{lem:cutoff}. The factor $L^{-(1-ar)/2}\leq 1$ of $\mathcal{D}_n$ has been dropped.
\end{proof}

\begin{proof}[Proof of Corollary \ref{cor:absolute_maximum}]
    We repeat the proof of Proposition \ref{prop:population} with the events $\lbrace\vert U_k\vert>x\rbrace$, $x>0$, in place of $\lbrace U_k>x\rbrace$, and correspondingly with the two-sided clipped exceedances $E_k=E_k^{+}\cup E_k^{-}$, where $E_k^{+}$ is the clipped exceedance of Section \ref{sec:pf_truncation} and $E_k^{-}$ is the same event for the observations with the opposite sign. Three observations show that the argument goes through.

    \emph{Signs.} For every choice of signs $\varsigma\in\lbrace-1,1\rbrace^d$ the vector $(\varsigma_kW_k)_{1\leq k\leq d}$ satisfies the assumptions with the same constants. Indeed, the absolute moments, the variances and the dependence measure do not change, the correlations change at most their sign, and the characteristic functions in the Cram\'{e}r conditions are evaluated at a vector with some coordinates of the opposite sign. The statistics of this vector are $\varsigma_kU_k$. Hence every estimate of the proof that concerns one or two components holds for all choices of signs. This applies to Lemmas \ref{lem:exceptional} and \ref{lem:switch}, to Proposition \ref{prop:marginal} and to Lemmas \ref{lem:pair} and \ref{lem:strip}.

    \emph{One component.} By Proposition \ref{prop:marginal} for $W_k$ and for $-W_k$,
    \begin{align*}
        \P(E_k)=2\psi_k-\gamma_k(x)-\gamma_k^{-}(x)+O\Big(\psi_k\big(w^{s+1}+\nu_nL^C\big)+n^{-A}\Big),
    \end{align*}
    where $\gamma_k^{-}$ is the correction term of $-W_k$. The polynomial of order $j$ of $-W_k$ is $(-1)^j$ times that of $W_k$. For normalized sums this is seen from \eqref{def:P_r_sums}, where every monomial of order $j$ is a product of cumulants whose orders add up to a number of the parity of $j$. For self-normalized sums the cumulants of order $l$ of $-T_{n,k}$ are $(-1)^l$ times those of $T_{n,k}$, and by \eqref{eq:edgeworth_expanison_construction_2} the polynomial of order $j$ contains only products in which the orders of the cumulants add up to a number of the parity of $j$. As a consequence, $\gamma_k+\gamma_k^{-}$ is twice the sum of the terms of even order of $\gamma_k$, and $\exp(-\sum_k\P(E_k))$ is the approximation of the corollary, up to the stated errors.

    \emph{Two and many components.} Lemma \ref{lem:m_dependent} holds for arbitrary events and applies to the events $E_k$. For $k\neq l$ the probability $\P(E_k\cap E_l)$ is at most the sum of the four probabilities $\P(E_k^{\pm}\cap E_l^{\pm})$, each of which is bounded by Lemma \ref{lem:pair} for the corresponding signs. In Step 2 the difference of the indicators is $D=D^{+}+D^{-}$, where $D^{\pm}$ are the differences of the indicators of $E_k^{\pm}$ at the two ranges. The two versions of $U_k$ have the same law, so that $\E[D\,B_{\mathrm{far}}]=0$ and \eqref{eq:pf_exchange} holds. Since $D\neq 0$ implies $D^{+}\neq 0$ or $D^{-}\neq 0$, the right-hand side of \eqref{eq:pf_exchange} is at most the sum, over the four combinations of signs, of the probabilities that $E_k^{\pm}$ switches and that some neighbour is in $E_l^{*,\pm}$. Each of these is bounded as before.

    Consequently all bounds of the proof hold with $2z$ in place of $z$ and with constants that are larger by a factor of at most four. This proves the corollary on the window $n^{-K}\leq 2z\leq K\ln(n)$. For $x\geq 0$ the distribution function of the maximum of the absolute values is monotone, and the two tails and the cut-off are treated as above.
\end{proof}

\section{Proofs for the estimated corrections}\label{sec:proofs_estimated}

This section contains the proofs of Theorem \ref{thm:empirical_bootstrap_paper}, of its variants in Remarks \ref{rem:variants} and \ref{rem:unequal_third_fourth_moments}, and of Theorem \ref{thm:unknown_means}. We keep the notation of Section \ref{sec:proof_of_Theorem_edgworth}, in particular $w=L^{3/2}n^{-1/2}$, $K=(s+1)/2$ and $z=d\,\Psi(x)$. Throughout, Assumption \ref{ass:self-norm} holds with $p>s+3$, and we write
\begin{align*}
    R_s=w^{s+1}+\frac{d^{-r}}{L^{(1-r)/2}}
\end{align*}
for the error bound of Theorem \ref{thm:edgeworth_exp_self_norm} in this case. The variances of the components agree, and we denote their common value by $\sigma^2$. As before, $Y_{i,k}=X_{i,k}/\sigma$, and $\mu_l=\E Y_k^l$ are the standardized moments.

The argument has three parts. First we show that the pooled moments are close to their targets with high probability (Section \ref{sec:pf_pooled}). The required accuracy depends on the order of the moment: the moment of order $l$ enters the correction term with a factor of the size $w^{l-2}$, and the total error has to be below $w^{s+1}$. Next we translate the errors of the moments into an error of the approximation (Section \ref{sec:pf_fitted}). Finally we derive the coverage of the critical values by a sandwich argument, which needs no sample splitting (Section \ref{sec:pf_coverage}). The first part requires a tail bound for sums over the whole array of observations, which we provide first.

\subsection{Two inequalities for sums over the components}\label{sec:pf_inequalities}

Both inequalities concern random variables that depend on a sequence of independent innovations in the manner of Section \ref{sec:spatial_dependence}. Let $Z_k=g_k\big((\epsilon_{k+j})_{j\in\Z}\big)$, $1\leq k\leq d$, be centred random variables with finite moments of order $q\geq 2$. As in Section \ref{sec:spatial_dependence}, let
\begin{align*}
    \omega_q(j)=\sup_{k}\big\Vert Z_k-Z_k^{(k+j)}\big\Vert_q,
\end{align*}
where $Z_k^{(k+j)}$ is $Z_k$ with the innovation at the position $k+j$ replaced by an independent copy.

\begin{lemma}[Weighted sums over the components]\label{lem:component_sums}
    For all real numbers $c_1,\ldots,c_d$,
    \begin{align*}
        \bigg\Vert\sum_{k=1}^dc_kZ_k\bigg\Vert_q\leq C_q\,\bigg(\sum_{k=1}^dc_k^2\bigg)^{1/2}\sum_{j\in\Z}\omega_q(j).
    \end{align*}
\end{lemma}
\begin{proof}
    Write $S=\sum_kc_kZ_k$, and let $\mathcal{F}_l$ be the $\sigma$-field generated by the innovations at the positions up to $l$. We decompose $S$ into the martingale differences $D_l=\E[S\mid\mathcal{F}_l]-\E[S\mid\mathcal{F}_{l-1}]$, $l\in\Z$. Let $S^{(l)}$ be the sum $S$ with the innovation at the position $l$ replaced by an independent copy. Then $\E[S^{(l)}\mid\mathcal{F}_l]=\E[S\mid\mathcal{F}_{l-1}]$, so that $D_l=\E[S-S^{(l)}\mid\mathcal{F}_l]$. Jensen's inequality and the triangle inequality give $\Vert D_l\Vert_q\leq\sum_k\vert c_k\vert\,\omega_q(l-k)$. Burkholder's inequality yields
    \begin{align*}
        \bigg\Vert\sum_{k=1}^dc_kZ_k\bigg\Vert_q\leq C_q\,\bigg(\sum_{l\in\Z}\Big(\sum_{k=1}^d\vert c_k\vert\,\omega_q(l-k)\Big)^2\bigg)^{1/2},
    \end{align*}
    and the right-hand side is at most $C_q(\sum_kc_k^2)^{1/2}\sum_j\omega_q(j)$, by Young's inequality for convolutions.
\end{proof}

The second inequality is a tail bound of Nagaev type for a sum over all observations and all components. It is the version for arrays, and for two-sided dependence, of the inequalities of \cite{liu_xiao_wu_2013} and \cite{wu_wu_2016} for causal processes. We measure the decay of the dependence by
\begin{align*}
    \Vert\omega\Vert_{q,\alpha'}=\sup_{M\geq 0}\,(1+M)^{\alpha'}\sum_{\vert j\vert\geq M}\omega_q(j),\qquad\alpha'>0 .
\end{align*}

\begin{lemma}[A Nagaev-type inequality for arrays]\label{lem:nagaev}
    Let $(Z_{i,k})_{1\leq k\leq d}$, $1\leq i\leq n$, be independent copies of $(Z_k)_{1\leq k\leq d}$. Let $q>2$, $\alpha_q>1/2-1/q$ and $\alpha_2>0$. Then, for all $y>0$,
    \begin{align}\label{eq:pf_nagaev}
        \P\bigg(\Big\vert\sum_{i=1}^n\sum_{k=1}^dZ_{i,k}\Big\vert\geq y\bigg)\leq C\,\frac{nd\,\Vert\omega\Vert_{q,\alpha_q}^{\,q}}{y^q}+C\exp\bigg(-\frac{c\,y^2}{nd\,\Vert\omega\Vert_{2,\alpha_2}^{\,2}}\bigg),
    \end{align}
    where $C$ and $c$ depend only on $q$, $\alpha_q$ and $\alpha_2$.
\end{lemma}

The bound has the form of the classical inequality of Fuk and Nagaev for a sum of $nd$ independent random variables. The condition $\alpha_q>1/2-1/q$ is what makes the dependence between the components invisible in the polynomial term.

\begin{proof}
    We follow the proof for causal processes. The idea is to split each $Z_k$ according to the distance of the innovations on which it depends, and to treat each distance by a blocking argument.

    \emph{Step 1: Lag increments.} Fix an observation and a component $k$. We reveal the innovations in the order $k,k+1,k-1,k+2,k-2,\ldots$ of their positions, and we let $I_{k,j}$ be the increment of the conditional expectation of $Z_k$ at the moment when the position $k+j$ is revealed. Then $Z_k=\sum_{j\in\Z}I_{k,j}$, and $\Vert I_{k,j}\Vert_\iota\leq\omega_\iota(j)$ for $\iota\in\lbrace 2,q\rbrace$ by Jensen's inequality. The following observation is the only point where the two-sided dependence requires a change. Fix $j>0$. The variable $I_{k,j}$ is a function of the innovations at the positions up to $k+j$, and its conditional expectation given the innovations at the positions below $k+j$ vanishes. Therefore, $(I_{k,j})_{k}$ is a sequence of martingale differences. For $j<0$ it is a sequence of reverse martingale differences, and for $j=0$ the variables are independent. By Burkholder's inequality and the triangle inequality, for every set $\mathcal{C}$ of components and every set $\mathcal{J}$ of lags,
    \begin{align}\label{eq:pf_nagaev_blocks}
        \bigg\Vert\sum_{k\in\mathcal{C}}\sum_{j\in\mathcal{J}}I_{k,j}\bigg\Vert_\iota\leq C_\iota\,\vert\mathcal{C}\vert^{1/2}\sum_{j\in\mathcal{J}}\omega_\iota(j).
    \end{align}

    \emph{Step 2: Levels and blocks.} Let $2^{J_d}\leq d<2^{J_d+1}$. In each observation we write
    \begin{align*}
        \sum_{k=1}^dZ_k=V_0+V_1+\dots+V_{J_d}+V_\infty,
    \end{align*}
    where $V_0$ collects the lags $\vert j\vert\leq 1$, $V_l$ the lags $2^{l-1}<\vert j\vert\leq 2^{l}$, and $V_\infty$ the lags $\vert j\vert>2^{J_d}$. The summands of $V_l$ depend only on the innovations within the distance $2^{l}$ of their component. We cut the components into consecutive blocks of length $2^{l+1}+1$. Then the sums over the blocks with odd numbers are independent, and so are the sums over the blocks with even numbers; both are also independent across the observations. By \eqref{eq:pf_nagaev_blocks} the sum over a block has an $L^\iota$ norm of at most $C2^{l/2}\,2^{-l\alpha_\iota}\Vert\omega\Vert_{\iota,\alpha_\iota}$. There are at most $n(d2^{-l}+1)$ blocks. The inequality of Fuk and Nagaev for independent random variables gives, for $y'>0$,
    \begin{align*}
        \P\bigg(\Big\vert\sum_{i=1}^nV_{l,i}\Big\vert\geq 2y'\bigg)\leq C\,\frac{nd\,2^{l(q/2-1-\alpha_qq)}\,\Vert\omega\Vert_{q,\alpha_q}^{\,q}}{y'^{\,q}}+4\exp\bigg(-\frac{c\,y'^{\,2}\,2^{2l\alpha_2}}{nd\,\Vert\omega\Vert_{2,\alpha_2}^{\,2}}\bigg).
    \end{align*}

    \emph{Step 3: Summation over the levels.} Fix $\varsigma$ with $0<\varsigma<\min\lbrace\alpha_q-1/2+1/q,\ \alpha_2\rbrace$, and apply the last bound with $y'=y_l=c_\varsigma2^{-\varsigma l}y$, where $c_\varsigma$ is so small that $2\sum_ly_l\leq y/2$. The polynomial terms then form a convergent geometric series, because $q/2-1-\alpha_qq+\varsigma q<0$, and their sum is at most the first term of \eqref{eq:pf_nagaev}. The exponents of the exponential terms grow geometrically in $l$, and their sum is at most the second term of \eqref{eq:pf_nagaev}.

    \emph{Step 4: The remainder.} By \eqref{eq:pf_nagaev_blocks} with $\mathcal{C}=\lbrace 1,\ldots,d\rbrace$ we have $\Vert V_\infty\Vert_\iota\leq Cd^{1/2-\alpha_\iota}\Vert\omega\Vert_{\iota,\alpha_\iota}$. The variables $V_{\infty,i}$ are independent. The inequality of Fuk and Nagaev gives the polynomial term $n\,d^{q/2-\alpha_qq}\Vert\omega\Vert_{q,\alpha_q}^{\,q}/y^q$, which is at most the first term of \eqref{eq:pf_nagaev} because $\alpha_q>1/2-1/q$, and an exponential term that is smaller than the second one.
\end{proof}

\subsection{Concentration of the pooled moments}\label{sec:pf_pooled}

We turn to the clipped pooled moments \eqref{eq:clipped_pooled_moments}. The accuracy that we need for the moment of order $l$ is $w^{a_l}$, where
\begin{align}\label{eq:pf_tolerances}
    a_2=a_3=s,\qquad a_l=s+3-l\quad\text{for }4\leq l\leq s+2 .
\end{align}

\begin{lemma}[Pooled moments]\label{lem:pooled_moments}
    Under the assumptions of Theorem \ref{thm:empirical_bootstrap_paper} there is an event of probability at least $1-Cn^{-K}$ on which
    \begin{align}\label{eq:pf_pooled}
        \Big\vert\frac{\hat{\sigma}^2}{\sigma^2}-1\Big\vert\leq w^{s}\qquad\text{and}\qquad\Big\vert\frac{\hat{M}_l}{\sigma^{l}}-\mu_l\Big\vert\leq w^{a_l},\quad 3\leq l\leq s+2 .
    \end{align}
\end{lemma}

The three conditions of the theorem on $b$ and $\beta$ correspond to the three sources of error. Clipping introduces a bias, which is small if the level is high. The fluctuation of the pooled sum has a Gaussian part, which is small if the dimension is large, and a part that is due to large entries, which is small if the level is low or the dimension is large.

\begin{proof}
    \emph{Step 1: The clipping level.} The level $\hat{\vartheta}$ depends on the data through $\hat{\sigma}_0$. We show that it takes one of at most three deterministic values, outside an event of probability $Cn^{-K}$. The sums $\xi_i=d^{-1/2}\sum_k(Y_{i,k}^2-1)$, $1\leq i\leq n$, are independent, and they are bounded in $L^{p/2}$. This follows from Lemma \ref{lem:component_sums} with $q=p/2$, since $\Vert Y^2-(Y')^2\Vert_{p/2}\leq\Vert Y-Y'\Vert_p\,\Vert Y+Y'\Vert_p$ for any two random variables. The inequality of Fuk and Nagaev gives
    \begin{align*}
        \P\Big(\Big\vert\frac{\hat{\sigma}_0^2}{\sigma^2}-1\Big\vert>\frac{1}{2}\Big)=\P\bigg(\Big\vert\sum_{i=1}^n\xi_i\Big\vert>\frac{n\sqrt{d}}{2}\bigg)\leq C\,n^{1-p/2}d^{-p/4}+e^{-cnd}\leq C\,n^{-K},
    \end{align*}
    where the last step uses $p>s+3$. On the complement, $\hat{\vartheta}$ is one of at most three powers of two, each of which lies between $\sigma n^{b}/2$ and $3\sigma n^{b}$. It suffices to prove \eqref{eq:pf_pooled} for each of these values. We fix one of them, write $\vartheta_n$ for its ratio to $\sigma$, and put $\tilde{Y}=\mathrm{clip}(Y,\vartheta_n)$. Thus $n^{b}/2\leq\vartheta_n\leq 3n^{b}$.

    \emph{Step 2: Bias.} For $2\leq l\leq s+2$,
    \begin{align*}
        \big\vert\E\tilde{Y}^{l}-\mu_l\big\vert\leq 2\,\E\big[\vert Y\vert^{l};\ \vert Y\vert>\vartheta_n\big]\leq C\,\vartheta_n^{\,l-p}.
    \end{align*}

    \emph{Step 3: Dependence of the clipped powers.} Let $Y'$ be the variable $Y$ with one innovation replaced by an independent copy. For $2\leq\iota\leq p$ H\"{o}lder's inequality and the bound $\E\vert\tilde{Y}\vert^{m}\leq C\vartheta_n^{(m-p)_+}$ give
    \begin{align*}
        \big\Vert\tilde{Y}^{l}-(\tilde{Y}')^{l}\big\Vert_\iota\leq l\,\Vert Y-Y'\Vert_p\ \Big\Vert\vert\tilde{Y}\vert^{l-1}+\vert\tilde{Y}'\vert^{l-1}\Big\Vert_{p\iota/(p-\iota)}\leq C\,\vartheta_n^{(l-p/\iota)_+}\,\Vert Y-Y'\Vert_p .
    \end{align*}
    For $\iota=p$ the second norm is the supremum norm. Hence the centred variables $Z_{i,k}=\tilde{Y}_{i,k}^{l}-\E\tilde{Y}_{i,k}^{l}$ satisfy, by \ref{T6},
    \begin{align*}
        \Vert\omega\Vert_{p,\alpha}\leq C\,\vartheta_n^{\,l-1}\qquad\text{and}\qquad\Vert\omega\Vert_{2,\alpha}\leq C\,\vartheta_n^{(l-p/2)_+}.
    \end{align*}

    \emph{Step 4: The tail bound.} We apply Lemma \ref{lem:nagaev} with $q=p$ and $\alpha_q=\alpha_2=\alpha$, which is admissible because $\alpha>1/2-1/p$. For the pooled moment $\tilde{M}_l$ with the level $\sigma\vartheta_n$ and for $y>0$ we obtain
    \begin{align}\label{eq:pf_pooled_tail}
        \P\Big(\big\vert\tilde{M}_l-\E\tilde{M}_l\big\vert>y\,\sigma^{l}\Big)\leq C\,(nd)^{1-p}\,\vartheta_n^{\,p(l-1)}\,y^{-p}+C\exp\Big(-c\,nd\,y^2\,\vartheta_n^{-(2l-p)_+}\Big).
    \end{align}

    \emph{Step 5: The three requirements.} We need that the bias is at most $w^{a_l}/2$ and that the right-hand side of \eqref{eq:pf_pooled_tail} is at most $Cn^{-K}$ for $y=w^{a_l}/2$. Since $\vartheta_n\asymp n^{b}$, $d\asymp n^{\beta}$ and $w\geq n^{-1/2}$, it suffices to compare the exponents of $n$; the powers of $L$ in $w$ only help. The requirements are
    \begin{align*}
        b\geq\frac{a_l}{2(p-l)},\qquad\beta\geq a_l-1+b\,(2l-p)_+,\qquad\beta\geq\frac{K+1-p+p\,a_l/2+p\,b\,(l-1)}{p-1},
    \end{align*}
    for the bias, for the exponential term and for the polynomial term, respectively. The first right-hand side is largest for $l=3$, because $p>s+3$. The other two are decreasing in $l\geq 3$, because $b<1/2$, and for $l=2$ they are smaller than for $l=3$. For $l=3$ the three requirements are $b\geq s/(2(p-3))$ and the two entries of condition \eqref{eq:condition_beta_moment_matching}. This proves \eqref{eq:pf_pooled}.
\end{proof}

\subsection{From the moments to the approximation}\label{sec:pf_fitted}

Let $G_s(x)=\exp(-z+B_s(x))$ and $\hat{G}_s(x)=\exp(-z+\hat{B}_s(x))$ be the approximation of Theorem \ref{thm:edgeworth_exp_self_norm} and its estimated version, both with the cut-off of \eqref{eq:def_B_s}.

\begin{lemma}[The estimated approximation]\label{lem:fitted}
    On the event of Lemma \ref{lem:pooled_moments},
    \begin{align}\label{eq:pf_fitted}
        \sup_{x\in\R}\big\vert\hat{G}_s(x)-G_s(x)\big\vert\leq C\,w^{s+1}.
    \end{align}
\end{lemma}
\begin{proof}
    Outside the window $n^{-K}\leq z\leq K\ln(n)$ both corrections vanish. Let $x$ be in the window.

    \emph{The coefficients.} The term of order $n^{-j/2}$ of the correction is $d\,n^{-j/2}\phi(x)$ times a polynomial in $x$ of degree $3j-1$. Each of its coefficients is a linear combination of products $\prod_i\mu_{l_i}$ of standardized moments, and the orders of the moments in a product satisfy $\sum_i(l_i-2)\leq j$. The estimated coefficients are the same combinations of the $\hat{\mu}_l=\hat{M}_l/\hat{\sigma}^{l}$. On the event of Lemma \ref{lem:pooled_moments}, $\hat{\sigma}/\sigma$ is within $w^{s}$ of one, and therefore
    \begin{align*}
        w^{l-2}\,\vert\hat{\mu}_l-\mu_l\vert\leq C\,w^{l-2}\big(w^{a_l}+w^{s}\big)\leq C\,w^{s+1},\qquad 3\leq l\leq s+2,
    \end{align*}
    by the definition \eqref{eq:pf_tolerances} of the exponents $a_l$. We distribute the factor $w^{j}$ over the factors of a product: each moment $\mu_{l_i}$ receives $w^{l_i-2}$, and what remains is a non-negative power of $w$. The quantities $w^{l-2}\mu_l$ are bounded. Replacing the moments by their estimates one factor at a time, we see that $w^{j}$ times the error of each coefficient of order $j$ is at most $Cw^{s+1}$.

    \emph{The approximation.} On the window, $d\,n^{-j/2}\phi(x)(1+x^{3j-1})\leq C\,z\,w^{j}$ by Lemma \ref{lem:window}. Therefore, $\vert\hat{B}_s(x)-B_s(x)\vert\leq C\,z\,w^{s+1}$, which tends to zero. Since $G_s(x)\leq e^{-z/2}$, the two approximations differ by at most $Cze^{-z/2}w^{s+1}\leq Cw^{s+1}$.
\end{proof}

\begin{proof}[Proof of the first statement of Theorem \ref{thm:empirical_bootstrap_paper}]
    By Theorem \ref{thm:edgeworth_exp_self_norm} in the version with the cut-off, see Section \ref{sec:pf_conclusion}, the distribution function of the maximum is within $CR_s$ of $G_s$. The claim follows from Lemmas \ref{lem:pooled_moments} and \ref{lem:fitted}.
\end{proof}

\subsection{Coverage}\label{sec:pf_coverage}

We prove the second statement of Theorem \ref{thm:empirical_bootstrap_paper}. The difficulty is that the critical value $\hat{x}_u$ and the maximum are computed from the same observations, so that we cannot simply insert $\hat{x}_u$ into the first statement. The way out is to enclose $\hat{x}_u$ between two deterministic levels.

Let $c_\eta<C_\eta$ be the constants in the definition of $\hat{x}_u$, so that $e^{-C_\eta}<\eta/2$ and $e^{-c_\eta}>1-\eta/2$, and let $I_\eta$ be the set of all $x$ with $c_\eta\leq z\leq C_\eta$. It is a compact interval, it lies inside the window, and $G_s$ and $\hat{G}_s$ are continuous on it. Let $\mathcal{G}$ be the event of Lemma \ref{lem:pooled_moments}, and let $C_1$ be the constant in \eqref{eq:pf_fitted}. Fix $u\in[\eta,1-\eta]$.

\emph{Existence.} On $\mathcal{G}$ the corrections are $o(1)$ on $I_\eta$, uniformly. At the left end of $I_\eta$ we therefore have $\hat{G}_s\leq e^{-C_\eta}(1+o(1))<u$, and at the right end $\hat{G}_s\geq e^{-c_\eta}(1-o(1))>u$. By continuity the equation $\hat{G}_s(x)=u$ has a solution in $I_\eta$, and $\hat{x}_u$ is the smallest one.

\emph{Deterministic bounds.} Consider the deterministic set
\begin{align*}
    \mathcal{X}_u=\Big\lbrace x\in I_\eta:\ \big\vert G_s(x)-u\big\vert\leq C_1w^{s+1}\Big\rbrace,
\end{align*}
and let $x_u^{-}$ and $x_u^{+}$ be its smallest and its largest element. On $\mathcal{G}$ the critical value belongs to $\mathcal{X}_u$ by \eqref{eq:pf_fitted}, and hence $x_u^{-}\leq\hat{x}_u\leq x_u^{+}$. By Theorem \ref{thm:edgeworth_exp_self_norm} the distribution function of the maximum at $x_u^{\pm}$ is within $CR_s$ of $G_s(x_u^{\pm})$, and hence within $C(R_s+w^{s+1})$ of $u$.

\emph{Sandwich.} Since the maximum is at most $\hat{x}_u$ whenever it is at most $x_u^{-}$ and $\mathcal{G}$ occurs, and since it is at most $x_u^{+}$ whenever it is at most $\hat{x}_u$ and $\mathcal{G}$ occurs,
\begin{align*}
    \P\Big(\max_{1\leq k\leq d}T_{n,k}\leq x_u^{-}\Big)-\P\big(\mathcal{G}^{c}\big)\leq\P\Big(\max_{1\leq k\leq d}T_{n,k}\leq\hat{x}_u\Big)\leq\P\Big(\max_{1\leq k\leq d}T_{n,k}\leq x_u^{+}\Big)+\P\big(\mathcal{G}^{c}\big).
\end{align*}
Both sides are within $C(R_s+n^{-K})$ of $u$, uniformly in $u$. This proves the second statement of the theorem. The argument uses neither a density of the maximum nor the monotonicity of the polynomial approximation.

\emph{The one-sided bound.} To prove \eqref{eq:one_sided_coverage} we use the left inequality only, together with the one-sided bound \eqref{eq:pf_one_sided} at $x_u^{-}$ in place of Theorem \ref{thm:edgeworth_exp_self_norm}. \hfill$\square$

\subsection{Variants}\label{sec:pf_variants}

We indicate the changes that prove Remarks \ref{rem:variants} and \ref{rem:unequal_third_fourth_moments}. Only Lemma \ref{lem:pooled_moments} has to be adapted. The remaining arguments use nothing but the bounds \eqref{eq:pf_pooled}.

\subsubsection*{Raw pooled moments}
Let $p>2(s+2)$, and let $\hat{M}_l$ be the pooled moments without clipping. There is no bias. We apply Lemma \ref{lem:nagaev} to $Z_{i,k}=Y_{i,k}^{l}-\mu_l$ with $q=p/l>2$. By H\"{o}lder's inequality the norms $\Vert\omega\Vert_{p/l,\alpha}$ and $\Vert\omega\Vert_{2,\alpha}$ are bounded, and $\alpha>1/2-1/p$ is more than the lemma requires. For $y=w^{a_l}/2$ the exponential term is at most $Cn^{-K}$ if $\beta\geq a_l-1$, and the polynomial term $(nd)^{1-p/l}y^{-p/l}$ is at most $Cn^{-K}$ if
\begin{align*}
    \beta\geq\frac{l(s+3)+p(a_l-2)}{2(p-l)} .
\end{align*}
This is the condition of Remark \ref{rem:variants} (i). We record the result for later use.

\begin{lemma}[Raw pooled moments]\label{lem:raw_moments}
    Under the conditions of Remark \ref{rem:variants} \textup{(i)} the bounds \eqref{eq:pf_pooled} hold for the raw pooled moments $\hat{M}_l=(nd)^{-1}\sum_{i,k}X_{i,k}^{l}$, on an event of probability at least $1-Cn^{-K}$. On the same event the pooled mean satisfies $\vert\hat{M}_1\vert\leq\sigma\,w^{s}$.
\end{lemma}

The bound for the pooled mean follows from Lemma \ref{lem:nagaev} with $Z_{i,k}=Y_{i,k}$, $q=p$ and $y=nd\,w^{s}$.

\subsubsection*{Without the condition on $\alpha$}
If $\alpha\leq 1/2-1/p$, Lemma \ref{lem:nagaev} is not available. Instead we bound the sum over the components of each observation by Lemma \ref{lem:component_sums}, which gives $\Vert\sum_kZ_{i,k}\Vert_p\leq C\sqrt{d}\,\vartheta_n^{\,l-1}$, and apply the inequality of Fuk and Nagaev to the $n$ independent observations. The polynomial term of \eqref{eq:pf_pooled_tail} is then replaced by $n^{1-p}d^{-p/2}\vartheta_n^{\,p(l-1)}y^{-p}$. For $l=3$ it is at most $n^{-K}$ if $\beta\geq s-2+(s+3)/p+4b$.

\subsubsection*{Independent components}
If the components are independent, the $nd$ entries are independent, and Bernstein's inequality applies to the clipped powers. The requirement for $l=3$ becomes $\beta\geq\max\lbrace s-1+b(6-p)_+,\ s/2-1+3b\rbrace$.

\subsubsection*{Unequal third and fourth moments}
Let $s=2$, and assume only that the variances agree. The correction term $\Tilde{B}_2$ depends on the moments of the components through three averages: those of the standardized third and fourth moments, which enter linearly, and that of the squared third moments. The pooled moments $\hat{M}_3$ and $\hat{M}_4$ estimate the first two. Indeed, the proof of Lemma \ref{lem:pooled_moments} did not use that the moments agree, if $\mu_l$ is read as the average over the components. It remains to consider the estimator of Remark \ref{rem:unequal_third_fourth_moments},
\begin{align*}
    \frac{1}{d\,n(n-1)\,\hat{\sigma}^{6}}\sum_{k=1}^d\bigg[\Big(\sum_{i=1}^n\tilde{X}_{i,k}^{3}\Big)^2-\sum_{i=1}^n\tilde{X}_{i,k}^{6}\bigg]=\frac{\sigma^{6}}{\hat{\sigma}^{6}}\cdot\frac{1}{d\,n(n-1)}\sum_{k=1}^d\sum_{i\neq i'}\tilde{Y}_{i,k}^{3}\,\tilde{Y}_{i',k}^{3},
\end{align*}
whose target is the average of the squared third moments. This average enters the term of order $n^{-1}$, and the required accuracy is $w$.

We write $\tilde{Y}_{i,k}^{3}=\bar{\gamma}_k+Z_{i,k}$ with $\bar{\gamma}_k=\E\tilde{Y}_k^{3}$. The double sum splits into three parts,
\begin{align*}
    \frac{1}{d}\sum_{k=1}^d\bar{\gamma}_k^2+\frac{2}{nd}\sum_{k=1}^d\sum_{i=1}^n\bar{\gamma}_kZ_{i,k}+\frac{1}{d\,n(n-1)}\sum_{k=1}^d\sum_{i\neq i'}Z_{i,k}Z_{i',k}.
\end{align*}
The first part differs from the target by the bias of the clipping, which is $O(\vartheta_n^{3-p})$. The second part is a pooled sum with bounded weights. The tail bound \eqref{eq:pf_pooled_tail} applies to it, and the accuracy $w$ that is needed here is lower than the accuracy $w^{2}$ for which that bound was used before. The third part is a degenerate sum, to which Lemma \ref{lem:degenerate} below applies. By Step 3 of the proof of Lemma \ref{lem:pooled_moments}, its assumptions hold for every $2\leq\iota\leq p$ with $\lambda_1=\lambda_2=C\vartheta_n^{(3-p/\iota)_+}$, so that the $L^\iota$ norm of the third part is at most $C\vartheta_n^{2(3-p/\iota)_+}/(n\sqrt{d})$. We use Markov's inequality with $\iota=\max\lbrace 2,p/3\rbrace$. The probability that the third part exceeds $w$ is at most $Cn^{-3/2}$ if $\beta\geq 9/p-1$ in the case $p\geq 6$, and if $\beta\geq 1/2+2b(6-p)$ in the case $p<6$. Both conditions follow from \eqref{eq:condition_beta_moment_matching}.

\subsection{Unknown means: proof of Theorem \ref{thm:unknown_means}}\label{sec:proof_unknown_means}

The pivot $t_{n,k}(\mu)$ and the centred entries $X_{i,k}-\Bar{X}_k$ do not depend on $\mu$. We may therefore assume that $\mu=0$, so that $X_{i,k}=W_{i,k}$. The standardized moments $\hat{\mu}^{\mathrm{c}}_l$ do not change if all entries are multiplied by a constant, and we may also assume that $\sigma=1$.

The idea of the proof is simple. By Lemma \ref{lem:raw_moments} the raw pooled moments are accurate enough for the arguments of Sections \ref{sec:pf_fitted} and \ref{sec:pf_coverage}. We show that centring changes the pooled moments by less than the accuracy that these arguments require. The effect of centring can be written down explicitly: it consists of averages, over the components, of products of the empirical moments of the components. Such an average is small for two reasons. Its expectation is of order $1/n$, which is the bias of Remark \ref{rem:centring_bias}. Its fluctuation is small as well, because the average extends over $d$ components.

\subsubsection*{Step 1: The effect of centring}
For $j\geq 1$ let $m_{j,k}=n^{-1}\sum_iX_{i,k}^{j}$ be the empirical moments of the $k$-th component, so that $m_{1,k}=\Bar{X}_k$, and let $\hat{M}_j=d^{-1}\sum_km_{j,k}$ be the raw pooled moments. For a product of empirical moments we write
\begin{align*}
    Q_{j_1\cdots j_m}=\frac{1}{d}\sum_{k=1}^d\ \prod_{i=1}^{m}m_{j_i,k} .
\end{align*}
Expanding the powers of $X_{i,k}-\Bar{X}_k$, we obtain the identities
\begin{align}\label{eq:centring_identities}
\begin{split}
    \hat{M}^{\mathrm{c}}_2&=\hat{M}_2-Q_{11},\\
    \hat{M}^{\mathrm{c}}_3&=\hat{M}_3-3\,Q_{12}+2\,Q_{111},\\
    \hat{M}^{\mathrm{c}}_4&=\hat{M}_4-4\,Q_{13}+6\,Q_{112}-3\,Q_{1111} .
\end{split}
\end{align}
By \eqref{eq:pf_tolerances} the accuracy that is required is $w^{s}$ for the moments of order two and three and, if $s=2$, $w$ for the moment of order four. For the raw pooled moments this accuracy is provided by Lemma \ref{lem:raw_moments}. By \eqref{eq:centring_identities} the theorem follows if we show that, outside an event of probability $Cn^{-K}$,
\begin{align}\label{eq:centring_goal}
    \vert Q_{11}\vert+\vert Q_{12}\vert+\vert Q_{111}\vert\leq C\,w^{s},\qquad\text{and}\qquad\vert Q_{13}\vert+\vert Q_{112}\vert+\vert Q_{1111}\vert\leq C\,w\quad\text{if } s=2 .
\end{align}
Indeed, the centred pooled moments then satisfy the bounds \eqref{eq:pf_pooled} with a larger constant, and Lemma \ref{lem:fitted} and the sandwich argument of Section \ref{sec:pf_coverage} apply without change. The same arguments apply to the two-sided critical values, with Corollary \ref{cor:absolute_maximum} in place of Theorem \ref{thm:edgeworth_exp_self_norm} and with the terms of even order only. Finally the passage from $T_{n,k}$ to the $t$ statistics is Corollary \ref{cor:student}.

\subsubsection*{Step 2: A moment bound for degenerate sums}
Products of means of a component are double sums over the observations. Their off-diagonal parts are controlled by the following lemma.

\begin{lemma}[Degenerate sums]\label{lem:degenerate}
    Let $q\geq 2$. For $j\in\lbrace 1,2\rbrace$ and $1\leq k\leq d$ let $h_{j,k}$ be functions with $\E h_{j,k}(W_k)=0$ and $\Vert h_{j,k}(W_k)\Vert_q\leq\lambda_j$. Suppose moreover that the dependence measure $\omega_q$ of the random variables $h_{1,k}(W_k)$, $1\leq k\leq d$, satisfies $\sum_{j\in\Z}\omega_q(j)\leq\lambda_1$. Then
    \begin{align*}
        \mathcal{U}=\frac{1}{n^2}\sum_{i\neq i'}\ \frac{1}{d}\sum_{k=1}^dh_{1,k}(X_{i,k})\,h_{2,k}(X_{i',k})\qquad\text{satisfies}\qquad\Vert\mathcal{U}\Vert_q\leq C_q\,\frac{\lambda_1\lambda_2}{n\sqrt{d}} .
    \end{align*}
\end{lemma}

The bound has two factors, and so has the proof. The factor $1/n$, in place of the trivial bound of order one, comes from the cancellation between different observations. The factor $1/\sqrt{d}$ comes from the cancellation between the components.

\begin{proof}
    Let $H(\textbf{X}_i,\textbf{X}_{i'})=d^{-1}\sum_kh_{1,k}(X_{i,k})\,h_{2,k}(X_{i',k})$ be the kernel of the double sum.

    \emph{Cancellation between observations.} Since the functions $h_{j,k}$ are centred and the observations are independent, the conditional expectation of the kernel given one of its two arguments vanishes. We order the pairs by their larger index and write
    \begin{align*}
        \sum_{i\neq i'}H(\textbf{X}_i,\textbf{X}_{i'})=\sum_{m=2}^n\xi_m,\qquad\xi_m=\sum_{i<m}\Big(H(\textbf{X}_i,\textbf{X}_m)+H(\textbf{X}_m,\textbf{X}_i)\Big).
    \end{align*}
    Then $(\xi_m)$ is a sequence of martingale differences with respect to the filtration generated by the observations. Moreover, given $\textbf{X}_m$, the variable $\xi_m$ is a sum of $m-1$ independent centred random variables. We apply Burkholder's inequality twice, first to the martingale and then, conditionally on $\textbf{X}_m$, to each $\xi_m$. Together with the triangle inequality in $L^{q/2}$ this gives
    \begin{align*}
        \bigg\Vert\sum_{i\neq i'}H(\textbf{X}_i,\textbf{X}_{i'})\bigg\Vert_q\leq C\Big(\sum_{m=2}^n\Vert\xi_m\Vert_q^2\Big)^{1/2}\leq C\Big(\sum_{m=2}^nm\Big)^{1/2}\Vert H(\textbf{X}_1,\textbf{X}_2)\Vert_q\leq C\,n\,\Vert H(\textbf{X}_1,\textbf{X}_2)\Vert_q .
    \end{align*}
    Here we used that $H(\textbf{X}_2,\textbf{X}_1)$ and $H(\textbf{X}_1,\textbf{X}_2)$ have the same law.

    \emph{Cancellation between components.} It remains to show that $\Vert H(\textbf{X}_1,\textbf{X}_2)\Vert_q\leq C\lambda_1\lambda_2d^{-1/2}$. We condition on $\textbf{X}_2$. Then $H$ is a weighted sum $\sum_kc_k\,h_{1,k}(X_{1,k})$ with the weights $c_k=d^{-1}h_{2,k}(X_{2,k})$, and Lemma \ref{lem:component_sums} bounds its conditional $L^q$ norm by $C\lambda_1(\sum_kc_k^2)^{1/2}$. We now take the $L^q$ norm with respect to $\textbf{X}_2$. By the triangle inequality in $L^{q/2}$,
    \begin{align*}
        \bigg\Vert\Big(\sum_{k=1}^dc_k^2\Big)^{1/2}\bigg\Vert_q\leq\Big(\sum_{k=1}^d\Vert c_k\Vert_q^2\Big)^{1/2}\leq\frac{\lambda_2}{\sqrt{d}} .
    \end{align*}
    Combining the two displays and dividing by $n^2$ completes the proof.
\end{proof}

We shall apply the lemma to the functions $h(y)=y^{e}-\E W_k^{e}$ with exponents $e\in\lbrace 1,2,3\rbrace$. If $qe\leq p$, their $L^q$ norms are bounded, and so is the sum of their dependence measure, by H\"{o}lder's inequality as in Step 3 of the proof of Lemma \ref{lem:pooled_moments}. For exponents $e_1,e_2$ and $q\max\lbrace e_1,e_2\rbrace\leq p$ the lemma then gives
\begin{align}\label{eq:degenerate_powers}
    \Vert\mathcal{U}_{e_1e_2}\Vert_q\leq\frac{C}{n\sqrt{d}},
\end{align}
where $\mathcal{U}_{e_1e_2}$ denotes the degenerate sum that belongs to the two exponents.

\subsubsection*{Step 3: The products of empirical moments}
We verify \eqref{eq:centring_goal}. All statements of this step hold outside an event of probability $Cn^{-K}$. By Lemma \ref{lem:raw_moments} the raw pooled moments $\hat{M}_2,\ldots,\hat{M}_{s+2}$ are bounded and $\vert\hat{M}_1\vert\leq w^{s}$. Recall also that $d\geq cn$ if $s=2$, by the condition on $\beta$.

\emph{The product $Q_{11}$.} We separate the diagonal of the double sum,
\begin{align*}
    Q_{11}=\frac{1}{d}\sum_{k=1}^d\Bar{X}_k^{\,2}=\frac{1}{n}\,\hat{M}_2+\mathcal{U}_{11}.
\end{align*}
The first term is at most $C/n\leq Cw^{s}$. For the second term \eqref{eq:degenerate_powers} and Markov's inequality give
\begin{align*}
    \P\big(\vert\mathcal{U}_{11}\vert>w^{s}\big)\leq\Big(\frac{C}{n\sqrt{d}\,w^{s}}\Big)^{q}.
\end{align*}
For $s=1$ we take $q=2$, and the bound is $O(1/(nd))$. For $s=2$ we take $q=3$, and the bound is $O(d^{-3/2})=O(n^{-3/2})$.

\emph{The product $Q_{12}$.} In the same way, using that the second moments are equal to one,
\begin{align*}
    Q_{12}=\frac{1}{d}\sum_{k=1}^d\Bar{X}_k\,m_{2,k}=\frac{1}{n}\,\hat{M}_3+\Big(1-\frac{1}{n}\Big)\hat{M}_1+\mathcal{U}_{12}.
\end{align*}
The first term is at most $C/n$, the second term is at most $w^{s}$, and the third term is treated as before. Here \eqref{eq:degenerate_powers} requires $2q\leq p$, which holds for $q=2$ and for $q=3$ because $p>2(s+2)$.

\emph{The product $Q_{111}$ for $s=1$.} The third absolute moment of $\Bar{X}_k$ is at most $Cn^{-3/2}$. By Markov's inequality, $\vert Q_{111}\vert\leq d^{-1}\sum_k\vert\Bar{X}_k\vert^{3}\leq w$ outside an event of probability $Cn^{-3/2}/w\leq C/n$. This completes the proof for $s=1$.

\emph{The products $Q_{1111}$ and $Q_{111}$ for $s=2$.} The product $Q_{1111}$ is non-negative, and by Jensen's inequality its second moment is at most $\E\Bar{X}_k^{\,8}\leq Cn^{-4}$, since $p>8$. By Chebyshev's inequality,
\begin{align*}
    Q_{1111}=\frac{1}{d}\sum_{k=1}^d\Bar{X}_k^{\,4}\leq\frac{1}{n}
\end{align*}
outside an event of probability $Cn^{-2}$. The Cauchy--Schwarz inequality and the bound for $Q_{11}$ then give
\begin{align*}
    \vert Q_{111}\vert\leq\frac{1}{d}\sum_{k=1}^d\vert\Bar{X}_k\vert^{3}\leq\big(Q_{11}\,Q_{1111}\big)^{1/2}\leq\Big(\frac{C\,L^{3}}{n}\cdot\frac{1}{n}\Big)^{1/2}\leq C\,w^{2}.
\end{align*}

\emph{The products $Q_{13}$ and $Q_{112}$ for $s=2$.} For these the required accuracy is only $w$. As for $Q_{12}$,
\begin{align*}
    Q_{13}=\frac{1}{n}\,\hat{M}_4+\Big(1-\frac{1}{n}\Big)\,\E W_1^{3}\ \hat{M}_1+\mathcal{U}_{13},
\end{align*}
and \eqref{eq:degenerate_powers} with $q=2$ shows that $\vert\mathcal{U}_{13}\vert\leq n^{-1/2}$ outside an event of probability $C/(nd)\leq Cn^{-2}$. For the last product we use the inequality between the geometric and the arithmetic mean and $m_{2,k}^2\leq m_{4,k}$,
\begin{align*}
    Q_{112}=\frac{1}{d}\sum_{k=1}^d\Bar{X}_k^{\,2}\,m_{2,k}\leq\frac{\sqrt{n}}{2}\,Q_{1111}+\frac{1}{2\sqrt{n}}\,\hat{M}_4\leq\frac{C}{\sqrt{n}} .
\end{align*}
This proves \eqref{eq:centring_goal} and completes the proof of Theorem \ref{thm:unknown_means}. \hfill$\square$

\section{Proofs for heterogeneous components and the lower bound}\label{sec:proofs_estimation}

This section contains the proofs of the two results of Section \ref{sec:cost_of_estimation}. Section \ref{sec:proof_lower_bound} proves the lower bound, Theorem \ref{thm:lower_bound}. Sections \ref{sec:proof_het_fit} and \ref{sec:proof_het_cov} prove the two assertions of Theorem \ref{thm:heterogeneous}. The two parts can be read independently of each other.

Throughout this section we write $\Psi=1-\Phi$ for the tail of the standard normal distribution, and
\begin{align*}
    L=\ln(en),\qquad K=\frac{s+1}{2},\qquad w=\frac{L^{3/2}}{\sqrt{n}},\qquad H_0=\frac{L^{3/2}}{n\sqrt{d}}=\frac{w}{\sqrt{nd}} .
\end{align*}
The letters $C$ and $c$ denote positive constants that depend only on the parameters in the assumptions. Their values may change from line to line.

\subsection{Proof of the lower bound}\label{sec:proof_lower_bound}

The proof is a two-point argument. We construct two laws $P_{+}$ and $P_{-}$ for the sample that are hard to tell apart, but for which the distribution functions of the maximum differ at the level $x_d=\Phi^{-1}(1-1/d)$. The two laws differ only in the third moment of half of the components, and the third moments differ by a multiple of $(nd)^{-1/2}$. This is the accuracy to which a third moment can be estimated from $nd$ observations. Every estimator of the distribution function must therefore err for one of the two laws.

The argument has five steps.
\begin{enumerate}[label=\arabic*.]
    \item We construct a family of densities with a prescribed small third moment, and from it the two laws.
    \item We check that the laws satisfy Assumption \ref{ass:self-norm}.
    \item We bound the Kullback--Leibler divergence between $P_{+}$ and $P_{-}$.
    \item We compute the difference of the two distribution functions at $x_d$.
    \item We combine the last two steps by a standard testing inequality.
\end{enumerate}
The fourth step requires care. The difference that we have to detect is of order $w(nd)^{-1/2}$. Depending on $\beta$, this is smaller than every error term of Theorem \ref{thm:edgeworth_exp_self_norm}, and even smaller than the difference of order $1/d$ between $(1-1/d)^d$ and $e^{-1}$. Subtracting two approximations of the distribution functions would therefore be inconclusive. Instead we compare the exact distribution functions, which are products over the components. For this we need to know how the tail probability of a single self-normalized sum changes with the third moment of the observations. Lemma \ref{lem:lb_tail} below answers this question by an exact calculation for perturbed Gaussian observations.

Fix $s\in\N$, $\beta>0$ and $A>0$, and let $1\leq t\leq AL$ be the deviation parameter of the theorem.

\subsubsection*{Step 1: The two laws}
Let
\begin{align*}
    h_3(y)=y^3-3y,\qquad h_6(y)=y^6-15y^4+45y^2-15
\end{align*}
be the Hermite polynomials of degree three and six. They are orthogonal to each other and to all polynomials of smaller degree with respect to the standard normal density $\phi$, and $\int h_3^2\phi=6$. For $\delta\in\R$ define
\begin{align}\label{eq:lb_density}
    f_\delta(y)=\phi(y)\big(1+\delta h_3(y)+\delta^2h_6(y)\big).
\end{align}
The term with $h_3$ creates a third moment. The term with $h_6$ has no effect on the moments of order at most five. Its only purpose is to keep $f_\delta$ positive.

\begin{lemma}[The perturbed density]\label{lem:lb_density}
    There is a number $\delta_*>0$ such that the following holds for all $\vert\delta\vert\leq\delta_*$.
    \begin{enumerate}[label=(\roman*)]
        \item The function $f_\delta$ is a probability density, and $f_\delta\geq\phi/4$.
        \item A random variable $Y_\delta$ with density $f_\delta$ satisfies $\E Y_\delta=0$, $\E Y_\delta^2=1$ and $\E Y_\delta^3=6\delta$.
        \item For every $p\geq 1$ the moments $\E\vert Y_\delta\vert^p$ are bounded uniformly in $\vert\delta\vert\leq\delta_*$.
    \end{enumerate}
\end{lemma}
\begin{proof}
    The polynomial $h_6-h_3^2/2$ has degree six and leading coefficient $1/2$. Hence it is bounded from below, say $h_6\geq h_3^2/2-C_0$. Completing the square, we obtain
    \begin{align*}
        1+\delta h_3+\delta^2h_6\geq 1+\delta h_3+\frac{1}{2}\delta^2h_3^2-C_0\delta^2=\frac{1}{2}+\frac{1}{2}\big(1+\delta h_3\big)^2-C_0\delta^2\geq \frac{1}{2}-C_0\delta^2 .
    \end{align*}
    The right-hand side is at least $1/4$ if $\delta^2\leq 1/(4C_0)$. This gives the lower bound in (i). Since $h_3$ and $h_6$ are orthogonal to the constant function, $f_\delta$ integrates to one. For (ii) note that $y$ and $y^2-1$ are orthogonal to $h_3$ and $h_6$, and that $y^3=h_3(y)+3y$. Therefore the first two moments are those of the normal distribution, and the third moment is $\delta\int h_3^2\phi=6\delta$. Assertion (iii) is clear from \eqref{eq:lb_density}.
\end{proof}

We now define the laws of the sample. Put $m=\lfloor d/2\rfloor$. For $\vert\delta\vert\leq\delta_*$ let $P_\delta$ be the law under which all entries $X_{i,k}$ are independent, and
\begin{align*}
    X_{i,k}\sim \tfrac{1}{2}\,Y_\delta\quad\text{for } k\leq m,\qquad\qquad X_{i,k}\sim N(0,1)\quad\text{for } k>m.
\end{align*}
The components of the first group have variance $1/4$ and third standardized moment $6\delta$. The components of the second group are standard normal. The two different scales play no role for the statistics $T_{n,k}$, which are scale invariant. They show that the lower bound holds in a class in which neither the variances nor the standardized laws of the components agree. The two laws of the argument are
\begin{align}\label{eq:lb_theta}
    P_{+}=P_{\theta},\qquad P_{-}=P_{-\theta},\qquad\text{where}\quad \theta=\frac{1}{16}\sqrt{\frac{t}{nd}} .
\end{align}
Since $t\leq AL$, we have $\theta\leq\delta_*$ for all large $n$. The class $\mathcal{P}$ of the theorem consists of the laws $P_\delta$ with $\vert\delta\vert\leq\delta_*$.

\subsubsection*{Step 2: The assumptions hold}

\begin{lemma}[The assumptions hold]\label{lem:lb_assumptions}
    For every $p$, every $\rho\in(0,1)$ and every $\alpha>0$, the laws $P_\delta$ with $\vert\delta\vert\leq\delta_*$ satisfy Assumption \ref{ass:self-norm} with $\kappa=1/4$ and with constants that do not depend on $\delta$, $n$ and $d$.
\end{lemma}
\begin{proof}
    Each component can be written as a function of its own innovation, by applying the quantile function to a uniform random variable. Hence \ref{T1} holds, and the dependence measure vanishes at all lags different from zero. This gives \ref{T6} for every $\alpha$. The variances are $1/4$ and $1$, the moments are bounded by Lemma \ref{lem:lb_density}, and the correlations are zero. This gives \ref{T2}, \ref{T3} and \ref{T5}.

    It remains to verify the Cram\'{e}r condition \ref{T4}. Consider first a single component, and let $\psi_\delta$ be the characteristic function of the vector $(Y_\delta,Y_\delta^2)$. The sum of two independent copies of this vector is the image of $(Y_\delta,Y_\delta')$ under the map $(a,b)\mapsto(a+b,a^2+b^2)$. The Jacobian of this map is $2(b-a)$, which vanishes only on the diagonal, and away from the diagonal the map is two-to-one. Therefore, the sum has a density, and its characteristic function $\psi_\delta^2$ tends to zero at infinity by the Riemann--Lebesgue lemma. The convergence is uniform in $\vert\delta\vert\leq\delta_*$, because $\delta\mapsto f_\delta$ is continuous in $L^1$ and the parameter set is compact. A change of scale does not affect this property. For a pair of components the characteristic function of $(W_k,W_k^2,W_l,W_l^2)$ is the product of the characteristic functions of the two components, by independence. If the argument has norm $r$, the part that belongs to one of the two components has norm at least $r/\sqrt{2}$. As a consequence, the product tends to zero at infinity as well, uniformly in $\delta$, and \ref{T4} holds with any $\cw\in(0,1)$.
\end{proof}

\subsubsection*{Step 3: The two laws are close}

\begin{lemma}[The two laws are close]\label{lem:lb_kl}
    The two laws \eqref{eq:lb_theta} satisfy $\mathrm{KL}(P_{+}\,\Vert\, P_{-})\leq t/4$ for the Kullback--Leibler divergence.
\end{lemma}
\begin{proof}
    The two laws are product measures. They differ only in the $nm$ entries of the first group, whose densities are $f_\theta$ and $f_{-\theta}$ up to the common scale. The divergence of a product is the sum of the divergences of the factors, and the divergence of two densities is at most their $\chi^2$-distance, because $\ln v\leq v-1$. Therefore
    \begin{align*}
        \mathrm{KL}(P_{+}\,\Vert\, P_{-})\leq nm\int\frac{(f_\theta-f_{-\theta})^2}{f_{-\theta}}\leq nm\int\frac{(2\theta h_3\phi)^2}{\phi/4}=96\,nm\,\theta^2 .
    \end{align*}
    The second inequality uses $f_\theta-f_{-\theta}=2\theta h_3\phi$ and the lower bound of Lemma \ref{lem:lb_density}. The last step uses $\int h_3^2\phi=6$. Since $m\leq d/2$ and $\theta^2=t/(256\,nd)$, the right-hand side is at most $3t/16$.
\end{proof}

\subsubsection*{Step 4: The two distribution functions are separated}
We write $x=x_d$ and $q=\Psi(x)=1/d$. Recall that $x^2\sim 2\ln d$, so that $x\asymp\sqrt{L}$. Under $P_\delta$ the self-normalized sums of different components are independent. Let
\begin{align*}
    p_\delta=P_\delta\big(T_{n,1}>x\big)
\end{align*}
be the probability that a self-normalized sum of $n$ independent observations with density $f_\delta$ exceeds $x$. For the components of the second group this probability is $p_0$. Consequently
\begin{align}\label{eq:lb_product}
    F_{P_\delta}(x)=\big(1-p_\delta\big)^{m}\big(1-p_0\big)^{d-m}.
\end{align}
The next lemma describes how $p_\delta$ depends on $\delta$. Its first-order term is the one that the Edgeworth expansion predicts: by Section \ref{sec:edgeworth_expansion} the correction of order one to the tail probability is $-n^{-1/2}\,\frac{1}{6}\E Y_\delta^3\,(2x^2+1)\phi(x)=-\delta\, n^{-1/2}(2x^2+1)\phi(x)$. The point of the lemma is the size of the remainder.

\begin{lemma}[The tail under the perturbation]\label{lem:lb_tail}
    Put $B_n=\phi(0)\big(1-x^2/n\big)^{(n-1)/2}$. Then
    \begin{align}\label{eq:lb_tail}
        p_\delta=p_0-\frac{\delta\,B_n}{\sqrt{n}}\Big(1+2\Big(1-\frac{1}{n}\Big)x^2\Big)+o\bigg(\frac{q\,L^{3/2}}{n\sqrt{d}}\bigg)
    \end{align}
    uniformly in $\vert\delta\vert\leq\theta$. Moreover $p_0\sim q$ and $B_n\sim\phi(x)\sim qx$.
\end{lemma}

We first show how the separation follows from Lemma \ref{lem:lb_tail}, and prove the lemma afterwards.

\begin{lemma}[Separation]\label{lem:lb_separation}
    For the two laws \eqref{eq:lb_theta},
    \begin{align}\label{eq:lb_separation}
        F_{P_{+}}(x_d)-F_{P_{-}}(x_d)=\Big(\frac{2}{e}+o(1)\Big)\frac{\theta\,x_d^3}{\sqrt{n}} ,
    \end{align}
    and the same is true for the approximations $G_{s,P_{+}}(x_d)-G_{s,P_{-}}(x_d)$.
\end{lemma}
\begin{proof}
    By Lemma \ref{lem:lb_tail} we have $dp_{\pm\theta}\longrightarrow 1$, and
    \begin{align*}
        p_{-\theta}-p_{\theta}=\frac{2\theta B_n}{\sqrt{n}}\Big(1+2\Big(1-\frac{1}{n}\Big)x^2\Big)+o\bigg(\frac{q\,L^{3/2}}{n\sqrt{d}}\bigg)=\big(4+o(1)\big)\frac{\theta\,q\,x^3}{\sqrt{n}} .
    \end{align*}
    The second step uses $B_n\sim qx$ and $x^3\asymp L^{3/2}$, together with $\theta\asymp\sqrt{t/(nd)}$ and $t\geq 1$, which show that the remainder is of smaller order than the main term. By \eqref{eq:lb_product} and the mean value theorem,
    \begin{align*}
        F_{P_{+}}(x)-F_{P_{-}}(x)=m\big(1-\tilde{p}\big)^{m-1}\big(1-p_0\big)^{d-m}\,\big(p_{-\theta}-p_\theta\big)
    \end{align*}
    for some $\tilde{p}$ between $p_\theta$ and $p_{-\theta}$. Since $d\tilde{p}\longrightarrow 1$ and $dp_0\longrightarrow 1$, the product of the two powers tends to $e^{-1}$. With $m\sim d/2$ and $dq=1$ we arrive at \eqref{eq:lb_separation}.

    For the approximations recall that $G_{s,P}(x)=\exp\big(-1+B_s(x)\big)$ at $x=x_d$. Under $P_\delta$ the term of order one of $B_s(x)$ equals $m\,\delta\,n^{-1/2}(2x^2+1)\phi(x)$, by Lemma \ref{lem:lb_density} (ii). Its values at $\delta=\pm\theta$ differ by $(2+o(1))\theta x^3/\sqrt{n}$. The term of order $j\geq 2$ is $n^{-j/2}$ times a polynomial of degree $3j-1$ in $x$ whose coefficients are polynomials in the moments of $Y_\delta$. These moments are polynomials in $\delta$. Hence this term changes by $O(\theta w^{j})$, which is of smaller order. Since $B_s(x)\longrightarrow 0$, the claim follows.
\end{proof}

\subsubsection*{Proof of Lemma \ref{lem:lb_tail}}
The proof has four parts. We expand the likelihood ratio in powers of $\delta$, compute the coefficient of $\delta$, bound the coefficients of the higher powers, and control the tail of the expansion.

\emph{Part 1: Expansion of the likelihood ratio.}
Let $G=(G_1,\ldots,G_n)$ be a standard normal vector, and let $D$ be the event that its self-normalized sum exceeds $x$. The probability $p_\delta$ is the expectation over $D$ of the likelihood ratio of $n$ observations,
\begin{align}\label{eq:lb_likelihood}
    p_\delta=\E\bigg[\1_D\prod_{i=1}^n\Big(1+\delta h_3(G_i)+\delta^2h_6(G_i)\Big)\bigg]=\sum_{j=0}^{2n}\delta^{j}\,\E\big[\1_D V_j\big],
\end{align}
where $V_j$ collects the terms of order $\delta^j$ of the product. In particular $V_0=1$ and $V_1=\sum_ih_3(G_i)$. Each $V_j$ is a sum of products of Hermite polynomials $h_3$ and $h_6$ in distinct coordinates. A product with $j_3$ factors $h_3$ and $j_6$ factors $h_6$ contributes to $V_j$ with $j=j_3+2j_6$. It involves at most $j$ coordinates, and its total degree is $3j$.

To describe the event $D$, let $e=n^{-1/2}(1,\ldots,1)$, and decompose
\begin{align*}
    Z=\langle e,G\rangle,\qquad R=\Vert G-Ze\Vert^2 .
\end{align*}
Then $Z$ is standard normal, $R$ has the $\chi^2$-distribution with $n-1$ degrees of freedom, and the two are independent. The self-normalized sum of $G$ is $\sqrt{n}Z/\sqrt{Z^2+R}$. A short computation shows that
\begin{align}\label{eq:lb_event}
    D=\big\lbrace Z>a\sqrt{R}\big\rbrace,\qquad\text{where}\quad a=\frac{x}{\sqrt{n-x^2}} .
\end{align}
The variable $R$ is concentrated: we have $\vert R-n\vert\leq C\sqrt{nL}$ outside an event whose probability is smaller than any fixed power of $n$, if $C$ is large. On this event $a^2R=x^2+o(1)$. Together with the inequalities for Mills' ratio this gives $p_0\sim q$. The relation $B_n\sim\phi(x)\sim qx$ follows from $x^4/n\longrightarrow 0$.

\emph{Part 2: The linear coefficient.}
We claim that
\begin{align}\label{eq:lb_linear}
    \E\big[\1_DV_1\big]=-\frac{B_n}{\sqrt{n}}\Big(1+2\Big(1-\frac{1}{n}\Big)x^2\Big).
\end{align}
To see this, write $G=Ze+G^{\perp}$, where $G^{\perp}$ is orthogonal to $e$ and $\Vert G^{\perp}\Vert^2=R$. Given $Z$ and $R$, the direction of $G^{\perp}$ is uniformly distributed, so that sums of odd powers of the coordinates of $G^{\perp}$ have conditional mean zero. Expanding $\sum_iG_i^3$ and using $\sum_iG^{\perp}_i=0$, we find
\begin{align*}
    \E\bigg[\sum_{i=1}^nh_3(G_i)\,\bigg\vert\, Z,R\bigg]=\frac{Z^3+3ZR-3nZ}{\sqrt{n}} .
\end{align*}
We integrate over the event $\lbrace Z>a\sqrt{R}\rbrace$ for fixed $R$. Since $\int_c^\infty z\phi(z)\,dz=\phi(c)$ and $\int_c^\infty z^3\phi(z)\,dz=(c^2+2)\phi(c)$, this yields
\begin{align*}
    \E\big[\1_DV_1\big]=\frac{1}{\sqrt{n}}\,\E\Big[\big((a^2+3)R+2-3n\big)\,\phi\big(a\sqrt{R}\big)\Big].
\end{align*}
The two expectations on the right-hand side are moments of a $\chi^2$-distribution with an exponential weight. They are
\begin{align*}
    \E\,\phi\big(a\sqrt{R}\big)=\phi(0)(1+a^2)^{-(n-1)/2}=B_n,\qquad \E\big[R\,\phi\big(a\sqrt{R}\big)\big]=\frac{(n-1)B_n}{1+a^2} ,
\end{align*}
where we used $1+a^2=n/(n-x^2)$. Inserting these values and simplifying, we obtain \eqref{eq:lb_linear}. Note that this calculation takes the dependence between the numerator and the denominator of the self-normalized sum fully into account.

\emph{Part 3: The coefficients of fixed order.}
We claim that for every fixed $j\geq 2$
\begin{align}\label{eq:lb_fixed_order}
    \big\vert\E\big[\1_DV_j\big]\big\vert\leq C_j\,q\,L^{C_j}\,n^{-j/2}.
\end{align}
The idea is that the expectation of a Hermite polynomial over an event is a derivative of the probability of the shifted event. For $\xi\in\R^n$ the density of $G+\xi$ relative to that of $G$ is $\exp(\langle\xi,G\rangle-\Vert\xi\Vert^2/2)$, and this function generates the products of Hermite polynomials: its Taylor coefficients in $\xi$ are the products $\prod_ih_{b_i}(G_i)/b_i!$. Therefore the expectation over $D$ of a product of Hermite polynomials of degrees $b_1,\ldots,b_n$ is the mixed partial derivative of order $(b_1,\ldots,b_n)$ at $\xi=0$ of the function
\begin{align*}
    \xi\longmapsto \P\big(G+\xi\in D\big).
\end{align*}
We now compute this function. By \eqref{eq:lb_event} it depends on $\xi$ only through
\begin{align*}
    \eta=\langle e,\xi\rangle\qquad\text{and}\qquad\zeta=\Vert\xi\Vert^2-\eta^2 .
\end{align*}
Indeed, the shift replaces $Z$ by $Z+\eta$, and it replaces $R$ by a non-central $\chi^2$-variable with $n-1$ degrees of freedom and non-centrality $\zeta$. The latter is a mixture of central $\chi^2$-variables: its number of degrees of freedom is $n-1+2N$, where $N$ has the Poisson distribution with mean $\zeta/2$. For a $\chi^2$-variable $R_m$ with $m$ degrees of freedom put
\begin{align*}
    g_m(\eta)=\E\,\Psi\big(a\sqrt{R_m}-\eta\big),\qquad \Delta g_m=g_{m+2}-g_m .
\end{align*}
Then
\begin{align}\label{eq:lb_shift}
    \P\big(G+\xi\in D\big)=e^{-\zeta/2}\sum_{l\geq 0}\frac{(\zeta/2)^l}{l!}\,g_{n-1+2l}(\eta)=\sum_{l\geq 0}\frac{\zeta^l}{2^l\,l!}\,\Delta^lg_{n-1}(\eta).
\end{align}
The second identity is the binomial formula for iterated differences. All derivatives of $g_m$ are bounded uniformly in $m$, so that the series may be differentiated term by term near $\xi=0$.

The functions $\Delta^lg_{n-1}$ are small. For fixed $j,l\geq 0$ we have
\begin{align}\label{eq:lb_differences}
    \big\vert\partial_\eta^{\,j}\Delta^lg_{n-1}(0)\big\vert\leq C_{j,l}\,q\,L^{C_{j,l}}\,n^{-l}.
\end{align}
To prove \eqref{eq:lb_differences}, realize $R_{n-1+2l}$ as $R_{n-1}$ plus $l$ independent $\chi^2$-variables $E_1,\ldots,E_l$ with two degrees of freedom. Then $\Delta^lg_{n-1}$ is the expectation of the $l$-fold difference of the function $v\mapsto\Psi(a\sqrt{v}-\eta)$ with increments $E_1,\ldots,E_l$, and this difference is the integral of the $l$-th derivative over the box spanned by the increments. Consider the event that $\vert R_{n-1}-n\vert\leq C\sqrt{nL}$ and $E_1+\ldots+E_l\leq CL$. On this event every derivative of order $b\geq 1$ of $v\mapsto a\sqrt{v}$ is of order $xn^{-b}$, and the normal density at $a\sqrt{v}$ is of order $qx$, because $a^2v=x^2+o(1)$. Therefore, the $l$-th derivative, and its derivatives with respect to $\eta$, are bounded by the right-hand side of \eqref{eq:lb_differences}. Integrating over the increments costs a product of moments of $E_1,\ldots,E_l$, which is bounded. On the complement of the event the difference is bounded by a constant, and the probability of the complement is smaller than any fixed power of $n$ if $C$ is large. This proves \eqref{eq:lb_differences}.

We can now prove \eqref{eq:lb_fixed_order}. Fix a product of Hermite polynomials that contributes to $V_j$. It has total degree $3j$ and involves at most $j$ coordinates. Its expectation over $D$ is a derivative of order $3j$ of \eqref{eq:lb_shift} at $\xi=0$. Now $\eta$ is linear in $\xi$ with coefficients $n^{-1/2}$, and $\zeta$ is quadratic in $\xi$ with bounded coefficients. A term $\eta^{\,j'}\zeta^{\,l}$ of the expansion of \eqref{eq:lb_shift} therefore survives the differentiation only if $j'+2l=3j$, and it contributes at most $C\,n^{-j'/2}\,\vert\partial_\eta^{\,j'}\Delta^lg_{n-1}(0)\vert$. By \eqref{eq:lb_differences} this is at most $C_j\,q\,L^{C_j}\,n^{-j'/2-l}=C_j\,q\,L^{C_j}\,n^{-3j/2}$. There are at most $C_jn^{j}$ products in $V_j$. Summing over the products proves \eqref{eq:lb_fixed_order}.

\emph{Part 4: The tail of the expansion.}
Products of Hermite polynomials in distinct sets of coordinates are orthogonal under the Gaussian law. Hence the $V_j$ are orthogonal, and for every real $\tau$
\begin{align*}
    \sum_{j=0}^{2n}\tau^{2j}\,\E V_j^2=\E\prod_{i=1}^n\Big(1+\tau h_3(G_i)+\tau^2h_6(G_i)\Big)^2=\big(1+6\tau^2+720\tau^4\big)^n .
\end{align*}
With $\tau=n^{-1/2}$ this shows that $\E V_j^2\leq Cn^{j}$ for all $j$. Since $\sqrt{n}\,\theta\leq C\sqrt{L/d}$ tends to zero, the Cauchy--Schwarz inequality gives, for every fixed $J$ and uniformly in $\vert\delta\vert\leq\theta$,
\begin{align*}
    \bigg\vert\sum_{j>J}\delta^j\,\E\big[\1_DV_j\big]\bigg\vert\leq\sum_{j>J}\theta^j\big(\E V_j^2\big)^{1/2}\leq C\big(\sqrt{n}\,\theta\big)^{J+1}\leq C\Big(\frac{L}{d}\Big)^{(J+1)/2}.
\end{align*}
We choose $J$ so large that $\beta(J+1)/2>1+3\beta/2$. Then the right-hand side is of smaller order than $qL^{3/2}/(n\sqrt{d})$. The finitely many terms with $2\leq j\leq J$ are bounded by \eqref{eq:lb_fixed_order}. Their sum is at most $C\,q\,L^{C}\theta^2/n\leq C\,q\,L^{C}/(n^2d)$, which is of smaller order as well. Finally, the terms with $j=0$ and $j=1$ of \eqref{eq:lb_likelihood} are $p_0$ and, by \eqref{eq:lb_linear}, the linear term of \eqref{eq:lb_tail}. This completes the proof of Lemma \ref{lem:lb_tail}.

\subsubsection*{Step 5: Conclusion}
Let $\hat{b}$ be an estimator, and let $b_{\pm}$ stand for the two values $F_{P_{\pm}}(x_d)$, or for the two values $G_{s,P_{\pm}}(x_d)$. Put $\Delta=\vert b_{+}-b_{-}\vert/2$. The estimator defines a test between the two laws: decide for the law whose value is closer to $\hat{b}$. If $\vert\hat{b}-b_{+}\vert<\Delta$, the test decides for $P_{+}$, and similarly for $P_{-}$. The sum of the two error probabilities of any test is at least $\int\min(dP_{+},dP_{-})$, and this overlap is at least $\frac{1}{2}\exp(-\mathrm{KL}(P_{+}\Vert P_{-}))$. Indeed, by Jensen's inequality the affinity $\int\sqrt{dP_{+}dP_{-}}$ is at least $\exp(-\mathrm{KL}/2)$, and by the Cauchy--Schwarz inequality its square is at most twice the overlap. Hence
\begin{align*}
    \max\Big\lbrace P_{+}\big(\vert\hat{b}-b_{+}\vert\geq\Delta\big),\ P_{-}\big(\vert\hat{b}-b_{-}\vert\geq\Delta\big)\Big\rbrace\geq\frac{1}{4}\exp\big(-\mathrm{KL}(P_{+}\,\Vert\, P_{-})\big)\geq\frac{1}{4}e^{-t/4}
\end{align*}
by Lemma \ref{lem:lb_kl}. The same holds for randomized estimators, because the randomization can be included in both laws. By Lemma \ref{lem:lb_separation} and \eqref{eq:lb_theta},
\begin{align*}
    \Delta=\Big(\frac{1}{e}+o(1)\Big)\frac{\theta\,x_d^3}{\sqrt{n}}\geq c\,\sqrt{t}\,\frac{L^{3/2}}{n\sqrt{d}}
\end{align*}
for all large $n$, since $x_d^2\sim 2\beta\ln n$. Both laws belong to $\mathcal{P}$, and $\mathcal{P}$ satisfies the assumptions by Lemma \ref{lem:lb_assumptions}. This proves Theorem \ref{thm:lower_bound}. \hfill$\square$

\subsection{Heterogeneous components: the error of the estimated corrections}\label{sec:proof_het_fit}

We turn to Theorem \ref{thm:heterogeneous}. In this subsection we prove its second assertion, which compares the estimated approximation with the population approximation. The coverage statement is proved in Section \ref{sec:proof_het_cov}.

We work under the assumptions of the theorem. Thus Assumption \ref{ass:self-norm} holds with $p=2\bar{p}$ moments, where $\bar{p}$ is an integer with
\begin{align}\label{eq:het_pbar}
    \bar{p}\geq 2(s+2)\qquad\text{and}\qquad\bar{p}>2(1+\beta).
\end{align}
We write $v_k=\E W_k^2\geq\kappa$ for the variances. Recall the meaning of the dependence measure $\delta_{2\bar{p}}$ of \ref{T6}: if the innovation at the position $k+\ell$ is replaced by an independent copy, the component $W_k$ changes by at most $\delta_{2\bar{p}}(\ell)$ in $L^{2\bar{p}}$. By \ref{T6} we have $\sum_\ell\delta_{2\bar{p}}(\ell)<\infty$.

\subsubsection*{The estimator}
Let us recall the construction of Section \ref{sec:cost_of_estimation}. Every coefficient of the correction term is a sum over the components of monomials $D_kv_k^{-a}$, see \eqref{eq:monomial}. A monomial that enters the term of order $n^{-j/2}$ is a product of $\mathsf{b}\leq j$ moments of orders $q_1,\ldots,q_{\mathsf{b}}\leq j+2$. We fix one monomial and write
\begin{align*}
    \tau_k=D_kv_k^{-a},\qquad\bar{\tau}=\frac{1}{d}\sum_{k=1}^d\tau_k
\end{align*}
for its value at the $k$-th component and for the average that we wish to estimate.

The first $n_0=\lfloor n/2\rfloor$ observations provide the pilot estimates $c_k=n_0^{-1}\sum_{i\leq n_0}X_{i,k}^2$ of the variances. The remaining observations are divided into $N$ disjoint tuples of $\mathsf{b}+\bar{p}-1$ observations, so that $N\asymp n$. For a tuple $J=(i_1,\ldots,i_{\mathsf{b}+\bar{p}-1})$ and a component $k$ we set, as in \eqref{eq:tuple_estimator},
\begin{align}\label{eq:het_tuple}
    \zeta_{J,k}=\bigg(\prod_{l=1}^{\mathsf{b}}X_{i_l,k}^{q_l}\bigg)\,c_k^{-a}\sum_{h=0}^{\bar{p}-1}\binom{-a}{h}\prod_{l=1}^{h}\bigg(\frac{X_{i_{\mathsf{b}+l},k}^2}{c_k}-1\bigg),
\end{align}
and $\zeta_{J,k}=0$ if $c_k=0$. The estimator of $\bar{\tau}$ is the average
\begin{align*}
    \hat{\tau}=\frac{1}{Nd}\sum_{J}\sum_{k=1}^d\zeta_{J,k} .
\end{align*}

The analysis of $\hat{\tau}$ follows the usual pattern. We condition on the pilot estimates and split the error into a bias and a fluctuation. The bias is small because the sum in \eqref{eq:het_tuple} is a Taylor polynomial of high degree (Lemma \ref{lem:het_bias}). The fluctuation is small because we average over $N\asymp n$ independent tuples and over $d$ weakly dependent components (Lemma \ref{lem:het_fluct}). We then weight the errors of the different monomials according to the order in which they enter the correction term (Lemma \ref{lem:het_weighted}), and pass from the coefficients to the distribution functions (Lemma \ref{lem:het_cdf}).

\subsubsection*{Step 1: The pilot estimates}

\begin{lemma}[Pilot estimates]\label{lem:het_pilot}
    The pilot estimates satisfy $\E\vert c_k-v_k\vert^{\bar{p}}\leq Cn^{-\bar{p}/2}$ for all $k$. Moreover, the event
    \begin{align*}
        \mathcal{A}=\Big\lbrace\min_{1\leq k\leq d}c_k\geq\kappa/2\Big\rbrace
    \end{align*}
    satisfies $\P(\mathcal{A}^c)\leq Cd\,e^{-cn}$.
\end{lemma}
\begin{proof}
    The difference $c_k-v_k$ is an average of $n_0$ independent centred random variables $X_{i,k}^2-v_k$, which have $\bar{p}$ moments. The first claim is the moment inequality of Rosenthal for such averages. For the second claim we use the exponential Markov inequality for the lower tail. Since $e^{-y}\leq 1-y+y^2/2$ for $y\geq 0$, we have for every $\lambda>0$
    \begin{align*}
        \E\exp\big(-\lambda X_{i,k}^2\big)\leq 1-\lambda v_k+\tfrac{1}{2}\lambda^2\,\E X_{i,k}^4\leq\exp\big(-\lambda v_k+\tfrac{1}{2}\lambda^2\,\E X_{i,k}^4\big).
    \end{align*}
    Hence $\P(c_k<v_k/2)\leq\exp\big(-n_0(\lambda v_k/2-\lambda^2\E X_{i,k}^4/2)\big)$. The fourth moments are uniformly bounded and $v_k\geq\kappa$. A small fixed $\lambda$ gives the bound $e^{-cn}$ for every component, and the union bound over the components completes the proof.
\end{proof}

\subsubsection*{Step 2: The bias}

\begin{lemma}[Bias]\label{lem:het_bias}
    On the event $\mathcal{A}$, for every tuple $J$ and every component $k$,
    \begin{align*}
        \big\vert\E\big[\zeta_{J,k}\,\big\vert\, c_k\big]-\tau_k\big\vert\leq C\,\vert c_k-v_k\vert^{\bar{p}} .
    \end{align*}
    Consequently the average absolute bias $\bar{B}=d^{-1}\sum_k\big\vert\E[\zeta_{J,k}\mid c_k]-\tau_k\big\vert$ satisfies
    \begin{align}\label{eq:het_bias}
        \E\big[\1_{\mathcal{A}}\bar{B}\big]\leq Cn^{-\bar{p}/2}\qquad\text{and}\qquad\P\Big(\mathcal{A}\cap\Big\lbrace\bar{B}>\frac{1}{\sqrt{nd}}\Big\rbrace\Big)=o\big(n^{-K}\big).
    \end{align}
\end{lemma}
\begin{proof}
    The observations of a tuple are independent of each other and of the pilot estimates. The conditional expectation of \eqref{eq:het_tuple} is therefore the product of the conditional expectations of its factors,
    \begin{align*}
        \E\big[\zeta_{J,k}\,\big\vert\, c_k\big]=D_k\,c_k^{-a}\sum_{h=0}^{\bar{p}-1}\binom{-a}{h}\Big(\frac{v_k}{c_k}-1\Big)^h .
    \end{align*}
    The sum on the right-hand side, multiplied by $c_k^{-a}$, is the Taylor polynomial of degree $\bar{p}-1$ of the function $v\mapsto v^{-a}$ at the point $c_k$, evaluated at $v_k$. On the event $\mathcal{A}$ both $c_k$ and $v_k$ are at least $\kappa/2$, and on $[\kappa/2,\infty)$ the derivative of order $\bar{p}$ of this function is bounded. Taylor's theorem bounds the difference to $v_k^{-a}$ by $C\vert c_k-v_k\vert^{\bar{p}}$. Since the moments $D_k$ are bounded, the first claim follows.

    The bound on the expectation in \eqref{eq:het_bias} follows from the first claim and Lemma \ref{lem:het_pilot}. By Markov's inequality the probability in \eqref{eq:het_bias} is at most $C\sqrt{nd}\,n^{-\bar{p}/2}\leq Cn^{(1+\beta-\bar{p})/2}$. The two conditions \eqref{eq:het_pbar} together give $\bar{p}>\beta+s+3$, so that this exponent is smaller than $-(s+2)/2<-K$.
\end{proof}

\subsubsection*{Step 3: The fluctuation}
Write $\zeta^\circ_{J,k}=\1_{\mathcal{A}}\big(\zeta_{J,k}-\E[\zeta_{J,k}\mid c_k]\big)$ for the centred tuple statistics. In the next lemma all norms are conditional on the pilot observations.

\begin{lemma}[Fluctuation]\label{lem:het_fluct}
    Consider a monomial that enters the term of order $n^{-j/2}$, and put $\iota_j=2\bar{p}/(j+2)$. Then $\iota_j\geq 4$, and
    \begin{align}\label{eq:het_fluct}
        \bigg\Vert\frac{1}{d}\sum_{k=1}^d\zeta^\circ_{J,k}\bigg\Vert_{\iota_j}\leq\frac{C}{\sqrt{d}}\qquad\text{and}\qquad\bigg\Vert\frac{1}{Nd}\sum_{J}\sum_{k=1}^d\zeta^\circ_{J,k}\bigg\Vert_{\iota_j}\leq\frac{C}{\sqrt{nd}} .
    \end{align}
    The second bound also holds for the average over any subset of the tuples whose size is proportional to $N$.
\end{lemma}
\begin{proof}
    The inequality $\iota_j\geq 4$ follows from $j\leq s$ and $\bar{p}\geq 2(s+2)$. We first check that $\zeta_{J,k}$ has $\iota_j$ moments, and that it depends weakly on distant innovations. The factors of \eqref{eq:het_tuple} belong to different observations and are independent. The $L^{\iota_j}$ norm of the product is therefore the product of the $L^{\iota_j}$ norms of the factors. A factor $X^{q}$ with $q\leq j+2$ has $\iota_j$ moments, because $\iota_jq\leq 2\bar{p}$, and so has each factor $X^2/c_k-1$ on the event $\mathcal{A}$. Next, replace the innovations at the position $k+\ell$ in all observations of the tuple by independent copies. A power $X^q$ then changes by at most $q\vert X-X^*\vert(\vert X\vert+\vert X^*\vert)^{q-1}$, where $X^*$ denotes the changed observation. By H\"{o}lder's inequality the $L^{\iota_j}$ norm of this change is at most $C\delta_{2\bar{p}}(\ell)$. Telescoping over the factors, we see that $\zeta_{J,k}$ changes by at most $C\delta_{2\bar{p}}(\ell)$ in $L^{\iota_j}$.

    We now apply Lemma \ref{lem:component_sums} to the sum over the components, conditionally on the pilot observations. To this end we regard the innovations at a given position, for all observations of the tuple, as a single innovation. By the preceding paragraph the centred statistics $\zeta^\circ_{J,k}$ then have a dependence measure that is at most $C\delta_{2\bar{p}}(\ell)$ at the lag $\ell$ in $L^{\iota_j}$. The lemma with unit weights and $q=\iota_j$ gives
    \begin{align*}
        \bigg\Vert\sum_{k=1}^d\zeta^\circ_{J,k}\bigg\Vert_{\iota_j}\leq C\sqrt{d}\,\sum_{\ell\in\Z}\delta_{2\bar{p}}(\ell).
    \end{align*}
    This proves the first bound in \eqref{eq:het_fluct}. Different tuples consist of different observations. Given the pilot observations, their statistics are independent, centred and identically distributed. The second bound follows from the first by the moment inequality of Rosenthal.
\end{proof}

\subsubsection*{Step 4: The weighted error}
The correction term $B_s$ involves finitely many monomials. For $1\leq j\leq s$ let $E_j$ be the sum of the errors $\vert\hat{\tau}-\bar{\tau}\vert$ over all monomials that enter the term of order $n^{-j/2}$, and define the weighted error
\begin{align}\label{eq:het_weighted_def}
    V_*=\sum_{j=1}^sw^{j}E_j .
\end{align}
The weights reflect the size of the terms: on the relevant range of $x$ the term of order $n^{-j/2}$ is of size $w^j$ relative to the leading term. The main contribution to $V_*$ comes from $j=1$, that is, from the average third moment.

\begin{lemma}[Weighted error]\label{lem:het_weighted}
    We have $\E\big[\1_{\mathcal{A}}V_*\big]\leq CH_0$, and
    \begin{align}\label{eq:het_weighted}
        \P\Big(\mathcal{A}\cap\big\lbrace V_*>CH_0\sqrt{t}\big\rbrace\Big)\leq C'e^{-t}\qquad\text{for } 1\leq t\leq K\ln(n).
    \end{align}
\end{lemma}
\begin{proof}
    Each error is at most the sum of the average absolute bias $\bar{B}$ and the absolute value of the fluctuation in \eqref{eq:het_fluct}. The bound on the expectation follows from Lemmas \ref{lem:het_bias} and \ref{lem:het_fluct}, since $w^j(nd)^{-1/2}\leq H_0$ for all $j\geq 1$.

    For the tail bound we may assume that $\bar{B}\leq(nd)^{-1/2}$ for all monomials. By \eqref{eq:het_bias} this fails with probability $o(n^{-K})$, which is at most $Ce^{-t}$ in the stated range of $t$. It remains to bound the fluctuations.

    \emph{The term with $j=1$.} There is one monomial, the third moment divided by $v_k^{3/2}$. By Lemma \ref{lem:het_fluct} the fluctuation is an average of $N$ independent centred random variables $\xi_J=\sqrt{d}\cdot d^{-1}\sum_k\zeta^\circ_{J,k}$, divided by $\sqrt{d}$, and $\Vert\xi_J\Vert_{\iota_1}\leq C$ with $\iota_1=2\bar{p}/3$. The inequality of Fuk and Nagaev for sums of independent random variables gives, for $y>0$,
    \begin{align*}
        \P\bigg(\Big\vert\sum_J\xi_J\Big\vert>y\bigg)\leq C\,N\,y^{-\iota_1}+2\exp\Big(-\frac{c\,y^2}{N}\Big).
    \end{align*}
    We apply it with $y=C_1\sqrt{Nt}$ for a large constant $C_1$. The second term is then at most $2e^{-2t}$. The first term is at most $CN^{1-\iota_1/2}$. Since $\iota_1/2=\bar{p}/3\geq 2(s+2)/3\geq K+1$, it is at most $Cn^{-K}\leq Ce^{-t}$. Therefore, the fluctuation for $j=1$ is at most $C\sqrt{t/(nd)}$ outside an event of probability $Ce^{-t}$, and it contributes at most $Cw\sqrt{t/(nd)}=CH_0\sqrt{t}$ to $V_*$.

    \emph{The terms with $j\geq 2$.} Here a crude bound suffices. By \eqref{eq:het_fluct} and Markov's inequality the fluctuation exceeds $n^{K/\iota_j}(nd)^{-1/2}$ with probability at most $Cn^{-K}$. Its contribution to $V_*$ is then at most
    \begin{align*}
        w^{j}\,\frac{n^{K/\iota_j}}{\sqrt{nd}}=H_0\,w^{j-1}n^{K/\iota_j} .
    \end{align*}
    This is of smaller order than $H_0$. Indeed, $K/\iota_j=(s+1)(j+2)/(4\bar{p})<(j+2)/8\leq(j-1)/2$ for $j\geq 2$, while $w^{j-1}\leq L^{C}n^{-(j-1)/2}$.
\end{proof}

\subsubsection*{Step 5: From the coefficients to the distribution function}
Let $z=d\,\Psi(x)$. Recall that the corrections $B_s$ and $\check{B}_s$ vanish outside the window $n^{-K}\leq z\leq K\ln(n)$. We compare
\begin{align*}
    G(x)=\exp\big(-z+B_s(x)\big)\qquad\text{and}\qquad\check{G}(x)=\exp\Big(\min\big\lbrace -z+\check{B}_s(x),\,1-z/2\big\rbrace\Big).
\end{align*}
The cap in the definition of $\check{G}$ only matters on exceptional samples. It ensures that $\check{G}$ is bounded.

\begin{lemma}[From the coefficients to the distribution function]\label{lem:het_cdf}
    For all large $n$ we have $\sup_x\vert\check{G}(x)-G(x)\vert\leq CV_*$, and always $\sup_x\vert\check{G}(x)-G(x)\vert\leq 2e$.
\end{lemma}
\begin{proof}
    Outside the window both corrections vanish, and the two functions coincide. Let $x$ be in the window. The coefficient of $n^{-j/2}$ in $\check{B}_s-B_s$ is $d\,\phi(x)$ times a polynomial of degree $3j-1$ whose coefficients are bounded by $CE_j$. The inequalities for Mills' ratio give $d\,\phi(x)(1+\vert x\vert^{3j-1})\leq C\,z\,L^{3j/2}$ on the window. Hence
    \begin{align*}
        \big\vert\check{B}_s(x)-B_s(x)\big\vert\leq C\,z\sum_{j=1}^sL^{3j/2}n^{-j/2}E_j=C\,z\,V_* .
    \end{align*}
    The same argument, with the bounded population moments in place of the errors, shows that $\vert B_s(x)\vert\leq Czw$. For large $n$ the population exponent $-z+B_s(x)$ is therefore at most $-z/2$, and in particular below the cap. The exponential function is Lipschitz with constant $e^{1-z/2}$ on the half-line to the left of the cap. We conclude that
    \begin{align*}
        \big\vert\check{G}(x)-G(x)\big\vert\leq e^{1-z/2}\,\big\vert\check{B}_s(x)-B_s(x)\big\vert\leq C\,z\,e^{-z/2}\,V_*\leq CV_* .
    \end{align*}
    The second claim holds because both functions take values in $[0,e]$.
\end{proof}

\subsubsection*{Proof of the second assertion of Theorem \ref{thm:heterogeneous}}
By Lemma \ref{lem:het_cdf}, the supremum of $\vert\check{G}-G\vert$ is at most $CV_*$ on the event $\mathcal{A}$ and at most $2e$ on its complement. Lemma \ref{lem:het_pilot} shows that $\P(\mathcal{A}^c)\leq Cde^{-cn}$, which is smaller than $H_0$ and smaller than $e^{-t}$ for $t\leq K\ln(n)$. The bound on the expectation and the tail bound now follow from Lemma \ref{lem:het_weighted}. \hfill$\square$

\subsection{Heterogeneous components: coverage}\label{sec:proof_het_cov}

We now prove the first assertion of Theorem \ref{thm:heterogeneous}. Fix $u\in[\eta,1-\eta]$, let $x_u$ be the solution of $G(x_u)=u$, and let $\check{x}_u$ be the critical value of the theorem. Write $M=\max_kT_{n,k}$ and $F(x)=\P(M\leq x)$.

\subsubsection*{The difficulty and the idea}
By Theorem \ref{thm:edgeworth_exp_self_norm} we have $\vert F(x_u)-u\vert\leq\mathcal{R}$, where $\mathcal{R}=\sup_x\vert F(x)-G(x)\vert\leq CR_s$. It therefore suffices to compare the events $\lbrace M\leq\check{x}_u\rbrace$ and $\lbrace M\leq x_u\rbrace$. They differ only if $M$ lies between the two critical values, so that
\begin{align}\label{eq:het_cov_basic}
    \big\vert\P(M\leq\check{x}_u)-u\big\vert\leq\mathcal{R}+\P\big(\vert M-x_u\vert\leq\vert\check{x}_u-x_u\vert\big).
\end{align}
Let us see heuristically what to expect. The distribution function $G$ has a derivative of order $\sqrt{L}$ near $x_u$, and by Lemma \ref{lem:het_cdf} the estimated function differs from $G$ by at most $CV_*$. Hence $\vert\check{x}_u-x_u\vert$ is of order $V_*/\sqrt{L}$. If $M$ were independent of $V_*$, the probability in \eqref{eq:het_cov_basic} would be about $\sqrt{L}\,\E V_*/\sqrt{L}\asymp H_0$, which is the claim.

But $M$ and $V_*$ are computed from the same observations. We overcome this difficulty in two steps. First, we show that $M$ is unlikely to fall into a short interval even \emph{conditionally} on a large part of the sample (Lemma \ref{lem:het_interval}). Second, we split the estimator into pieces, each of which depends only on part of the sample, and we apply the conditional bound to each piece.

\subsubsection*{Step 1: The maximum is unlikely to fall into a short interval}
The statement involves clipped versions of the statistics. Let $Y_{i,k}=X_{i,k}/\sqrt{v_k}$ be the standardized observations, and let $\Bar{Y}_{i,k}$ be $Y_{i,k}$ clipped to the interval $[-\sqrt{B_n},\sqrt{B_n}]$, where
\begin{align*}
    B_n=n^{b_0}\qquad\text{with}\quad b_0<\frac{1}{2}\quad\text{and}\quad b_0\,\bar{p}>1+\beta .
\end{align*}
Such a choice is possible by \eqref{eq:het_pbar}. Define the normalized sums of the clipped observations and of their centred squares,
\begin{align*}
    U_k=\frac{1}{\sqrt{n}}\sum_{i=1}^n\Bar{Y}_{i,k},\qquad V_k=\frac{1}{\sqrt{n}}\sum_{i=1}^n\big(\Bar{Y}_{i,k}^2-1\big),
\end{align*}
and the clipped statistic $\Bar{T}_k=U_k/\sqrt{1+V_k/\sqrt{n}}$. For a constant $C_A$ and for $h>0$ let
\begin{align*}
    D_k(h)=\Big\lbrace\vert U_k\vert\leq C_A\sqrt{L},\ \vert V_k\vert\leq C_A\sqrt{L},\ \vert\Bar{T}_k-x\vert\leq h\Big\rbrace .
\end{align*}

\begin{lemma}[Short intervals]\label{lem:het_interval}
    Fix constants $0<a_1<a_2$, $A'>0$, $C'>0$ and $\lambda_0<1$. Let $x$ satisfy $a_1\leq d\,\Psi(x)\leq a_2$, and let $\mathcal{B}$ be the $\sigma$-field generated by the observations with indices in a fixed set $I_0$ with $\vert I_0\vert\leq\lambda_0n$. Then the conditional expected number of components whose clipped statistic lies within $h$ of $x$,
    \begin{align*}
        S_h=\sum_{k=1}^d\P\big(D_k(h)\,\big\vert\,\mathcal{B}\big),
    \end{align*}
    satisfies
    \begin{align}\label{eq:het_interval}
        \Vert S_h\Vert_2\leq C\,h\sqrt{L}\qquad\text{for } n^{-A'}\leq h\leq C'/\sqrt{L} .
    \end{align}
\end{lemma}

The bound is of the order that one obtains without conditioning. Indeed, each statistic has a density of order $\phi(x)$ near $x$, and $d\,\phi(x)\asymp x\asymp\sqrt{L}$.

\begin{proof}
    The proof has four parts.

    \emph{Part 1: Two replicas.} We write the second moment of $S_h$ as a sum of probabilities. Create a second sample which shares the observations with indices in $I_0$ with the original one, and whose remaining observations are independent copies. We mark the quantities of the second sample by a prime. Given $\mathcal{B}$ the two samples are independent, and therefore
    \begin{align}\label{eq:het_replica}
        \E S_h^2=\sum_{k=1}^d\sum_{l=1}^d\P\big(D_k(h)\cap D'_l(h)\big).
    \end{align}
    The sum includes the terms with $k=l$. Fix a pair $(k,l)$, and write $U=(U_k,U'_l)$ and $V=(V_k,V'_l)$. The two coordinates of $U$ are correlated only through the shared observations. Their correlation has absolute value
    \begin{align*}
        \varrho=\varrho_{kl}=\frac{\vert I_0\vert}{n}\,\big\vert\corr(W_k,W_l)\big\vert\leq\lambda_0,
    \end{align*}
    up to a negligible effect of the clipping. This is true also for $k=l$, and it is the reason for the restriction $\lambda_0<1$.

    \emph{Part 2: An exponential moment.} We bound the probability of $D_k(h)\cap D'_l(h)$ by an exponential change of measure. Put
    \begin{align*}
        \vartheta=\frac{(x,x)}{1+\varrho},\qquad b=\Sigma_{VU}\,\vartheta,
    \end{align*}
    where $\Sigma_{VU}$ is the covariance of $V$ and $U$. We claim that for every $\gamma\in\lbrace -1,1\rbrace^2$
    \begin{align}\label{eq:het_tilt}
        \ln\E\exp\big(\langle\vartheta,U\rangle+\langle\gamma,V\rangle\big)\leq\frac{x^2}{1+\varrho}+\langle\gamma,b\rangle+C .
    \end{align}
    To see this, expand the logarithm of the moment generating function of the sum of the $n$ independent observations to the second order. The quadratic form of the covariance of $(U,V)$ at $(\vartheta,\gamma)$ consists of three parts. The part of $U$ is at most $x^2(2+2\varrho)/(1+\varrho)^2$, and half of it is $x^2/(1+\varrho)$. The mixed part is $\langle\gamma,b\rangle$. The part of $V$ is bounded, because the fourth moments are bounded. The clipping changes the means by $O(\sqrt{n}B_n^{1-\bar{p}})$ and the covariances by $O(B_n^{2-\bar{p}})$, by H\"{o}lder's inequality on the event that an observation is clipped. Finally, the term of third order is $O(L^{3/2}/\sqrt{n})$, because the third moments are bounded and $B_n\sqrt{L/n}\longrightarrow 0$. All these errors are bounded, which gives \eqref{eq:het_tilt}.

    \emph{Part 3: Small boxes under the tilted law.} Consider the law under which the density of the sample is proportional to $\exp(\langle\vartheta,U\rangle+\langle\gamma,V\rangle)$. We claim that under this law every cube in $\R^4$ of side $Ch$ has probability at most $Ch^4$ for the vector $(U,V)$, for $h$ in the range \eqref{eq:het_interval}.

    This is a local limit bound. The observations that are not shared provide at least $(1-\lambda_0)n$ independent summands, in each of which the contributions to $(U_k,V_k)$ and to $(U'_l,V'_l)$ are independent. The Cram\'{e}r condition \ref{T4} for a single component passes to these summands. It yields a lower bound for their covariance and a bound strictly below one for the modulus of their characteristic function outside every fixed ball around the origin. Here we use the elementary inequalities $1-\vert\psi(jv)\vert^2\leq j^2(1-\vert\psi(v)\vert^2)$ and $1-\vert\psi(v)\vert^2\leq\langle v,\Sigma v\rangle$ for a characteristic function $\psi$ with covariance $\Sigma$. Clipping and tilting perturb the characteristic function of a summand by $O(B_n^{-\bar{p}}+B_n\sqrt{L/n})$, uniformly, and they preserve the non-degeneracy and the bounded third moments. Consequently the characteristic function of $(U,V)$ under the tilted law is bounded in modulus by $\exp(-c_1\Vert v\Vert^2)$ for $\Vert v\Vert\leq c_2\sqrt{n}$ and by $e^{-c_3n}$ beyond. The shared observations contribute a factor of modulus at most one. Now the indicator of a cube of side $Ch$ is dominated by a constant multiple of a product of squared sinc functions at scale $h$, whose Fourier transform has height $O(h^4)$ and is supported in a ball of radius $O(1/h)$. Fourier inversion proves the claim. Note that it does not require a density for the shared observations.

    \emph{Part 4: Conclusion.} We cover the plane of the values of $V$ by unit squares with centres $b+\nu$, $\nu\in\Z^2$, and we choose the signs $\gamma$ in \eqref{eq:het_tilt} to agree with those of $\nu$. On the event $D_k(h)\cap D'_l(h)$ both coordinates of $U$ are at least $x-C/\sqrt{L}$, since $h\leq C'/\sqrt{L}$. Returning from the tilted law to the original one on the part of the event where $V$ lies in the square with centre $b+\nu$ therefore costs a factor of at most
    \begin{align*}
        \exp\Big(\frac{x^2}{1+\varrho}+\langle\gamma,b\rangle+C-\frac{2x^2}{1+\varrho}-\langle\gamma,b\rangle-\Vert\nu\Vert_1\Big)=C\exp\Big(-\frac{x^2}{1+\varrho}-\Vert\nu\Vert_1\Big).
    \end{align*}
    We divide each unit square into $O(h^{-2})$ cells of side at most $h$. On the event under consideration, and for $V$ in a fixed cell, each coordinate of $U$ is confined to an interval of length $Ch$. This follows from the definition of $\Bar{T}_k$, because the function $V_k\mapsto x\sqrt{1+V_k/\sqrt{n}}$ has a derivative of order $x/\sqrt{n}$. By Part 3 each cell contributes at most $Ch^4$ under the tilted law. Summing over the cells and over $\nu$, we obtain
    \begin{align*}
        \P\big(D_k(h)\cap D'_l(h)\big)\leq C\,h^2\exp\Big(-\frac{x^2}{1+\varrho}\Big).
    \end{align*}
    It remains to sum over the pairs in \eqref{eq:het_replica}. The function $\varrho\mapsto\exp(-x^2/(1+\varrho))$ is convex on $[0,\lambda_0]$ for large $n$, so that it lies below its chord. Moreover the correlations are summable: $\sup_k\sum_l\vert\corr(W_k,W_l)\vert\leq\kappa^{-1}\big(\sum_\ell\delta_{2\bar{p}}(\ell)\big)^2$. Hence
    \begin{align*}
        \sum_{k,l}\exp\Big(-\frac{x^2}{1+\varrho_{kl}}\Big)\leq C\Big(d^2e^{-x^2}+d\,e^{-x^2/(1+\lambda_0)}\Big)\leq CL .
    \end{align*}
    The last step uses $d\,\Psi(x)\asymp 1$, which gives $d^2e^{-x^2}\asymp x^2$ and $d\,e^{-x^2/(1+\lambda_0)}\longrightarrow 0$. Thus $\E S_h^2\leq Ch^2L$, which is \eqref{eq:het_interval}.
\end{proof}

\subsubsection*{Step 2: The critical values}
Choose constants $0<a_1<a_2$ with $e^{-a_2}<\eta/2$ and $e^{-a_1}>1-\eta/2$. Recall that $\check{x}_u$ is the smallest solution of $\check{G}(x)=u$ in the range $a_1\leq d\,\Psi(x)\leq a_2$, if there is one.

On this range the function $G$ is increasing with a derivative of order $\sqrt{L}$. Indeed, the derivative of $-z$ with respect to $x$ is $d\,\phi(x)\asymp x$, while the derivative of the correction $B_s$ is $O(w\sqrt{L})$, by the degrees of the polynomials. For large $n$ the solution $x_u$ of $G(x_u)=u$ therefore exists, it is unique, and it lies in the interior of the range. By Lemma \ref{lem:het_cdf}, if $V_*$ is smaller than a suitable constant, then $\check{G}$ takes the value $u$ in the range as well, and
\begin{align}\label{eq:het_roots}
    \vert\check{x}_u-x_u\vert\leq\frac{C\,V_*}{\sqrt{L}} .
\end{align}
In any case two points of the range differ by at most $C'/\sqrt{L}$.

\subsubsection*{Step 3: Splitting the estimator}
We want to apply Lemma \ref{lem:het_interval} with a $\sigma$-field that determines the estimation error. The whole sample is not admissible, since the lemma requires $\lambda_0<1$. We therefore divide the tuples of every monomial into two groups of equal size, up to rounding. For $g\in\lbrace 1,2\rbrace$ let $Z_g$ be the sum over all monomials of the weighted absolute fluctuations $w^j\vert(Nd)^{-1}\sum_{J}\sum_k\zeta^\circ_{J,k}\vert$, where the sum over $J$ is restricted to the tuples of group $g$. We set $Z_g=0$ on the complement of $\mathcal{A}$. These variables have three properties.
\begin{itemize}
    \item $\Vert Z_g\Vert_4\leq CH_0$, by Lemma \ref{lem:het_fluct}, because $\iota_j\geq 4$.
    \item $Z_g$ is measurable with respect to the pilot observations and the observations of group $g$. These are at most $7n/8$ observations for large $n$.
    \item On the event $\mathcal{E}_0$ that $\mathcal{A}$ holds and that all average biases are at most $(nd)^{-1/2}$, we have $V_*\leq C(H_0+Z_1+Z_2)$.
\end{itemize}
By Lemmas \ref{lem:het_pilot} and \ref{lem:het_bias} the complement of $\mathcal{E}_0$ has probability $O(n^{-K})$. By Markov's inequality, $Z_1+Z_2$ exceeds a given constant with probability $O(H_0^4)$. Outside these two events \eqref{eq:het_roots} holds, and it reads
\begin{align}\label{eq:het_roots2}
    \vert\check{x}_u-x_u\vert\leq\frac{C_1\big(H_0+Z_1+Z_2\big)}{\sqrt{L}} .
\end{align}

\subsubsection*{Step 4: Shells}
We now bound the probability in \eqref{eq:het_cov_basic} on the event that \eqref{eq:het_roots2} holds. Let
\begin{align*}
    h_m=C_0\,2^m\,\frac{H_0}{\sqrt{L}},\qquad m=0,1,2,\ldots,
\end{align*}
with a large constant $C_0$, and divide the event according to the size of $\vert M-x_u\vert$. For the moment suppose that the component that attains the maximum has no clipped observation and satisfies the bounds on $U_k$ and $V_k$ in the definition of $D_k(h)$. Its statistic then coincides with the clipped statistic $\Bar{T}_k$.

\emph{The innermost shell.} If $\vert M-x_u\vert\leq h_0$, then $D_k(h_0)$ occurs for some $k$. By Lemma \ref{lem:het_interval} with the trivial $\sigma$-field, the probability of this is at most $\E S_{h_0}\leq Ch_0\sqrt{L}=CH_0$. The lemma applies if we take $A'>1+\beta/2$, so that $h_0\geq n^{-A'}$.

\emph{The other shells.} Suppose that $h_m<\vert M-x_u\vert\leq h_{m+1}$ and that $\vert M-x_u\vert\leq\vert\check{x}_u-x_u\vert$. Then \eqref{eq:het_roots2} forces $Z_1+Z_2>(C_0/C_1)2^mH_0-H_0$. If $C_0$ is large, some $Z_g$ is at least $c\,2^mH_0$. For this $g$ let $\mathcal{B}_g$ be the $\sigma$-field of the pilot observations and of the observations of group $g$. The event $\lbrace Z_g\geq c\,2^mH_0\rbrace$ belongs to $\mathcal{B}_g$, and $D_k(h_{m+1})$ occurs for some $k$. Conditioning on $\mathcal{B}_g$ and applying the Cauchy--Schwarz inequality, Lemma \ref{lem:het_interval} with $\lambda_0=7/8$ and the bound on the fourth moment of $Z_g$, we find that the probability of this is at most
\begin{align*}
    \E\Big[\1\big\lbrace Z_g\geq c\,2^mH_0\big\rbrace\,S_{h_{m+1}}\Big]\leq\P\big(Z_g\geq c\,2^mH_0\big)^{1/2}\,\Vert S_{h_{m+1}}\Vert_2\leq C\,2^{-2m}\,h_{m+1}\sqrt{L}\leq C\,2^{-m}H_0 .
\end{align*}
The shells are needed only as long as $h_m\leq C'/\sqrt{L}$, since two points of the range do not differ by more. Summing over $m$ and over $g$, we obtain a total of at most $CH_0$.

\subsubsection*{Step 5: Clipped observations}
It remains to remove the two restrictions that we imposed on the maximizing component. The bounds on $U_k$ and $V_k$ fail for some component with probability $O(dn^{-A})$ for every fixed $A$, by Bernstein's inequality for the bounded clipped observations, if $C_A$ is large.

Consider next a component with a clipped observation. An observation is clipped with probability at most $B_n^{-\bar{p}}$, so that the expected number of clipped observations in a component is at most $\nu=nB_n^{-\bar{p}}$. Two or more clipped observations in the same component occur for some component with probability $O(d\nu^2)$. Suppose that a component has exactly one clipped observation and that its statistic is at least $x_u-C'/\sqrt{L}$. Deleting one observation lowers the square of a self-normalized sum by at most one, by Lemma \ref{lem:delete}. The self-normalized sum of the remaining observations is therefore at least $\sqrt{(x_u-C'/\sqrt{L})^2-1}$. These observations are not clipped and are independent of the deleted one. As in \eqref{eq:het_tilt}, the logarithm of the moment generating function of their normalized sum at $x_u$ is at most $x_u^2/2+o(1)$, so that the probability of this event is $O(\sqrt{L}/d)$. Summing over the components, we see that a maximizing component with exactly one clipped observation has probability $O(\nu\sqrt{L})$. In total the two restrictions cost
\begin{align*}
    O\big(d\nu^2+\nu\sqrt{L}+dn^{-A}\big)=o\big(d^{-1}\big),
\end{align*}
because $\nu=n^{1-b_0\bar{p}}$ and $b_0\bar{p}>1+\beta$.

\subsubsection*{Conclusion}
We insert the bounds of Steps 3 to 5 into \eqref{eq:het_cov_basic} and obtain
\begin{align*}
    \big\vert\P(M\leq\check{x}_u)-u\big\vert\leq\mathcal{R}+C\Big(H_0+n^{-K}+H_0^4\Big)+o\big(d^{-1}\big)
\end{align*}
uniformly in $u\in[\eta,1-\eta]$. Now $\mathcal{R}\leq CR_s$ by Theorem \ref{thm:edgeworth_exp_self_norm}, whose moment condition holds because $2\bar{p}>s+3$. The terms $n^{-K}$, $H_0^4$ and $o(d^{-1})$ are at most of the order of $R_s$. Finally, the cap in the definition of $\check{G}$ is inactive whenever $V_*$ is small, so that the bound holds for the critical values with and without the cap. This proves the first assertion of Theorem \ref{thm:heterogeneous}. \hfill$\square$

\section{Sharpness of the error terms}\label{sec:sharpness}

The bounds of Theorems \ref{thm:edgeworth_exp} and \ref{thm:edgeworth_exp_self_norm} consist of a truncation term, a dependence term and a moment term. In this section we give examples that show that none of them can be removed. In all examples the components are independent, or they form independent pairs, so that \ref{S6} and \ref{T6} hold for every $\alpha$. As in Section \ref{sec:proof_of_Theorem_edgworth} we write $\Psi=1-\Phi$ and $w=L^{3/2}n^{-1/2}$, and $G_s$ denotes the approximation of the respective theorem.

\subsection{The dependence term}

\subsubsection*{Normalized sums}
Fix $\kappa\leq 1$ and $\rho\in(0,1)$. Let $x$ be the solution of $d\,\Psi(x/\sqrt{\kappa})=1$, and put $\psi=\Psi(x)$. By the Gaussian tail estimate \eqref{eq:pf_mills},
\begin{align*}
    \psi\asymp d^{-\kappa}L^{-(1-\kappa)/2}.
\end{align*}
Choose an even number $m\asymp 1/\psi$ with $m\leq d/2$. The first $m$ components are standard normal and form $m/2$ independent pairs, with correlation $\rho$ within each pair. The remaining $d-m$ components are independent of these and of each other, and they have the law $N(0,\kappa)$. Assumptions \ref{S1}--\ref{S6} hold with moments of every order. Since all components are Gaussian, the correction terms vanish, and $G_s(x)=e^{-z}$ with $z=m\psi+(d-m)/d\asymp 1$.

We claim that
\begin{align}\label{eq:sharp_dependence}
    \P\Big(\max_{1\leq k\leq d}S_{n,k}\leq x\Big)-G_s(x)\asymp\frac{d^{-\kappa r}}{L^{(1-\kappa r)/2}} .
\end{align}
Thus the dependence term is attained, including its logarithmic factor. The difference is positive, in accordance with Corollary \ref{cor:one_sided}.

To prove the claim, let $\pi_{12}$ be the probability that both components of a pair exceed $x$. Then
\begin{align*}
    \pi_{12}\asymp x^{-2}\exp\Big(-\frac{x^2}{1+\rho}\Big).
\end{align*}
The lower bound follows by integrating the density of the pair over the square $[x,x+1/x]^2$. For the upper bound we write the two coordinates as $x+v_1$ and $x+v_2$ with $v_1,v_2\geq 0$. The linear part of the negative logarithm of the density then increases by $x(v_1+v_2)/(1+\rho)$, and the quadratic part is non-negative. Now $S_{n,k}$ has the same law as $W_k$, and the pairs and the remaining components are independent. Therefore
\begin{align*}
    \ln\P\Big(\max_{1\leq k\leq d}S_{n,k}\leq x\Big)-\ln G_s(x)&=\frac{m}{2}\ln\big(1-2\psi+\pi_{12}\big)+(d-m)\ln\Big(1-\frac{1}{d}\Big)+z\\
    &=\frac{m\,\pi_{12}}{2}+O\Big(m\psi^2+\frac{1}{d}\Big).
\end{align*}
By \eqref{eq:pf_mills} we have $m\,\pi_{12}\asymp\psi^{r}L^{-(1-r)/2}\asymp d^{-\kappa r}L^{-(1-\kappa r)/2}$, while $m\psi^2+1/d$ is of smaller order. Since $G_s(x)\asymp 1$, this proves \eqref{eq:sharp_dependence}.

\subsubsection*{Self-normalized sums}
Let $d\asymp n$ be even, and let all components be standard normal and form $d/2$ independent pairs with correlation $\rho=1/3$, so that $r=1/2$. Take $s=2$ and $x=\Phi^{-1}(1-1/d)$. Let $\pi_x$ be the probability that $T_{n,1}$ exceeds $x$, and $\pi_{12}$ the probability that both self-normalized sums of a pair exceed $x$.

The probability $\pi_{12}$ is of the same order as the corresponding probability for the Gaussian pair. Indeed, the root mean squares $(n^{-1}\sum_iX_{i,k}^2)^{1/2}$ of the two components lie within $C\sqrt{L/n}$ of one, outside an event of probability $n^{-A}$, and the levels $x(1\pm C\sqrt{L/n})$ change $x^2$ by $o(1)$. No independence between the sums and their normalizations is needed for this. Next, Proposition \ref{prop:marginal} and Lemma \ref{lem:truncation} give $d\,\pi_x=-\ln G_2(x)+O(w^3)+o(1/d)$, and in particular $d\,\pi_x\longrightarrow 1$. Expanding $\frac{d}{2}\ln(1-2\pi_x+\pi_{12})$ as before, we obtain
\begin{align*}
    \P\Big(\max_{1\leq k\leq d}T_{n,k}\leq x\Big)-G_2(x)\asymp d\,\pi_{12}\asymp d^{-1/2}L^{-1/4}.
\end{align*}
This is the dependence term, and it is of larger order than $w^3$.

\subsubsection*{Approximations that use only the marginal laws}
The two examples show more than the sharpness of our bounds. In each of them, replace every pair by two independent components with the same marginal laws. The new vector satisfies the same assumptions, and its components are independent. The distribution function of its maximum at $x$ is a product, $(1-\psi)^m(1-1/d)^{d-m}$ in the first example and $(1-\pi_x)^d$ in the second. It differs from $G_s(x)$ by $O(m\psi^2+1/d)$ and from $G_2(x)$ by $O(w^3+1/d)$, respectively, and both quantities are of smaller order than the dependence term. Hence the distribution functions of the maximum with and without the pairs differ at $x$ by a quantity of the exact order of the dependence term. In the second example the comparison can also be made directly, since
\begin{align*}
    \big(1-2\pi_x+\pi_{12}\big)^{d/2}-\big(1-\pi_x\big)^{d}\asymp d\,\big(\pi_{12}-\pi_x^2\big)\asymp d\,\pi_{12}
\end{align*}
as soon as $d\,\pi_x\asymp 1$. The argument for $\pi_{12}$ given above then yields the order $d^{-r}L^{-(1-r)/2}$ for every $\rho\in(0,1)$ and every dimension $d\asymp n^{\beta}$.

Now consider any approximation of the distribution function of the maximum that depends on the law of $\textbf{W}$ only through the marginal laws of its components. It cannot distinguish the two vectors, and so its error at $x$ is at least half of the difference for one of them. No approximation of this kind improves on the order of the dependence term uniformly over the laws that satisfy our assumptions. The dependence term is therefore not a defect of $G_s$. It is the price of working with marginal laws, and only statistics that involve pairs of components can lower it.

\subsubsection*{Independent components}
Even without dependence a term of order $1/d$ is necessary. For independent standard normal components and $d\,\Psi(x)=1$ the distribution function of $\max_kS_{n,k}$ at $x$ is $(1-1/d)^d$, while $G_s(x)=e^{-1}$, and
\begin{align*}
    \Big(1-\frac{1}{d}\Big)^d-e^{-1}\sim-\frac{1}{2e\,d} .
\end{align*}
The sign is negative. This is why Corollary \ref{cor:one_sided} retains a term that is smaller than the dependence term by a power of $n$, but does not vanish.

\subsection{The moment term}

\subsubsection*{Normalized sums}
Let $d=n$ and $s=1$, and let $P=5+\epsilon$ with $0\leq\epsilon<1/3$. The example adds a rare large value to a Gaussian variable. Put
\begin{align*}
    x=\Phi^{-1}\Big(1-\frac{1}{n}\Big),\qquad\lambda_n=3\sqrt{n}\,x,\qquad\varpi_n=\lambda_n^{-P},\qquad W=\frac{Z+\lambda_n(\xi-\varpi_n)}{\sqrt{1+\lambda_n^2\varpi_n(1-\varpi_n)}},
\end{align*}
where $Z$ is standard normal and $\xi$ is a Bernoulli variable with parameter $\varpi_n$ that is independent of $Z$. All entries $X_{i,k}$ are independent copies of $W$. They have variance one, their moments of order $P$ are bounded uniformly in $n$, and the Gaussian part provides the Cram\'{e}r condition \ref{S4}. As a consequence, Assumptions \ref{S1}--\ref{S6} hold with $\beta=1$, $p=5$ and, say, $\rho=1/5$.

We claim that
\begin{align}\label{eq:sharp_moment}
    \P\Big(\max_{1\leq k\leq d}S_{n,k}\leq x\Big)-G_1(x)\sim-e^{-1}\,d\,n\,\varpi_n,\qquad d\,n\,\varpi_n\asymp n^{-(1+\epsilon)/2}L^{-P/2}.
\end{align}
The right-hand side is the moment term $d\,n^{1-P/2}L^{-P/2}$ of Theorem \ref{thm:edgeworth_exp}. The other terms of the bound, and the term $1/d$, are of smaller order. The example shows that the power of $L$ in the moment term matters as well as the power of $n$.

To prove the claim we compute the probability that one component exceeds $x$. The probability that $\xi=1$ for at least one of the $n$ entries of the component is $n\varpi_n(1+o(1))$, and on this event the normalized sum exceeds $x$ with probability $1-o(1)$, because the large value alone contributes about $3x$. On the complementary event the sum is Gaussian with a shifted and rescaled level. The level changes by $O(x\lambda_n^2\varpi_n+\sqrt{n}\,\lambda_n\varpi_n)=O(n\varpi_nx^3)$, and the tail probability changes by $O(n^{-1}\cdot n\varpi_n\,x^4)=o(n\varpi_n)$. We conclude that the probability of an exceedance is $1/n+n\varpi_n(1+o(1))$. Finally $\vert\E W^3\vert\leq C\lambda_n^3\varpi_n$, so that the first correction term of a component is at most $Cn^{-1}\cdot n\varpi_n\,x^6=o(n\varpi_n)$. Since the components are independent, \eqref{eq:sharp_moment} follows.

\subsubsection*{Self-normalized sums}
Here we rely on \cite[Proposition 2.10]{das_2026}. For $s\geq 2$ and $s+2<p\leq s+3$ that result provides two product laws with the following properties. Their components are independent and symmetric, with uniformly bounded moments of order $p$ and uniform Cram\'{e}r bounds. Their moments of order at most $s+2$ agree. Finally, the probabilities of the event $\lbrace\max_kT_{n,k}\leq x\rbrace$ at $d\,\Psi(x)=1$ under the two laws differ by at least a constant times $L^{p/2}n^{-(p-2)/2}$. (The laws contain occasional observations of the size $\sqrt{n}/x$.) The approximation $G_s$ depends on the law only through the moments of order at most $s+2$. It is therefore the same for both laws, and for one of the two laws the error is at least half of the difference. This shows that the moment term $n^{-(p-2)/2+\varepsilon}$ of Theorem \ref{thm:edgeworth_exp_self_norm} is sharp up to the factor $n^{\varepsilon}$.

\subsection{The truncation term}

For either statistic let all entries be independent copies of $Y=E-1$, where $E$ has the standard exponential law. Then $\E Y=0$, $\E Y^2=1$ and $\mu_3=\E Y^3=2$. The Cram\'{e}r condition for self-normalized sums holds, because the sum of two independent copies of $(Y,Y^2)$ has a density, as a change of variables away from the diagonal shows. Let $\beta>(s+3)/2$. Then the theorems apply with $s+1$ in place of $s$ and with a small $\rho$, and the error of the approximation $G_{s+1}$ is $o(w^{s+1})$. We claim that, at the level $x$ with $d\,\Psi(x)=1$,
\begin{align*}
    \Big\vert\P\Big(\max_{1\leq k\leq d}U_{k}\leq x\Big)-G_s(x)\Big\vert\asymp w^{s+1}=\frac{L^{3(s+1)/2}}{n^{(s+1)/2}},\qquad U_k\in\lbrace S_{n,k},T_{n,k}\rbrace .
\end{align*}
Thus the truncation term is attained, including its logarithmic factor.

Since the error of $G_{s+1}$ is $o(w^{s+1})$ and $G_s(x)\asymp 1$, it suffices to show that the term of order $s+1$ of the correction, by which the exponents of $G_{s+1}$ and $G_s$ differ, is of the exact order $w^{s+1}$. This term is $d\,n^{-(s+1)/2}\phi(x)$ times a polynomial of degree at most $3s+2$ in $x$. By \eqref{eq:pf_mills} and $d\,\Psi(x)=1$ it is of the exact order $w^{s+1}$, provided that the coefficient of $x^{3s+2}$ does not vanish. In fact, in the correction of order $j$ the coefficient of $x^{3j-1}$ is
\begin{align*}
    -\frac{1}{j!}\Big(\frac{\mu_3}{6}\Big)^{j}\quad\text{for } S_{n,k},\qquad\qquad -\frac{1}{j!}\Big(-\frac{\mu_3}{3}\Big)^{j}\quad\text{for } T_{n,k}.
\end{align*}
Both numbers are different from zero, because $\mu_3\neq 0$.

To verify the two formulas we recall the construction of the corrections in Appendix \ref{sec:appendix_polynomials}. The correction of order $j$ is $P_j(-D)\Phi$, where $P_j(y)$ is the coefficient of $n^{-j/2}$ in the expansion of
\begin{align*}
    \exp\bigg(\sum_{r\geq 1}\frac{1}{n^{r/2}}\,\mathsf{c}_r(y)\bigg).
\end{align*}
Here $\mathsf{c}_r$ is a polynomial of degree at most $r+2$, and $\mathsf{c}_1(y)$ has the cubic term $k_3y^3/6$, where $n^{-1/2}k_3$ is the leading term of the third cumulant of the statistic; see \eqref{def:P_r_sums} and \eqref{eq:edgeworth_expanison_construction_2}. A product of $m$ of the polynomials $\mathsf{c}_r$ whose orders add up to $j$ has degree at most $j+2m$. This is less than $3j$ unless $m=j$ and all factors have the order one. Hence $P_j$ has degree at most $3j$, and the coefficient of $y^{3j}$ is $(k_3/6)^{j}/j!$. Now $(-D)^{i}\Phi=-He_{i-1}\,\phi$ for $i\geq 1$, where $He_{i-1}$ is the Hermite polynomial of degree $i-1$ with leading coefficient one. The coefficient of $x^{3j-1}$ in the correction of order $j$ is therefore $-(k_3/6)^{j}/j!$. Finally, $k_3=\mu_3$ for the normalized sum and $k_3=-2\mu_3$ for the self-normalized sum; see Section \ref{edgeworth_self-norm_sum}. For $T_{n,k}$ and $j\leq 4$ the formula can also be read off from the polynomials that are listed there. This completes the proof of the claim.

\appendix

\section{Edgeworth expansions: definitions and polynomials}\label{sec:appendix_polynomials}

\subsection{Edgeworth expansion for normalized sums}\label{edgeworht_expansion_normalized_sums}

This appendix collects the definitions of the Edgeworth polynomials that enter the correction terms $\Tilde{A}_s$ and $\Tilde{B}_s$, and, for the self-normalized sums, their explicit form up to the fourth order. We start with the statistic $S_n=n^{-1/2} \sum_{i=1}^n X_i$, where the $X_i$ are i.i.d.\ random vectors, and follow \cite{edgeworth_exp_book}. To define Edgeworth expansions, we first recall the definitions of multivariate moments and cumulants. For the remainder of this subsection, let $\textbf{X}{}=(X_1,\ldots,X_d)$ be a random vector in $\mathbb{R}^d$.

Recall that the moment generating function is given by $M_X(t)=\E e^{ \langle t, X \rangle} $ and the cumulant generating function by $\chi_X(t)=\ln\big(\E e^{\langle t,X\rangle}\big)$.

\begin{definition}
Let $\nu=(\nu_1, \ldots, \nu_d)$ be a non-negative integral vector. The \emph{$\nu$-th moment} $\mu_\nu$ is given by $\mu_\nu=\E X^\nu =\E(X_1^{\nu_1} X_2^{\nu_2} \ldots X_d^{\nu_d})$ or by the $\nu$-th coefficient of the Taylor expansion 
\begin{align*}
    M_X(t)=\sum\limits_{\nu\in\N_0^d} \mu_\nu \frac{t^\nu}{\nu !}
\end{align*}
if the power series converges. The \emph{$\abs{\nu}$-th absolute moment} is $\rho_{\abs{\nu}}=\E\Vert X\Vert^{\abs{\nu}}$, where $\norm{\cdot}$ is the Euclidean norm. 
\end{definition}

\begin{definition}
Let $\nu=(\nu_1, \ldots, \nu_d)$ be a non-negative integral vector. The \emph{$\nu$-th cumulant} of $X$ is given by
\begin{align*}
    i^{-|\nu|}D^\nu \ln \big(\E e^{ i\langle t, X\rangle} \big) (0),
\end{align*}
where $D^\nu$ is the partial derivative of order $\nu$ with respect to $t$. As usual, $\nu !=\nu_1!\cdots\nu_d!$ and $\abs{\nu}=\nu_1+\ldots+\nu_d$.
\end{definition}

\begin{remark}
Cumulants can be expressed as polynomials in the moments, by using
\begin{align*}
\ln(1+z) = \sum\limits_{n=1}^{\infty} (-1)^{n+1}\frac{1}{n}z^n \qquad (z\in\mathbb{C},~\abs{z} < 1)
\end{align*}
to obtain
\begin{align*}
\sum\limits_{\abs{\nu}\geq 1} \chi_\nu \frac{t^\nu}{\nu !} &= \ln (\E e^{\langle t, X \rangle} ) = \ln \bigg( 1+ \sum\limits_{\abs{\nu}\geq 1} \mu_\nu \frac{t^\nu}{\nu !} \bigg)\\
&= \sum\limits_{n=1}^{\infty} (-1)^{n+1}\frac{1}{n} \bigg(\sum\limits_{\abs{\nu} \geq 1} \mu_\nu \frac{t^\nu}{\nu !}\bigg)^n.
\end{align*}
Hence, if we reorder the terms on the right-hand side by collecting the terms containing the same powers of $t$, we obtain a formula for the cumulants in terms of moments:
\begin{align}\label{eq:formular_of_cumulants_in_terms_of_mmoments}
\chi_\nu= \sum\limits_{s=1}^{\vert \nu\vert} \sum c(\nu_1,\ldots,\nu_s,j_1,\ldots,j_s)\mu_{\nu_1}^{j_1}\cdots \mu_{\nu_s}^{j_s}.
\end{align}
Here the second sum runs over all $s$-tuples of non-negative integers $(j_1,\ldots,j_s)$ and all $s$-tuples of non-negative integral vectors $(\nu_1,\ldots,\nu_s)$ such that $\sum_{i=1}^s j_i \nu_i = \nu$. The argument extends to the case where not all derivatives of the characteristic function exist, by omitting the higher-order coefficients.
\end{remark}

We now define the multivariate Edgeworth expansion for normalized sums. The construction follows the same arguments as for self-normalized sums in Section \ref{edgeworth_self-norm_sum}, with $W(x)=x$ for all $x\in\R^d$. First we define the polynomials of the expansion.

Let $\textbf{X}=(X_1,\ldots,X_d)$ be a random vector in $\mathbb{R}^d$, having a finite absolute moment $\rho_{r+2}$ of order $r+2$ for some integer $r\geq 1$. Let $\chi_\nu$ denote the cumulants of $X$ for all non-negative integral vectors $\nu$ with $\abs{\nu} \leq r+2$. We set 
\begin{align}\label{def:P_r_sums}
P^{\textbf{S}_n}_r(\textbf{x}) = \sum\limits_{m=1}^r \frac{1}{m!}  \sum\limits_{\substack{(j_1,\ldots, j_m)\\ \sum_{i=1}^m j_i = r \\ 0<j_i\in \mathbb{N}}}  \sum\limits_{\substack{(\nu_1,\ldots,\nu_m) \\ \abs{\nu_i} = j_i+2 \\ \nu_i\in\N_0^d}} \frac{\chi_{\nu_1} \cdots \chi_{\nu_m}}{\nu_1 ! \cdots \nu_m !} \textbf{x}^{\nu_1 + \ldots + \nu_m}
\end{align}
for all $\textbf{x}\in \R^d$. Here the $\nu_i$ are non-negative integral vectors, and $\textbf{x}^{\nu_i}$ denotes the product $x^{\nu_i}=x_1^{\nu_{i,1}} \cdots x_d^{\nu_{i,d}}$.  For $r=0$ we set
\begin{align*}
P^{\textbf{S}_n}_0 \equiv 0
\end{align*}

\begin{remark}
The degree of the polynomial $P^{\textbf{S}_n}_r(x)$ is $3r$ and the smallest order of terms is $r+2$. The coefficients only involve $\chi_\nu$ with $\abs{\nu} \leq r+2$.
\end{remark}

We can now define the multivariate Edgeworth expansion.

\begin{definition}\label{def:Edgeworth_normalized_sums}
Let $\textbf{X}_1,\ldots,\textbf{X}_n\stackrel{i.i.d.}{\sim} \textbf{X}$ be a sequence of i.i.d.\ random vectors with $\E(\textbf{X})=0$ in $\mathbb{R}^d$ having a finite absolute moment $\rho_{p+2}$ of order $p+2$ for some integer $p\geq 1$ and let $\phi_\Sigma(x)$ be the density of the normal distribution in $\mathbb{R}^d$ with expectation 0 and covariance matrix $\Sigma=\Var \textbf{X}_i$. The \emph{Edgeworth expansion of order $p$ of $\textbf{S}_n=n^{-1/2}\sum_{i=1}^n \textbf{X}_i$} is then given by
\begin{align*}
\Phi_\Sigma + \sum\limits_{r=1}^p \frac{1}{n^{r/2}}\edgeworthpoly{r}{\textbf{S}_n}(D)\Phi_\Sigma
\end{align*}
where $\edgeworthpoly{r}{\textbf{S}_n}(D)\Phi_\Sigma(x)= P^{\textbf{S}_n}_r(-D)\Phi_\Sigma(x)$.
\end{definition}

\begin{remark}
    In the above notation the term $D^\nu \Phi_\Sigma(\textbf{x})$ stands for
    \begin{align*}
        \frac{\partial^{|\nu|}}{\partial x_1^{\nu_1}\cdots\partial x_d^{\nu_d}}\Phi_\Sigma(\textbf{x}).
    \end{align*}
\end{remark}
The Edgeworth expansion is a signed measure that approximates the law of $\textbf{S}_n$. Its density is
\begin{align*}
    \phi_\Sigma + \sum\limits_{r=1}^p \frac{1}{n^{r/2}} P^{\textbf{S}_n}_r(-D)\phi_\Sigma.
\end{align*}
The Edgeworth expansion need not be a probability measure, because its density can become negative. Under the Cram\'{e}r condition and $p+2$ finite moments it approximates the distribution of $\textbf{S}_n$ uniformly over convex sets with an error $o(n^{-p/2})$, see \cite[pp.~208--215]{edgeworth_exp_book}. This classical result is not used in our proofs.

\begin{remark}
    In the univariate case $P^{S_n}_r(-D)\Phi_\sigma$ is $\phi_\sigma$ times a polynomial of degree $3r-1$, whose coefficients are, up to numerical factors, products of moments of $X$ of order at most $r+2$. This is an immediate consequence of the fact that the derivatives of $\phi$ are $\phi$ times Hermite polynomials.
\end{remark}
\begin{remark}
    Let $X_1, \ldots X_n\stackrel{i.i.d.}{\sim}X$ be a sequence of i.i.d.\ random variables in $\R$. Then $P^{S_n}_1(x)=\nu_3 x^3/6$, where $\Var X=\sigma^2$ and $\nu_3=\mu_3=\E X^3 $. Thus the Edgeworth expansion of order 1 of $\P(S_n\leq x)$ is given by
    \begin{align}\label{eq:edgworht_exp_sums_order_1}
        \Phi\Big(\frac{x}{\sigma}\Big) +  \frac{1}{n^{1/2}}\edgeworthpoly{1}{S_n}(D)\Phi\Big(\frac{x}{\sigma}\Big)= \Phi_\sigma(x) -\frac{\nu_3}{6\sigma^2\sqrt{n}}\bigg(\frac{x^2}{\sigma^2}-1\bigg)\phi_\sigma(x).
    \end{align}
\end{remark}

\subsection{Edgeworth expansion for self-normalized sums}\label{edgeworth_self-norm_sum}
In the previous section, we defined Edgeworth expansions for $\textbf{S}_n=n^{-1/2}\sum_{i=1}^n \textbf{X}_i$, where $\textbf{X}_i$ are i.i.d.\ random vectors in $\R^d$ with $\Var \textbf{X}_i =\Sigma$ and $\E(\textbf{X}_i)=0$. In this case, the Edgeworth expansions of order $s$ depend on the first $s+2$ moments, in particular on $\Sigma$. In some cases, one would like to normalize this so that $\Var X_{i,k} =1$ for $1\leq k \leq d$, that is, each component of the vector is normalized. This is easy if $\Var X_{i,k} $ are known for all $1\leq k \leq d$. If the componentwise variances are not known, we can use an estimator for them, scale each component with it, and try again to find an Edgeworth expansion. The goal of this section is to define an expansion for such a statistic by following the ideas and arguments given in \cite{edgeworth_hall_book} and \cite{edgeworth_of_functions_paper}.

Assume we have a sequence of i.i.d.\ random vectors $\textbf{X}_1,\ldots, \textbf{X}_n\stackrel{i.i.d.}{\sim}\textbf{X}$ in $\R^d$ with $\E \textbf{X} =0$. We first define a sequence of random vectors in $\R^{2d}$ by
\begin{align*}
    \Tilde{X}_{i,j} = \begin{cases}
         X_{i,k}   & \text{if}\quad 2 k -1= j\\
         X_{i,k}^2 & \text{if}\quad 2 k= j,
    \end{cases}
\end{align*}
where $1\leq i \leq n$ and $1\leq j \leq 2d$. The random vectors  $(\Tilde{\textbf{X}}_i)_{i=1}^n$ are again i.i.d.\ and have expectation $\Tilde{\mu}=\E \tilde{\textbf{X}}_i $. The vector $\Tilde{\mu}$ has the following structure:
\begin{align*}
    \Tilde{\mu}_i= \begin{cases}
       0& \text{if}\quad i\mod 2 \equiv 1\\
       \Var X_{1,i/2} & \text{if} \quad i\mod 2 \equiv 0.
    \end{cases}
\end{align*}
We consider the function $W: \R^{2d}\longrightarrow \R^d$ given by
\begin{align*}
    &W: \R^{2d}\longrightarrow \R^d\notag\\
    &(w_i)_{i=1}^{2d} \longmapsto \big(A(w_{2i-1}, w_{2i})\big)_{i=1}^d,
\end{align*}
where 
\begin{align*}
    A(x,y)= \frac{x}{\sqrt{y}}.
\end{align*}
We have $W\in\mathcal{C}^\infty(U)$ for some neighbourhood $U$ of $\E \Tilde{\textbf{X}_i} $, because $\Var X_{i,k} >0$, and $W(\Tilde{\mu})=0$.
Set
\begin{align}\label{eq:tn_edgeworth_bivariate_expample}
    \textbf{T}_n=\big(T_{n,k}\big)_{1\leq k \leq d}= \sqrt{n} W\Bigg(\frac{1}{n}\sum_{i=1}^n \Tilde{\textbf{X}}_i  \Bigg) = \Bigg( \frac{\sum_{i=1}^n X_{i,k}}{(\sum_{i=1}^n X_{i,k}^2)^{1/2}} \Bigg)_{k=1}^d,
\end{align}
which is a statistic whose componentwise  asymptotic variance equals $1$. We now construct an Edgeworth expansion for $\textbf{T}_n$. The following theorem states the existence and the approximation properties of Edgeworth expansions of statistics of the form $W(\Bar{\textbf{X}})$:

\begin{theorem}\label{thm:stud_edgeworth}
    Let $\textbf{X}_1,\ldots,\textbf{X}_n\stackrel{i.i.d.}{\sim}\textbf{X}$ be a sequence of i.i.d.\ random vectors in $\R^d$ such that 
    \begin{align*}
        \limsup_{\norm{t}\longrightarrow \infty} \abs{\E \exp(i \langle \textbf{X}, t\rangle) } < 1
    \end{align*}
    and $\E \norm{\textbf{X}}^{s+2} < \infty$ for some $s\in\N$ . Furthermore, let $W: \R^d \longrightarrow \R^{d'}$ be a function, and set $M=V\Sigma V^{\top}$ and
    \begin{align*}
        V=\big(V_{i,j}\big)_{\substack{1\leq i \leq d';\\1\leq j \leq d}}=\bigg(\frac{\partial W_i}{\partial x_j}(\mu)\bigg)_{\substack{1\leq i \leq d';\\1\leq j \leq d}}.
    \end{align*}
    Assume that the following conditions hold:
    \begin{itemize}
        \item $W\in \mathcal{C}^{s+2}(U)$ for some neighbourhood $U$ of $\mu=\E \textbf{X} \in\R^{d}$
        \item $W(\mu)=0$
        \item $M=V\Sigma V^{\top}$ is positive definite.
    \end{itemize}  
    Then 
    \begin{align*}
        \sup_{C\in \mathcal{C}} \Big\vert\P\big(\textbf{S}_n\in C\big)-\Phi_M(C)-\sum_{r=1}^s\frac{1}{n^{r/2}} \int_C\edgeworthpoly{r}{\textbf{S}_n}(D)\phi_M(x)dx\Big\vert= o(n^{-s/2}),
    \end{align*}
    where $\textbf{S}_n=(S_{n,k})_{k=1}^{d'}=\sqrt{n}W(\Bar{\textbf{X}})$, $\mathcal{C}=\lbrace C \in \mathcal{B}(\R^{d'})| C ~\text{convex} \rbrace$ and the $\edgeworthpoly{r}{\textbf{S}_n}$ are $d'$-variate polynomials of degree at most $3r$ with coefficients depending on the first $r+2$ moments of $\textbf{X}$. 
\end{theorem}
\begin{proof}
    For a detailed construction in the univariate case see \cite[pp.~52--68]{edgeworth_hall_book} and for the proof see \cite{edgeworth_of_functions_paper}.
\end{proof}


\begin{remark}
    The coefficients consist of products of cumulants and of partial derivatives of $W$. To see this, consider the Taylor expansion of $W:\R^d\longrightarrow \R^{d'}$ at $\mu$ for each component, i.e.
    \begin{align*}
        S_{n,k} \approx \sqrt{n}W_k(\mu)+ \sum_{i=1}^d a_{k,i} Z_{i} + \ldots+ n^{-(s-1)/2}\frac{1}{s!}\sum_{i_1=1}^d \cdots\sum_{i_s=1}^d a_{k,i_1\ldots i_s} Z_{i_1} \cdots Z_{i_s},
    \end{align*}
    where
    \begin{align*}
        Z_{i}=\sqrt{n}(\Bar{\textbf{X}}_i-\mu_i)
    \end{align*}
    and 
    \begin{align*}
        a_{k,i_1\ldots i_j}=\frac{\partial^j}{\partial x_{i_1}\cdots \partial x_{i_j}} W_k(\textbf{x}) \Big|_{\textbf{x}=\mu}.
    \end{align*}
    The error for each component is of order $n^{-s/2}$, and one expects that the difference between the distributions of $\textbf{S}_n$ and its Taylor expansion is also of order $n^{-s/2}$. Therefore, we replace $\textbf{S}_n$ with its Taylor expansion in the construction, which in turn gives us the desired form of the coefficients because the moments of the Taylor expansion are of the desired form. For more details, see \cite[p.~59]{edgeworth_hall_book} or \cite[pp.~435--436]{edgeworth_of_functions_paper}. Both constructions are in the univariate case, but for the multivariate case we approximate each component by its Taylor expansion and use the multivariate version of the characteristic function (as done for $n^{-1/2}\sum_{i=1}^n \textbf{X}_i$ in \cite{edgeworth_exp_book}).
\end{remark}



Next we construct the univariate Edgeworth expansion explicitly for the statistic
\begin{align*}
    T_n=\sqrt{n}\,W\Big(\frac{1}{n}\sum_{i=1}^n X_i\Big),
\end{align*}
where $X_1,\ldots, X_n$ are i.i.d.\ random vectors in $\R^d$ with mean $\mu$ and $W:\R^d\longrightarrow \R$ is a smooth function with $W(\mu)=0$. To do this, we argue as in the standard construction of Edgeworth expansions. First recall that the cumulants of a random variable $T_n$ are given as coefficients of the power series of 
\begin{align*}
    \ln\big(M_{T_n}(t)\big)=\ln\big(\E \exp(itT_n) \big)= \sum_{j=1}^\infty \chi_{j,n} \frac{(it)^j}{j!},
\end{align*}
which gives
\begin{align}\label{eq:edgeworth_expanison_construction_1}
    M_{T_n}(t)= \exp\bigg( \sum_{j=1}^\infty \chi_{j,n} \frac{(it)^j}{j!}\bigg).
\end{align}  
Next we assume that the $j$-th cumulant $\chi_{j,n}$ is of the form
\begin{align}\label{eq:form_of_cumulants_of_Sn}
    \chi_{j,n}= n^{-(j-2)/2}\bigg(\sum_{k=1}^\infty k_{j,k} n^{-(k-1)} \bigg),
\end{align}
where $k_{1,1}=0$, $k_{2,1}=1$ and the other coefficients $k_{j,k}$ depend only on the derivatives of $W$. Furthermore, we can assume that $k_{j,k}$ depends only on the first $j$ moments of $T_n$ and only a finite number (independent of $n$) of them are nonzero, because during the proof of the Edgeworth expansion it is shown that we can without loss of generality truncate the $\Vert \textbf{X}_i\Vert $ at $\sqrt{n}$. An easy way to calculate the desired expression of the cumulants $\chi_{j,n}$ is to use a Taylor expansion for $T_n=W(\Bar{X})$ and to calculate an approximation for the moments of $T_n$ by sorting with respect to the powers of $n$. We then use that the cumulants are polynomials in the moments to obtain the desired result. For details, see \cite[pp.~53--55]{edgeworth_hall_book} or Theorem 2.1 in \cite{edgeworth_hall_book}. For example 
\begin{align}\label{eq:cumulant_approximation_of_Sn}
   &\chi_{1,n}=\E T_n =\frac{1}{2\sqrt{n}}\sum_{i=1}^d \sum_{j=1}^d a_{i,j}\mu_{i,j}+ O\bigg(\frac{1}{n}\bigg),\notag\\
   &\chi_{2,n}=\E T_n^2 -\E^2 T_n =\sum_{i=1}^d \sum_{j=1}^d a_i a_j\mu_{i,j}+ O\bigg(\frac{1}{n}\bigg), \notag\\
   &\chi_{3,n}=\E T_n^3 -3\E T_n^2 \E T_n +2\E^3 T_n+ O\bigg(\frac{1}{n}\bigg)\notag\\
   &~~~~~= \frac{1}{\sqrt{n}}\Bigg[\sum_{i=1}^d \sum_{j=1}^d \sum_{k=1}^d a_i a_j a_k\mu_{i,j,k}+ 3 \sum_{i=1}^d \sum_{j=1}^d \sum_{k=1}^d \sum_{l=1}^d a_i a_j a_{k,l} \mu_{i,k} \mu_{j,l} \Bigg]+ O\bigg(\frac{1}{n}\bigg)
\end{align}
where
\begin{align*}
    &a_{j_1,\ldots,j_i}=\pdv{}{x_{j_1} \ldots x_{j_i}} W(x)\Big|_{x=\mu}, & 1 \leq j_1, \ldots, j_i \leq d\\
    &\mu_{j_1,\ldots,j_i} = \E\big(X_{j_1}\cdots X_{j_i}\big), & 1 \leq j_1, \ldots, j_i \leq d.
\end{align*}
Using \eqref{eq:form_of_cumulants_of_Sn} in \eqref{eq:edgeworth_expanison_construction_1} we obtain
\begin{align}\label{eq:edgeworth_expanison_construction_2}
    M_{T_n}(t)&=\exp\bigg( \sum_{j=1}^\infty \frac{(it)^j}{j!}n^{-(j-2)/2}\bigg(\sum_{k=1}^\infty k_{j,k} n^{-(k-1)} \bigg) \bigg)\notag\\
    &= \exp\bigg( \sum_{j=1}^\infty \sum_{k=1}^\infty \frac{(it)^j}{j!}k_{j,k} n^{-(j+2k-4)/2} \bigg)\notag\\
    &=  \exp\big(-t^2/2\big) \exp\Bigg( \sum_{r=1}^\infty n^{-r/2}\sum_{\substack{j,k\geq 1\\ j+2k-4=r}} \frac{(it)^j}{j!}k_{j,k}  \Bigg)\notag\\
    &=  \exp\big(-t^2/2\big)\Bigg[1+\sum_{m=1}^{\infty}\frac{1}{m!}\bigg( \sum_{r=1}^\infty n^{-r/2}\sum_{\substack{j,k\geq 1\\ j+2k-4=r}} \frac{(it)^j}{j!}k_{j,k}  \bigg)^m \Bigg]\notag\\
    &= \exp\big(-t^2/2\big) \bigg[1+\sum_{r=1}^\infty\frac{1}{n^{r/2}} P^{T_n}_r(it) \bigg],
\end{align}
where $P^{T_n}_r$ is a polynomial of degree at most $3r$, whose coefficients only depend on the $k_{j,k}$. Noting that the characteristic function of a random variable is the Fourier--Stieltjes transform of its distribution function, we can invert this transform term by term in \eqref{eq:edgeworth_expanison_construction_2} and obtain the Edgeworth expansion
\begin{align*}
    \Phi+\sum_{r=1}^\infty\frac{1}{n^{r/2}} P^{T_n}_r(-D) \Phi=\Phi+\sum_{r=1}^\infty\frac{1}{n^{r/2}} \edgeworthpoly{r}{T_n}(D) \Phi
\end{align*}
of $T_n$. Here $\edgeworthpoly{r}{T_n}$ is a polynomial of degree at most $3r$, whose coefficients only depend on $k_{j,k}$. As in the case of $S_n=n^{-1/2} \sum_{i=1}^n X_i$, the Edgeworth expansion is a signed measure with density
\begin{align*}
    \phi(x)+\sum_{r=1}^\infty\frac{1}{n^{r/2}} P^{T_n}_r(-D) \phi(x) = \phi(x)+\sum_{r=1}^\infty\frac{1}{n^{r/2}} \edgeworthpoly{r}{T_n}(x)  \phi(x).
\end{align*}
\begin{remark}
    The $k_{j,k}$ depend on products of moments and partial derivatives of $W$, because they are constructed using the Taylor expansion of $W(\Bar{X})$.
\end{remark}

\begin{remark}
    We calculate the polynomial $P_r^{T_n}$ for $r=1,2,3,4$. We have 
    \begin{align*}
        P_1^{T_n}(x)&=\sum_{\substack{j,k\geq 1\\ j+2k-4=1}} \frac{x^j}{j!}k_{j,k}=k_{1,2}x+\frac{1}{3!}k_{3,1}x^3=k_{1,2}x+\frac{1}{6}k_{3,1}x^3,
    \end{align*}
    because $m=1$ is the only way to obtain first-order correction terms. Next we have
    \begin{align}\label{eq:self_norm_sum_2nd_order_edgeworth_polynomial}
        P_2^{T_n}(x)&=\sum_{\substack{j,k\geq 1\\ j+2k-4=2}} \frac{x^j}{j!}k_{j,k}+\frac{1}{2}\bigg( \sum_{\substack{j,k\geq 1\\ j+2k-4=1}} \frac{x^j}{j!}k_{j,k}\bigg)^2\notag\\
        &=\frac{1}{2!}k_{2,2}x^2 +\frac{1}{4!}k_{4,1}x^4+ \frac{1}{2!}\Big(k_{1,2}x+\frac{1}{3!}k_{3,1}x^3\Big)^2\notag\\
        &=\frac{1}{2}\big(k_{2,2}+k_{1,2}^2\big) x^2+\Big(\frac{1}{24}k_{4,1}+\frac{1}{6}k_{3,1}k_{1,2} \Big)x^4+k_{3,1}^2\frac{1}{72} x^6.
    \end{align}
    For $r=3$ we have
    \begin{align}\label{eq:self_norm_sum_3rd_order_edgeworth_polynomial}
        P_3^{T_n}(x)&=\sum_{\substack{j,k\geq 1\\ j+2k-4=3}} \frac{x^j}{j!}k_{j,k}+2\frac{1}{2!}\bigg(\sum_{\substack{j,k\geq 1\\ j+2k-4=2}} \frac{x^j}{j!}k_{j,k}\bigg)\bigg(\sum_{\substack{j,k\geq 1\\ j+2k-4=1}} \frac{x^j}{j!}k_{j,k} \bigg)\notag\\
        &\quad +\frac{1}{3!}\bigg( \sum_{\substack{j,k\geq 1\\ j+2k-4=1}} \frac{x^j}{j!}k_{j,k}\bigg)^3\notag\\
        &= k_{1,3}x+ \frac{1}{3!}k_{3,2}x^3+\frac{1}{5!}k_{5,1}x^5+ 2\frac{1}{2!}\Big( \frac{1}{2!}k_{2,2}x^2 +\frac{1}{4!}k_{4,1}x^4\Big) \Big(k_{1,2}x+\frac{1}{3!}k_{3,1}x^3 \Big)\notag\\
        &\quad+ \frac{1}{3!}\Big(k_{1,2}x+\frac{1}{3!}k_{3,1}x^3 \Big)^3\notag\\
        &=k_{1,3}x+\Big(\frac{1}{6}k_{3,2}+\frac{1}{2}k_{1,2}k_{2,2}+\frac{1}{6}k_{1,2}^3 \Big)x^3+\Big(\frac{1}{120} k_{5,1}+\frac{1}{12}k_{2,2}k_{3,1}+\frac{1}{24}k_{4,1}k_{1,2}\notag\\
        &\quad+3\frac{1}{(3!)^2} k_{1,2}^2k_{3,1}\Big)x^5+\Big(\frac{1}{144}k_{4,1}k_{3,1}+3\frac{1}{(3!)^3}k_{1,2}k_{3,1}^2\Big)x^7+\frac{1}{(3!)^4} k_{3,1}^3 x^9\notag\\
        &=k_{1,3}x+\Big(\frac{1}{6}k_{3,2}+\frac{1}{2}k_{1,2}k_{2,2}+\frac{1}{6}k_{1,2}^3 \Big)x^3+\Big(\frac{1}{120} k_{5,1}+\frac{1}{12}k_{2,2}k_{3,1}+\frac{1}{24}k_{4,1}k_{1,2}\notag\\
        &\quad+\frac{1}{12} k_{1,2}^2k_{3,1}\Big)x^5+\Big(\frac{1}{144}k_{4,1}k_{3,1}+\frac{1}{72}k_{1,2}k_{3,1}^2\Big)x^7+\frac{1}{1296} k_{3,1}^3 x^9.
    \end{align}
    For the $4$-th Edgeworth polynomial we have
    \begin{align}\label{eq:self_norm_sum_4th_order_edgeworth_polynomial}
        P_4^{T_n}(x)&=\sum_{\substack{j,k\geq 1\\ j+2k-4=4}} \frac{x^j}{j!}k_{j,k}+2\frac{1}{2!}\bigg(\sum_{\substack{j,k\geq 1\\ j+2k-4=3}} \frac{x^j}{j!}k_{j,k}\bigg)\bigg(\sum_{\substack{j,k\geq 1\\ j+2k-4=1}} \frac{x^j}{j!}k_{j,k} \bigg)\notag\\
        &\quad +\frac{1}{2!}\bigg( \sum_{\substack{j,k\geq 1\\ j+2k-4=2}} \frac{x^j}{j!}k_{j,k}\bigg)^2+3 \frac{1}{3!} \bigg( \sum_{\substack{j,k\geq 1\\ j+2k-4=1}} \frac{x^j}{j!}k_{j,k}\bigg)^2\bigg( \sum_{\substack{j,k\geq 1\\ j+2k-4=2}} \frac{x^j}{j!}k_{j,k}\bigg)\notag\\
        &\quad + \frac{1}{4!}\bigg( \sum_{\substack{j,k\geq 1\\ j+2k-4=1}} \frac{x^j}{j!}k_{j,k}\bigg)^4\notag\\
        &=\frac{1}{2!}k_{2,3}x^2+\frac{1}{4!}k_{4,2}x^4+\frac{1}{6!}k_{6,1}x^6+\Big(k_{1,3}x+ \frac{1}{3!}k_{3,2}x^3+\frac{1}{5!}k_{5,1}x^5 \Big)\Big(k_{1,2}x+\frac{1}{3!}k_{3,1}x^3 \Big)\notag\\
        &\quad+\frac{1}{2}\Big(\frac{1}{2!}k_{2,2}x^2 +\frac{1}{4!}k_{4,1}x^4 \Big)^2 + \frac{1}{2}\Big(k_{1,2}x+\frac{1}{3!}k_{3,1}x^3 \Big)^2\Big(\frac{1}{2!}k_{2,2}x^2 +\frac{1}{4!}k_{4,1}x^4\Big)\notag\\
        &\quad+\frac{1}{24}\Big( k_{1,2}x+\frac{1}{3!}k_{3,1}x^3\Big)^4\notag\\
        &=\Big(\frac{1}{2}k_{2,3}+ k_{1,3}k_{1,2} \Big)x^2+\Big( \frac{1}{24}k_{4,2}+\frac{1}{6}k_{1,3}k_{3,1}+\frac{1}{6}k_{3,2}k_{1,2}+\frac{1}{8}k_{2,2}^2+\frac{1}{4}k_{1,2}^2k_{2,2}+\frac{1}{24}k_{1,2}^4 \Big)x^4\notag\\
        &\quad+\Big(\frac{1}{720}k_{6,1}+\frac{1}{36}k_{3,2}k_{3,1}+\frac{1}{120}k_{5,1}k_{1,2}+\frac{1}{48}k_{2,2}k_{4,1}+\frac{1}{48}k_{1,2}^2k_{4,1}\notag\\
        &\quad+\frac{1}{12}k_{1,2}k_{3,1}k_{2,2}+\frac{1}{36}k_{1,2}^3k_{3,1} \Big)x^6\notag\\
        &\quad+\Big(\frac{1}{720} k_{5,1} k_{3,1}+\frac{1}{1152}k_{4,1}^2+\frac{1}{144}k_{1,2}k_{3,1}k_{4,1}+\frac{1}{144}k_{3,1}^2k_{2,2}+\frac{1}{144}k_{1,2}^2k_{3,1}^2\Big)x^8\notag\\
        &\quad+ \Big(\frac{1}{1728}k_{3,1}^2k_{4,1}+\frac{1}{1296}k_{1,2}k_{3,1}^3 \Big)x^{10}+\frac{1}{31104}k_{3,1}^4 x^{12}.
    \end{align}
\end{remark}

\begin{remark}
    Assume that $T_n=\sqrt{n}\,W\big(n^{-1}\sum_{i=1}^nX_i,\,n^{-1}\sum_{i=1}^nX_i^2\big)$ with $W(x,y)=\frac{x}{\sqrt{y}}$, $\E X =0$ and $\sigma^2=\Var X $. The Edgeworth expansion of $T_n$ is then given by
    \begin{align*}
        \P\big(T_n\leq x)=\Phi(x)+\frac{1}{\sqrt{n}}\edgeworthpoly{1}{T_n}\big(D\big)\Phi(x)+o\big(n^{-1/2}\big),
    \end{align*}
    where the error is uniform in $x$. It is easy to calculate $\edgeworthpoly{1}{T_n}$ in this case, as the only way to obtain a power of $n^{-1/2}$ is if $m=1$ and $j+2k=5$ in \eqref{eq:edgeworth_expanison_construction_2}. Thus, $P^{T_n}_1(x)=\frac{x^1}{1!}k_{1,2}+\frac{x^3}{3!}k_{3,1}=x k_{1,2}+\frac{x^3}{6}k_{3,1}$. We have
    \begin{align*}
        &a_1=\pdv{W}{x}~(0,\sigma^2)=\frac{1}{\sqrt{y}}(0,\sigma^2)=\frac{1}{\sigma}\\
        &a_2=\pdv{W}{y}~(0,\sigma^2)=-\frac{x}{2 y^{3/2}}(0,\sigma^2)=0\\
        &a_{1,1}=\pdv[2]{W}{x}~(0,\sigma^2)=0 \\
        &a_{1,2}=a_{2,1}=\pdv{W}{x}{y}~(0,\sigma^2)=\pdv{W}{y}{x}(0,\sigma^2)= -\frac{1}{2y^{3/2}}(0,\sigma^2)=-\frac{1}{2\sigma^{3}} \\
        &a_{2,2}=\pdv[2]{W}{y}~(0,\sigma^2)=\frac{3x}{4y^{5/2}}(0,\sigma^2)=0 \\
    \end{align*}
    Using the calculations in \eqref{eq:cumulant_approximation_of_Sn} we have
    \begin{align*}
        k_{1,2}&= \frac{1}{2}\sum_{i=1}^2 \sum_{j=1}^2 a_{i,j}\mu_{i,j}\\
        &=\frac{1}{2}\bigg[\pdv[2]{W}{x}~(0,\sigma^2) \E X^2 +2\pdv{W}{x}{y}~(0,\sigma^2)\E X^3 +\pdv[2]{W}{y}~(0,\sigma^2) \E X^4 \bigg]\\
        &= - \frac{1}{2\sigma^3} \E X^3 
    \end{align*}
    and 
    \begin{align*}
        k_{3,1}&=\sum_{i=1}^2 \sum_{j=1}^2 \sum_{k=1}^2 a_i a_j a_k\mu_{i,j,k}+ 3 \sum_{i=1}^2 \sum_{j=1}^2 \sum_{k=1}^2 \sum_{l=1}^2 a_i a_j a_{k,l} \mu_{i,k} \mu_{j,l}\\
        &= \bigg(\frac{1}{\sigma}\bigg)^3 \E X^3  +3 \bigg(\frac{1}{\sigma}\bigg)^2\sum_{1\leq k\neq l\leq 2}  a_{k,l} \mu_{1,k} \mu_{1,l}\\
        &= \bigg(\frac{1}{\sigma}\bigg)^3 \E X^3  -6 \bigg(\frac{1}{\sigma}\bigg)^2  \frac{1}{2\sigma^{3}}\E X^3 \sigma^2\\
        &= -2 \frac{1}{\sigma^3}  \E X^3 ,
    \end{align*}
    which gives
    \begin{align*}
        P_1^{T_n}(x)= - \frac{1}{2\sigma^3} \E X^3  x - 2 \frac{1}{\sigma^3} \E X^3 \frac{x^3}{6}.
    \end{align*}
    Therefore
    \begin{align*}
        \P\big(T_n\leq x)&=\Phi(x)+\frac{1}{\sqrt{n}}P^{T_n}_1\big(-D\big)\Phi(x)+o\big(n^{-1/2}\big)\\
        &=\Phi(x)+\frac{\mu_3}{\sqrt{n}}\bigg[ \frac{1}{2\sigma^3} \phi(x) +  \frac{1}{3 \sigma^3} D^2\phi(x) \bigg]+o\big(n^{-1/2}\big)\\
        &=\Phi(x)+\frac{\mu_3}{\sigma^3\sqrt{n}}\Bigg[ \frac{1}{2} + \frac{1}{3}(x^2-1) \Bigg]\phi(x)+o\big(n^{-1/2}\big)\\
        &=\Phi(x)+\frac{\mu_3}{6\sigma^3\sqrt{n}}\big[2 x^2 +  1 \big]\phi(x)+o\big(n^{-1/2}\big),
    \end{align*}
    where $\mu_3=\E X^3 $. For reference, see \cite[pp.~70--74]{edgeworth_hall_book}.
\end{remark}

\subsubsection{The second order}
    Next we compute the second-order Edgeworth polynomial of $T_n$. Recall that $\E X_i =0$. We may assume that $\Var X=1$, because
    \begin{align*}
        \frac{\sum_{i=1}^n X_i}{\sqrt{\sum_{i=1}^n X_i^2}}=\frac{\sum_{i=1}^n \frac{1}{\sigma} X_i}{\sqrt{\sum_{i=1}^n \big(\frac{X_i}{\sigma}\big)^2}}
    \end{align*}
    We follow the procedure of \cite[pp.~70--74]{edgeworth_hall_book}. We first note that the Taylor expansion of $(1+x)^{-1/2}$ at $0$ for $x\geq 0$ is given by
    \begin{align*}
        \frac{1}{\sqrt{1+x}}&=1-\frac{1}{2} x + \frac{3}{8} x^2+ O(x^3).
    \end{align*}
    Therefore,
    \begin{align*}
        T_n&=\frac{\sum_{i=1}^n X_i}{\sqrt{\sum_{i=1}^nX_i^2}}=\frac{\frac{1}{\sqrt{n}}\sum_{i=1}^n X_i}{\sqrt{1+\frac{1}{n}\sum_{i=1}^n(X_i^2-1)}}\\
        &=S_n \bigg(1-\frac{1}{2}\frac{1}{n} \sum_{i=1}^n (X_i^2-1)+ \frac{3}{8}\bigg(\frac{1}{n}\sum_{i=1}^n(X_i^2-1)\bigg)^2+ O_p\big(n^{-3/2}\big) \bigg),
    \end{align*}
    because $n^{-1/2} \sum_{i=1}^n (X_i^2-1) =O_\P(1)$ due to Markov's inequality. For the further computation we will disregard the error term, because it is shown in the proof of the Edgeworth expansion that it can be omitted.
    
    Next we calculate approximations for the first four moments of $T_n$. To do this we first note that
    \begin{align}\label{eq:moment_approximation_self_norm_sums}
        \E\bigg(S_n^k \bigg(\frac{1}{n} \sum_{i=1}^n (X_i^2-1)\bigg)^m\bigg)=O\big(n^{\lfloor (k+m)/2\rfloor -m-k/2}\big),
    \end{align}
    where $m,k\in\N$, because
    \begin{align*}
        \E\bigg( & S_n^k \bigg(\frac{1}{n} \sum_{i=1}^n (X_i^2-1)\bigg)^m\bigg)\\
        &=\frac{1}{n^{k/2+m}}\sum_{i_1,\ldots,i_{m+k}=1}^n \E\big(X_{i_1}\cdots X_{i_k} (X_{i_{k+1}}^2-1)\cdots (X_{i_{m+k}}^2-1) \big) \\
        &=\frac{1}{n^{k/2+m}} \sum_{\substack{1\leq i_1,\ldots,i_{m+k} \leq n\\ |\lbrace i_1,\ldots, i_{k+m} \rbrace |\leq \lfloor (k+m)/2\rfloor }} \E\big(X_{i_1}\cdots X_{i_k} (X_{i_{k+1}}^2-1)\cdots (X_{i_{m+k}}^2-1) \big)\\
        &=O\big( n^{\lfloor (k+m)/2\rfloor - m-k/2}\big).
    \end{align*}
    Here we used $\E X_i =\E(X^2-1)=0$. The condition $|\lbrace i_1, \ldots, i_{k+m}\rbrace| \leq \lfloor (k+m)/2\rfloor$ means that each index $i_j$ appears at least twice in each summand.

    We can now compute the moments. For the expectation we have
    \begin{align*}
        \E T_n &=-\frac{1}{2}\frac{1}{n^{1/2}} \E X^3  + \frac{3}{8} \frac{1}{n^{3/2}} \big(\E X^5-2\E X^3\big)+ O(n^{-3/2})\\
        &  =-\frac{1}{2}\frac{1}{n^{1/2}} \E X^3 + O(n^{-1}).
    \end{align*}
    We compute the approximation for the second moment by using $(a+b+c)^2=a^2+b^2+c^2+2ab+2ac+2bc$ and \eqref{eq:moment_approximation_self_norm_sums} for $k=2$ and $m=3,4$:
    \begin{align*}
        \E T_n^2 &=\E\Bigg[S_n \bigg(1-\frac{1}{2}\frac{1}{n} \sum_{i=1}^n (X_i^2-1)+ \frac{3}{8}\bigg(\frac{1}{n}\sum_{i=1}^n(X_i^2-1)\bigg)^2\bigg) \Bigg]^2+O(n^{-3/2})\\
        &=\E\Bigg[S_n^2 \bigg(1+ \frac{1}{4}\bigg(\frac{1}{n}\sum_{i=1}^n (X_i^2-1)\bigg)^2+ \frac{3}{4}\bigg(\frac{1}{n}\sum_{i=1}^n(X_i^2-1)\bigg)^2\\
        &-\frac{1}{n} \sum_{i=1}^n (X_i^2-1)\bigg)\Bigg]+O(n^{-3/2})\\
        &=\E\Bigg[S_n^2 \bigg(1-  \frac{1}{n} \sum_{i=1}^n (X_i^2-1)+\bigg(\frac{1}{n}\sum_{i=1}^n (X_i^2-1)\bigg)^2\bigg)\Bigg]+O(n^{-3/2})\\
        &=1- \frac{1}{n} \big(\E X^4 -1 \big) + \frac{1}{n^3}  \sum_{\substack{i,j=1\\i\neq j }}^n \Big[\E\big(X_i^2 (X_j^2-1)^2\big)+ 2\E\big(X_i(X_i^2-1)X_j (X_j^2-1)\big) \Big]\\
        & + \frac{1}{n^3}  \sum_{i=1}^n \E\big(X_i^2 (X_i^2-1)^2\big)+O(n^{-3/2}) \\
        &=1- \frac{1}{n} \big(\E X^4 -1 \big)+ \frac{1}{n}\big(\E X^4 -1\big)+ 2 \frac{1}{n}\E^2 X^3  +O(n^{-3/2}) \\
        &=1+ 2\frac{1}{n}\E^2 X^3 +O(n^{-3/2}).
    \end{align*}
    For the approximation of the third moment we use \eqref{eq:moment_approximation_self_norm_sums} with $k=3$ and $m=2,\ldots,6$ to omit nearly all terms:
    \begin{align*}
        \E T_n^3 &=\E\Bigg[S_n\bigg(1-\frac{1}{2}\frac{1}{n} \sum_{i=1}^n (X_i^2-1)+ \frac{3}{8}\bigg(\frac{1}{n}\sum_{i=1}^n (X_i^2-1)\bigg)^2\bigg) \Bigg]^3+O\big(n^{-3/2}\big)\\
        &=\E\Bigg[S_n^3\bigg(1-\frac{3}{2}\frac{1}{n} \sum_{i=1}^n (X_i^2-1)\bigg) \Bigg]+O\big(n^{-3/2}\big)\\
        &=\frac{1}{\sqrt{n}}\E X^3 -\frac{3}{2}\frac{1}{n^{5/2}}\sum_{\substack{i,j=1\\i\neq j }}^n 3 \E\big(X_i^2 (X_j^2-1)X_j\big)- \frac{3}{2}\frac{1}{n^{5/2}}  \sum_{i=1}^n \E\big(X_i^3 (X_i^2-1)\big)+O\big(n^{-3/2}\big) \\
        &=\frac{1}{\sqrt{n}}\E X^3 -\frac{9}{2}\frac{1}{n^{1/2}}\E X^3 +O\big(n^{-3/2}\big)\\
        &=-\frac{7}{2}\frac{1}{n^{1/2}}\E X^3 + O(n^{-3/2}\big)
    \end{align*}
    The fourth moment can be approximated by using \eqref{eq:moment_approximation_self_norm_sums} with $k=4$ and $m=3,\ldots,8$ to omit nearly all terms:
    \begin{align*}
        \E T_n^4 &=\E\Bigg[S_n\bigg(1-\frac{1}{2}\frac{1}{n} \sum_{i=1}^n (X_i^2-1)+ \frac{3}{8}\bigg(\frac{1}{n}\sum_{i=1}^n (X_i^2-1)\bigg)^2\bigg) \Bigg]^4+O\big(n^{-3/2}\big)\\
        &=\E\Bigg[S_n^4\bigg(1- 4 \frac{1}{2}\frac{1}{n} \sum_{i=1}^n (X_i^2-1)+\bigg(\binom{4}{2}\frac{1}{4}+4\frac{3}{8} \bigg) \bigg(\frac{1}{n}\sum_{i=1}^n (X_i^2-1)\bigg)^2\bigg) \Bigg]+O\big(n^{-3/2}\big)\\
        &=\E\Bigg[S_n^4\bigg(1- 2\frac{1}{n} \sum_{i=1}^n (X_i^2-1)+3 \bigg(\frac{1}{n}\sum_{i=1}^n (X_i^2-1)\bigg)^2 \bigg)\Bigg]+O\big(n^{-3/2}\big)\\
        &=\binom{4}{2}\frac{n(n-1)}{2n^2}+\frac{1}{n}\E X^4 -2\frac{1}{n^3}\sum_{\substack{i,j=1\\i\neq j }}^n \bigg[2*2\E\big(X_i^3 X_j (X_j^2-1)\big)+ 2 \binom{3}{1}\E\big(X_i^2 (X_i^2-1)X_j^2\big) \bigg]\\
        &+3\frac{1}{n^4}\sum_{\substack{i,j=1\\i\neq j }}^n O\bigg(\E\big(X_i^3 X_j (X_j^2-1)^2\big)+\E\big(X_i^2(X_i^2-1) X_j^2 (X_j^2-1)\big)\\
        &+ \E\big(X_i^2 (X_i^2-1)^2X_j^2\big) + \E\big(X_i^4 (X_i^2-1)^2 \big)+ \E\big(X_i^3 (X_i^2-1) X_j(X_j^2-1)\big) \bigg)\\
        &+3\frac{1}{n^4}\sum_{i,j,k=1}^n\bigg[\binom{3}{1} \E\big(X_i^2 X_j^2 (X_k^2-1)^2\big)+4\binom{3}{1}\E\big(X_i^2 X_j (X_j^2-1) X_k(X_k^2-1)\big)\bigg]\\
        &+3\frac{1}{n^4}\sum_{i=1}^n \E\big(X_i^4(X_i^2-1)^2\big) +O\big(n^{-3/2}\big)\\
        &=3+\frac{1}{n}\big[\E X^4-3\big] -2 \frac{1}{n}\Big[ 4\E^2 X^3 +6 \big(\E X^4 -1\big)\Big]+ 3\frac{1}{n}\Big[3 \big(\E X^4 -1\big)+12 \E^2 X^3   \Big]+O\big(n^{-3/2}\big)\\
        &=3+\frac{1}{n}\big[-2\E X^4 +28 \E^2 X^3 \big]+O\big(n^{-3/2}\big).
    \end{align*}
    Before we can compute approximations for the cumulants of $T_n$ we recall the following theorem from \cite{edgeworth_hall_book}:
    \begin{theorem}\label{thm:form_of_cumulants_of_taylor_expansion}
        Let $\textbf{Z}=\sqrt{n}(\Bar{X}-\mu)$, where $\Bar{X}=\frac{1}{n}\sum_{i=1}^nX_i$ and $X_1,\ldots, X_n$ are i.i.d.\ random vectors with finite $j$-th moments and mean $\mu$. Set
        \begin{align*}
            U_{n,r}&=\sum_{i=1}^d b_i Z^{(i)}+n^{-1/2} \sum_{i_1=1}^d\sum_{i_2=1}^d b_{i_1} b_{i_2} Z^{(i_1)} Z^{(i_2)}+\ldots\\
            &\quad+n^{-r/2}\sum_{i_1=1}^d \cdots \sum_{i_r=1}^d b_{i_1}\cdots b_{i_r} Z^{(i_1)}\cdots Z^{(i_r)}
        \end{align*}
        for arbitrary but fixed constants $b$. Then the $j$-th cumulant of $U_{n,r}$ has the form
        \begin{align*}
            \kappa_{j,n,r}=n^{-(j-2)/2}\big(k_{j,1}+n^{-1} k_{j,2}+n^{-2}k_{j,3}+\ldots\big),
        \end{align*}
        where the constants $k_{j,l}$ depend only on the $b$'s, on the moments of $\textbf{X}$ up to the $j$-th and on $r$, and where the series contains only a finite number (not depending on $n$) of nonzero terms. The values of $k_{j,l}$ for $l\leq r+2-j$ do not depend on $r$.
    \end{theorem}
    \begin{proof}
        See \cite[pp.~59--65]{edgeworth_hall_book}.
    \end{proof}
    By this theorem the approximations for the cumulants of odd order contain only half-integer powers of $n$, while those of even order contain only integer powers of $n$. This will enable us to improve the order of the error terms of $\kappa_{1,n}, \kappa_{2,n}, \kappa_{4,n}$ from $n^{-1}, n^{-3/2}, n^{-3/2}$ to $n^{-3/2}, n^{-2}, n^{-2}$.
    \begin{eqnarray*}
        &\kappa_{1,n}&=\E T_n =-\frac{1}{2}\frac{1}{\sqrt{n}}\E X^3 +O(n^{-1})=-\frac{1}{2}\frac{1}{\sqrt{n}}\E X^3 +O(n^{-3/2})\\
        &\kappa_{2,n}&=\Var T_n =\E T_n^2 -\E^2(T_n)\\
        &&=1+2\frac{1}{n}\E^2 X^3 +O(n^{-3/2})-\Big(-\frac{1}{2}\frac{1}{\sqrt{n}}\E X^3 +O(n^{-1})\Big)^2\\
        &&=1+\frac{7}{4}\frac{1}{n}\E^2 X^3 +O(n^{-3/2})\\
        &&=1+\frac{7}{4}\frac{1}{n}\E^2 X^3 +O(n^{-2})\\
        &\kappa_{3,n}&=\E\big(T_n-\E T_n \big)^3=\E T_n^3 -3 \E T_n^2  \E T_n +3\E T_n  \E^2 T_n -\E^3 T_n \\
        &&=\E T_n^3 -3 \E T_n^2  \E T_n +2\E^3 T_n \\
        &&=-\frac{7}{2}\frac{1}{\sqrt{n}}\E X^3 +O(n^{-3/2})-3 \Big[1+2\frac{1}{n}\E^2 X^3 +O(n^{-3/2}) \Big] \Big[-\frac{1}{2}\frac{1}{\sqrt{n}}\E X^3 +O(n^{-3/2}) \Big]\\
        &&+2 \Big[-\frac{1}{2}\frac{1}{\sqrt{n}}\E X^3 +O(n^{-1}) \Big]^3  \\
        &&=-2\frac{1}{\sqrt{n}}\E X^3    +O(n^{-3/2})\\
        &\kappa_{4,n}&=\E\big(T_n-\E T_n \big)^4-3 \Var^2 T_n \\
        &&=\E T_n^4 -4 \E T_n^3 \E T_n +6 \E T_n^2 \E^2 T_n -3 \E^4 T_n -3 \kappa_{2,n}^2\\
        &&= 3+\frac{1}{n}\big[-2\E X^4 +28 \E^2 X^3  \big]+O(n^{-3/2})\\
        &&-4 \Big[-\frac{7}{2}\frac{1}{n^{1/2}}\E X^3 + O(n^{-3/2}\big) \Big]\Big[-\frac{1}{2}\frac{1}{\sqrt{n}}\E X^3 +O(n^{-3/2})\Big]\\
        &&+6\Big[ 1+ 2\frac{1}{n}\E^2 X^3  +O(n^{-3/2})\Big]\Big[-\frac{1}{2}\frac{1}{\sqrt{n}}\E X^3 +O(n^{-3/2}) \Big]^2\\
        &&-3\Big[-\frac{1}{2}\frac{1}{\sqrt{n}}\E X^3 +O(n^{-3/2}) \Big]^4-3 \Big[1+\frac{7}{4}\frac{1}{n}\E^2 X^3 +O(n^{-2}) \Big]^2\\
        &&=3+\frac{1}{n}\big[-2\E X^4 +28 \E^2 X^3  \big]-7\frac{1}{n}\E^2 X^3 +\frac{3}{2}\frac{1}{n}\E^2 X^3 \\
        &&-3-\frac{21}{2} \frac{1}{n}\E^2 X^3  +O(n^{-3/2})\\
        &&=\frac{1}{n} \big[-2 \E X^4 +12 \E^2 X^3  \big] +O(n^{-3/2})\\
        &&=\frac{1}{n} \big[-2 \E X^4 +12 \E^2 X^3  \big] +O(n^{-2}).
    \end{eqnarray*}
    Hence,
    \begin{eqnarray*}
        &k_{1,2}=-\frac{1}{2}\E X^3 , & k_{2,2}=\frac{7}{4}\E^2 X^3 ,\\
        & k_{3,1}=-2\E X^3 , & k_{4,1}=-2\E X^4 +12\E^2 X^3 .
    \end{eqnarray*}
    Using $(2.25)$ from \cite[p.~48]{edgeworth_hall_book} or collecting terms of order $n^{-1}$ in \eqref{eq:edgeworth_expanison_construction_2} (see \eqref{eq:self_norm_sum_2nd_order_edgeworth_polynomial}) we have
    \begin{align*}
        &\edgeworthpoly{2}{T_n}(D)\Phi(x)/\phi(x)=P_2^{T_n}(-D)\Phi(x)/\phi(x)\\
        &=-\bigg[\frac{1}{2}\big(k_{2,2}+k_{1,2}^2\big)He_1(x)+\frac{1}{24}\big( k_{4,1}+4k_{1,2}k_{3,1}\big)He_3(x)+\frac{1}{72}k_{3,1}^2 He_5(x)\bigg]\\
        &=-x\bigg[ \frac{1}{2}\big(k_{2,2}+k_{1,2}^2\big)+\frac{1}{24}\big( k_{4,1}+4k_{1,2}k_{3,1}\big)(x^2-3)+\frac{1}{72}k_{3,1}^2(x^4-10x^2+15)\bigg]\\
        &=-x\bigg[ \frac{1}{2}\bigg[\frac{7}{4}\E^2 X^3 +\frac{1}{4}\E^2 X^3 \bigg]+\frac{1}{24}\big[ -2\E X^4 +12\E^2 X^3 +4 \E^2 X^3 \big](x^2-3)\\
        &\quad+\frac{4}{72}\E^2 X^3(x^4-10x^2+15)\bigg]\\
        &=-x\bigg[ \E^2 X^3 +\frac{1}{24}\big[ -2\E X^4 +16\E^2 X^3  \big](x^2-3)+\frac{1}{18}\E^2 X^3 (x^4-10x^2+15)\bigg]\\
        &=-x\bigg[-\frac{1}{12} \E X^4 (x^2-3)+\frac{1}{18} \E^2 X^3 (x^4+2 x^2-3) \bigg].
    \end{align*}

\subsubsection{The third and fourth order}\label{sec:third_and_fourth_order_edgeworth_self_norm}

We proceed as in the case of the second order. The $k$-th derivative of $f(x)=(1+x)^{-1/2}$ is
\begin{align*}
    f^{(k)}(x)=(-1)^k\frac{1}{(1+x)^{(2k+1)/2}} \frac{1}{2}\frac{3}{2}\cdots \frac{2k-1}{2}.
\end{align*}
Hence, the Taylor expansion of order $4$ of $f$ at $0$ for $x\geq 0$ is given by
\begin{align*}
    \frac{1}{\sqrt{1+x}}&=1-\frac{1}{2} x + \frac{3}{8} x^2- \frac{1}{3!} \frac{15}{8} x^3+ \frac{1}{4!} \frac{105}{16}x^4+O(x^5)\\
    &=1-\frac{1}{2} x + \frac{3}{8} x^2-  \frac{5}{16} x^3+ \frac{35}{128}x^4+O(x^5).
\end{align*}
Thus
\begin{align*}
    T_n&=\frac{\sum_{i=1}^n X_i}{\sqrt{\sum_{i=1}^nX_i^2}}=\frac{\frac{1}{\sqrt{n}}\sum_{i=1}^n X_i}{\sqrt{1+\frac{1}{n}\sum_{i=1}^n(X_i^2-1)}}\\
    &=S_n \bigg(1-\frac{1}{2}\frac{1}{n} \sum_{i=1}^n (X_i^2-1)+ \frac{3}{8}\bigg(\frac{1}{n}\sum_{i=1}^n(X_i^2-1)\bigg)^2- \frac{5}{16}\bigg(\frac{1}{n}\sum_{i=1}^n (X_i^2-1)\bigg)^3\\
    &\quad + \frac{35}{128}\bigg(\frac{1}{n}\sum_{i=1}^n (X_i^2-1)\bigg)^4+ O_p\big(n^{-5/2}\big) \bigg).
\end{align*}
Next we can calculate the moments of $T_n$ by the same arguments as for the second-order expansion:
\begin{align*}
    \E T_n &= -  \frac{1}{2}\frac{1}{\sqrt{n}} \E X^3+ \frac{3}{8} \frac{1}{n^{3/2}} \Big( -\frac{5}{2} \E X^3 \E X^4 + \frac{1}{2} \E X^3 + \E X^5 \Big)+O\big(n^{-5/2}\big),\\
    \E T_n^2&= 1+ 2 \frac{1}{n} \E^2 X^3 + 2 \frac{1}{n^2} \Big(6 \E^2 X^3 \E X^4 - \E^2 X^3-3 \E X^3 \E X^5 \Big)+O\big( n^{-5/2}\big)\\
    \E T_n^3&= -\frac{7}{2} \frac{1}{\sqrt{n}} \E X^3 + \frac{3}{8}\frac{1}{n^{3/2}} \Big(-35 \E^3 X^3-\frac{35}{2} \E X^3 \E X^4+\frac{7}{2} \E X^3 +11 \E X^5 \Big)+O\big( n^{-5/2}\big)\\
    \E T_n^4&=  3 + 2 \frac{1}{n} \Big(14 \E^2 X^3- \E X^4 \Big) + 2 \frac{1}{n^2}\Big(60 \E^4 X^3+ 84 \E^2 X^3 \E X^4-14 \E^2 X^3\\
    &\quad - 54\E X^3 \E X^5- 3 \E^2 X^4 + \E X^4 + 2 \E X^6 \Big) +O\big( n^{-5/2}\big)\\
    \E T_n^5&= -\frac{55}{2} \frac{1}{\sqrt{n}} \E X^3+ \frac{1}{4} \frac{1}{n^{3/2}} \Big( -1225 \E^3 X^3 - \frac{425}{4} \E X^3 \E X^4+ \frac{165}{4}\E X^3\\
    &\quad +\frac{333}{2} \E X^5\Big) +O\big( n^{-5/2}\big)\\
    \E T_n^6&= 15+ 10 \frac{1}{n}\Big(37 \E^2 X^3-3\E X^4 \Big)+ 2 \frac{1}{n^2} \Big(2100 \E^4 X^3+ 930 \E^2 X^3 \E X^4-185 \E^2 X^3\\
    &\quad - 849 \E X^3 \E X^5-45 \E^2 X^4+15 \E X^4+38 \E X^6\Big) +O\big( n^{-5/2}\big).
\end{align*}

Now we compute the cumulants of $T_n$:
\begin{align*}
    \kappa_{1,n}&=\E T_n =-\frac{1}{2}\frac{1}{\sqrt{n}}\E X^3 + \frac{3}{8} \frac{1}{n^{3/2}} \Big( -\frac{5}{2} \E X^3 \E X^4 + \frac{1}{2} \E X^3 + \E X^5 \Big)+O\big(n^{-5/2}\big)\\
    \kappa_{2,n}&=\Var T_n=\E T_n^2 -\E^2(T_n)\\
    &=1+\frac{7}{4}\frac{1}{n}\E^2 X^3+ \frac{1}{8} \frac{1}{n^2} \Big(\frac{177}{2}\E^2 X^3 \E X^4- \frac{29}{2} \E^2 X^3- 45 \E X^3 \E X^5 \Big) +O(n^{-5/2})\\
    \kappa_{3,n}&=\E\big(T_n-\E T_n \big)^3=\E T_n^3 -3 \E T_n^2  \E T_n +2\E^3 T_n  \\
    &=-2\frac{1}{\sqrt{n}}\E X^3 + \frac{1}{n^{3/2}} \Big(-\frac{83}{8} \E^3 X^3-\frac{15}{4} \E X^3 \E X^4+\frac{3}{4} \E X^3 +3 \E X^5 \Big)   +O(n^{-5/2})\\
    \kappa_{4,n}&=\E T_n^4 -4 \E T_n^3 \E T_n +6 \E T_n^2 \E^2 T_n -3 \E^4 T_n -3 \kappa_{2,n}^2\\
    &=\frac{1}{n} \Big(-2 \E X^4 +12 \E^2 X^3  \Big)+ \frac{1}{n^2}\Big(\frac{699}{8} \E^4 X^3+ 81 \E^2 X^3 \E X^4 - 13 \E^2 X^3\\
    &\quad - 63 \E X^3 \E X^5 - 6 \E^2 X^4+ 2 \E X^4+ 4\E X^6\Big) +O(n^{-5/2})\\
    \kappa_{5,n}&= \frac{1}{n^{3/2}} \Big(-105 \E^3 X^3+20\E X^3 \E X^4 +6 \E X^5\Big)+O(n^{-5/2})\\
    \kappa_{6,n}&=2\frac{1}{n^2}\Big(600 \E^4 X^3-75 \E^2 X^3 \E X^4-5 \E^2 X^3 -105 \E X^3 \E X^5 + 8 \E X^6 \Big)+O(n^{-5/2}).
\end{align*}
This decomposition with respect to the order of $n$ now proves that
\renewcommand{\arraystretch}{2}
\begin{align*}
\begin{array}{l@{\qquad\qquad}l}
    k_{1,2}= -\frac{1}{2}\E X^3, & \qquad\qquad k_{1,3}=\frac{3}{8} \Big( -\frac{5}{2} \E X^3 \E X^4 + \frac{1}{2} \E X^3 + \E X^5 \Big) \\
    k_{2,2}=\frac{7}{4}\E^2 X^3, & \qquad\qquad k_{2,3}=\frac{1}{8}  \Big(\frac{177}{2}\E^2 X^3 \E X^4- \frac{29}{2} \E^2 X^3- 45 \E X^3 \E X^5 \Big) \\
    k_{3,1}=-2\E X^3, &\qquad\qquad k_{3,2}= \Big(-\frac{83}{8} \E^3 X^3-\frac{15}{4} \E X^3 \E X^4+\frac{3}{4} \E X^3 +3 \E X^5 \Big)\\
\multicolumn{2}{l}{
\begin{aligned}[t]
    &k_{4,1}=-2 \E X^4 +12 \E^2 X^3\\[2ex]
    &k_{4,2}=\frac{699}{8} \E^4 X^3+ 81 \E^2 X^3 \E X^4 - 13 \E^2 X^3- 63 \E X^3 \E X^5 - 6 \E^2 X^4+ 2 \E X^4+ 4\E X^6\\[2ex]
    &k_{5,1}= -105 \E^3 X^3+20\E X^3 \E X^4 +6 \E X^5\\[2ex]
    &k_{6,1}=2\Big(600 \E^4 X^3-75 \E^2 X^3 \E X^4-5 \E^2 X^3 -105 \E X^3 \E X^5 + 8 \E X^6 \Big).
\end{aligned} 
}
\end{array}
\end{align*}
Therefore, by using \eqref{eq:self_norm_sum_3rd_order_edgeworth_polynomial}, \eqref{eq:self_norm_sum_4th_order_edgeworth_polynomial} and this result
\begin{align*}
    &\edgeworthpoly{3}{T_n}(D)\Phi(x)/\phi(x)=P_3^{T_n}(-D)\Phi(x)/\phi(x)\\
    &=-k_{1,3}+\Big(\frac{1}{6}k_{3,2}+\frac{1}{2}k_{1,2}k_{2,2}+\frac{1}{6}k_{1,2}^3 \Big)(-1)^3\big(x^2-1\big)+\Big(\frac{1}{120} k_{5,1}+\frac{1}{12}k_{2,2}k_{3,1}+\frac{1}{24}k_{4,1}k_{1,2}\notag\\
    &\quad+\frac{1}{12} k_{1,2}^2k_{3,1}\Big)(-1)^5\big( x^4-6x^2+3\big)+\Big(\frac{1}{144}k_{4,1}k_{3,1}+\frac{1}{72}k_{1,2}k_{3,1}^2\Big)(-1)^7\big( x^6-15x^4+45x^2-15\big)\\
    &\quad +\frac{1}{1296} k_{3,1}^3 (-1)^9\big( x^8-28x^6+210x^4-420x^2+105\big)\\
    &=x^8  \frac{\E^3 X^3}{162}  + 
    x^6 \bigg( \frac{7 }{324}\E^3 X^3 - \frac{1}{36}\E X^3 \E X^4 \bigg) + 
    x^4 \bigg( -\frac{35 }{216}\E^3 X^3 + \frac{5 }{24}\E X^3 \E X^4 - \frac{1}{20}\E X^5 \bigg)\\
    &\quad +x^2 \bigg( -\frac{175 }{432}\E^3 X^3 + \frac{5 }{8}\E X^3 \E X^4 - \frac{1}{8}\E X^3 - \frac{1}{5}\E X^5 \bigg) \\
    &\quad + 
    \bigg( -\frac{35 }{432}\E^3 X^3 + \frac{5 }{48}\E X^3 \E X^4 -\frac{1 }{16}\E X^3 - \frac{1 }{40}\E X^5 \bigg)
\end{align*}
and 
\begin{align*}
    &\edgeworthpoly{4}{T_n}(D)\Phi(x)/\phi(x)=P_4^{T_n}(-D)\Phi(x)/\phi(x)\\
    &=-\bigg[\Big(\frac{1}{2}k_{2,3}+ k_{1,3}k_{1,2} \Big)x+\Big( \frac{1}{24}k_{4,2}+\frac{1}{6}k_{1,3}k_{3,1}+\frac{1}{6}k_{3,2}k_{1,2}+\frac{1}{8}k_{2,2}^2+\frac{1}{4}k_{1,2}^2k_{2,2}\notag\\
    &\quad+\frac{1}{24}k_{1,2}^4 \Big)\big(x^3-3x \big)+\Big(\frac{1}{720}k_{6,1}+\frac{1}{36}k_{3,2}k_{3,1}+\frac{1}{120}k_{5,1}k_{1,2}+\frac{1}{48}k_{2,2}k_{4,1}+\frac{1}{48}k_{1,2}^2k_{4,1}\notag\\
    &\quad+\frac{1}{12}k_{1,2}k_{3,1}k_{2,2}+\frac{1}{36}k_{1,2}^3k_{3,1} \Big)\big(x^5-10x^3+15x\big)+\Big(\frac{1}{720} k_{5,1} k_{3,1}\notag\\
    &\quad+\frac{1}{1152}k_{4,1}^2+\frac{1}{144}k_{1,2}k_{3,1}k_{4,1}+\frac{1}{144}k_{3,1}^2k_{2,2}+\frac{1}{144}k_{1,2}^2k_{3,1}^2\Big)\big(x^7-21x^5+105x^3-105x \big)\notag\\
    &\quad+ \Big(\frac{1}{1728}k_{3,1}^2k_{4,1}+\frac{1}{1296}k_{1,2}k_{3,1}^3 \Big)\big(x^9-36x^7+378x^5-1260x^3+945x \big)\\
    &\quad+\frac{1}{31104}k_{3,1}^4\big(x^{11}-55x^9+990x^7-6930x^5+17325x^3-10395x \big)\bigg]\\
    &=-x^{11}\frac{1 }{1944}\E^4 X^3 + x^9 \bigg( -\frac{5 }{1944}\E^4 X^3 + \frac{1}{216} \E^2 X^3 \E X^4\bigg) \\
    &\quad+ x^7 \bigg( \frac{5 }{108}\E^4 X^3 - \frac{1}{18}\E^2 X^3 \E X^4 + \frac{1}{60}\E X^3 \E X^5 - \frac{1}{288}\E^2 X^4 \bigg) \\
    &\quad+ x^5 \bigg( \frac{25 }{108}\E^4 X^3 - \frac{5 }{12}\E^2 X^3 \E X^4 + \frac{1}{18}\E^2 X^3 + \frac{2 }{15} \E X^3 \E X^5 + \frac{7 }{96}\E^2 X^4 - \frac{1}{45}\E X^6 \bigg) \\
    &\quad+ x^3 \bigg( -\frac{5 }{216}\E^4 X^3 + \frac{1}{6}\E^2 X^3 \E X^4 + \frac{1}{9}\E^2 X^3 - \frac{1}{12}\E X^3 \E X^5 - \frac{11 }{96}\E^2 X^4 - \frac{1}{12}\E X^4 + \frac{1}{18}\E X^6 \bigg) \\
    &\quad+ x \bigg( -\frac{35 }{72}\E^4 X^3 + \frac{29 }{24}\E^2 X^3 \E X^4 - \frac{1}{6}\E^2 X^3 - \frac{1}{2}\E X^3 \E X^5 - \frac{37 }{96}\E^2 X^4 + \frac{1}{4}\E X^4 + \frac{1}{6} \E X^6\bigg).
\end{align*}

\subsection{Edgeworth expansion for studentized sums}\label{sec:appendix_studentized}

We only state the first- and second-order expansions for the statistic $\frac{S_n}{\hat{s}_n}$, where 
\begin{align*}
    \hat{s}_n=\sqrt{\frac{1}{n}\sum_{i=1}^n \Big( X_i-\frac{1}{n}\sum_{j=1}^n X_j \Big)^2}.
\end{align*}
The estimator $\hat{s}_n$ carries the factor $1/n$, whereas the statistic $t_{n,k}$ of Section \ref{sec:student} carries the factor $1/(n-1)$. We can assume without loss of generality that $\sigma^2=1$, because
\begin{align*}
    \frac{S_n}{\hat{s}_n}&=\frac{\frac{1}{\sqrt{n}}\sum_{i=1}^n X_i/\sigma}{\sqrt{\frac{1}{n}\sum_{i=1}^n \Big(X_i/\sigma -\frac{1}{n}\sum_{j=1}^n X_j/\sigma \Big)^2}}.
\end{align*}
For the proof we refer to \cite[pp.~70--74]{edgeworth_hall_book}. Here
\begin{align*}
    &\chi_4=\frac{1}{\sigma^4} \E X^4 -3\\
    &\mu_3=\frac{1}{\sigma^{3}} \E X^3 .
\end{align*}
We have
\begin{align*}
    \P\Big(\frac{S_n}{\hat{s}_n}\leq x\Big)&=\Phi(x)+\frac{1}{\sqrt{n}}\edgeworthpoly{1}{}(D)\Phi(x)+\frac{1}{n}\edgeworthpoly{2}{}(D)\Phi(x)+o\big(n^{-1}\big)\\
    &=\Phi(x)+\frac{1}{\sqrt{n}}q_1(x)\phi(x)+\frac{1}{n}q_2(x)\phi(x)+o\big(n^{-1}\big),
\end{align*}
where
\begin{align*}
        q_1(x)= \frac{\mu_3}{6}\big[2 x^2 +  1 \big]
    \end{align*}
and
\begin{align*}
        q_2(x)=\frac{1}{12} \chi_4 x(x^2-3)-\frac{1}{18}\mu_3^2 x(x^4+2x^2-3) - \frac{1}{4}x(x^2+3).
    \end{align*}

\section{Additional simulations}\label{sec:appendix_simulations}

This appendix reports further results for the settings with non-uniform moments of Section \ref{sec:simulations}. As there, the tables show the simulated probabilities $\P\big(\max_{1\leq k \leq d} T_{n,k} > \hat{q}_{1-\alpha}\big)$ for $\alpha\in\lbrace 0.2, 0.1, 0.05\rbrace$, and the notation for the processes is the same.


\subsection{Independent blocks}

\subsubsection{n=20, d=800}
\begin{center}
    \begin{tabular}{c|c|c|c}
    \textbf{Empirical bootstrap}&  0.2 & 0.1 & 0.05\\
    \hline
    0.1*$\mathcal{N}(0,1)+0.9*\Gamma(4,3)$  & 0.31495 & 0.17930 & 0.10480
\\
     0.3*$\mathcal{N}(0,1)+0.7*\Gamma(4,3)$ &  0.56075 & 0.38435 & 0.25980

 \\
     0.5*$\mathcal{N}(0,1)+0.5*\Gamma(4,3)$ & 0.78125 & 0.62480 & 0.47845

 \\
     0.7*$\mathcal{N}(0,1)+0.3*\Gamma(4,3)$  & 0.89175 & 0.75590 & 0.59075
  \\
     0.9*$\mathcal{N}(0,1)+0.1*\Gamma(4,3)$ & 0.50445 & 0.29005 & 0.15785

\end{tabular}
\end{center}

\begin{center}
    \begin{tabular}{c|c|c|c}
    \textbf{Empirical bootstrap}&  0.2 & 0.1 & 0.05 \\
    \hline
    $0.2*\mathcal{N}(0,1)+0.4*\Gamma(4,3)+0.4*\mathrm{Weibull}(2,1)$ & 0.80500 & 0.66155 & 0.51795
\\
    $0.4*\mathcal{N}(0,1)+0.3*\Gamma(4,3)+0.3*\mathrm{Weibull}(2,1)$ & 0.89025 & 0.76440 & 0.61980

 \\
    $0.6*\mathcal{N}(0,1)+0.2*\Gamma(4,3)+0.2*\mathrm{Weibull}(2,1)$ & 0.83135 & 0.64165 & 0.44125

 \\
    $0.8*\mathcal{N}(0,1)+0.1*\Gamma(4,3)+0.1*\mathrm{Weibull}(2,1)$  & 0.52130 & 0.31270 & 0.17425
    \\
    \makecell{$0.25*\mathcal{N}(0,1)+0.25*\Gamma(4,3)$\\$ +0.25*\mathrm{Weibull}(2,1)+0.25*\mathrm{Beta}(4,2)$} & 0.9859 & 0.9514 & 0.8879
\end{tabular}
\end{center}

\begin{center}
    \begin{tabular}{c|c|c|c}
    \textbf{Empirical bootstrap}&  0.2 & 0.1 & 0.05 
\\
    \hline
    0.1*$\mathcal{N}(0,1)+0.9*\Gamma(2,0.5)$  & 0.26445 & 0.15235 & 0.08960

\\
     0.3*$\mathcal{N}(0,1)+0.7*\Gamma(2,0.5)$ & 0.31180 & 0.19015 & 0.11785

 \\
     0.5*$\mathcal{N}(0,1)+0.5*\Gamma(2,0.5)$ & 0.29965 & 0.17630 & 0.10155

 \\
     0.7*$\mathcal{N}(0,1)+0.3*\Gamma(2,0.5)$  &  0.26240 & 0.14475 & 0.08010

\\
     0.9*$\mathcal{N}(0,1)+0.1*\Gamma(2,0.5)$ & 0.21935 & 0.11515 & 0.05890

\end{tabular}
\end{center}

\begin{center}
    \begin{tabular}{c|c|c|c}
    \textbf{Empirical bootstrap}&  0.2 & 0.1 & 0.05 \\
    \hline
    $0.2*\mathcal{N}(0,1)+0.4*\Gamma(2,0.5)+0.4*\mathrm{Weibull}(2,1)$ & 0.3183 & 0.1840 & 0.1088

\\
    $0.4*\mathcal{N}(0,1)+0.3*\Gamma(2,0.5)+0.3*\mathrm{Weibull}(2,1)$ & 0.3056 & 0.1783 & 0.1039

 \\
    $0.6*\mathcal{N}(0,1)+0.2*\Gamma(2,0.5)+0.2*\mathrm{Weibull}(2,1)$ & 0.26695 & 0.14860 & 0.08220
 
 \\
    $0.8*\mathcal{N}(0,1)+0.1*\Gamma(2,0.5)+0.1*\mathrm{Weibull}(2,1)$  & 0.24015 & 0.12935 & 0.06840

    \\
    \makecell{$0.25*\mathcal{N}(0,1)+0.25*\Gamma(2,0.5)$\\$ +0.25*\mathrm{Weibull}(2,1)+0.25*\mathrm{Beta}(4,2)$} & 0.68425 & 0.52410 & 0.38770
\end{tabular}
\end{center}

\subsubsection{n=40, d=800}
\begin{center}
    \begin{tabular}{c|c|c|c}
    \textbf{Empirical bootstrap}&  0.2 & 0.1 & 0.05 \\
    \hline
    $0.5*\mathcal{N}(0,1)+0.5*t(8)$&0.20360 & 0.10105 & 0.05155

    \\
    $0.5*\mathcal{N}(0,1)+0.5*\Gamma(2,0.5) $& 0.2433 & 0.1402 & 0.0797
    \\
    $0.5*\mathcal{N}(0,1)+0.5*\Gamma(0.5,2)$ & 0.69175 & 0.52345 & 0.37790
    \\
    $0.5*\mathcal{N}(0,1)+0.5*Weibul(2,1)$ &0.20530 & 0.11000 & 0.05905

    \\
    $0.5*\mathcal{N}(0,1)+0.5*\mathrm{Beta}(4,2) $&0.53510 & 0.37620 &0.26565\\
    
    $0.5*\mathcal{N}(0,1)+0.5*\mathrm{Beta}(1,2)$ &0.24815 & 0.14515 & 0.08370
    \\
    $0.5*\mathcal{N}(0,1)+0.5*\mathrm{GARCH}(1,1)$ & 0.25135 & 0.13500 & 0.07285
    \\
\end{tabular}
\end{center}

\begin{center}
    \begin{tabular}{c|c|c|c}
    \textbf{Moment matching}&  0.2 & 0.1 & 0.05 \\
    \hline
    $0.5*\mathcal{N}(0,1)+0.5*t(8)$& 0.21215 & 0.10620 & 0.05460

    \\
    $0.5*\mathcal{N}(0,1)+0.5*\Gamma(2,0.5) $& 0.21460 & 0.11970 &0.06375
    \\
    $0.5*\mathcal{N}(0,1)+0.5*\Gamma(0.5,2)$ & 0.70175 & 0.53775&  0.39420
    \\
    $0.5*\mathcal{N}(0,1)+0.5*Weibul(2,1)$ & 0.17265 & 0.08805 & 0.04570

    \\
    $0.5*\mathcal{N}(0,1)+0.5*\mathrm{Beta}(4,2) $& 0.41510 & 0.26415 & 0.16245

    \\
    
    $0.5*\mathcal{N}(0,1)+0.5*\mathrm{Beta}(1,2)$ &0.17870 & 0.09010 & 0.04655

    \\
    $0.5*\mathcal{N}(0,1)+0.5*\mathrm{GARCH}(1,1)$ & 0.2249 & 0.1153 & 0.0602

    \\
\end{tabular}
\end{center}

\begin{center}
    \begin{tabular}{c|c|c|c}
    \textbf{Double bootstrap}&  0.2 & 0.1 & 0.05 \\
    \hline
    $0.5*\mathcal{N}(0,1)+0.5*t(8)$&0.28840 & 0.16010 & 0.08575

    \\
    $0.5*\mathcal{N}(0,1)+0.5*\Gamma(2,0.5) $& 0.32685 & 0.19540 & 0.11365
    \\
    $0.5*\mathcal{N}(0,1)+0.5*\Gamma(0.5,2)$ &0.36225 & 0.22360 & 0.13620
    \\
    $0.5*\mathcal{N}(0,1)+0.5*Weibul(2,1)$ &0.28220& 0.16135 & 0.08945

    \\
    $0.5*\mathcal{N}(0,1)+0.5*\mathrm{Beta}(4,2) $& 0.27760 &0.15690 & 0.08685

    \\
    
    $0.5*\mathcal{N}(0,1)+0.5*\mathrm{Beta}(1,2)$ & 0.27210 &0.15575  &0.08585

    \\
    $0.5*\mathcal{N}(0,1)+0.5*\mathrm{GARCH}(1,1)$ & 0.2782 & 0.1553 & 0.0826

    \\
\end{tabular}
\end{center}

\subsubsection{Change point detection, n=20, d=800}
\begin{center}
    \begin{tabular}{c|c|c|c}
    \textbf{Empirical bootstrap}&  0.2 & 0.1 & 0.05 \\
    \hline
    $0.5*\mathcal{N}(0,1)+0.5*t(8)$&  0.1951 & 0.0965 & 0.0500

    \\
    $0.5*\mathcal{N}(0,1)+0.5*\Gamma(4,3) $& 0.21500 & 0.11465 & 0.05785

    \\
    $0.5*\mathcal{N}(0,1)+0.5*Weibul(2,1)$ & 0.20315  &0.10360 & 0.05195

    \\
    $0.5*\mathcal{N}(0,1)+0.5*\mathrm{Beta}(4,2) $& 0.21420 & 0.11310 & 0.05955

    \\ 
    $0.5*\mathcal{N}(0,1)+0.5*\mathrm{GARCH}(1,1)$ & 0.19255 & 0.09825 & 0.04950

    \\
\end{tabular}
\end{center}

\subsection{Changing innovations}

\subsubsection{n=80, d=800}

\begin{center}
    \begin{tabular}{c|c|c|c}
    \textbf{Empirical bootstrap}&  0.2 & 0.1 & 0.05 \\
    \hline
    $0.5*\mathcal{N}(0,1)+0.5*t(8)$& 0.20435 & 0.10140 & 0.05000

    \\
    $0.5*\mathcal{N}(0,1)+0.5*\Gamma(2,0.5) $& 0.2084 & 0.1131 & 0.0622
    \\
    $0.5*\mathcal{N}(0,1)+0.5*Weibul(2,1)$ & 0.17970 & 0.09115 & 0.04655

    \\
    $0.5*\mathcal{N}(0,1)+0.5*\mathrm{Beta}(4,2) $& 0.3762 & 0.2320 & 0.1426
  
\end{tabular}
\end{center}

\begin{center}
    \begin{tabular}{c|c|c|c}
    \textbf{Moment matching}&  0.2 & 0.1 & 0.05 \\
    \hline
    $0.5*\mathcal{N}(0,1)+0.5*t(8)$&0.21305 & 0.10745 & 0.05620

    \\
    $0.5*\mathcal{N}(0,1)+0.5*\Gamma(2,0.5) $& 0.21250 & 0.11790 & 0.06295
    \\
    $0.5*\mathcal{N}(0,1)+0.5*Weibul(2,1)$ &0.17125 & 0.08640 & 0.04385

    \\
    $0.5*\mathcal{N}(0,1)+0.5*\mathrm{Beta}(4,2) $& 0.41780 & 0.25965  &0.16075
\end{tabular}
\end{center}

\begin{center}
    \begin{tabular}{c|c|c|c}
    \textbf{Double bootstrap}&  0.2 & 0.1 & 0.05 \\
    \hline
    $0.5*\mathcal{N}(0,1)+0.5*t(8)$&  0.19880 & 0.10025 & 0.04910

    \\
    $0.5*\mathcal{N}(0,1)+0.5*\Gamma(2,0.5) $& 0.23365 & 0.12485 & 0.06570

    \\
    $0.5*\mathcal{N}(0,1)+0.5*Weibul(2,1)$ & 0.20750 & 0.10715 & 0.05320

    \\
    $0.5*\mathcal{N}(0,1)+0.5*\mathrm{Beta}(4,2) $&  0.16690 & 0.08160 & 0.03825

\end{tabular}
\end{center}

\subsubsection{n=100, d=800}

\begin{center}
    \begin{tabular}{c|c|c|c}
    \textbf{Empirical bootstrap}&  0.2 & 0.1 & 0.05 
\\
    \hline
    0.1*$\mathcal{N}(0,1)+0.9*\Gamma(4,3)$  & 0.2519 & 0.1361 & 0.0706
\\
     0.3*$\mathcal{N}(0,1)+0.7*\Gamma(4,3)$ & 0.36905 & 0.22285 & 0.13310 
 \\
     0.5*$\mathcal{N}(0,1)+0.5*\Gamma(4,3)$ & 0.50910 & 0.33835 & 0.21525

 \\
     0.7*$\mathcal{N}(0,1)+0.3*\Gamma(4,3)$  & 0.67495 & 0.49500 & 0.35220 
\\
     0.9*$\mathcal{N}(0,1)+0.1*\Gamma(4,3)$ & 0.77995 & 0.60175 & 0.43700

\end{tabular}
\end{center}

\begin{center}
    \begin{tabular}{c|c|c|c}
    \textbf{Empirical bootstrap}&  0.2 & 0.1 & 0.05 \\
    \hline
    $0.2*\mathcal{N}(0,1)+0.4*\Gamma(4,3)+0.4*\mathrm{Weibull}(2,1)$ & 0.50570 & 0.33325  &0.21230
\\
    $0.4*\mathcal{N}(0,1)+0.3*\Gamma(4,3)+0.3*\mathrm{Weibull}(2,1)$ & 0.63265 & 0.45305 & 0.31270

 \\
    $0.6*\mathcal{N}(0,1)+0.2*\Gamma(4,3)+0.2*\mathrm{Weibull}(2,1)$ & 0.74380 & 0.57385 & 0.42725

 \\
    $0.8*\mathcal{N}(0,1)+0.1*\Gamma(4,3)+0.1*\mathrm{Weibull}(2,1)$  & 0.78060 & 0.60590 & 0.44235

    \\
    \makecell{$0.25*\mathcal{N}(0,1)+0.25*\Gamma(4,3)$\\$ +0.25*\mathrm{Weibull}(2,1)+0.25*\mathrm{Beta}(4,2)$} & 0.77895 & 0.62425 & 0.47810

\end{tabular}
\end{center}

\begin{center}
    \begin{tabular}{c|c|c|c}
    \textbf{Empirical bootstrap}&  0.2 & 0.1 & 0.05 
\\
    \hline
    0.1*$\mathcal{N}(0,1)+0.9*\Gamma(2,0.5)$  &  0.19760 & 0.10110 & 0.05375

\\
     0.3*$\mathcal{N}(0,1)+0.7*\Gamma(2,0.5)$ & 0.20405 & 0.10700 & 0.05890

 \\
     0.5*$\mathcal{N}(0,1)+0.5*\Gamma(2,0.5)$ & 0.19955 & 0.10460 & 0.05490

 \\
     0.7*$\mathcal{N}(0,1)+0.3*\Gamma(2,0.5)$  & 0.19785 & 0.10365 & 0.05285
\\
     0.9*$\mathcal{N}(0,1)+0.1*\Gamma(2,0.5)$ &  0.19870 & 0.09865 & 0.04980

\end{tabular}
\end{center}

\begin{center}
    \begin{tabular}{c|c|c|c}
    \textbf{Empirical bootstrap}&  0.2 & 0.1 & 0.05 \\
    \hline
    $0.2*\mathcal{N}(0,1)+0.4*\Gamma(2,0.5)+0.4*\mathrm{Weibull}(2,1)$ & 0.22440 & 0.11805 & 0.06435
\\
    $0.4*\mathcal{N}(0,1)+0.3*\Gamma(2,0.5)+0.3*\mathrm{Weibull}(2,1)$ & 0.19915 & 0.10390 & 0.05555
 \\
    $0.6*\mathcal{N}(0,1)+0.2*\Gamma(2,0.5)+0.2*\mathrm{Weibull}(2,1)$ & 0.19155 & 0.09760 & 0.04915
 \\
    $0.8*\mathcal{N}(0,1)+0.1*\Gamma(2,0.5)+0.1*\mathrm{Weibull}(2,1)$  & 0.19345 & 0.09690 & 0.04755

    \\
    \makecell{$0.25*\mathcal{N}(0,1)+0.25*\Gamma(2,0.5)$\\$ +0.25*\mathrm{Weibull}(2,1)+0.25*\mathrm{Beta}(4,2)$} & 0.35345 & 0.21485 & 0.13010
\end{tabular}
\end{center}

\subsubsection{n=20, d=4000}

\begin{center}
    \begin{tabular}{c|c|c|c}
    \textbf{Empirical bootstrap}&  0.2 & 0.1 & 0.05 
\\
    \hline
    0.1*$\mathcal{N}(0,1)+0.9*\Gamma(4,3)$  & 0.38610 & 0.23395 & 0.13825
\\
     0.3*$\mathcal{N}(0,1)+0.7*\Gamma(4,3)$ & 0.73720 & 0.55285 & 0.39720
 \\
     0.5*$\mathcal{N}(0,1)+0.5*\Gamma(4,3)$ & 0.95020 & 0.86015 & 0.73180

 \\
     0.7*$\mathcal{N}(0,1)+0.3*\Gamma(4,3)$  &  0.9838 & 0.9142 & 0.7711
\\
     0.9*$\mathcal{N}(0,1)+0.1*\Gamma(4,3)$ & 0.52665 & 0.30205 & 0.16730

\end{tabular}
\end{center}

\begin{center}
    \begin{tabular}{c|c|c|c}
    \textbf{Empirical bootstrap}&  0.2 & 0.1 & 0.05 \\
    \hline
    $0.2*\mathcal{N}(0,1)+0.4*\Gamma(4,3)+0.4*\mathrm{Weibull}(2,1)$ & 0.96570 & 0.89765 &  0.79310

\\
    $0.4*\mathcal{N}(0,1)+0.3*\Gamma(4,3)+0.3*\mathrm{Weibull}(2,1)$ & 0.98845  &0.94215 & 0.83855

 \\
    $0.6*\mathcal{N}(0,1)+0.2*\Gamma(4,3)+0.2*\mathrm{Weibull}(2,1)$ & 0.92580 & 0.75360  &0.53935
 \\
    $0.8*\mathcal{N}(0,1)+0.1*\Gamma(4,3)+0.1*\mathrm{Weibull}(2,1)$  & 0.57040 & 0.34065 & 0.19500

    \\
    \makecell{$0.25*\mathcal{N}(0,1)+0.25*\Gamma(4,3)$\\$ +0.25*\mathrm{Weibull}(2,1)+0.25*\mathrm{Beta}(4,2)$} & 1.0000 & 0.9993 & 0.9947
\end{tabular}
\end{center}

\subsubsection{Change point detection, n=20, d=800}

\begin{center}
    \begin{tabular}{c|c|c|c}
    \textbf{Empirical bootstrap}&  0.2 & 0.1 & 0.05 \\
    \hline
    $0.5*\mathcal{N}(0,1)+0.5*t(8)$& 0.19205 & 0.09705 & 0.04895

    \\
    $0.5*\mathcal{N}(0,1)+0.5*\Gamma(4,3) $  &0.21755 & 0.11655 & 0.05780
    \\
    $0.5*\mathcal{N}(0,1)+0.5*Weibul(2,1)$ &0.20360 & 0.10465 & 0.05195

    \\
    $0.5*\mathcal{N}(0,1)+0.5*\mathrm{Beta}(4,2) $&0.20580 & 0.10815 & 0.05715
    
\end{tabular}
\end{center}

\begin{center}
    \begin{tabular}{c|c|c|c}
    \textbf{Empirical bootstrap}&  0.2 & 0.1 & 0.05 
\\
    \hline
    0.1*$\mathcal{N}(0,1)+0.9*\Gamma(4,3)$  & 0.19595 & 0.10275 & 0.05365
\\
     0.3*$\mathcal{N}(0,1)+0.7*\Gamma(4,3)$ & 0.21575 & 0.11790 & 0.06330 
 \\
     0.5*$\mathcal{N}(0,1)+0.5*\Gamma(4,3)$ & 0.21755 & 0.11655 & 0.05780

 \\
     0.7*$\mathcal{N}(0,1)+0.3*\Gamma(4,3)$  & 0.2130 & 0.1112 & 0.0562
\\
     0.9*$\mathcal{N}(0,1)+0.1*\Gamma(4,3)$ &  0.21195 & 0.11010 & 0.05650

\end{tabular}
\end{center}

\begin{center}
    \begin{tabular}{c|c|c|c}
    \textbf{Empirical bootstrap}&  0.2 & 0.1 & 0.05 \\
    \hline
    $0.2*\mathcal{N}(0,1)+0.4*\Gamma(4,3)+0.4*\mathrm{Weibull}(2,1)$ & 0.18270 & 0.09655 & 0.05055

\\
    $0.4*\mathcal{N}(0,1)+0.3*\Gamma(4,3)+0.3*\mathrm{Weibull}(2,1)$ &  0.19990 & 0.10285 & 0.05300

 \\
    $0.6*\mathcal{N}(0,1)+0.2*\Gamma(4,3)+0.2*\mathrm{Weibull}(2,1)$ & 0.19530  &0.10175 &0.05335

 \\
    $0.8*\mathcal{N}(0,1)+0.1*\Gamma(4,3)+0.1*\mathrm{Weibull}(2,1)$  & 0.20210 & 0.10530 & 0.05515

    \\
    \makecell{$0.25*\mathcal{N}(0,1)+0.25*\Gamma(4,3)$\\$ +0.25*\mathrm{Weibull}(2,1)+0.25*\mathrm{Beta}(4,2)$} & 0.42950 &0.28150 & 0.17815

\end{tabular}
\end{center}

\section{Author contributions and use of AI}

The authors developed all the underlying ideas and proof strategies and established the results presented in this paper. AI tools (Fable~5.2 and Astra~6.3) were used to assist with the preparation of the manuscript and the assessment of the correctness of the proofs.

\paragraph{Previous presentations.}
Daniel Peer has previously presented these results at the following events.

\begin{enumerate}
    \item \emph{On the Edgeworth expansion of the maxima and the blessings of dimensionality}, ISNPS, Thessaloniki, Greece, June 2026.

    \item \emph{On the Edgeworth expansion of the maxima and the blessings of dimensionality} (poster presentation), Higher-Order Pattern-Discovery in High-Dimensional Data, Aarhus, Denmark, 30--31 March 2026.

    \item \emph{An approximation for the quantiles of the maxima}, International Conference on Econometrics and Statistics, Tokyo, Japan, August 2025.

    \item \emph{An approximation for the quantiles of the maxima}, German Probability and Statistics Days 2025, Dresden, Germany, March 2025.
\end{enumerate}

\end{document}